\documentclass[11pt, letterpaper]{amsart}

\calclayout

\usepackage[thinlines]{easytable}
\usepackage{graphicx}

\usepackage{amsmath,amssymb,amsfonts,amsthm,mathtools,mathrsfs}
\usepackage{enumitem}
\usepackage[margin=1in]{geometry}
\usepackage{microtype}

\usepackage[colorlinks=true]{hyperref}

\numberwithin{equation}{section}
\allowdisplaybreaks
\newtheorem{theorem}{Theorem}[section]
\newtheorem{proposition}[theorem]{Proposition}
\newtheorem{lemma}[theorem]{Lemma}
\newtheorem{corollary}[theorem]{Corollary}
\theoremstyle{definition}

\theoremstyle{remark}
\newtheorem{remark}[theorem]{Remark}
\newtheorem*{remark*}{Remark}

\newcommand{\Sp}{\operatorname{Sp}}
\newcommand{\SL}{\operatorname{SL}}
\newcommand{\GL}{\operatorname{GL}}
\newcommand{\SO}{\operatorname{SO}}
\renewcommand{\O}{\operatorname{O}}
\newcommand{\U}{\operatorname{U}}
\newcommand{\Ind}{\operatorname{Ind}}
\newcommand{\CT}{\operatorname{CT}}
\newcommand{\Lie}{\operatorname{Lie}}
\newcommand{\Q}{\mathbb Q}
\newcommand{\Z}{\mathbb Z}
\newcommand{\R}{\mathbb R}
\newcommand{\C}{\mathbb C}
\newcommand{\A}{\mathbb A}
\newcommand{\D}{\mathcal D}
\title[Vanishing near the virtual cohomological dimension]
{Vanishing near the virtual cohomological\\
dimension of $\Sp_{2n}(\Z)$}

\author{Taiwang Deng}
\address{Beijing Institute of Mathematical Sciences and Applications (BIMSA), Huairou District, 100084, Beijing, China}
\email{dengtaiw@bimsa.cn}
\date{}

\begin{document}

\begin{abstract}
We prove that
\[
 H^{n^2-i}(\Sp_{2n}(\Z);\Q)=0,\qquad n\ge1,\quad 0\le i<n.
\]
This answers a question of Br\"uck, Santos Rego and Sroka for
the integral symplectic groups.

Franke's comparison theorem reduces the assertion to proving that
each cuspidal support contributes to cohomology only in degrees
$q\le n(n-1)$. For the trivial cuspidal support we use
Franke's complex of compact duals. For the other supports we use
constant terms of Eisenstein series to group the inducing factors
into blocks of an intermediate Levi subgroup. The coefficient on
the symplectic block $\Sp_{2M}$ in Kostant's decomposition need
not be trivial. We relate its highest weight to a count of roots
outside the Levi subgroup. To bound the cohomological degree on
$\Sp_{2M}$, we compare $\U(M)$-types and study the kernels of
Eisenstein coefficient maps.
\end{abstract}

\maketitle

\tableofcontents

\section{Introduction}\label{sec:target}

\subsection{Background}
For $n\ge1$ put
\begin{equation}\label{eq:group}
 J=\begin{pmatrix}0&I_n\\-I_n&0\end{pmatrix},\qquad
 G_n=\Sp_{2n}=\{g\in\GL_{2n}:g^{\mathsf t}Jg=J\},\qquad
 \Gamma_n=G_n(\Z).
\end{equation}
Let
\[
 X_n=G_n(\R)/\U(n),\qquad Y_n=\Gamma_n\backslash X_n.
\]
Since $X_n$ is contractible and the stabilizers are finite,
$H^*(\Gamma_n;E)=H^*(Y_n;E)$ for $E=\Q,\C$.
The rational rank of $G_n$ is $n$. By Borel--Serre \cite{BS},
\begin{equation}\label{eq:dimensions}
 d_n=\dim_\R X_n=n(n+1),\qquad
 N_n=\operatorname{vcd}(\Gamma_n)=d_n-n=n^2.
\end{equation}
Thus $H^q(\Gamma_n;\Q)=0$ for $q>N_n$. How far does this
vanishing extend below $N_n$?

For $\SL_{n+1}(\Z)$, also of rational rank $n$, we proved in
\cite[Theorem~1.1]{DengGL} that
\[
 H^{\binom{n+1}{2}-i}(\SL_{n+1}(\Z);\Q)=0\qquad(0\le i<n).
\]
For $\Sp_{2n}(\Z)$, Br\"uck, Santos Rego and Sroka
\cite[Question~1.2]{BRS} asked whether
$H^{n^2-i}(\Gamma_n;\Q)$ vanishes for $0\le i<n$.

For the automorphic argument we pass to compact supports.
By Poincar\'e duality (Proposition~\ref{prop:duality}),
\[
 H^{n^2-i}(\Gamma_n;\C)^\vee
 \simeq H_c^{d_n-n^2+i}(Y_n;\C)=H_c^{n+i}(Y_n;\C).
\]
The vanishing above $N_n$ accounts for the degrees $j<n$.
The question is therefore equivalent to asking whether
\[
 H_c^j(Y_n;\C)=0\qquad(j<2n).
\]

\subsection{Main result and previous work}
\leavevmode\par\nobreak\noindent
In Theorem~\ref{thm:main}\textup{(ii)} we prove that for every $n\ge1$
and every integer $0\le i<n$,
\begin{equation}\label{eq:target}
 H^{n^2-i}(\Gamma_n;\Q)=0.
\end{equation}
Br\"uck, Santos Rego and Sroka proved the case $i=0$
\cite[Theorem~1.1]{BRS}, and Br\"uck, Patzt and Sroka proved
the case $i=1$ for $n\ge2$ \cite[Theorem~A]{BPS}.
For $n=3,4$ the result also follows from the computations of Hain
\cite[Theorem~1]{Hain} and Hulek--Tommasi \cite[Corollary~3]{HT},
respectively.

The range in \eqref{eq:target} is sharp for every $n$.
Indeed, $Y_n$ is the coarse moduli space over $\C$ of principally
polarized abelian varieties of dimension $n$. Let $\mathbb E$ be
the Hodge bundle on the corresponding moduli stack.
By van der Geer's description of the tautological ring
\cite[\S3]{HTTopology}, the square-free monomials in
$c_1(\mathbb E),\ldots,c_{n-1}(\mathbb E)$ are linearly independent
in $H^*(Y_n;\Q)$. In particular,
\[
 0\ne c_1(\mathbb E)\cdots c_{n-1}(\mathbb E)
 \in H^{n(n-1)}(Y_n;\Q)=H^{N_n-n}(\Gamma_n;\Q).
\]
For $n=1$ the empty product is $1$.

\subsection{The automorphic framework}
Let $\A$ be the ring of adeles of $\Q$. Put
\[
 K_\infty=\U(n),\qquad K_f=G_n(\widehat\Z),\qquad
 \mathfrak g=\Lie(G_n(\R)),\qquad
 \mathfrak g_\C=\mathfrak g\otimes_\R\C=\mathfrak{sp}_{2n}(\C).
\]
Let $J_0$ be the annihilator of the trivial representation in the
centre of $U(\mathfrak g_\C)$. As in \cite[\S2.3]{DengGL},
write $\mathcal A(G_n)$ for the space of automorphic forms on
$G_n(\Q)\backslash G_n(\A)$.
By Franke's comparison theorem \cite[Theorem~18]{Franke} and the
decomposition by cuspidal support \cite[\S\S1.3--1.4]{FS}, we have
(Proposition~\ref{prop:conditional})
\[
 H^q(\Gamma_n;\C)\simeq
 \bigoplus_{\mathfrak c}
 H^q(\mathfrak g,K_\infty;\mathcal A_{\mathfrak c}^{K_f}).
\]
Here $\mathfrak c$ runs over
the full-level cuspidal supports compatible with $J_0$, i.e.,
those with infinitesimal character represented by
$\rho_n=(n,n-1,\ldots,1)$. The corresponding summand
$\mathcal A_{\mathfrak c}$ of $\mathcal A(G_n)$ is spanned by the
values and derivatives of all finite orders of the regularized
Eisenstein series attached to $\mathfrak c$.

In Theorem~\ref{thm:main}\textup{(i)} we prove that
\[
 H^q(\mathfrak g,K_\infty;\mathcal A_{\mathfrak c}^{K_f})\ne0
 \quad\Longrightarrow\quad j:=d_n-q\ge2n.
\]
Since $d_n-2n=n(n-1)$, this gives \eqref{eq:target}.

Let $T\simeq\GL_1^n$ be the diagonal maximal torus of $G_n$.
The only support in the above sum with Levi subgroup $T$ is the
support of the trivial representation. Its cohomology lies in the
generalized eigenspace for the trivial Hecke character.
For this eigenspace we use Franke's spectral sequence of compact
duals \cite[\S3]{FrankeModel} in compactly supported cohomology.
Dualizing the first differential gives a bar complex.
After passing to the quotients in \eqref{eq:module-quotient},
the factors of ranks $a$ and $m$ coming from $\GL_a$ and
$\Sp_{2m}$ have internal degrees at least $2a-1$ and $2m$,
respectively. Thus for $a_1+\cdots+a_r+m=n$ a nonzero term
of bar degree $r$ and internal degree $h$ satisfies
\[
 h+r\ge\sum_{i=1}^r(2a_i-1)+2m+r=2n.
\]
This proves the required vanishing for the trivial support
(Theorem~\ref{thm:trivial}).

\subsection{The degree bound for nontrivial support}
For the other cuspidal supports we proceed in three steps.

\begin{enumerate}[label=\textup{(\arabic*)},leftmargin=2.2em]
\item \emph{Separate the inducing factors.}
By Lemma~\ref{lem:sp-coefficient-independence}, we may represent
$\mathfrak c$ by
\[
 \left(\mathop{\boxtimes}_{i=1}^a\pi_i|{\det}|_\A^{t_i^0}\right)
 \boxtimes\sigma,\qquad \sum_{i=1}^a r_i+m=n,
\]
where $\pi_i$ and $\sigma$ are unitary cuspidal representations of
$\GL_{r_i}(\A)$ and $\Sp_{2m}(\A)$, respectively. We take
$t_1^0\ge\cdots\ge t_a^0>0$ if $a>0$ and omit $\sigma$ if $m=0$.

By Proposition~\ref{prop:sp-nongeneric-candidate-walls}, the only
possible polar hyperplanes of the cuspidal constant terms through
$t^0$ involving two variables are
\[
 t_i-t_j=1\qquad(i<j,\ \pi_i\simeq\pi_j).
\]
Mark the points $t_i^0$ on the real line and join $t_j^0$ to $t_i^0$
by $[t_j^0,t_i^0]$ for each such pair with $t_i^0-t_j^0=1$.
For $m>0$ adjoin the interval starting at $0$ in
Lemma~\ref{lem:sp-general-tail-anchor}. It contains all $t_i^0$ for
which a pole in one variable is possible. For $m=0$ use the symmetric
subset of $\R$ defined after Lemma~\ref{lem:sp-degree-after-separation}.

Let $K_0$ be the connected component containing $0$ and
$K_1,\ldots,K_b$ the positive components in decreasing order.
As in \S\ref{eqn: subsection-separation-constant-term} and the
beginning of Section~\ref{sec:remaining}, the factors with
$t_j^0\in K_0$, together with $\sigma$ if $m>0$, give $\Sp_{2M}$.
Those with $t_j^0\in K_i$ give $\GL_{a_i}$, where
\[
 M=m+\sum_{t_j^0\in K_0}r_j,\qquad
 a_i=\sum_{t_j^0\in K_i}r_j\quad(1\le i\le b).
\]
Write $P=M_PN_P$ for the resulting parabolic, with
\[
 M_P=\GL_{a_1}\times\cdots\times\GL_{a_b}\times\Sp_{2M}.
\]
Taking the constant term along $P$ expresses
$\mathcal A_{\mathfrak c}^{K_f}$ in terms of normalized induction
from the coefficient modules on these factors
(Theorem~\ref{thm:sp-nongeneric-anchored-separation}).

\item \emph{Compute the complementary degree.}
Consider a nonzero $E_2$-term of total
degree $q$ in \eqref{eq:HS} arising from the summand indexed by
$v\in W^P$ in Kostant's decomposition. Let $q_i$ be its degree on
$(\mathfrak{sl}_{a_i},\O(a_i))$ and $q_0$ its degree on
$\Sp_{2M}$. By Lemma~\ref{lem:sp-degree-after-separation}, its
degree on the split centre of $M_P$ is zero. Hence
\[
 q=\ell_W(v)+\sum_{i=1}^b q_i+q_0,
\]
where $\ell_W(v)$ is the Coxeter length of the minimal representative
$v$ modulo the Weyl group of $M_P$. Hence
\[
 j=M(M+1)-q_0+
 \sum_{i=1}^b\left(\frac{a_i(a_i+1)}2-1-q_i\right)
 +\dim N_P-\ell_W(v)+b.
\]

\item \emph{Estimate the contribution of the symplectic factor.}
For the general linear factors we use the bounds of
\S\ref{sec:GL-inputs}, following \cite{DengGL}.
Suppose $M>0$.  Since $v\in W^P$, the last $M$
coordinates of $v^{-1}\rho_n$ satisfy $z_M>\cdots>z_1>0$.
The coefficient on $\Sp_{2M}$ has highest weight
\[
 \lambda=(z_M,\ldots,z_1)-\rho_M,\qquad
 |\lambda|=\sum_{i=1}^M(z_i-i).
\]
The absolute values of the coordinates of $v^{-1}\rho_n$ are
$1,\ldots,n$. Of the $z_i-1$ absolute values below $z_i$, exactly
$i-1$ occur on $\Sp_{2M}$. Thus $z_i-i$ counts the entries on the
general linear factors with absolute value less than $z_i$.

Combining this count with the bounds for the general linear
factors, Lemma~\ref{lem:sp-central-block-exterior-slack} gives
\[
 2\bigl(M(M+1)-q_0\bigr)+|\lambda|\ge4M+2
 \quad\Longrightarrow\quad j\ge2n.
\]
Thus a larger $|\lambda|$ allows a smaller lower bound for
$M(M+1)-q_0$. Let $\mathfrak p_{G_M}$ be the complexified tangent
space of $X_M$ at the base point and $E_\lambda$ the representation
of highest weight $\lambda$. We bound $M(M+1)-q_0$ using the
necessary condition
\[
 \operatorname{Hom}_{\U(M)}
 \bigl(\textstyle\bigwedge^{q_0}\mathfrak p_{G_M},
       \mathcal A_0\otimes E_\lambda\bigr)\ne0,
\]
where $\mathcal A_0$ is the coefficient module on $\Sp_{2M}$
(Proposition~\ref{prop:sp-general-tail-compact}).
When the symplectic block is induced from characters and one
elliptic cuspidal factor, we also use the kernel of the Eisenstein
coefficient map.
\end{enumerate}

\subsection{Organization of the paper}
Section~\ref{sec:automorphic-setup} treats the support of the trivial
representation. Sections~\ref{sec:degrees} and~\ref{sec:symplectic-separation}
give the degree formula and the constant-term calculation.
Section~\ref{sec:coefficient-kernels} studies the kernels of the
Eisenstein coefficient maps. We prove Theorem~\ref{thm:main}
in Section~\ref{sec:remaining}, using the exceptional cases treated
in Section~\ref{sec:mixed-cohomology}.

\subsection*{Acknowledgements}
The author is supported by the National Natural Science Foundation
of China (Grant No.~12401013) and the Beijing Natural Science
Foundation (Grant No.~1244042).

The author used ChatGPT (OpenAI) for 
editorial assistance in improving the language, exposition, and notational inconsistencies of the manuscript. All mathematical content and references were verified by the author, who take full responsibility for the manuscript.

\section{Cohomological and automorphic setup}\label{sec:automorphic-setup}

\subsection{Duality and cuspidal support}\label{subsec:duality-cuspidal-support}

\begin{proposition}\label{prop:duality}
For fixed $n$, each of the following assertions is equivalent to
\eqref{eq:target}.
\begin{align}
 H^q(\Gamma_n;\Q)&=0 &&(q>n(n-1)),\label{eq:ordinary-target}\\
 H_c^j(Y_n;\C)&=0 &&(j<2n).\label{eq:compact-target}
\end{align}
\end{proposition}

\begin{proof}
Take a torsion-free normal subgroup $\Gamma'\subset\Gamma_n$
of finite index. Put $Y'=\Gamma'\backslash X_n$ and
$D=\Gamma_n/\Gamma'$. The connected group $G_n(\R)$ preserves
orientation. Poincar\'e duality and averaging over $D$ give
\[
 H^q(\Gamma_n;\C)^\vee
 \simeq (H^q(Y';\C)^\vee)^D
 \simeq H_c^{d_n-q}(Y';\C)^D
 \simeq H_c^{d_n-q}(Y_n;\C).
\]
In particular,
\begin{equation}\label{eq:PD}
 H^{n^2-i}(\Gamma_n;\C)^\vee\simeq H_c^{n+i}(Y_n;\C).
\end{equation}
The finite Borel--Serre model gives scalar extension from $\Q$ to $\C$
and vanishing for $q>n^2$. Now
\[
 n(n-1)<q\le n^2
 \quad\Longleftrightarrow\quad n\le d_n-q<2n.\qedhere
\]
\end{proof}

Put
\[
 \mathfrak k=\Lie(K_\infty),\qquad
 \mathfrak Z_{G_n}=Z(U(\mathfrak g_\C)),\qquad
 [G_n]=G_n(\Q)\backslash G_n(\A).
\]
As in \cite[\S2.3]{DengGL}, let $\mathcal A(G_n)$ be the space of
smooth functions on $[G_n]$ of uniform moderate growth, finite under
both $K_\infty$ and $\mathfrak Z_{G_n}$, and right invariant under some
compact open subgroup of $G_n(\A_f)$
\cite{BorelJacquet1979}, \cite[\S\S3.1 and~4.3]{Borel2007}.

The diagonal torus $T\subset G_n$ has complexified Lie algebra
$\mathfrak t_\C=\Lie(T)_\C$, the diagonal Cartan subalgebra of $\mathfrak g_\C$.
For $1\le i\le n$ we write $e_i$ for the $i$-th coordinate character
of $T$ and its differential on $\mathfrak t_\C$, so that
\[
\begin{aligned}
 e_i\bigl(\operatorname{diag}(t_1,\ldots,t_n,t_1^{-1},\ldots,t_n^{-1})\bigr)&=t_i,\\
 e_i\bigl(\operatorname{diag}(h_1,\ldots,h_n,-h_1,\ldots,-h_n)\bigr)&=h_i.
\end{aligned}
\]
In the basis $e_1,\ldots,e_n$ of $\mathfrak t_\C^*$ we identify
$\lambda=\sum_{i=1}^n\lambda_i e_i$ with $(\lambda_1,\ldots,\lambda_n)$.
Let $P_0=TN_0$ be the standard Borel subgroup of $G_n$. Denote by
$\Phi^+$ the set of positive roots of $(G_n,T)$ determined by $P_0$,
i.e., the weights of $T$ on $\Lie(N_0)_\C$ under the adjoint action.

Under the Harish--Chandra isomorphism \cite[Chap.~VI, \S0.2]{BW},
\begin{equation}
\label{eqn: H-C-chi}
 \mathfrak Z_{G_n}\simeq\C[x_1,\ldots,x_n]^{W(C_n)},\qquad
 \chi_\lambda(z)=z(\lambda).
\end{equation}
The trivial representation has infinitesimal character $\chi_{\rho_n}$,
where $\rho_n=\frac12\sum_{\alpha\in\Phi^+}\alpha=(n,n-1,\ldots,1)$
by \eqref{eq:roots}. Following \cite[\S4, (1)]{Franke}, put
\[
 J_0=\operatorname{Ann}_{\mathfrak Z_{G_n}}(\mathbf1)=\ker\chi_{\rho_n},\qquad
 \operatorname{Fin}_{J_0}V=\bigcup_{a\ge1}\ker(J_0^a\mid V).
\]
All parabolic inductions are normalized.

A \emph{cuspidal support} $\mathfrak c$ is the Weyl-associate class
of a pair $(M,\sigma)$ with $\sigma$ cuspidal on $M(\A)$.
For $P=MN_P$ write
\[
 \sigma=\sigma_0 e^{\langle\lambda_0,H_P\rangle},\qquad
 \langle\chi,H_P(m)\rangle=\log|\chi(m)|_\A
 \quad(\chi\in X_\Q^*(M)),
\]
where $\sigma_0$ is unitary cuspidal. We call $\mathfrak c$
\emph{$J_0$-compatible} if $\lambda(\sigma_\infty)\in W(C_n)\rho_n$,
where $\lambda(\sigma_\infty)$ represents the infinitesimal character
modulo the Levi Weyl group.

Let $f$ run over flat sections induced from the full $\sigma_0$-isotypic
cuspidal space. Write $E_P^{G_n}(f,\lambda)$ for the associated Eisenstein
series. Choose a nonzero polynomial $p$ clearing the poles at
$\lambda_0$ and put
\[
 E_P(\lambda)f=E_P^{G_n}(f,\lambda),\qquad
 (pE_P)(\lambda)f=p(\lambda)E_P^{G_n}(f,\lambda).
\]
By \cite[\S\S1.3--1.4]{FS} and
\cite[\S2]{Grbac2012}, summing over these supports gives
\[
 \operatorname{Fin}_{J_0}\mathcal A(G_n)
   =\bigoplus_{\mathfrak c}\mathcal A_{\mathfrak c},\qquad
 \mathcal A_{\mathfrak c}
   =\operatorname{span}_{f,\alpha}
       \left.\partial_\lambda^\alpha
       \bigl((pE_P)(\lambda)f\bigr)\right|_{\lambda=\lambda_0}.
\]
For $M=G_n$ this is the cuspidal isotypic space.

Let $z=(z_1,\ldots,z_d)$ be spectral coordinates centred at the inducing
point. Recall that $R_z=\C\{z_1,\ldots,z_d\}$ is the ring of complex
power series convergent in a neighbourhood of $0$, or equivalently
the ring of holomorphic germs at $0\in\C^d$. Its maximal ideal is
$\mathfrak m_z=(z_1,\ldots,z_d)$.
The space of finite-order distributions at $0$ is
\[
 \D_z=\bigcup_{N\ge0}(R_z/\mathfrak m_z^{N+1})^\vee,\qquad
 (r\eta)(f)=\eta(rf)\quad(r,f\in R_z,\ \eta\in\D_z).
\]
On the compact realization the Lie algebra acts by differentiating
the parameter-dependent action, and $K_\infty$ acts trivially on $\D_z$.

Strong approximation identifies
$[G_n]/K_\infty K_f$ with $Y_n$. By Franke's comparison theorem
\cite[Theorem~18]{Franke},
\begin{equation}\label{eq:Franke}
 H^q(\Gamma_n;\C)\simeq
 H^q\bigl(\mathfrak g,K_\infty;
         (\operatorname{Fin}_{J_0}\mathcal A(G_n))^{K_f}\bigr).
\end{equation}

\begin{proposition}\label{prop:conditional}
We have
\[
 H^q(\Gamma_n;\C)\simeq
 \bigoplus_{\mathfrak c} H^q(\mathfrak g,K_\infty;\mathcal A_{\mathfrak c}^{K_f}).
\]
It suffices to prove
\begin{equation}\label{eq:sp-actual-support-target}
 H^q(\mathfrak g,K_\infty;\mathcal A_{\mathfrak c}^{K_f})=0
                     \qquad(q>n(n-1))
\end{equation}
on each support, or on the successive quotients of a finite
filtration of each support module.
\end{proposition}

\begin{proof}
Averaging over $K_f$ is exact. Put
$\mathfrak p_{G_n}=(\mathfrak g/\mathfrak k)\otimes_\R\C$.
Since $\mathfrak p_{G_n}$ is finite dimensional, the functor
\[
 V\longmapsto\operatorname{Hom}_{K_\infty}
       \bigl(\textstyle\bigwedge^q\mathfrak p_{G_n},V\bigr)
\]
commutes with direct sums. Thus \eqref{eq:Franke} gives the decomposition.

Fix $\mathfrak c$ and put $V=\mathcal A_{\mathfrak c}^{K_f}$,
$H^q(W)=H^q(\mathfrak g,K_\infty;W)$. For a finite filtration
$0=F_0\subset\cdots\subset F_r=V$, exactness of
\[
 H^q(F_{i-1})\longrightarrow H^q(F_i)
 \longrightarrow H^q(F_i/F_{i-1})
\]
gives $H^q(V)=0$ by induction if $H^q(F_i/F_{i-1})=0$ for all $i$.

Suppose $V=\bigcup_\tau V_\tau$, where the submodules $V_\tau$
increase with the growth bound $\tau$. If the preceding argument
gives $H^q(V_\tau)=0$ for every $\tau$, then $H^q(V)=0$.
Indeed, the values of a cocycle $c$ on a basis of
$\bigwedge^q\mathfrak p_{G_n}$ lie in a single $V_\tau$. Hence
\[
 c=db,\qquad b\in C^{q-1}(\mathfrak g,K_\infty;V_\tau)
 \subseteq C^{q-1}(\mathfrak g,K_\infty;V).\qedhere
\]
\end{proof}

\subsection{The trivial support}\label{sec:trivial}
Since
$\Q^\times\backslash\A^\times/\widehat\Z^\times
\simeq\R_{>0}$ by the adelic norm, every full-level cuspidal support
with Levi subgroup conjugate to $T$ is represented by
\[
 \left(T,\mathop{\boxtimes}_{i=1}^n|\cdot|_\A^{\lambda_i}\right).
\]
Compatibility with $J_0$ gives $\lambda\in W(C_n)\rho_n$. Since
$-1\in W(C_n)$, we may take $\lambda=-\rho_n$. The constant functions give
\[
 \mathbf1\hookrightarrow
 \Ind_{P_0(\A)}^{G_n(\A)}\delta_{P_0}^{-1/2},
 \qquad
 \delta_{P_0}^{-1/2}|_{T(\A)}
 =\mathop{\boxtimes}_{i=1}^n|\cdot|_\A^{-(n+1-i)}.
\]
Thus among the full-level cuspidal supports with Levi subgroup $T$,
only the support $\mathrm{triv}$ of the trivial representation is
compatible with $J_0$.

Let $\mathcal H$ be the spherical Hecke algebra, with
$\operatorname{vol}(K_f)=1$. For an $\mathcal H$-module $H$ put
\begin{equation}\label{eq:Hecke-ideal}
 I=\ker\left(\mathcal H\longrightarrow\C,\quad h\longmapsto\int h(g)\,dg\right),
 \qquad H_I=\bigcup_{a\ge1}\{v\in H:I^av=0\}.
\end{equation}
Here we take $H=H^q(\Gamma_n;\C)$ or $H=H_c^j(Y_n;\C)$.
The adjoint $h^\ast(g)=h(g^{-1})$ preserves $I$. Thus the duality
in Proposition~\ref{prop:duality} restricts to the $I$-primary parts.

\begin{theorem}\label{thm:trivial}
For every $n\ge1$,
\begin{equation}\label{eq:trivial-bound}
 H_c^j(Y_n;\C)_I=0\quad(j<2n),\qquad
 H^q(\Gamma_n;\C)_I=0\quad(q>n(n-1)).
\end{equation}
In particular, \eqref{eq:sp-actual-support-target} holds for
$\mathfrak c=\mathrm{triv}$.
\end{theorem}

Write $\Sp(m)$ for the compact symplectic group and put
\begin{equation}\label{eq:compact-rings}
 A_a=H^*(\mathrm{SU}(a)/\SO(a);\C)^{\O(a)},\qquad
 R_m=H^*(\Sp(m)/\U(m);\C),\qquad A_0=R_0=\C .
\end{equation}

\begin{proposition}\label{prop:compact-incidence}
\leavevmode
\begin{enumerate}[label=\textup{(\roman*)},leftmargin=2em]
\item There is a spectral sequence
\begin{equation}\label{eq:compact-incidence}
 E_1^{r,q}=
 \bigoplus_{\substack{a_1+\cdots+a_r+m=n\\a_i\ge1,\ m\ge0}}
 \left(A_{a_1}\otimes\cdots\otimes A_{a_r}\otimes R_m\right)^q
 \quad\Longrightarrow\quad H_c^{r+q}(Y_n;\C)_I .
\end{equation}
Here $q$ is the internal cohomological degree, so
\[
 \left(A_{a_1}\otimes\cdots\otimes A_{a_r}\otimes R_m\right)^q
 =\bigoplus_{q_1+\cdots+q_r+q_0=q}
 A_{a_1}^{q_1}\otimes\cdots\otimes A_{a_r}^{q_r}\otimes R_m^{q_0}.
\]

\item Write the two block restrictions as
\[
 \Delta^A_{a,b}:A_{a+b}\longrightarrow A_a\otimes A_b,\qquad
 \Delta^C_{a,m}:R_{a+m}\longrightarrow A_a\otimes R_m.
\]
Let $u=u_1\otimes\cdots\otimes u_r$ with $u_i\in A_{a_i}$ and
let $y\in R_m$ with $u\otimes y$ of degree $q$. Then
$d_1:E_1^{r,q}\to E_1^{r+1,q}$ is given by
\[
 \begin{aligned}
 d_1(u\otimes y)
 &=\sum_{j=1}^r(-1)^{j-1}\sum_{b=1}^{a_j-1}
 u_{<j}\otimes\Delta^A_{b,a_j-b}(u_j)\otimes u_{>j}\otimes y+(-1)^r\sum_{b=1}^{m}u\otimes\Delta^C_{b,m-b}(y),
 \end{aligned}
\]
where $u_{<j}=u_1\otimes\cdots\otimes u_{j-1}$ and
$u_{>j}=u_{j+1}\otimes\cdots\otimes u_r$. An empty tensor is $1$.

\item The ring $A_a$ and $\Delta^A_{a,b}$ are given by
\begin{equation}\label{eq:A-ring}
 A_a=\bigwedge(x_d:3\le d\le a,\ d\ \text{odd}),\qquad
 |x_d|=2d-1,\qquad \Delta^A_{a,b}(x_d)=x_d\otimes1+1\otimes x_d .
\end{equation}
Set $x_d=0$ on a block of size less than $d$. Let $\mathcal S_m$
be the tautological subbundle on the Lagrangian Grassmannian
$\Sp(m)/\U(m)$, with fibre $L$ at a Lagrangian subspace $L\subset\C^{2m}$.
Its Chern polynomial is
\[
 c(z)=1+\sum_{i=1}^m c_i z^i,\qquad
 c_i=c_i(\mathcal S_m)\in H^{2i}(\Sp(m)/\U(m);\C).
\]
With $[z^j]$ denoting the coefficient of $z^j$, we have
\begin{equation}\label{eq:R-ring}
 R_m=\C[c_1,\ldots,c_m]\big/
 \bigl([z^{2k}]c(z)c(-z):1\le k\le m\bigr),\qquad |c_i|=2i.
\end{equation}
\end{enumerate}
\end{proposition}

\begin{proof}
\textup{(i)} Apply \cite[\S3, (3.4)]{FrankeModel} to the standard
parabolic $P$ with
\[
 M_P=\prod_{i=1}^r\GL_{a_i}\times\Sp_{2m},\qquad
 \varepsilon_i(g_1,\ldots,g_r,h)=\det(g_i).
\]
The split centre has dimension $r$. Since $\SL_{a_i}$ and $\Sp_{2m}$
have no nontrivial algebraic characters,
\[
 X_\Q^*(M_P)=\bigoplus_{i=1}^r\Z\varepsilon_i,\qquad
 \bigcap_{\chi\in X_\Q^*(M_P)}\ker\chi
 =\bigcap_{i=1}^r\ker\varepsilon_i
 =\prod_{i=1}^r\SL_{a_i}\times\Sp_{2m}.
\]
The common kernel is connected. On its compact dual we take invariants
under $D=K_\infty\cap P_0(\R)\simeq\{\pm1\}^n$. Changing one sign
in each block independently gives a surjection
\[
 D\twoheadrightarrow\{\pm1\}^r,\qquad
 d\longmapsto(\varepsilon_1(d),\ldots,\varepsilon_r(d)).
\]
For $d\in D$ let $d^{(i)}\in\O(a_i)$ be its $i$-th diagonal block.
Then $D$ acts on $\mathrm{SU}(a_i)/\SO(a_i)$ by
\[
 d\cdot(g\SO(a_i))=d^{(i)}g(d^{(i)})^{-1}\SO(a_i).
\]
Since $\SO(a_i)$ is connected, the induced action on cohomology
depends only on $\det(d^{(i)})=\varepsilon_i(d)$.
Thus the $D$-invariants on this factor are $A_{a_i}$. The last $m$
signs lie in the connected group $\U(m)$ and act trivially on $R_m$.
At finite level $P(\A_f)\backslash G_n(\A_f)/K_f$ is a point by
Iwasawa decomposition. This gives \eqref{eq:compact-incidence}.

\textup{(ii)} Let $P$ be the standard parabolic as in (i), let 
\[
F_P^q:=\left(A_{a_1}\otimes\cdots\otimes A_{a_r}\otimes R_m\right)^q.
\]

For $Q\subset P$, let $F_{QP}:F_P^q\to F_Q^q$ be
restriction along the inclusion of compact duals. The finite pullback
sends $1$ to $1$. To order the terms of Franke's differential, number
the simple roots by
\[
 \alpha_i=e_i-e_{i+1}\quad(i<n),\qquad \alpha_n=2e_n.
\]
Put $s_0=0$ and $s_i=a_1+\cdots+a_i$ for $1\le i\le r$.
The $\GL_{a_i}$ block has simple roots $\alpha_j$ with
$s_{i-1}<j<s_i$, and the $\Sp_{2m}$ block has those with $s_r<j\le n$.
Thus the indices omitted from the Levi are precisely the endpoints
of the general linear blocks,
\[
 S(P)=\{j:\alpha_j\text{ is not a root of }M_P\}
     =\{s_1,\ldots,s_r\}.
\]
Inclusion of standard parabolics reverses inclusion of these sets.
For $S(Q)=\{t_0<\cdots<t_r\}$, the immediate successors $Q_i$ of $Q$
are determined by $S(Q_i)=S(Q)\setminus\{t_i\}$. Franke's differential
\cite[\S3, (3.2)]{FrankeModel} is
\[
 f=(f_P)_P\in E_1^{r,q}=\bigoplus_{|S(P)|=r}F_P^q,\qquad
 (d_1f)_Q=\sum_{i=0}^r(-1)^i F_{Q Q_i}(f_{Q_i}).
\]
For fixed $P$, the component from $F_P^q$ to $F_Q^q$ occurs when
$S(Q)=S(P)\cup\{s\}$ with $s\notin S(P)$. Its sign is
$(-1)^{\#\{t\in S(P):t<s\}}$. Explicitly,
\[
 \begin{array}{c|c|c|c}
 & b & \text{change of block sizes} & \text{signed restriction}\\ \hline
 s_{j-1}<s<s_j & s-s_{j-1} & a_j\mapsto(b,a_j-b)
    & (-1)^{j-1}\Delta^A_{b,a_j-b}\\
 s_r<s\le n & s-s_r & m\mapsto(b,m-b)
    & (-1)^r\Delta^C_{b,m-b}.
 \end{array}
\]

\textup{(iii)} Let $\mu(g,h)=gh$ be multiplication on $\mathrm{SU}(a)$.
A class $\xi\in H^{>0}(\mathrm{SU}(a);\C)$ is \emph{primitive} if,
under the K\"unneth isomorphism,
\[
 \mu^*\xi=\xi\otimes1+1\otimes\xi.
\]
By \cite[\S7]{FrankeModel}, one can choose primitive classes $\xi_d$
of degree $2d-1$ compatibly under the standard inclusions, with
\[
 x_d=\iota_a^*\xi_d,\qquad
 \iota_a:\mathrm{SU}(a)/\SO(a)\longrightarrow\mathrm{SU}(a),\quad
 g\SO(a)\longmapsto gg^{\mathsf t}.
\]
Since $\operatorname{diag}(g,h)=
\operatorname{diag}(g,I_b)\operatorname{diag}(I_a,h)$ for
$g\in\mathrm{SU}(a)$ and $h\in\mathrm{SU}(b)$, primitivity gives
the restriction formula in \eqref{eq:A-ring}.
The map $\iota_a$ is $\O(a)$-equivariant for conjugation.
Since $\U(a)$ is connected and normalizes
$\mathrm{SU}(a)$, conjugation by any element of $\O(a)$ is homotopic
to the identity on $\mathrm{SU}(a)$. Thus $\O(a)$ fixes each $x_d$.

For even $a\ge2$ the additional generator is the Euler class of
the oriented real bundle $\mathcal E_a=\mathrm{SU}(a)\times_{\SO(a)}\R^a$.
The reflection $s=\operatorname{diag}(-1,1,\ldots,1)\in\O(a)$
in the hyperplane $v_1=0$ acts by
\[
 g\SO(a)\longmapsto sgs^{-1}\SO(a),\qquad
 [g,v]\longmapsto[sgs^{-1},sv]\quad\text{on }\mathcal E_a.
\]
Since $\det s=-1$, this lift reverses the orientation of each fibre.
Hence $s^*e(\mathcal E_a)=-e(\mathcal E_a)$, leaving precisely the
exterior algebra in \eqref{eq:A-ring} as the $\O(a)$-invariants.
Finally \cite[\S1, p.~2]{KT} gives
\eqref{eq:R-ring} for the tautological quotient bundle. This bundle
is dual to the tautological subbundle, and replacing $c(z)$ by
$c(-z)$ leaves the relations unchanged.
\end{proof}

\begin{lemma}\label{lem:compact-restriction}
For $a\ge1$ and $m\ge0$, the symplectic block restriction is
\begin{equation}\label{eq:R-restriction}
 \Delta^C_{a,m}:R_{a+m}\longrightarrow A_a\otimes R_m,\qquad
 c_i\longmapsto
 \begin{cases}
  1\otimes c_i,&1\le i\le m,\\
  0,&m<i\le a+m.
 \end{cases}
\end{equation}
For $m\ge1$, identify
$A_1\otimes R_{m-1}$ with $R_{m-1}$ via $A_1=\C$. Then
$\rho_m=\Delta^C_{1,m-1}:R_m\to R_{m-1}$ is surjective and satisfies
\begin{equation}\label{eq:R-kernel}
 \ker\rho_m=(c_m),\qquad
 \ker\rho_m\cap R_m^q=0\quad(q<2m)
\end{equation}
where $R_m^q=H^q(\Sp(m)/\U(m);\C)$.
\end{lemma}

\begin{proof}
Use the symplectic direct sum $\C^{2(a+m)}=\C^{2a}\oplus\C^{2m}$.
On $\C^{2a}$ the Levi embedding sends $g\in\mathrm{SU}(a)$ to
$\operatorname{diag}(g,g^{-\mathsf t})=\operatorname{diag}(g,\overline g)$.
Take the $\mathrm i$-eigenspace of $J$ in \eqref{eq:group} as the base
Lagrangian. On the first summand it is $L_0=\{(v,\mathrm i v):v\in\C^a\}$,
whose stabilizer in $\mathrm{SU}(a)$ is $\{g:\overline g=g\}=\SO(a)$.
Thus $\Delta^C_{a,m}$ is the pullback along the inclusion of compact duals
\[
 \begin{aligned}
 \iota_{a,m}:\mathrm{SU}(a)/\SO(a)\times\Sp(m)/\U(m)
 &\longrightarrow \Sp(a+m)/\U(a+m),\\
 (g\SO(a),L)&\longmapsto
 \{(gv,\mathrm i\overline g v):v\in\C^a\}\oplus L .
 \end{aligned}
\]
On the first summand the projection onto the first $a$ coordinates
and its inverse are
\[
 (gv,\mathrm i\overline g v)\longmapsto gv,\qquad
 w\longmapsto (w,\mathrm i\overline g g^{-1}w).
\]
For $k\in\SO(a)$ we have
$\overline{gk}(gk)^{-1}=\overline g g^{-1}$, so the inverse depends
only on $g\SO(a)$. The projection is therefore a bundle isomorphism
onto the trivial bundle of rank $a$ \cite[Lemma~2.3]{MilnorStasheff1974}.
Writing $\operatorname{pr}_2$ for the second projection, we get
\[
 \iota_{a,m}^*\mathcal S_{a+m}
 \simeq\underline{\C}^{\,a}\oplus\operatorname{pr}_2^*\mathcal S_m.
\]
By \cite[Lemmas~14.2 and~14.3]{MilnorStasheff1974},
\[
 \iota_{a,m}^*c_i(\mathcal S_{a+m})
 =c_i(\operatorname{pr}_2^*\mathcal S_m)
 =\operatorname{pr}_2^*c_i(\mathcal S_m),
\]
which is \eqref{eq:R-restriction}.
For $m\ge1$, setting $c_m=0$ in \eqref{eq:R-ring} leaves precisely
the relations for $R_{m-1}$. Thus $\rho_m$ induces an isomorphism
$R_m/(c_m)\simeq R_{m-1}$. Since $\deg c_m=2m$,
\[
 \ker\rho_m\cap R_m^q=c_m R_m^{q-2m}=0\qquad(q<2m).\qedhere
\]
\end{proof}

\begin{proof}[Proof of Theorem~\ref{thm:trivial}]
Dualize the complex $(E_1^{\bullet,q},d_1)$ in \eqref{eq:compact-incidence}
for each $n$ and $q$, keeping both indices. For $a,m\in\Z_{\ge0}$
put $B_a=A_a^\vee$ and $M_m=R_m^\vee$, with $B_0=M_0=\C$. Set
\begin{equation}\label{eq:bar-algebra}
 B=\bigoplus_{a\ge0} B_a,\qquad
 M=\bigoplus_{m\ge0} M_m,\qquad B_+=\bigoplus_{a>0}B_a .
\end{equation}
Here $a$ is the size of a general linear block and $m$ is the rank
of the symplectic factor. For $b_i\in(A_{a_i}^{q_i})^\vee$ and
$y\in(R_m^{q_0})^\vee$, the tensor $b_1\otimes\cdots\otimes b_r\otimes y$
has bidegree
\[
 (n,q)=(a_1+\cdots+a_r+m,\ q_1+\cdots+q_r+q_0).
\]
Thus $n$ is the rank of $G_n=\Sp_{2n}$ and $q$ is the internal
cohomological degree in \eqref{eq:compact-incidence}.

For $b\in B_a$, $b'\in B_{a'}$ and $y\in M_m$ with $a,a'\ge1$, put
\[
 bb'=(\Delta^A_{a,a'})^\vee(b\otimes b'),\qquad
 by=(\Delta^C_{a,m})^\vee(b\otimes y).
\]
Successive block restrictions are independent of the order of
splitting. Thus $B$ is an algebra with unit $1\in B_0$ and $M$ is
a left $B$-module. For $r\ge1$ and $b_i\in B_+$ write
$b_{<j}=b_1\otimes\cdots\otimes b_{j-1}$ and
$b_{>j}=b_{j+1}\otimes\cdots\otimes b_r$, with empty tensors equal to $1$.
Transposing Proposition~\ref{prop:compact-incidence}\textup{(ii)} gives
\[
 \begin{aligned}
 d_1^\vee(b_1\otimes\cdots\otimes b_r\otimes y)
 &=\sum_{j=1}^{r-1}(-1)^{j-1}
 b_{<j}\otimes(b_jb_{j+1})\otimes b_{>j+1}\otimes y+(-1)^{r-1}b_{<r}\otimes(b_ry).
 \end{aligned}
\]
Let $\epsilon:B\to B_0=\C$ be the augmentation. Using
$B/(\C\cdot1)\simeq\ker\epsilon=B_+$, the normalized bar resolution
of $M$ \cite[\S8.6.12 and Exercise~8.6.4]{Weibel1994} is
\[
 \cdots\xrightarrow{\partial_3}\mathcal B_2
 \xrightarrow{\partial_2}\mathcal B_1
 \xrightarrow{\partial_1}\mathcal B_0
 \xrightarrow{\partial_0}M\longrightarrow0,\qquad
 \mathcal B_r=B\otimes B_+^{\otimes r}\otimes M.
\]
Each $\mathcal B_r$ is free over $B$ via the first factor.
For $b_0\in B$ we have $\partial_0(b_0\otimes y)=b_0y$, and for $r\ge1$,
\[
 \begin{aligned}
 \partial_r(b_0\otimes b_1\otimes\cdots\otimes b_r\otimes y)
 &=(b_0b_1)\otimes b_{>1}\otimes y\\
 &\quad+\sum_{j=1}^{r-1}(-1)^j
 b_0\otimes b_{<j}\otimes(b_jb_{j+1})\otimes b_{>j+1}\otimes y\\
 &\quad+(-1)^r b_0\otimes b_{<r}\otimes(b_ry).
 \end{aligned}
\]
After tensoring over $B$ with $\C$ via $\epsilon$, the first term
vanishes since $\epsilon(b_1)=0$. Thus
\[
 \C\otimes_B\mathcal B_r\simeq B_+^{\otimes r}\otimes M,\qquad
 1\otimes_B\partial_r=-d_1^\vee\quad(r\ge1).
\]
Multiplication by $(-1)^r$ in degree $r$ identifies the two complexes.
Hence
\[
 (E_1^{r,q})^\vee=(B_+^{\otimes r}\otimes M)_{n,q},\qquad
 (E_2^{r,q})^\vee=\operatorname{Tor}^B_r(\C,M)_{n,q}.
\]

Let $t\in B_1$ be dual to $1$. Both multiplications by $t$ on $B$
are dual to $A_a\twoheadrightarrow A_{a-1}$, and its action on $M$
is dual to $\rho_m$. Thus $t$ is central and injective on $B,M$.
Put $\overline B=B/(t)$ and $\overline M=M/tM$. For $a,m\ge1$,
\begin{equation}\label{eq:module-quotient}
 \overline B_a=\bigl(\ker(A_a\to A_{a-1})\bigr)^\vee,\qquad
 \overline M_m=(\ker\rho_m)^\vee .
\end{equation}
With $(-1)$ denoting a rank shift, we have
\[
 0\longrightarrow B(-1)\xrightarrow{\,t\,}B
   \longrightarrow\overline B\longrightarrow0,\qquad
 \operatorname{Tor}^B_i(\overline B,M)=
 \begin{cases}\overline M&i=0,\\0&i>0.\end{cases}
\]
Thus $\overline B\otimes_B\mathcal B_\bullet$ is a free resolution
of $\overline M$ over $\overline B$. Tensoring with $\C$ gives
$\operatorname{Tor}^B_r(\C,M)\simeq
  \operatorname{Tor}^{\overline B}_r(\C,\overline M)$.

By \eqref{eq:A-ring}, the restriction $A_a\to A_{a-1}$ fixes $x_d$
for $d<a$ and kills $x_a$ when $a\ge3$ is odd. Thus its kernel is
$(x_a)$ in this case and zero otherwise.

Put $\overline B_+=\bigoplus_{a>0}\overline B_a$ and denote the internal
degree by a second subscript. In the reduced bar complex we have
\[
 (\overline B_+^{\otimes r}\otimes\overline M)_{n,q}
 =\bigoplus_{\substack{a_1+\cdots+a_r+m=n,\ a_i\ge1,\ m\ge0\\
                       q_1+\cdots+q_r+q_0=q}}
 \overline B_{a_1,q_1}\otimes\cdots\otimes
 \overline B_{a_r,q_r}\otimes\overline M_{m,q_0}.
\]
By \eqref{eq:module-quotient}, in a nonzero summand each $a_i$ is odd
and at least $3$. Every monomial in $(x_{a_i})$ contains $x_{a_i}$,
and $\ker\rho_m=(c_m)$ for $m\ge1$ by \eqref{eq:R-kernel}.
Since duality preserves the internal degree,
\[
 q_i\ge |x_{a_i}|=2a_i-1\quad(1\le i\le r),\qquad
 q_0\ge |c_m|=2m\quad(m\ge1).
\]
For $m=0$ we have $\overline M_0=\C$ and $q_0=0$. Hence
\[
 q+r=q_0+\sum_{i=1}^r(q_i+1)
 \ge 2m+\sum_{i=1}^r2a_i=2n.
\]
Thus $E_2^{r,q}=0$ for $r+q<2n$. By \eqref{eq:compact-incidence}
and duality we obtain \eqref{eq:trivial-bound}.

For $\lambda_0\in W(C_n)\rho_n$ and a $K_f$-fixed flat section $f$ put
\[
 F_f(z)=(pE_{P_0})(\lambda_0+z)f.
\]
This family is holomorphic at $z=0$. For $h\in\mathcal H$ we have
$hF_f(z)=\chi_z(h)F_f(z)$, where $\chi_z$ is the spherical Hecke
character of the inducing family and $\chi_0(h)=\int h(g)\,dg$. Hence
\[
 h_0,\ldots,h_a\in I
 \quad\Longrightarrow\quad
 \prod_{i=0}^a\chi_z(h_i)\in\mathfrak m_z^{a+1}
 \quad\Longrightarrow\quad
 I^{a+1}\partial_z^\alpha F_f(0)=0\quad(|\alpha|\le a).
\]
Each cochain uses only finitely many coefficients. Thus the
Hecke-equivariant decomposition in Proposition~\ref{prop:conditional} gives
\[
 H^q(\mathfrak g,K_\infty;\mathcal A_{\mathrm{triv}}^{K_f})
 \subseteq H^q(\Gamma_n;\C)_I=0
 \qquad(q>n(n-1)).\qedhere
\]
\end{proof}

\section{Signed parameters and the exact degree formula}\label{sec:degrees}

\subsection{Levi subgroups and infinitesimal characters}

Let $P=M_PN_P$ be a standard parabolic subgroup of $G_n$ and put
$K_{P,\infty}=K_\infty\cap M_P(\R)$. Write
\begin{equation}\label{eq:Levi}
 M_P=\prod_{\nu=1}^r\GL_{a_\nu}\times\Sp_{2m},
 \qquad a_\nu\ge1,\qquad m\ge0,\qquad m+\sum_{\nu=1}^r a_\nu=n.
\end{equation}
Then $K_{P,\infty}=\prod_{\nu=1}^r\O(a_\nu)\times\U(m)$ is a
maximal compact subgroup of $M_P(\R)$.
For $k\ge1$, put
\[
 \GL_k(\R)^1=\{g\in\GL_k(\R):|\det g|=1\}.
\]
Its Lie algebra is $\mathfrak{sl}_k(\R)$ and $\O(k)$ is a maximal
compact subgroup.
For the split centre $A_P$ of $M_P$ put
$\mathfrak a_P=X_*(A_P)\otimes_\Z\R$. Write
\begin{equation}\label{eq:Levi-dimensions}
 d^A_a=\frac{a(a+1)}2-1,\qquad d^C_m=m(m+1),\qquad u_P=\dim N_P .
\end{equation}
Thus $d^A_a=\dim(\GL_a(\R)^1/\O(a))$. In particular $d^A_1=d^C_0=0$.
We allow $P=G_n$, with $r=0$.
For the Borel subgroup $P_0=TN_0$ we have
\begin{equation}\label{eq:roots}
 \Phi^+=\{e_i\pm e_j:1\le i<j\le n\}\cup\{2e_i:1\le i\le n\},
 \qquad \rho=\rho_n=\sum_{i=1}^n(n+1-i)e_i.
\end{equation}
Let $\Phi_M^+$ be the set of positive roots of $(M_P,T)$ determined
by $P_0\cap M_P$. Put $s_0=0$ and $s_\nu=a_1+\cdots+a_\nu$ for
$1\le\nu\le r$. By \eqref{eq:Levi},
\[
\begin{aligned}
 \Phi_M^+
 =\bigcup_{\nu=1}^r\{e_i-e_j:s_{\nu-1}<i<j\le s_\nu\}\cup\{e_i\pm e_j:s_r<i<j\le n\}\cup\{2e_i:s_r<i\le n\}.
\end{aligned}
\]

\begin{lemma}\label{lem:unipotent-dim}
For $P$ as in \eqref{eq:Levi}, we have
\begin{equation}\label{eq:unipotent-dim}
 u_P=n^2-m^2-\sum_\nu\binom{a_\nu}{2},
 \qquad d_n=u_P+r+d^C_m+\sum_\nu d^A_{a_\nu}.
\end{equation}
\end{lemma}
\begin{proof}
Counting the roots above gives
\[
 |\Phi^+|=2\binom n2+n=n^2,\qquad
 |\Phi_M^+|=\sum_\nu\binom{a_\nu}{2}+2\binom m2+m
 =\sum_\nu\binom{a_\nu}{2}+m^2.
\]
Since $\Lie(N_P)_\C$ is the direct sum of the one-dimensional root spaces for
$\alpha\in\Phi^+\setminus\Phi_M^+$, we obtain
\[
 u_P=|\Phi^+|-|\Phi_M^+|=n^2-m^2-\sum_\nu\binom{a_\nu}{2}.
\]
By \eqref{eq:Levi} and \eqref{eq:Levi-dimensions},
\[
 u_P+r+d^C_m+\sum_\nu d^A_{a_\nu}
 =n^2+m+\sum_\nu a_\nu=n(n+1)=d_n.\qedhere
\]
\end{proof}

Let $\lambda=\sum_{i=1}^n\lambda_i e_i$ be the concatenation of the Harish--Chandra parameters
of the inducing factors, including their twists. For the $\GL_{a_\nu}$
factors we use \cite[Definition~3.1]{DengGL}. For normalized
induction the condition of trivial infinitesimal character is
\begin{equation}\label{eq:IC}
 \lambda\in W(C_n)\rho
 \quad\Longleftrightarrow\quad
 \{|\lambda_1|,\ldots,|\lambda_n|\}=\{1,\ldots,n\},
 \quad\lambda_i\in\R .
\end{equation}
Indeed, $W(C_n)$ acts on $\mathfrak t_\C^*$ by all signed
permutations. By \eqref{eq:roots},
\[
 w(e_i)=\varepsilon_i e_{\sigma(i)}
 \quad\Longrightarrow\quad
 w\rho=\sum_{i=1}^n\varepsilon_i(n+1-i)e_{\sigma(i)},
\]
where $\sigma$ runs over $S_n$ and the signs $\varepsilon_i=\pm1$
are independent.

Write $W_{G_n}=W(C_n)$ and $W_M=W_{M_P}$ for the Weyl groups of $G_n$
and $M_P$. Let $\ell_W(v)$ denote the Coxeter length of $v\in W_{G_n}$,
i.e., the least number of simple reflections in an expression for $v$.
For a standard parabolic $R=M_RN_R$, let $W^R$ be the set of
minimal-length representatives of $W_{G_n}/W_{M_R}$. In particular,
$W^P=\{v\in W_{G_n}:v\Phi_M^+\subset\Phi^+\}$.
For a dominant integral weight $\Lambda$ let $F=E_\Lambda$ be
the corresponding algebraic representation of $G_n$. We use
$\Lambda=0$ for the ambient group and allow general $\Lambda$
on its symplectic Levi factors.

\begin{lemma}\label{lem:length}
For $v\in W^P$ put $x=v^{-1}(\Lambda+\rho)$. Then
\begin{align}
 \ell_W(v)
 &=\#\{i<j:x_i<x_j\}
   +\#\{i<j:x_i+x_j<0\}
   +\#\{i:x_i<0\},\label{eq:length}\\
 u_P-\ell_W(v)
 &=\sum_{\alpha\in\Phi^+\setminus\Phi_M^+}
       \mathbf1_{\langle x,\alpha^\vee\rangle>0}.
       \label{eq:complementary-roots}
\end{align}
\end{lemma}
\begin{proof}
Strict dominance gives
\[
 \langle x,\alpha^\vee\rangle
 =\langle\Lambda+\rho,(v\alpha)^\vee\rangle<0
 \quad\Longleftrightarrow\quad v\alpha\in-\Phi^+.
\]
By \cite[\S1.6 and Corollary~1.7]{Humphreys1990},
\[
 \ell_W(v)=\#\{\alpha\in\Phi^+:v\alpha\in-\Phi^+\}.
\]
The three types of roots in \eqref{eq:roots} give the pairings
$x_i-x_j$, $x_i+x_j$ and $x_i$, respectively. This proves
\eqref{eq:length}. None vanishes, and $v\in W^P$ makes all pairings
on $\Phi_M^+$ positive. Thus \eqref{eq:complementary-roots} follows
from $u_P=|\Phi^+\setminus\Phi_M^+|$.
\end{proof}

\subsection{The exact complementary degree}

Put $\mathfrak m_P=\Lie(M_P)_\C$, $\mathfrak n_P=\Lie(N_P)_\C$ and
$\mathfrak p_P=\mathfrak m_P\ltimes\mathfrak n_P$. Let
$\rho_M$ be the half-sum of $\Phi_M^+$ and $\rho_P=\rho-\rho_M$.
Write $\C_{\rho_P}$ for the character $\delta_P^{1/2}$, where
\[
 \delta_P(m)=\bigl|\det(\operatorname{Ad}(m)|_{\Lie(N_P(\R))})\bigr|
 \qquad(m\in M_P(\R)).
\]

Recall that $K_{P,\infty}=K_\infty\cap M_P(\R)=K_\infty\cap P(\R)$.
Let $V$ be an admissible $(\mathfrak m_P,K_{P,\infty})$-module.
For normalized induction we use the compact realization
$\mathcal I_{R,K}(\sigma_{t,\infty})$ of
\cite[Definition~2.4(i), (2.12)]{DengGL}, with $P$ in place of $R$.
The spectral twist is included in $V$ and is trivial on $K_{P,\infty}$.
Thus we put
\[
 I_P(V)=
 \bigl\{f\in C^\infty(K_\infty)\otimes_\C V:
 f(hk)=h f(k)\quad(h\in K_{P,\infty},\ k\in K_\infty)\bigr\}_{K_\infty\text{-finite}},
\]
where $(k_0 f)(k)=f(kk_0)$.

\begin{lemma}\label{lem:compact-induction}
Let $V$ be the $K_{P,\infty}$-finite part of a smooth representation
$(\pi,V^\infty)$ of $M_P(\R)$. Restriction to $K_\infty$ identifies
$I_P(V)$ with the space of right $K_\infty$-finite smooth functions
$\widetilde f:G_n(\R)\to V^\infty$ satisfying
\[
 \widetilde f(mug)=\delta_P(m)^{1/2}\pi(m)\widetilde f(g)
 \qquad(m\in M_P(\R),\ u\in N_P(\R),\ g\in G_n(\R)).
\]
\end{lemma}
\begin{proof}
The span of the $\widetilde f(k)$ for $k\in K_\infty$ is finite
dimensional by right $K_\infty$-finiteness. Since
$\widetilde f(hk)=\pi(h)\widetilde f(k)$ for $h\in K_{P,\infty}$,
this span lies in $V$. Thus $\widetilde f|_{K_\infty}\in I_P(V)$.

By $G_n(\R)=P(\R)K_\infty$, the inverse must send $f\in I_P(V)$ to
\[
 \widetilde f(muk)=\delta_P(m)^{1/2}\pi(m)f(k).
\]
If $muk=m'u'k'$, then
\[
 h=(m'u')^{-1}mu=k'k^{-1}\in P(\R)\cap K_\infty=K_{P,\infty},
 \qquad m=m'h.
\]
Since $\delta_P(h)=1$ and $f(k')=\pi(h)f(k)$,
\[
 \delta_P(m')^{1/2}\pi(m')f(k')=\delta_P(m)^{1/2}\pi(m)f(k).
\]
The extension is smooth by the Iwasawa decomposition, satisfies the
required covariance and commutes with right translation by $K_\infty$.
\end{proof}

The action $\tau$ of $\mathfrak p_P$
on $V\otimes\C_{\rho_P}$ is given by
\[
 \tau(Y_M+Y_N)v=Y_Mv+
 \tfrac12\operatorname{tr}(\operatorname{ad}(Y_M)|_{\mathfrak n_P})v
 \qquad(Y_M\in\mathfrak m_P,\ Y_N\in\mathfrak n_P).
\]
For $X\in\mathfrak g$ and $k\in K_\infty$, use the Iwasawa decomposition
to write
\[
 \operatorname{Ad}(k)X=Y+Z,\qquad
 Y\in\Lie(P(\R)),\quad Z\in\mathfrak k.
\]
Define
\[
 (Xf)(k)=\tau(Y)f(k)+
 \left.\frac{d}{dt}\right|_{t=0}f(\exp(tZ)k).
\]
For $A\in\Lie(P(\R))\cap\mathfrak k=\Lie(K_{P,\infty})$ we have
$\left.\frac{d}{dt}\right|_{t=0}f(\exp(tA)k)=\tau(A)f(k)$.
Thus replacing $(Y,Z)$ by $(Y+A,Z-A)$ preserves $(Xf)(k)$.

For $V$ as in Lemma~\ref{lem:compact-induction}, this is the derivative
of $\widetilde f(k\exp(tX))$ at $t=0$.

\begin{lemma}\label{lem:sp-levi-matching}
Let $V$ be an admissible Levi module or an increasing union of such
modules, with $I_P(V)$ defined by the compact realization above.
There is a spectral sequence
\begin{equation}\label{eq:HS}
 E_2^{h,b}=H^h\!\left(\mathfrak m_P,K_{P,\infty};
        V\otimes\C_{\rho_P}\otimes H^b(\mathfrak n_P;F)\right)
 \quad\Longrightarrow\quad H^{h+b}(\mathfrak g,K_\infty;I_P(V)\otimes F),
\end{equation}
where, as $M_P$-modules,
\begin{equation}\label{eq:Kostant}
 H^b(\mathfrak n_P;F)
 =\bigoplus_{\substack{v\in W^P\\\ell_W(v)=b}} V^{M_P}_{\mu_v},
 \qquad \mu_v=v^{-1}(\Lambda+\rho)-\rho .
\end{equation}
Here $V^{M_P}_{\mu_v}$ has highest weight $\mu_v$.
If $V$ has a generalized infinitesimal character represented by
$\lambda$, the $v$-summand of $E_2^{h,b}$ can be nonzero only if
\begin{equation}\label{eq:sp-levi-matching}
             \lambda\in W_M(-x),\qquad x=v^{-1}(\Lambda+\rho).
\end{equation}
\end{lemma}

\begin{proof}
By the Iwasawa decomposition, inclusion induces an isomorphism
$\mathfrak p_P/\Lie(K_{P,\infty})_\C\simeq\mathfrak g_\C/\mathfrak k_\C$.
Evaluation at $1$ gives Shapiro's isomorphism \cite[III.2.5]{BW}
\[
 C^q(\mathfrak g,K_\infty;I_P(V)\otimes F)
 \xrightarrow{\ \sim\ }
 C^q(\mathfrak p_P,K_{P,\infty};V\otimes\C_{\rho_P}\otimes F).
\]
For $\xi\in\bigwedge^q(\mathfrak g_\C/\mathfrak k_\C)$,
the above map and its inverse are given by
\[
 c_P(\xi)=c(\xi)(1),\qquad
 c(\xi)(k)=(1\otimes k^{-1})c_P(\operatorname{Ad}(k)\xi).
\]
The second formula follows from $K_\infty$-equivariance of $c$.
Conversely, $K_{P,\infty}$-equivariance of $c_P$ gives
$c(\xi)(hk)=(h\otimes 1)c(\xi)(k)$ for $h\in K_{P,\infty}$.
The function $c(\xi)$ is $K_\infty$-finite since the exterior power
and $F$ are finite dimensional. For $X\in\mathfrak p_P$ we have
$(Xf)(1)=\tau(X)f(1)$, so evaluation at $1$ commutes with the differentials.

Since $\mathfrak n_P$ acts trivially on $V\otimes\C_{\rho_P}$,
\[
 C^\bullet(\mathfrak n_P;V\otimes\C_{\rho_P}\otimes F)
 =V\otimes\C_{\rho_P}\otimes C^\bullet(\mathfrak n_P;F).
\]
The relative Hochschild--Serre spectral sequence \cite[I.6.5]{BW} for
$\mathfrak n_P\subset\mathfrak p_P$ therefore gives \eqref{eq:HS}.
Kostant's theorem \cite[III.3.1]{BW} gives \eqref{eq:Kostant}.
Substituting \eqref{eq:Kostant} into \eqref{eq:HS}, we obtain
\[
 E_2^{h,b}=
 \bigoplus_{\substack{v\in W^P\\\ell_W(v)=b}}
 H^h\!\left(\mathfrak m_P,K_{P,\infty};
 V\otimes\C_{\rho_P}\otimes V^{M_P}_{\mu_v}\right).
\]

Suppose $V$ has a generalized infinitesimal character represented by
$\lambda$. Put $W=V\otimes\C_{\rho_P}$ and $D_v=(V^{M_P}_{\mu_v})^\vee$.
The $v$-summand is
\[
 H^h(\mathfrak m_P,K_{P,\infty};W\otimes D_v^\vee)
 \simeq\operatorname{Ext}^h_{(\mathfrak m_P,K_{P,\infty})}(D_v,W).
\]
The two actions of $Z(U(\mathfrak m_P))$ on this Ext group agree
\cite[I.4.4 and I.5.2]{BW}. Let $\chi_W$ and $\chi_{D_v}$ denote the
generalized infinitesimal character of $W$ and the infinitesimal
character of $D_v$, respectively. If they differ, choose
$z\in\ker\chi_{D_v}$ with $\chi_W(z)\ne0$. Then $z$ acts by zero
on $D_v$ and invertibly on $W$, since $z-\chi_W(z)$ acts locally
nilpotently on $W$. Hence the Ext group vanishes.
Thus a nonzero $v$-summand requires
\[
 \lambda+\rho_P\in W_M(-\mu_v-\rho_M)
 =W_M(-x+\rho_P)=W_M(-x)+\rho_P.
\]
The last equality holds because $W_M$ fixes $\rho_P$.
Subtracting $\rho_P$ gives \eqref{eq:sp-levi-matching}.
\end{proof}

\begin{lemma}\label{lem:sp-derivative-matching}
Let $U(z)$ be a holomorphic family of admissible Levi modules on a
fixed $K_{P,\infty}$-module $U$. Suppose the generalized infinitesimal
character of $U(0)$ is represented by $\lambda$. For derivatives of
total order at most $N$ at $z=0$, put
\[
 V_N=U\otimes(R_z/\mathfrak m_z^{N+1})^\vee\quad(N\ge0),\qquad
 V_\infty=\bigcup_{N\ge0}V_N=U\otimes\D_z.
\]
Let $K_{P,\infty}$ act on the first factor. For $X\in\mathfrak m_P$
write $\pi_z(X)=\sum_\alpha z^\alpha\pi_\alpha(X)$ for its action
on $U(z)$ and define its action on $V_N$ by
\[
 X(u\otimes\eta)=\sum_{|\alpha|\le N}\pi_\alpha(X)u\otimes z^\alpha\eta.
\]
For $V=V_N$ or $V=V_\infty$, the $v$-summand of $E_2^{h,b}$ in
\eqref{eq:HS} can be nonzero only if \eqref{eq:sp-levi-matching} holds.
\end{lemma}
\begin{proof}
Put $V_{-1}=0$. Since $\mathfrak m_z V_N\subseteq V_{N-1}$,
$X$ acts on $V_N/V_{N-1}$ through $\pi_0(X)$. Thus
\[
 V_N/V_{N-1}\simeq
 U(0)\otimes(\mathfrak m_z^N/\mathfrak m_z^{N+1})^\vee .
\]
If \eqref{eq:sp-levi-matching} fails for $v$, the $v$-summand vanishes
for $U(0)$ by Lemma~\ref{lem:sp-levi-matching}, hence also for each
quotient $V_N/V_{N-1}$. Induction on $N$ using the long exact
cohomology sequence gives
\[
 H^h(\mathfrak m_P,K_{P,\infty};
 V_N\otimes\C_{\rho_P}\otimes V^{M_P}_{\mu_v})=0
 \qquad(h,N\ge0).
\]
For $V_\infty$, the values of a cocycle on a finite basis of its
domain involve derivatives of order at most $N$ for some $N$.
The cocycle is therefore already a coboundary for $V_N$.
\end{proof}

\begin{proposition}\label{prop:degree}
Let $R=M_RN_R$ be a standard parabolic with Levi subgroup as in
\eqref{eq:Levi} and put $u_R=\dim N_R$.
Consider a nonzero term of \eqref{eq:HS} arising
from the summand indexed by $v\in W^R$ in the Kostant decomposition
\eqref{eq:Kostant}. Let $a$ be its degree on the split centre,
$q_0$ its degree on $\Sp_{2m}$ and $q_\nu$ its degree on
$(\mathfrak{sl}_{a_\nu},\O(a_\nu))$. Its total degree $q$ satisfies
\begin{equation}\label{eq:degree}
 d_n-q=(d^C_m-q_0)+\sum_\nu(d^A_{a_\nu}-q_\nu)
               +(u_R-\ell_W(v))+(r-a).
\end{equation}
\end{proposition}
\begin{proof}
We follow the proof of \cite[Proposition~3.11]{DengGL},
keeping the split-centre degree $a$ and the symplectic degree $q_0$.
We have
\[
 \mathfrak m_R=(\mathfrak a_R)_\C\oplus\mathfrak{sp}_{2m}
              \oplus\bigoplus_{\nu=1}^r\mathfrak{sl}_{a_\nu},
 \qquad \dim_\R\mathfrak a_R=r.
\]
Applying the relative Hochschild--Serre spectral sequence successively
to these factors gives
\[
 h=a+q_0+\sum_\nu q_\nu,\qquad 0\le a\le r.
\]
By \eqref{eq:HS} and \eqref{eq:Kostant}, $q=h+b=h+\ell_W(v)$.
Subtracting $q$ from $d_n$ in \eqref{eq:unipotent-dim} with $P=R$
gives \eqref{eq:degree}.
\end{proof}

For $F=\C$ we need $d_n-q\ge2n$ by \eqref{eq:ordinary-target}.
In particular we must keep the contribution of the split centre.

\begin{lemma}\label{lem:jets}
Let $H_1,\ldots,H_r$ be a basis of $\mathfrak a_P$ and let
$\eta=(\eta_1,\ldots,\eta_r)\in\C^r$. On
$\D=\bigotimes_{i=1}^r\D_{z_i}$ let $H_i$ act by multiplication
by $z_i+\eta_i$ on the $i$-th factor. Then
\[
 H^a(\mathfrak a_P;\D)=
 \begin{cases}
 \C\operatorname{ev}_0,&a=0,\ \eta=0,\\
 0,&\text{otherwise}.
 \end{cases}
\]
Thus the full distribution module contributes $r-a=r$
in \eqref{eq:degree} at a matching character.
\end{lemma}

\begin{proof}
We follow the proof of \cite[Lemma~3.9]{DengGL}, writing
$x_i=z_i+\eta_i$ in coordinates centred at the inducing parameter.
Put $\mathfrak a=(\mathfrak a_P)_\C$ and let $\theta_1,\ldots,\theta_r$
be the basis dual to $H_1,\ldots,H_r$. We identify
\[
 C^a(\mathfrak a_P;\D)
 =\operatorname{Hom}_\C\!\left(\bigwedge^a\mathfrak a,\D\right)
 \simeq\D\otimes\bigwedge^a\mathfrak a^*.
\]
Since $\mathfrak a$ is abelian, the bracket terms in the
Chevalley--Eilenberg differential vanish. For $u\in\D$,
$\omega\in\bigwedge^a\mathfrak a^*$ and $X_0,\ldots,X_a\in\mathfrak a$,
\[
\begin{aligned}
 d(u\otimes\omega)(X_0,\ldots,X_a)
 &=\sum_{j=0}^a(-1)^j(X_j u)\,
   \omega(X_0,\ldots,\widehat X_j,\ldots,X_a),\\
 X_j u&=\sum_{i=1}^r\theta_i(X_j)(z_i+\eta_i)u.
\end{aligned}
\]
Here the hat indicates that $X_j$ is omitted. By the definition
of the exterior product we obtain the Koszul differential
\[
 d(u\otimes\omega)=
 \sum_{i=1}^r (z_i+\eta_i)u\otimes(\theta_i\wedge\omega).
\]

If $\eta_i\ne0$, then $z_i+\eta_i$ is a unit in $R_{z_i}$.
Contraction with $H_i$ satisfies
\[
 \iota_{H_i}(\theta_j\wedge\omega)+\theta_j\wedge\iota_{H_i}\omega
 =\theta_j(H_i)\omega=\delta_{ij}\omega.
\]
Hence
\[
 h(u\otimes\omega)=(z_i+\eta_i)^{-1}u\otimes\iota_{H_i}\omega,
 \qquad dh+hd=\operatorname{id}.
\]
If $\eta=0$, the complex is the tensor product of the two-term
complexes $\D_{z_i}\xrightarrow{z_i}\D_{z_i}$ in degrees $0$ and $1$.
In one variable the basis $e_j(f)=f^{(j)}(0)/j!$ satisfies
\[
 ze_0=0,\qquad ze_{j+1}=e_j\quad(j\ge0).
\]
Each map is surjective with kernel $\C e_0$. By the K\"unneth formula
the only cohomology is $\C e_0^{\otimes r}=\C\operatorname{ev}_0$
in degree zero. For $r=0$ the empty tensor product is $\C$ in degree zero.
\end{proof}

\begin{remark}\label{rem:split-centre-submodule}
The conclusion $a=0$ of Lemma~\ref{lem:jets} need not hold for a
submodule of $\D$.
For $r=1$ and $\eta_1=0$, put $z=z_1$ and $W=\C e_0\subset\D_z$.
Since $z\D_z=\D_z$ and $zW=0$,
\[
 H^1(\C H_1;\D_z)\simeq\D_z/z\D_z=0,\qquad
 H^1(\C H_1;W)\simeq W/zW=W.
\]
Thus $W$ contributes in degree $a=1$, for which the term $r-a$
in \eqref{eq:degree} is $0$.
\end{remark}

\subsection{General linear cuspidal factors}

\begin{lemma}\label{lem:sp-fine-GL-archimedean}
Let $\Pi=\pi|\det|^c$ be a cuspidal representation of $\GL_k(\A)$
of full level, where $\pi$ is unitary with trivial central character.
Suppose that the Harish--Chandra parameter of $\Pi_\infty$
consists of $k$ nonzero integers with pairwise distinct absolute values.
Then $\pi_\infty$ is tempered, with Harish--Chandra parameter
\[
 \{\pm w_1/2,\ldots,\pm w_h/2\}\ \sqcup\
 \begin{cases}
 \varnothing,&k=2h,\\
 \{0\},&k=2h+1,
 \end{cases}
 \qquad w_1>\cdots>w_h>0,\quad w_i\in\Z.
\]
The entries of this parameter have integral differences, and
$c\in\tfrac12\Z\setminus\{0\}$.
For odd $k$ one has $c\in\Z$.
\end{lemma}

\begin{proof}
Write $(\mu_1,\ldots,\mu_k)$ for the Harish--Chandra parameter of
$\pi_\infty$. On the positive diagonal torus the twist $|\det|^c$
sends $\operatorname{diag}(t_1,\ldots,t_k)$ to $\prod_{i=1}^k t_i^c$.
Thus the parameter of $\Pi_\infty$
has entries $\lambda_i=\mu_i+c$, which are integers by hypothesis.
Hence
\[
 \mu_i-\mu_j=(\lambda_i-c)-(\lambda_j-c)
 =\lambda_i-\lambda_j\in\Z\qquad(1\le i,j\le k).
\]

Since $\pi$ has trivial central character, $\omega_\Pi=|\cdot|_\A^{kc}$.
As in \cite[\S3.11]{CR}, write $L(\Pi_\infty)$ for the local
Langlands parameter of $\Pi_\infty$, a continuous semisimple
representation of the real Weil group $W_\R$,
\[
 L(\Pi_\infty)\colon W_\R\longrightarrow\GL_k(\C),\qquad
 L(\Pi_\infty)\simeq L(\pi_\infty)\otimes|\cdot|^c.
\]
We view $|\cdot|$ and $\operatorname{sgn}$ as characters of $W_\R$
via $W_\R^{\mathrm{ab}}\simeq\R^\times$.
Clozel's purity lemma \cite[Lemma~3.13]{CR} gives $a\in\Z$ with
\[
 L(\Pi_\infty)\otimes|\cdot|^{a/2}
 \simeq\bigoplus_i I_{w_i}\oplus\bigoplus_j\operatorname{sgn}^{e_j},
 \qquad e_j\in\{0,1\}.
\]
Here $I_w=\Ind_{\C^\times}^{W_\R}(z\mapsto(\bar z/|z|)^w)$
has exponents $\pm w/2$ with $w\in \Z$. Restricting the determinant to
$\R_{>0}$ gives $k(c+a/2)=0$. Thus $c=-a/2$ and $L(\pi_\infty)$
is bounded. Regularity excludes $I_0$, repeated pairs and two
one-dimensional summands. For odd $k$, the middle entry of the parameter of
$\Pi_\infty$ is $c$, so $c$ is a nonzero integer. For even $k$,
$c=0$ would give two entries with the same absolute value.
\end{proof}

Let $\pi$ be a regular algebraic unitary cuspidal representation of
$\GL_k(\A)$. Write $\lambda_1<\cdots<\lambda_k$ for the entries of
the Harish--Chandra parameter of $\pi_\infty$. In the normalization
of \cite[\S3.1]{DengGL}, these entries lie in $\tfrac12\Z$ and
have integral pairwise differences. By purity \cite[Lemma~3.13]{CR}
and unitarity, $\lambda_{k+1-i}=-\lambda_i$. As in
\cite[Definition~8.2.7]{CL}, we define the motivic weight of $\pi$ by
\[
 w=w(\pi):=-2\lambda_1=\lambda_k-\lambda_1.
\]

\begin{lemma}\label{lem:sp-cuspidal-degrees}
Suppose that $\pi$ has full level and trivial central character.
For $k\ge2$,
\begin{equation}\label{eq:CL}
 w(\pi)\ge
 \begin{cases}
 11,&k=2,\\
 22,&k=3,\\
 19,&k=4,\\
 23,&k\ge5 .
 \end{cases}
\end{equation}
For an algebraic coefficient $E$ and $k\ge1$,
\begin{equation}\label{eq:GL-cusp}
 H^q(\mathfrak{sl}_k,\O(k);\pi_\infty\otimes E)\ne0
 \quad\Longrightarrow\quad
 d^A_k-q\ge\left\lfloor k^2/4\right\rfloor .
\end{equation}
\end{lemma}

\begin{proof}
For $k=1$ we have $d_1^A=q=0$. Suppose $k\ge2$.
Since $\pi$ has trivial central character, it descends to
$\mathrm{PGL}_k(\A)$.
Thus \eqref{eq:CL} follows from \cite[Lemma~3.2, (3.5)]{DengGL}.
For $k\ge2$ the weights $w(\pi)\le22$ in \cite[Theorem~F]{CL} are
\[
 \begin{array}{c|ccc}
 k&2&3&4\\ \hline
 w&11,15,17,19,21&22&19,21
 \end{array}.
\]
In odd rank the width is even.
In rank two $-I_2$ acts by $(-1)^{w+1}$ on the lowest positive
$\SO(2)$-type, so $w$ is odd.

For \eqref{eq:GL-cusp}, apply \cite[Proposition~3.10]{DengGL}
with $\ell=1$ and coefficient $E$. Since $J(1,\pi)=\pi$ and
$d_k^A=d_k$, we obtain
\[
 d_k^A-q\ge b(k,1)=
 \begin{cases}
 k^2/4,&k\ \text{even},\\
 (k^2-1)/4,&k\ \text{odd}
 \end{cases}
 =\left\lfloor k^2/4\right\rfloor .\qedhere
\]
\end{proof}

\subsection{The symplectic cuspidal factor}\label{sec:general-cuspidal}

Let $\psi$ be a real Arthur parameter for $\Sp_{2m}(\R)$ and
$\Pi_\psi$ its Arthur packet \cite[\S1.5]{Arthur}.
By \cite[Appendix~A.2, Definition~A.4 and the following paragraph]{CR},
$\psi$ is an \emph{Adams--Johnson parameter} if and only if its
infinitesimal character is that of a finite-dimensional algebraic
representation and $\operatorname{Std}\circ\psi$ is multiplicity-free.
Here $\operatorname{Std}$ is the standard representation of
$\SO_{2m+1}(\C)$.

For such a parameter, Adams and Johnson \cite[\S2]{AJ1987} construct
a packet $\Pi_\psi^{\mathrm{AJ}}$ by cohomological induction.
Its members are the $A_{\mathfrak q}(\eta)$ attached to $\psi$,
where $\mathfrak q$ is a parabolic subalgebra stable under the Cartan
involution and $\eta$ is a unitary character of its Levi subgroup
\cite[\S8.2, (8.2) and Definition~8.2]{AMR}.
Arancibia, M{\oe}glin and Renard \cite[Theorem~1.1]{AMR} prove that
\[
 \Pi_\psi=\Pi_\psi^{\mathrm{AJ}}.
\]

\begin{lemma}\label{lem:sp-final-fine-support-reduction}
Let $\mathfrak c$ be a cuspidal support of $G_n$ such that
\[
 \mathcal A_{\mathfrak c}\subseteq
 \operatorname{Fin}_{J_0}\mathcal A(G_n),\qquad
 \mathcal A_{\mathfrak c}^{K_f}\ne0.
\]
Here $J_0=\ker\chi_{\rho_n}\subseteq\mathfrak Z_{G_n}$ is the
annihilator of the trivial representation of $G_n(\R)$, as in
\S\ref{subsec:duality-cuspidal-support}. Choose a representative
$(M_P,\tau)$ with $M_P$ as in \eqref{eq:Levi} and write
\[
 \tau=\left(\mathop{\boxtimes}_{\nu=1}^r\Pi_\nu\right)\boxtimes\sigma,
\]
where $\Pi_\nu$ is cuspidal on $\GL_{a_\nu}(\A)$ and $\sigma$ is
cuspidal on $\Sp_{2m}(\A)$. Omit $\sigma$ if $m=0$.
Let $\lambda(\tau_\infty)$ be the concatenation of the Harish--Chandra
parameters of the factors of $\tau_\infty$, including their twists,
as in the paragraph preceding \eqref{eq:IC}.
Then every factor is spherical at each finite place. The normalized
induction of $\tau_\infty$ to $G_n(\R)$ has infinitesimal character
$\chi_{\rho_n}$, i.e., $\lambda(\tau_\infty)\in W(C_n)\rho_n$.
\begin{enumerate}[label=\textup{(\roman*)},leftmargin=2em]
\item For each $\nu$ we have
\[
 \Pi_\nu=\pi_\nu|\det|^{c_\nu},\qquad
 c_\nu\in\tfrac12\Z\setminus\{0\},
\]
where $\pi_\nu$ is unitary cuspidal with central character $\omega_{\pi_\nu}=1$. If $a_\nu$ is odd, then
$c_\nu\in\Z$.
\item If $m>0$, the dominant Harish--Chandra parameter of
$\sigma_\infty$ is $(b_m,\ldots,b_1)$ with
\[
 A=\{b_1<\cdots<b_m\}\subseteq\{1,\ldots,n\}.
\]
For any full-level cuspidal $\sigma$ with this Harish--Chandra parameter,
let $\psi_\sigma$ be the global Arthur parameter of $\sigma$ and
$\psi_{\sigma,\infty}$ its localization at the real place.
Let $F_\lambda$ be the irreducible algebraic representation of
$\Sp_{2m}$ of highest weight
\[
 \lambda=(b_m,\ldots,b_1)-\rho_m=(b_m-m,\ldots,b_1-1).
\]
Then $\psi_{\sigma,\infty}$ is an Adams--Johnson parameter,
$\sigma_\infty\in\Pi^{\mathrm{AJ}}_{\psi_{\sigma,\infty}}$ and
\[
 H^\bullet(\mathfrak{sp}_{2m},\U(m);
               \sigma_\infty\otimes F_\lambda)\ne0 .
\]
\end{enumerate}
\end{lemma}

\begin{proof}
The compact realization gives
\[
 \left(\Ind_{P(\A_f)}^{G_n(\A_f)}\tau_f\right)^{K_f}
      \simeq \tau_f^{K_f\cap M_P(\A_f)}
 \qquad\bigl(G_n(\A_f)=P(\A_f)K_f\bigr).
\]
Averaging over $K_f$ commutes with the coefficient maps. Thus
$\mathcal A_{\mathfrak c}^{K_f}\ne0$ implies
$\tau_f^{K_f\cap M_P(\A_f)}\ne0$, so every factor has full level.

The normalized induction of $\tau_\infty$ to $G_n(\R)$ has
infinitesimal character $\chi=\chi_{\lambda(\tau_\infty)}$ (cf. \eqref{eqn: H-C-chi}).
Under the Harish--Chandra isomorphism recalled in
\S\ref{subsec:duality-cuspidal-support},
\[
 \chi(Z)=Z\bigl(\lambda(\tau_\infty)\bigr)
 \qquad (Z\in\mathfrak Z_{G_n}).
\]
Assume that $P$ is given as in \eqref{eq:Levi}. As in
\S\ref{subsec:duality-cuspidal-support}, write
$\tau=\tau_0 e^{\langle\lambda_0,H_P\rangle}$ and let $f$ run over
the smooth $K_\infty$-finite flat sections induced from the full
$\tau_0$-isotypic cuspidal space. Thus
$f_{\lambda_0+z}(k)=f_{\lambda_0}(k)$ for $k\in K_\infty K_f$.
Put
\[
 F_f(z)=(pE_P)(\lambda_0+z)f,\qquad
 \chi_z(Z)=Z\bigl(\lambda(\tau_\infty)+z\bigr),
\]
where $z=(z_1,\ldots,z_r)$ adds $z_\nu$ to each of the $a_\nu$
coordinates of the $\nu$-th general linear factor and leaves the
symplectic coordinates unchanged.

Since $\mathcal A_{\mathfrak c}\ne0$, choose $f$ and $\alpha$ such that
$\partial_z^\alpha F_f(0)\ne0$ with $|\alpha|$ minimal.
For every $Z\in\mathfrak Z_{G_n}$ we have
$ZF_f(z)=\chi_z(Z)F_f(z)$ since the Eisenstein operator
intertwines the action of $G_n(\R)$. Since
$\chi_0(Z)=\chi(Z)$, Leibniz's rule gives
\[
 (Z-\chi(Z))\partial_z^\alpha F_f(0)
 =\sum_{\substack{\beta\le\alpha\\\beta\ne0}}
   \binom{\alpha}{\beta}
   \left.\partial_z^\beta\chi_z(Z)\right|_{z=0}
   \partial_z^{\alpha-\beta}F_f(0).
\]
Since $|\alpha-\beta|=|\alpha|-|\beta|<|\alpha|$, each term on the
right vanishes by minimality. Hence
\[
 Z\partial_z^\alpha F_f(0)=\chi(Z)\partial_z^\alpha F_f(0).
\]
On the other hand, $\partial_z^\alpha F_f(0)\in\mathcal A_{\mathfrak c}
\subset\operatorname{Fin}_{J_0}\mathcal A(G_n)$ and
$Z-\chi_{\rho_n}(Z)\in J_0$. Thus for some $a\ge1$ we have
\[
 0=(Z-\chi_{\rho_n}(Z))^a\partial_z^\alpha F_f(0)
  =(\chi(Z)-\chi_{\rho_n}(Z))^a\partial_z^\alpha F_f(0).
\]
Hence $\chi=\chi_{\rho_n}$, and $\lambda(\tau_\infty)$ satisfies
\eqref{eq:IC}.

\textup{(i)} Since $\Pi_\nu$ has full level, $\omega_{\Pi_\nu}$ is
trivial on $\widehat\Z^\times$. The decomposition
$\A^\times=\Q^\times\R_{>0}\widehat\Z^\times$ gives
$\omega_{\Pi_\nu}=|\cdot|_\A^{a_\nu c_\nu}$ for a unique $c_\nu\in\C$.
Thus
\[
 \pi_\nu:=\Pi_\nu|\det|^{-c_\nu},\qquad
 \omega_{\pi_\nu}=\omega_{\Pi_\nu}|\cdot|_\A^{-a_\nu c_\nu}=1.
\]
Hence $\pi_\nu$ is unitary. By \eqref{eq:IC} the entries of the parameter of
$\Pi_{\nu,\infty}$ are nonzero integers with distinct absolute
values. Lemma~\ref{lem:sp-fine-GL-archimedean} gives \textup{(i)}.

\textup{(ii)} The description of $A$ follows from \eqref{eq:IC}.
For any such $A$, the weight $\lambda$ is dominant integral since
\[
 \lambda_i-\lambda_{i+1}=b_{m+1-i}-b_{m-i}-1\ge0\quad(1\le i<m),
 \qquad \lambda_m=b_1-1\ge0 .
\]
Thus $\sigma_\infty$ and $F_\lambda$ have the same infinitesimal
character. By Arthur's classification \cite[Theorem~1.5.2]{Arthur},
in the notation of \cite[\S3.18, Theorem~3.19 and Definition~3.20]{CR},
the global Arthur parameter of $\sigma$ has the form
\[
 \psi_\sigma=\boxplus_a\pi_a[d_a],\qquad
 d_a\ge1,\qquad \sum_a r_a d_a=2m+1,
\]
where $\pi_a$ is a full-level self-dual cuspidal representation of
$\GL_{r_a}(\A)$ and $[d_a]$ denotes the representation
$\nu_{d_a}=\operatorname{Sym}^{d_a-1}\C^2$ of the Arthur $\SL_2(\C)$.
By \cite[\S3.21]{CR}, the local Arthur parameter
\[
 \psi_{\sigma,\infty}\colon W_\R\times\SL_2(\C)\longrightarrow\SO_{2m+1}(\C)
\]
is determined up to conjugacy by
\[
 \operatorname{Std}\circ\psi_{\sigma,\infty}
 \simeq\bigoplus_a L(\pi_{a,\infty})\boxtimes\nu_{d_a},
\]
where $L(\pi_{a,\infty})$ denotes the representation
of $W_\R$ attached to $\pi_{a,\infty}$ by the local Langlands
correspondence, as in the proof of Lemma~\ref{lem:sp-fine-GL-archimedean}.
Put $\psi_\infty=\psi_{\sigma,\infty}$.
The infinitesimal character of $\operatorname{Std}\circ\psi_\infty$
has the $2m+1$ distinct entries $0,\pm b_1,\ldots,\pm b_m$.
Thus $\operatorname{Std}\circ\psi_\infty$ is multiplicity-free
\cite[Lemma~3.23(i)]{CR}. Since $\lambda+\rho_m=(b_m,\ldots,b_1)$,
the infinitesimal character of $\psi_\infty$ is that of $F_\lambda$.
Hence $\psi_\infty$ is an Adams--Johnson parameter. Arthur's
classification \cite[Theorem~1.5.2]{Arthur} and the packet
comparison \cite[Theorem~1.1]{AMR} give
\[
 \sigma_\infty\in\Pi_{\psi_\infty}=\Pi_{\psi_\infty}^{\mathrm{AJ}}.
\]
By \cite[Theorem~5.5]{VZ}, every member of this Adams--Johnson
packet has nonzero $(\mathfrak{sp}_{2m},\U(m))$-cohomology with
coefficients in $F_\lambda^\vee\simeq F_\lambda$.
\end{proof}

\begin{remark}
\label{rem: unique-global-Arthur}
The full-level cuspidal representation $\sigma$ of $\Sp_{2m}(\A)$
determines its global Arthur parameter $\psi_\sigma$ uniquely up to
equivalence by \cite[Theorem~3.19 and Definition~3.20]{CR}.
Distinct local Arthur packets of $\Sp_{2m}(\R)$ may contain the same
holomorphic discrete series by \cite[Lemma~9.4]{CR} and
\cite[Theorem~1.1]{AMR}. In Lemma~\ref{lem:sp-final-fine-support-reduction}\textup{(ii)},
we obtain $\psi_{\sigma,\infty}$ by localizing $\psi_\sigma$ at $\infty$.
We only need $\sigma_\infty\in\Pi_{\psi_{\sigma,\infty}}$.
\end{remark}

\begin{proposition}\label{prop:sp-weighted-SK-residual}
Let $m\ge2$ and $b\ge m-1$. Let $\pi$ be the unitary cuspidal
representation of $\GL_2(\A)$ associated with a level-one
holomorphic cuspidal Hecke eigenform of weight $2b+2$.
Let $\Lambda(s,\pi)$ be its
completed $L$-function in unitary normalization. For $m=2$ assume also that
$\Lambda(1/2,\pi)\ne0$. The unique full-level discrete member of
$\pi[2]\boxplus1[2m-3]$ is residual.
\end{proposition}

\begin{proof}
Put $k=m-2$. Write $\Lambda(s)$ for the completed Riemann zeta function
and $\rtimes$ for normalized parabolic induction.
For the standard maximal parabolic $P$ of $\Sp_{2m}$ with
Levi $\GL_2\times\Sp_{2k}$, let
\[
 M(s)\colon \pi|{\det}|_\A^s\rtimes1_{\Sp_{2k}}
 \longrightarrow \pi^\vee|{\det}|_\A^{-s}\rtimes1_{\Sp_{2k}}
\]
be the standard global intertwining operator associated with the Weyl
element $w$ sending $(e_1,e_2)$ to $(-e_2,-e_1)$ and fixing $e_i$
for $i>2$. Its normalizing factor is
\[
 \prod_{j=-k}^k\frac{\Lambda(s+j,\pi)}{\Lambda(s+1+j,\pi)}
       \frac{\Lambda(2s)}{\Lambda(2s+1)}
 =\frac{\Lambda(s-k,\pi)}{\Lambda(s+k+1,\pi)}
       \frac{\Lambda(2s)}{\Lambda(2s+1)}
\]
because the Arthur parameter of $1_{\Sp_{2k}}$ is $1[2k+1]$ and $\wedge^2\pi=\omega_\pi=1$.
At $s=1/2$ the last quotient has a simple pole, and
\[
 \Lambda(1/2-k,\pi)=\pm\Lambda(1/2+k,\pi)\ne0
\]
by the Euler product for $k>0$ and the hypothesis for $k=0$.
The finite normalized maps preserve spherical vectors. At infinity
$b+1>b>k$ gives regularity, hence nonzero normalized image
\cite[\S6.2]{Moeglin2011}.

Choose a $K_f$-fixed flat section $f=(f_s)$ with
$\operatorname{Res}_{s=1/2}M(s)f_s\ne0$.
Let $Q\subseteq P$ be the standard parabolic with Levi
$\GL_2\times\GL_1^k$. By cuspidality of $\pi$, the Weyl elements
contributing to \cite[(6.17)]{BL} lie in
\[
 \{v\in W(C_m):v(e_1-e_2)=\pm(e_1-e_2)\}
 =W_{M_P}\sqcup wW_{M_P},
 \qquad W_{M_P}=S_2\times W(C_k).
\]
For $a\in\GL_2(\A)$, $t\in(\A^\times)^k$ and $u\in K_\infty K_f$,
the normalized constant term of the Eisenstein series $E_P(s)f$ is
\[
 (\CT_Q E_P(s)f)((a,t)u)
 =\prod_{j=1}^k|t_j|_\A^{-(k+1-j)}
 \left(
 |{\det}a|_\A^s[f_s(u)](a,1)
 +|{\det}a|_\A^{-s}[(M(s)f_s)(u)](a,1)
 \right).
\]
Here the product is $(\delta_P/\delta_Q)^{1/2}(a,t)$ and is $1$ for $k=0$.
Only the $w$-term has a pole at $s=1/2$. Hence
\[
 \CT_Q\left(\operatorname{Res}_{s=1/2}E_P(s)f\right)
 =\operatorname{Res}_{s=1/2}\CT_Q E_P(s)f\ne0 .
\]
By regularity of the infinitesimal character and
\cite[\S1.2.2, Remarks~1 and~3, and \S1.2.3, Proposition~1]{Moeglin2008},
the residue is square-integrable with unramified parameter
$\psi=\pi[2]\boxplus1[2k+1]$.

In the notation of the proof of Lemma~\ref{lem:sp-fine-GL-archimedean},
the weight $2b+2$ gives $L(\pi_\infty)\simeq I_{2b+1}$.
By \cite[Appendix~A.2]{CR}, the Langlands parameter associated with
$\psi_\infty$ is obtained by restriction along
\begin{equation}\label{eq:sp-arthur-restriction}
 W_\R\longrightarrow W_\R\times\SL_2(\C),\qquad
 w\longmapsto\left(w,\operatorname{diag}(|w|^{1/2},|w|^{-1/2})\right).
\end{equation}
Here $\nu_2$ is the standard representation of $\SL_2(\C)$, so
$I_{2b+1}\boxtimes\nu_2$ restricts to
$I_{2b+1}|\cdot|^{1/2}\oplus I_{2b+1}|\cdot|^{-1/2}$.
Since $b>k$, the dominant representative of the infinitesimal
character of $\psi_\infty$ is
\[
 \left(\underbrace{\tfrac{2b+1}{2}+\tfrac12,\,
                   \tfrac{2b+1}{2}-\tfrac12}_{\pi[2]},\,
       \underbrace{k,\ldots,1}_{1[2k+1]}\right)
 =(b+1,b,k,\ldots,1),
\]
where the list $k,\ldots,1$ is empty for $k=0$.

It remains to prove uniqueness at full level.
By \cite[Lemma~3.28 and (3.10)]{CR}, the component group of $\psi$ is
$C_\psi=\{1,s_\psi\}$, where $s_\psi$ acts by $-1$ on $\pi[2]$ and
by $1$ on $1[2k+1]$. Arthur's global character $\epsilon_\psi$ satisfies
\[
 \epsilon_\psi(s_\psi)=\epsilon(1/2,\pi)^{\min(2,2k+1)}=1.
\]
Here the exponent is $2$ for $k>0$, while for $k=0$ the functional
equation and $\Lambda(1/2,\pi)\ne0$ give $\epsilon(1/2,\pi)=1$.

At each finite place $v=p$, the representation $\pi_v$ is unramified
since the eigenform has level one. Let $a_p$ be its Hecke eigenvalue
at $p$. The form is new, so by Deligne
\cite[Th\'eor\`eme~(8.2)]{Deligne1974} both roots of
$X^2-a_pX+p^{2b+1}$ have absolute value $p^{b+1/2}$.
Dividing them by $p^{b+1/2}$ gives the Satake parameters of $\pi_v$.
Thus $\pi_v$ is tempered. Its Satake parameters are $p^{\pm s_v}$
with $s_v\in i\R$, we obtain
\[
 \operatorname{Std}\circ\psi_v\simeq
 \bigl(|\cdot|_v^{s_v}\oplus|\cdot|_v^{-s_v}\bigr)\boxtimes\nu_2
 \oplus 1\boxtimes\nu_{2k+1}.
\]
Hence $\psi_v$ is unramified of the form required in
\cite[Proposition~2.6]{Atobe2018}. The packet has a unique spherical
member $\sigma_v$, and its character on the local component group
is trivial by \cite[Theorem~2.1]{Atobe2018}.
Put $\sigma_f=\bigotimes'_{v<\infty}\sigma_v$.
By \cite[\S2.5]{Atobe2018}, the real packet consists of
three representations $\sigma_{\infty,p}$, $p=0,1,2$, obtained by
cohomological induction from the Levi subgroups
$\Sp_{2k}(\R)\times\U(p,2-p)$. Evaluating the character attached to
$\sigma_{\infty,p}$ on the image of $s_\psi$ in the real component
group gives, by \cite[Theorem~2.9]{Atobe2018},
\[
 \langle s_\psi,\sigma_{\infty,p}\rangle
 =(-1)^{(p-(2-p))/2}=(-1)^{p-1}.
\]
Since all finite places contribute $1$, Arthur's multiplicity formula
\cite[Theorem~1.5.2]{Arthur} reduces to
\[
 \operatorname{mult}_{\mathrm{disc}}(\sigma_{\infty,p}\otimes\sigma_f)
 =\begin{cases}
 1 & \text{if }\langle s_\psi,\sigma_{\infty,p}\rangle
                  =\epsilon_\psi(s_\psi),\\
 0 & \text{otherwise}
 \end{cases}
 =\begin{cases}
 1 & p=1,\\
 0 & p=0,2.
 \end{cases}\qedhere
\]
\end{proof}

Let $\Delta_{11}$ be the representation associated with the
weight-twelve cusp form $\Delta$. For $s\in\R$, the Mellin formula gives
\begin{equation}\label{eq:sp4-delta-positive-mellin}
 \Lambda(s,\Delta_{11})=C_\Delta
 \int_0^\infty e^{-2\pi y}\prod_{j\ge1}(1-e^{-2\pi jy})^{24}
                  y^{s+11/2}\,\frac{dy}{y}>0,\qquad C_\Delta>0.
\end{equation}
Indeed, the product is positive for $y>0$, and
$\Delta(iy)=y^{-12}\Delta(i/y)$ gives rapid decay at zero.

\begin{corollary}\label{cor:sp-small-coordinate-cusp}
Let $1\le m\le n$ and let $\sigma$ be a cuspidal automorphic
representation of $\Sp_{2m}(\A)$ of full level, i.e.,
$\sigma_f^{\Sp_{2m}(\widehat\Z)}\ne0$. Suppose that the dominant
Harish--Chandra parameter of $\sigma_\infty$ is $(b_m,\ldots,b_1)$ with
\[
 A=\{b_1<\cdots<b_m\}\subseteq\{1,\ldots,n\}.
\]
Then $\max A=b_m\ge7$.
\end{corollary}

\begin{proof}
Suppose that $\max A\le6$. For each summand $\pi_a[d_a]$ of
$\psi_\sigma$, the largest entry of the Harish--Chandra parameter
of $\pi_{a,\infty}$ is $w(\pi_a)/2$. Under restriction along
\eqref{eq:sp-arthur-restriction},
$\nu_{d_a}=\operatorname{Sym}^{d_a-1}\C^2$ contributes the shifts
$(d_a-1)/2-j$ for $0\le j<d_a$. Thus the largest entry contributed
by $\pi_a[d_a]$ satisfies
\[
 \frac{w(\pi_a)}2+\frac{d_a-1}2\le b_m=\max A\le6
 \quad\Longrightarrow\quad w(\pi_a)+d_a-1\le12.
\]
By \eqref{eq:CL} and $\dim S_{12}(\SL_2(\Z))=1$ the only possible
noncharacter label is $\Delta_{11}$. By \cite[\S3.18, (ii)]{CR},
\[
 (-1)^{d_a-1}=\operatorname{sgn}(\pi_a)
 =\begin{cases}
  1 & \text{if $\pi_a$ is orthogonal},\\
 -1 & \text{if $\pi_a$ is symplectic}.
 \end{cases}
\]
For $\pi_a=\Delta_{11}$, the trivial central character gives
$\operatorname{sgn}(\pi_a)=-1$. Thus $d_a$ is even and
$11+d_a-1\le12$ gives $d_a=2$. By regularity and odd dimension,
\[
 \psi_\sigma=1[2m+1]\quad\text{or}\quad
 \Delta_{11}[2]\boxplus1[2m-3].
\]
In the first case every finite component is trivial by the Satake
isomorphism. Thus $\sigma$ is trivial by strong approximation, as in
\cite[proof of Proposition~8.2]{MagaardSavin2020}.
In the second case $m\le6$, so
Proposition~\ref{prop:sp-weighted-SK-residual} applies with $b=5$ by
\eqref{eq:sp4-delta-positive-mellin}. Neither member is cuspidal.
\end{proof}

Keep the notation of Corollary~\ref{cor:sp-small-coordinate-cusp}.
A summand $\eta\boxtimes\nu_d$ of $\operatorname{Std}\circ\psi_{\sigma,\infty}$
with $\dim\eta=1$ has $d$ odd by orthogonality. Its entries
$(d-1)/2-j$ for $0\le j<d$ form a string through zero.
Since $2m+1$ is odd and $0$ occurs only once, there is exactly one
such summand.
By \cite[\S3.21 and Appendix~A.2]{CR} and
\cite[\S2.5, Theorem~2.9]{Atobe2018}, we may write
\begin{equation}\label{eq:sp-weighted-tail-parameter}
 \begin{aligned}
 \operatorname{Std}\circ\psi_{\sigma,\infty}
 &=\eta\boxtimes\nu_{2z+1}\oplus\bigoplus_i I_{w_i}\boxtimes\nu_{d_i},\\
 L_\sigma&=\Sp_{2z}(\R)\times\prod_i\U(p_i,q_i),\qquad
 p_i+q_i=d_i,\qquad \kappa=\sum_i d_i=m-z,
 \end{aligned}
\end{equation}
where $\eta\in\{1,\operatorname{sgn}\}$ and $L_\sigma$ is the Levi
subgroup defining $\sigma_\infty$ by cohomological induction.

In the realization \eqref{eq:group} of $G_m$, the Cartan involution
is $\theta(X)=-X^{\mathsf t}$. Its $(-1)$-eigenspace is
\[
 \mathfrak p
 =\{X\in\mathfrak{sp}_{2m}(\C):X^{\mathsf t}=X\}
 =\left\{\begin{pmatrix}A&B\\ B&-A\end{pmatrix}:
 A,B\in M_m(\C),\ A^{\mathsf t}=A,\ B^{\mathsf t}=B\right\}.
\]
Thus $\dim_\C\mathfrak p=m(m+1)$.
Let $\mathfrak q=\mathfrak l\oplus\mathfrak u$ be the
$\theta$-stable parabolic subalgebra defining $\sigma_\infty$,
with $\mathfrak l=\Lie(L_\sigma)_\C$ and nilradical $\mathfrak u$.
Taking the $(-1)$-eigenspaces of $\theta$ in
$\mathfrak{sp}_{2m}(\C)=\overline{\mathfrak u}\oplus\mathfrak l
\oplus\mathfrak u$ gives
\[
 \mathfrak p=(\overline{\mathfrak u}\cap\mathfrak p)
 \oplus(\mathfrak l\cap\mathfrak p)\oplus(\mathfrak u\cap\mathfrak p).
\]
Since $L_\sigma\cap\U(m)\simeq
\U(z)\times\prod_i(\U(p_i)\times\U(q_i))$, we have
\[
 \dim_\C(\mathfrak l\cap\mathfrak p)
 =z(z+1)+\sum_i\bigl((p_i+q_i)^2-p_i^2-q_i^2\bigr)
 =z(z+1)+2\sum_i p_iq_i .
\]
Complex conjugation interchanges $\mathfrak u\cap\mathfrak p$ and
$\overline{\mathfrak u}\cap\mathfrak p$. Hence
\begin{equation}\label{eq:sp-weighted-tail-R}
 \begin{aligned}
 R_\sigma=\dim(\mathfrak u\cap\mathfrak p)
 &=\tfrac12\bigl(\dim\mathfrak p-\dim(\mathfrak l\cap\mathfrak p)\bigr)\\
 &=\frac{m(m+1)-z(z+1)}2-\sum_i p_iq_i\\
 &=\frac{\kappa(2m-\kappa+1)}2-\sum_i p_iq_i.
 \end{aligned}
\end{equation}

\begin{lemma}\label{lem:sp-weighted-tail-small-kappa}
Let $1\le m\le n$ and let $\sigma$ be a full-level cuspidal automorphic
representation of $\Sp_{2m}(\A)$ with dominant Harish--Chandra parameter
$(b_m,\ldots,b_1)$ at infinity, where
$A=\{b_1<\cdots<b_m\}\subseteq\{1,\ldots,n\}$.
For $\kappa=m-z=\sum_i d_i$ as in \eqref{eq:sp-weighted-tail-parameter}, we have
\[
 m=1\quad\Longrightarrow\quad\kappa=1,\qquad
 m\ge2\quad\Longrightarrow\quad 2\le\kappa\le m.
\]
If $\kappa=2$ and $m\ge3$, then
\[
 \begin{gathered}
 \psi_\sigma=\pi_4[1]\boxplus1[2m-3],\qquad
 A=\{1,\ldots,m-2,b,a\},\\
 a>b\ge m-1,\qquad a-b\ge11,\qquad R_\sigma=2m-1,
 \end{gathered}
\]
where $\pi_4$ is cuspidal on $\GL_4$.
\end{lemma}

\begin{proof}
If $\kappa=0$, then $\psi_\sigma=1[2m+1]$, so $\sigma$ is trivial
by the proof of Corollary~\ref{cor:sp-small-coordinate-cusp},
contrary to cuspidality. Thus $1\le\kappa=m-z\le m$, which gives
$\kappa=1$ for $m=1$.

Suppose $1\le\kappa\le2$ and $m>\kappa$, so $z=m-\kappa\ge1$.
Write $\psi_\sigma=\boxplus_a\pi_a[d_a]$. Comparing the decomposition
in the proof of Lemma~\ref{lem:sp-final-fine-support-reduction}\textup{(ii)}
with \eqref{eq:sp-weighted-tail-parameter}, we obtain
\[
 \bigoplus_a L(\pi_{a,\infty})\boxtimes\nu_{d_a}
 \simeq \eta\boxtimes\nu_{2z+1}\oplus
        \bigoplus_i I_{w_i}\boxtimes\nu_{d_i}.
\]
So
there is a unique index $a$ for which $\eta$ occurs in $L(\pi_{a,\infty})$.
For this $a$, let $\rho=\pi_a$ be the corresponding full-level
self-dual cuspidal representation of $\GL_{r_a}(\A)$.
Then $d_a=2z+1$ and $\eta$ occurs with multiplicity one in $L(\rho_\infty)$.
If $L(\rho_\infty)$ also contained a two-dimensional summand $I_w$,
then $I_w\boxtimes\nu_{2z+1}$ would be one of the summands
$I_{w_i}\boxtimes\nu_{d_i}$ in \eqref{eq:sp-weighted-tail-parameter}.
For this $i$ we would have
\[
 2\ge\kappa=\sum_j d_j\ge d_i=2z+1\ge3,
\]
a contradiction. Since $\eta\boxtimes\nu_{2z+1}$ is the only summand
with a one-dimensional $W_\R$-factor, $L(\rho_\infty)=\eta$.
Thus $r_a=\dim L(\rho_\infty)=1$. The only full-level self-dual
character of $\GL_1(\A)$ is trivial, so $\pi_a[d_a]=1[2z+1]$.

For $j\ne a$, $L(\pi_{j,\infty})$ is a direct sum of two-dimensional
representations $I_w$ by \eqref{eq:sp-weighted-tail-parameter}.
Thus $r_j$ is even. If $r_j=2$, then $\pi_j$ is symplectic since
its central character is trivial. Hence $d_j$ is even by
\cite[\S3.18, (ii)]{CR}. It follows that
\[
 r_jd_j\ge4\quad(j\ne a),\qquad
 \sum_{j\ne a}r_jd_j=(2m+1)-(2z+1)=2\kappa.
\]
If $\kappa=1$ and $m\ge2$, the sum would be $2$, a contradiction.
If $\kappa=2$ and $m\ge3$, the sum is $4$, so there is exactly one
remaining summand, either $\pi_2[2]$ or $\pi_4[1]$.
Here $z=m-\kappa=m-2$. Under restriction along
\eqref{eq:sp-arthur-restriction}, the summand
$1[2z+1]=1[2m-3]$ gives
\[
 \operatorname{Sym}^{2m-4}\bigl(|\cdot|^{1/2}\oplus|\cdot|^{-1/2}\bigr)
 \simeq\bigoplus_{j=0}^{2m-4}|\cdot|^{m-2-j}.
\]
Thus $\{1,\ldots,m-2\}\subseteq A$. Writing $b=b_{m-1}$ and $a=b_m$
for the two remaining integers, we obtain
\[
 A=\{1,\ldots,m-2,b,a\},\qquad a>b\ge m-1.
\]
For $\pi_2[2]$, the calculation in the proof of
Proposition~\ref{prop:sp-weighted-SK-residual} gives the two positive entries
\[
 (a,b)=\left(\frac{w(\pi_2)+1}{2},\frac{w(\pi_2)-1}{2}\right)
       =(b+1,b).
\]
Thus $\pi_2$ corresponds to a level-one cuspidal Hecke eigenform of weight
$w(\pi_2)+1=2b+2$. Since $b\ge m-1$ and $m\ge3$,
Proposition~\ref{prop:sp-weighted-SK-residual} implies that $\sigma$
is residual, contrary to cuspidality.

It follows that $\psi_\sigma=\pi_4[1]\boxplus1[2m-3]$ with $\pi_4$
orthogonal and $\pi_{4,\infty}$ of infinitesimal character $\{\pm a,\pm b\}$.
By \cite[Definition~1.9(ii)]{CR}, $O(2a,2b)$ counts the isomorphism
classes of full-level orthogonal cuspidal automorphic representations
of $\GL_4(\A)$ with Hodge weights $2a,2b$, corresponding in unitary
normalization to the entries $\pm a,\pm b$ at infinity.
Thus $\pi_4$ is counted by $O(2a,2b)$, and
\cite[Theorem~1.15(ii) and Proposition~4.15]{CR} give
\[
 0<O(2a,2b)=
 \dim S_{a+b+1}(\SL_2(\Z))\,\dim S_{a-b+1}(\SL_2(\Z)).
\]
Hence $a-b\ge11$. Both unitary blocks have size one, giving
$R_\sigma=2m-1$ by \eqref{eq:sp-weighted-tail-R}.
\end{proof}

\subsection{Signed folding and the numerical correction}

For $P$ as in \eqref{eq:Levi}, let $\widetilde P\subset\GL_{2n+1}$
have block sizes $(a_1,\ldots,a_r,2m+1,a_r,\ldots,a_1)$.
Write $u_C$ and $u_A$ for the dimensions of the unipotent radicals
of $P$ and $\widetilde P$, respectively. By \eqref{eq:unipotent-dim},
\[
 u_C=u_P=\dim N_P=n^2-m^2-\sum_{\nu=1}^r\binom{a_\nu}{2},
 \qquad u_A=\dim N_{\widetilde P}.
\]
Let $\widetilde v\in S_{2n+1}$ act as $v\in W(C_n)$ on the ordered
symbols $(1,\ldots,n,0,-n,\ldots,-1)$, fixing $0$.

\begin{lemma}\label{lem:sp-exact-folding}
For $v\in W^P$ the permutation $\widetilde v$ is minimal modulo
$W_{M_{\widetilde P}}$ on the right. Put $x=v^{-1}\rho$ and
\[
 p=\#\{i\le n-m:x_i>0\},\qquad E_C=u_C-\ell_W(v),\qquad
 E_A=u_A-\ell_W(\widetilde v).
\]
Then
\begin{equation}\label{eq:sp-folding-exact}
 u_A=2u_C+n-m,\qquad
 \ell_W(\widetilde v)=2\ell_W(v)+\#\{i:x_i<0\},\qquad E_A=2E_C+p.
\end{equation}
Moreover,
\begin{equation}\label{eq:sp-positive-root-budget}
 E_C\ge mp+\frac{p(p+1)}2 .
\end{equation}
\end{lemma}

\begin{proof}
Since $v\in W^P$, we have $v\Phi_M^+\subset\Phi^+$. Hence
\[
 \langle x,\alpha^\vee\rangle
 =\langle\rho,(v\alpha)^\vee\rangle>0
 \qquad(\alpha\in\Phi_M^+).
\]
Taking $\alpha=e_i-e_j$ for $i<j$ in the same Levi block gives
$x_i>x_j$. For $n-m<i\le n$, the root $2e_i$ belongs to
$\Phi_M^+$, so $x_i=\langle x,(2e_i)^\vee\rangle>0$.
Thus $(x_1,\ldots,x_n,0,-x_n,\ldots,-x_1)$ decreases on each
block of $\widetilde P$, proving the minimality of $\widetilde v$.
Also
\[
 u_A=\binom{2n+1}{2}-\binom{2m+1}{2}-2\sum_\nu\binom{a_\nu}2
     =2u_C+n-m .
\]
In this list the inversions in \eqref{eq:length} occur as follows.
\[
 \begin{array}{c|l}
 \text{condition}&\text{inverted pairs}\\ \hline
 x_i<x_j,\ i<j&(x_i,x_j),\,(-x_j,-x_i)\\
 x_i+x_j<0,\ i<j&(x_i,-x_j),\,(x_j,-x_i)\\
 x_i<0&(x_i,0),\,(0,-x_i),\,(x_i,-x_i)
 \end{array}
\]
Hence $\ell_W(\widetilde v)=2\ell_W(v)+n-m-p$, proving
\eqref{eq:sp-folding-exact}.

To prove \eqref{eq:sp-positive-root-budget}, put
\[
 I=\{1\le i\le n-m:x_i>0\},\qquad J=\{n-m+1,\ldots,n\}.
\]
Then $|I|=p$, $|J|=m$ and $x_i>0$ for every $i\in I\cup J$.
Every root in $\Phi_M^+$ involving an index in $I$ is of the form
$e_i-e_j$ with $i,j$ in the same general linear block.
Thus the following three disjoint families lie in
$\Phi^+\setminus\Phi_M^+$.
\[
 \begin{array}{c|c|c|c}
 \alpha & \text{indices} & \langle x,\alpha^\vee\rangle
        & \text{number of roots}\\ \hline
 2e_i    & i\in I          & x_i>0     & p\\
 e_i+e_j & i,j\in I,\ i<j & x_i+x_j>0 & \binom p2\\
 e_i+e_j & i\in I,\ j\in J & x_i+x_j>0 & pm
 \end{array}
\]
By \eqref{eq:complementary-roots}, each of these roots contributes
one to $E_C$. Hence
\[
 E_C\ge p+\binom p2+pm=mp+\frac{p(p+1)}2 .\qedhere
\]
\end{proof}

For $1\le\nu\le r$, let $\mathcal A_\nu$ be the coefficient module on
the $\nu$-th block $\GL_{a_\nu}$ of $M_P$. Write $\chi_\nu$ for its
generalized infinitesimal character on $\mathfrak{sl}_{a_\nu}$.
\par\pagebreak[3]
For $J_\nu\in\R$, we say that $\mathcal A_\nu$ has \emph{bound $J_\nu$} in \eqref{eq:degree}
if $H^{q_\nu}(\mathfrak{sl}_{a_\nu},\O(a_\nu);\mathcal A_\nu\otimes F_\nu)=0$
whenever $d^A_{a_\nu}-q_\nu<J_\nu$, for every irreducible algebraic
$\GL_{a_\nu}$-module $F_\nu$ of either determinant parity with
$\chi_{F_\nu^\vee}=\chi_\nu$ on $\mathfrak{sl}_{a_\nu}$.
Define $J_0^A$ and $J_0^C$ similarly for $\GL_{2m+1}$ and $\Sp_{2m}$, respectively.

\begin{lemma}\label{lem:sp-score-transfer}
Suppose $\mathcal A_\nu$ and its contragredient on blocks $\nu$ and
$2r+2-\nu$ of $M_{\widetilde P}$ have the same bound $J_\nu$.
With all derivatives in the split centre variables, put
$J_C=J_0^C+\sum_\nu J_\nu+E_C+r$ and
$J_A=J_0^A+2\sum_\nu J_\nu+E_A+2r$. Then
\begin{equation}\label{eq:sp-score-transfer}
 J_A-2J_C=p+J_0^A-2J_0^C .
\end{equation}
If $J_0^C=2m$, $J_0^A=4m$ and $J_C\in\Z$, then for every $S\in\R$,
\begin{equation}\label{eq:sp-score-consequence}
 J_A\ge4n+S\quad\Longrightarrow\quad
 J_C\ge 2n+\left\lceil\frac{S-p}{2}\right\rceil .
\end{equation}
In particular, $J_A\ge4n$ gives $J_C\ge2n-\lfloor p/2\rfloor$,
and $J_A\ge4n+p-1$ gives $J_C\ge2n$.
\end{lemma}
\begin{proof}
Subtract $2J_C$ from $J_A$ and use $E_A-2E_C=p$.
For $J_0^C=2m$ and $J_0^A=4m$, we have
$2J_C=J_A-p\ge4n+S-p$ whenever $J_A\ge4n+S$.
Since $J_C-2n\in\Z$, this gives \eqref{eq:sp-score-consequence}.
\end{proof}

In the notation of Lemma~\ref{lem:sp-final-fine-support-reduction}, assume $c_\nu>0$ for all $\nu$.
Let $B_\nu$ be the set of entries of the Harish--Chandra parameter of
$\Pi_{\nu,\infty}=\pi_{\nu,\infty}|\det|^{c_\nu}$.
By \eqref{eq:IC}, $0\notin B_\nu$.
For $t\in\R\setminus B_\nu$, define
$d_\nu(t)=\min\bigl(\#\{b\in B_\nu:b<t\},\#\{b\in B_\nu:b>t\}\bigr)$.
By Lemma~\ref{lem:sp-fine-GL-archimedean}, $b\mapsto 2c_\nu-b$ permutes
$B_\nu$ and sends negative entries to positive ones. Thus
$d_\nu(0)=\#\{b\in B_\nu:b<0\}$, which is zero for $a_\nu=1$.

Recall from Lemma~\ref{lem:sp-exact-folding} that $p$ counts the positive
entries of $x=v^{-1}\rho$ in the general linear blocks.
If $v$ satisfies \eqref{eq:sp-levi-matching} for $F=\C$, the entries
in block $\nu$ form the set $-B_\nu$. Thus
\[
 p=\#\{1\le i\le n-m:x_i>0\}
   =\sum_{\nu=1}^r\#\{b\in B_\nu:b<0\}
   =\sum_{\nu=1}^r d_\nu(0).
\]

\begin{lemma}\label{lem:sp-prefix-separation}
Let $t_1\ge\cdots\ge t_n\ge0$ and $0=k_0<k_1<\cdots<k_r\le n$,
where $t_{k_r}>0$ and $t_{k_b}>t_{k_b+1}$ for $k_b<n$,
$1\le b\le r$. For every signed permutation $w$,
\begin{equation}\label{eq:sp-prefix-inequality}
 \sum_{i=1}^{k_b}(wt)_i\le\sum_{i=1}^{k_b}t_i
 \qquad (1\le b\le r).
\end{equation}
Equality holds in \eqref{eq:sp-prefix-inequality} for all $1\le b\le r$
if and only if $w$ preserves each block $\{k_{b-1}+1,\ldots,k_b\}$
with positive signs. The action on the indices $i>k_r$ is unrestricted.
\end{lemma}
\begin{proof}
Write $(wt)_i=\epsilon_i t_{\sigma(i)}$. For $k=k_b$,
\[
 \sum_{i\le k}\epsilon_i t_{\sigma(i)}
 \le\sum_{i\le k}t_{\sigma(i)}\le\sum_{i\le k}t_i .
\]
For $k<n$, equality on the right forces $\sigma([1,k])=[1,k]$
since $t_k>t_{k+1}$. For $k=n$ this holds automatically.
Since $t_k>0$, equality on the
left then forces $\epsilon_i=1$ for $i\le k$. Thus $\sigma$ preserves
each block $[1,k_b]\setminus[1,k_{b-1}]$. Conversely, summing over
the first $b$ blocks gives equality.
\end{proof}

\subsection{Degree bounds on general linear blocks}\label{sec:GL-inputs}
\label{subsec:sp-GL-input-catalog}

For $\bar x=N^{-1}\sum_i x_i$, the twist by $|\det|^{-\bar x}$ sends
the Harish--Chandra parameter $(x_i)$ to $(x_i-\bar x)$ and is trivial
on $\GL_N(\A)^1=\ker|\det|_\A$.

Put $K_{r,f}=\prod_p\GL_r(\Z_p)$ and $\mathcal A_{1,1}^{K_{1,f}}=\C$.
For $r\ge2$, let $B_r$ be the upper triangular Borel of $\GL_r$.
For $\sum_i z_i=0$ put $t_i=(r+1-2i)/2+z_i$ and use the coordinates
$u_i=z_i-z_{i+1}$, $1\le i<r$.
Let $V_r$ consist of the $\O(r)$-finite, $K_{r,f}$-fixed sections
$f=(f_t)$ of $\Ind_{B_r(\A)}^{\GL_r(\A)}(\boxtimes_{i=1}^r|\cdot|^{t_i})$
with $f_t|_{\O(r)K_{r,f}}$ independent of $t$.
By \cite[Proposition~4.5 and (6.4)]{DengGL},
$H_r(u)f=(u_1\cdots u_{r-1})E_{B_r}^{\GL_r}(t)f$ is holomorphic at $u=0$.
Consider the coefficient module
\[
 \mathcal A_{r,1}^{K_{r,f}}
 =\operatorname{span}_{\C}\left\{
 \left.\frac{1}{\alpha!}\partial_u^\alpha\bigl(H_r(u)f\bigr)\right|_{u=0}
 : f\in V_r,\ \alpha\in\Z_{\ge0}^{r-1}\right\}.
\]

\begin{proposition}\label{prop:sp-typeA-toral-input}
For $r\ge1$ and $\varepsilon=0,1$,
\begin{equation}\label{eq:sp-typeA-toral-input}
 H^q(\mathfrak{sl}_r,\O(r);\mathcal A_{r,1}^{K_{r,f}}\otimes{\det}^\varepsilon)=0
                 \qquad(d_r^A-q<2r-2).
\end{equation}
\end{proposition}

\begin{proof}
For $r=1$ the assertion follows from $d_1^A=0$.
For $r\ge2$, \cite[Theorem~6.1]{DengGL} identifies
$\mathcal A_{r,1}^{K_{r,f}}$ with $\mathcal M_\varnothing$.
Apply \cite[Proposition~6.4]{DengGL} with $D=\varnothing$.
\end{proof}

For $c\in\C$, the shift $t_i\mapsto t_i+c$ multiplies $f_t(g)$ and,
by the product formula, $(H_r(u)f)(g)$ by $|\det g|_\A^c$.
Thus the coefficient module on $\GL_r(\A)^1$ is unchanged.

\begin{corollary}\label{cor:sp-consecutive-character-block}
Let $r\ge1$ and let $x_1,\ldots,x_r\in\C$ satisfy
$x_i-x_{i+1}=1$ for $1\le i<r$. Then the coefficient module
for the characters $|\cdot|^{x_1},\ldots,|\cdot|^{x_r}$ has bound $2r-2$.
\end{corollary}

\begin{proof}
For $r=1$ the module is $\C$. For $r\ge2$,
$x_i=x_r+r-i=(r+1-2i)/2+\bar x$, where $\bar x=x_r+(r-1)/2$.
Thus the module is $\mathcal A_{r,1}^{K_{r,f}}$.
Every irreducible algebraic $\GL_r$-module $F$ whose dual has the
trivial infinitesimal character on $\mathfrak{sl}_r$ is a determinant
power. Apply \eqref{eq:sp-typeA-toral-input}.
\end{proof}

Let $P\subseteq\GL_N$ be the standard parabolic with Levi subgroup
$\prod_{j=1}^s\GL_{n_j}$, where $\sum_j n_j=N$. Fix automorphic
realizations of unitary cuspidal representations $\tau_j$ of
$\GL_{n_j}(\A)$ and put
\[
 I_P(t)=\Ind_{P(\A)}^{\GL_N(\A)}
       \left(\mathop{\boxtimes}_{j=1}^s\tau_j|\det|^{t_j}\right),
 \qquad \sum_{j=1}^s n_jt_j=0 .
\]
Fix $t^0$ on this hyperplane and let $\mathfrak c$ be the cuspidal
support of $I_P(t^0)$. Write $t=t^0+z$, with independent coordinates
$z_1,\ldots,z_{s-1}$ and $z_s=-\sum_{j<s}n_jz_j/n_s$.
Let $V_P$ consist of the $\O(N)$-finite, $K_{N,f}$-fixed sections
$f=(f_t)$ of $I_P(t)$ with $f_t|_{\O(N)K_{N,f}}$ independent of $t$.
We restrict the Eisenstein series $E_P^{\GL_N}(t)f$ of
\cite[\S4.3]{DengGL} to $\GL_N(\A)^1$.
Choose a nonzero scalar holomorphic germ $p(z)$ such that
$H(z)f=p(z)E_P^{\GL_N}(t^0+z)f$ is holomorphic at $z=0$ for every
$f\in V_P$. The coefficient module is
\[
 \mathcal A_{\mathfrak c}^{K_{N,f}}
 =\operatorname{span}_{\C}\left\{
 \left.\frac{1}{\alpha!}\partial_z^\alpha\bigl(H(z)f\bigr)\right|_{z=0}
 : f\in V_P,\ \alpha\in\Z_{\ge0}^{s-1}\right\}.
\]
For $s=1$ we take $p=1$ and $E_P^{\GL_N}=\mathrm{id}$.
Only the term of order zero occurs in this case.

The span is independent of $p$ and of the representative of $\mathfrak c$.
Indeed, multiplication by a nonzero scalar germ preserves the coefficient
span, so any two choices $p,p'$ give the same span as $pp'$
(see also the proof of Lemma~\ref{lem:sp-coefficient-independence}).
To compare two representatives,
we clear the poles of the intertwining operator and its inverse on
each finite set of $\O(N)$-types and compare Taylor coefficients
as in the proof of \cite[Proposition~4.9]{DengGL}.

In the applications below, the $\tau_j$ have full level and trivial
central character, the $t_j^0$ are real and $I_P(t^0)_\infty$ has
regular infinitesimal character $\chi$ on $\mathfrak{sl}_N$.
Order the factors so that $t_1^0\ge\cdots\ge t_s^0$.
By \cite[Proposition~4.5]{DengGL} we may take
\[
 p(z)=\prod_{\substack{i<j,\ \tau_i\simeq\tau_j\\t_i^0-t_j^0=1}}
          (z_i-z_j).
\]
Then \cite[Corollary~4.12]{DengGL} gives
\[
 \mathcal A_{\mathfrak c}^{K_{N,f}}
 =\bigl(\operatorname{Fin}_{\ker\chi}\mathcal A(\GL_N)_{\mathfrak c}\bigr)^{K_{N,f}}.
\]

Let the weights form any disjoint union
\[
 \Omega=C\sqcup\bigsqcup_\nu B_\nu\subset[-n,n]\cap\Z,\qquad
 B_\nu=\{b_{\nu,1}<\cdots<b_{\nu,k_\nu}\},\quad k_\nu\ge2.
\]
Here $C$ consists of character weights and $B_\nu-c_\nu$ is the
parameter of a full-level regular algebraic unitary cuspidal
representation $\pi_\nu$ with trivial central character. Its
symmetry about zero gives
\[
 b_{\nu,i}+b_{\nu,k_\nu+1-i}=2c_\nu,\qquad
 h_\nu=\lfloor k_\nu/2\rfloor,\qquad b_\nu=\lfloor k_\nu^2/4\rfloor .
\]
As in \cite[p.~39, after (5.2)]{DengGL}, let $K$ range over the
connected components of the subset of $\R$
\[
 C\cup\{c_\nu\}_\nu
 \cup\bigcup_{a,a+1\in C}[a,a+1]
 \cup\bigcup_{\substack{\pi_\nu\simeq\pi_\mu\\c_\mu=c_\nu+1}}[c_\nu,c_\mu].
\]
Write $\nu\in K$ for $c_\nu\in K$. A \emph{character run} in $K$ is
a maximal interval of consecutive integers in $C\cap K$.
A \emph{cuspidal run} in $K$ is a maximal sequence of indices
$\nu_1,\ldots,\nu_\ell\in K$ such that
\[
 \pi_{\nu_1}\simeq\cdots\simeq\pi_{\nu_\ell},\qquad
 c_{\nu_{i+1}}=c_{\nu_i}+1\quad(1\le i<\ell).
\]
Let $r_K$ and $t_K$ count the character runs and cuspidal runs,
respectively, including singletons.
The weights belonging to $K$ are
$\Omega_K=(C\cap K)\sqcup\bigsqcup_{\nu\in K} B_\nu$.
For $n_K=|\Omega_K|$ put $\bar c_K=n_K^{-1}\sum_{x\in\Omega_K}x$.
Let $\mathfrak c_K$ be the cuspidal support on $\GL_{n_K}$ represented by
\[
 \left(\mathop{\boxtimes}_{c\in C\cap K}|\cdot|^{c-\bar c_K}\right)
 \boxtimes\left(\mathop{\boxtimes}_{\nu\in K}
              \pi_\nu|\det|^{c_\nu-\bar c_K}\right).
\]
As in \cite[(5.5)]{DengGL}, for disjoint finite subsets $A,B$ of $\R$ put
\[
 p(A,B)=\min\bigl(\#\{(a,b)\in A\times B:a<b\},
                  \#\{(a,b)\in A\times B:a>b\}\bigr).
\]
For $x\notin B$ put $d_B(x)=p(\{x\},B)$.
For $x\notin B_\nu$, $d_\nu(x)=d_{B_\nu}(x)$ counts the paired intervals
$(b_{\nu,i},b_{\nu,k_\nu+1-i})$, $1\le i\le h_\nu$, containing $x$.
Following \cite[p.~41, before (5.9)]{DengGL}, put
\[
 G_K=\sum_{c\in C\cap K}\sum_{c_\nu\in K}d_\nu(c),\qquad
 P_K=\sum_{\substack{\nu<\mu\\c_\nu,c_\mu\in K}}p(B_\nu,B_\mu).
\]

For $l\ge1$ and a unitary cuspidal representation $\pi$ of $\GL_k(\A)$,
write $J(l,\pi)$ for the discrete Speh representation of $\GL_{kl}(\A)$
attached to $\pi$ \cite{MW}. As in \cite[\S3.1]{DengGL}, its
cuspidal support is represented on $\GL_k^l$ by
\[
 \mathop{\boxtimes}_{j=0}^{l-1}\pi|{\det}|^{(l-1)/2-j}.
\]

Let $Q=M_QN_Q\subseteq\GL_N$ be the standard parabolic with
$M_Q=\prod_{b=1}^s\GL_{n_b}$. For each $b$, let $\mathcal A_b$ be a
$(\mathfrak{sl}_{n_b},\O(n_b))$-module with generalized infinitesimal
character $\chi_b$ represented by a set $\Omega_b$ of $n_b$ real numbers.
Assume that the $\Omega_b$ are pairwise disjoint. Put
\[
 \bar c=\frac1N\sum_{b=1}^s\sum_{x\in\Omega_b}x,\qquad
 c_b=\frac1{n_b}\sum_{x\in\Omega_b}x-\bar c,\qquad
 Y=\left\{y\in\C^s:\sum_b n_by_b=0\right\}.
\]
For $y\in Y$ put $V(y)=\boxtimes_{b=1}^s\mathcal A_b|{\det}|^{c_b+y_b}$.
This can be extended to be  a $(\Lie(M_Q)_\C,\prod_b\O(n_b))$-module: on the $b$-th
factor 
\[
 (X+tI_{n_b})v=Xv+n_bt(c_b+y_b)v
 \qquad(X\in\mathfrak{sl}_{n_b},\ t\in\C,\ v\in\mathcal A_b).
\]
Consider  the compact realization
defined before Lemma~\ref{lem:compact-induction} and let
\[
 \mathcal I_Q(y)=I_Q(V(y)),\qquad
 \mathcal M=\mathcal I_Q(0)\otimes\D_y .
\]
Here $\D_y$ consists of the finite-order distributions at $0\in Y$,
and the Lie algebra acts on $\mathcal M$ by differentiating
$\mathcal I_Q(y)$ as in \cite[Proposition~4.9]{DengGL}.

\begin{lemma}\label{lem:sp-GL-block-calculus}
\textup{(i)} Suppose that $\mathcal A_b$ has bound $J_b$ for $1\le b\le s$.
For every irreducible algebraic representation $F$ of  $\GL_N$,
\[
 H^q(\mathfrak{sl}_N,\O(N);\mathcal M\otimes F)\ne0
 \quad\Longrightarrow\quad
 d_N^A-q\ge\sum_{b=1}^s J_b+
 \sum_{b<b'}\#\{(x,y)\in\Omega_b\times\Omega_{b'}:x<y\}+s-1.
\]

\noindent\textup{(ii)} Let $k\ge2$, $l\ge1$ and let $\pi$ be a regular
algebraic unitary cuspidal representation of $\GL_k(\A)$ with trivial
central character. For every finite-dimensional algebraic  representation $E$ of $\GL_{kl}$,
\[
 H^q(\mathfrak{sl}_{kl},\O(kl);J(l,\pi)_\infty\otimes E)\ne0
 \quad\Longrightarrow\quad
 d_{kl}^A-q\ge b(k,l):=
 l\left\lfloor\frac{k^2}{4}\right\rfloor+\binom l2\binom k2 .
\]
\end{lemma}

\begin{proof}
(i) We follow the proofs of \cite[Proposition~3.11 and Lemma~5.3]{DengGL}.
Suppose the cohomology in \textup{(i)} is nonzero. Let $\Lambda_F$ be
the highest weight of $F$ and put $\gamma=\Lambda_F+\rho^A_N$, where
$\rho^A_N=((N+1-2i)/2)_{1\le i\le N}$.
By Shapiro's lemma and the relative Hochschild--Serre spectral sequence
\cite[III.2.5 and I.6.5]{BW}, some Levi summand of
$H^\bullet(\mathfrak n_Q;F)$, where $\mathfrak n_Q=\Lie(N_Q)_\C$,
contributes in total degree $q$. By Kostant's theorem
\cite[III.3.1]{BW}, it has the form
\[
 V_{\mu_v}^{M_Q}=\mathop{\boxtimes}_{b=1}^s E_{b,v}
 \subset H^{\ell_W(v)}(\mathfrak n_Q;F),\qquad
 \mu_v=v^{-1}\gamma-\rho^A_N,
\]
where $v\in S_N$ is increasing on each block.
The Lie algebra of the relative split centre is
\[
 \mathfrak a_Q^{\GL_N}=
 \left\{\operatorname{diag}(t_1I_{n_1},\ldots,t_sI_{n_s}):
 t_b\in\R,\ \sum_b n_bt_b=0\right\}.
\]
For $1\le i<s$ let $H_i$ have $t_i=1/n_i$, $t_s=-1/n_s$ and all
other $t_b=0$. In the summand indexed by $v$, the inducing twist,
the normalizing character $\delta_Q^{1/2}$ and the coefficient
$V_{\mu_v}^{M_Q}$ give
\[
 H_i\xi=(y_i-y_s+\eta_i)\xi,\qquad
 \eta_i=c_i-c_s+\tfrac12\operatorname{tr}
 (\operatorname{ad}(H_i)|_{\mathfrak n_Q})+\mu_v(H_i)
 \quad(\xi\in\D_y).
\]
The $H_i$ form a basis of $\mathfrak a_Q^{\GL_N}$, and $y_i-y_s$
for $1\le i<s$ are coordinates on $Y$ since $\sum_b n_by_b=0$.
By Lemma~\ref{lem:jets},
\[
 H^a(\mathfrak a_Q^{\GL_N};\D_y)=
 \begin{cases}
 \C\operatorname{ev}_0,&a=0\ \text{and all }\eta_i=0,\\
 0,&\text{otherwise}.
 \end{cases}
\]
Since this summand contributes, all $\eta_i$ vanish and $a=0$.
The K\"unneth formula gives
\[
 q=\ell_W(v)+\sum_b q_b,\qquad
 H^{q_b}(\mathfrak{sl}_{n_b},\O(n_b);
       \mathcal A_b\otimes E_{b,v})\ne0\quad(1\le b\le s).
\]
By \cite[I.4.4 and I.5.2]{BW}, $\chi_{E_{b,v}^\vee}=\chi_b$ on
$\mathfrak{sl}_{n_b}$, so $d_{n_b}^A-q_b\ge J_b$. Since
$d_N^A-\sum_b d_{n_b}^A=\sum_{b<b'}n_bn_{b'}+s-1$, we obtain
\[
 d_N^A-q=\sum_b(d_{n_b}^A-q_b)+\dim\mathfrak n_Q-\ell_W(v)+s-1.
\]

Put $m_b=\sum_{a<b}n_a$ and write
$\Omega_b=\{h_{m_b+1}<\cdots<h_{m_b+n_b}\}$.
The parameter of $\mathcal A_b|{\det}|^{c_b}$ is $\Omega_b-\bar c$.
These entries sum to zero over all blocks. Filtering $\D_y$ by order
gives the same generalized infinitesimal character on each successive
quotient, as in the proof of Lemma~\ref{lem:sp-derivative-matching}.
Thus \cite[Lemma~3.7, (3.8)]{DengGL} gives
\[
 h_u-h_w=\gamma_{v(w)}-\gamma_{v(u)}\qquad(1\le u,w\le N).
\]
Since $\gamma_1>\cdots>\gamma_N$, we have $h_u<h_w$ if and only if
$v(u)<v(w)$. The matrix units in $\mathfrak n_Q$ are indexed by
pairs $u<w$ in different blocks. Since $v$ is increasing within
each block, $\ell_W(v)$ counts those pairs with $v(u)>v(w)$. Hence
\[
 \dim\mathfrak n_Q-\ell_W(v)
 =\sum_{b<b'}\#\{(x,y)\in\Omega_b\times\Omega_{b'}:x<y\},
\]
which proves \textup{(i)}.

\noindent\textup{(ii)} Since $\pi$ descends to $\mathrm{PGL}_k(\A)$,
\cite[Proposition~3.10]{DengGL} gives
\[
 d_{kl}^A-q\ge
 \begin{cases}
 kl(kl-l+1)/4,& k\text{ even},\\
 \bigl(kl(kl-l+1)-l\bigr)/4,& k\text{ odd}
 \end{cases}
 =l\left\lfloor\frac{k^2}{4}\right\rfloor+\binom l2\binom k2 .
 \qedhere
\]
\end{proof}

Recall that $r_K$ counts maximal integer intervals in $C\cap K$ and
$t_K$ counts maximal sequences of step one among the $c_\nu\in K$,
separately for each isomorphism class of $\pi_\nu$.

\begin{lemma}\label{par:sp-sparse-GL-component}
If $K$ contains a cuspidal factor, $\mathcal A_{\mathfrak c_K}^{K_{n_K,f}}$ has bound
\begin{equation}\label{eq:sp-GL-catalog-component}
 J_K^0=G_K+\sum_{\nu\in K}b_\nu+P_K+r_K+t_K-1 .
\end{equation}
For $c\in C\cap K$, either all paired intervals in $K$ contain $c$,
or $\sum_{\nu\in K}d_\nu(c)\ge4$. In particular this sum is at
least $\min(4,\sum_{\nu\in K}h_\nu)$.
\end{lemma}

\begin{proof}
For the first assertion we follow the proof of
\cite[Lemma~5.3]{DengGL}. There $\Omega_K-\bar c_K$ is already
allowed to have gaps. The partition of $\{0,\ldots,n-1\}$ in
\cite[(5.1)]{DengGL} is used only for integrality and disjointness.
Let $F$ be an irreducible algebraic representation of $\GL_{n_K}$
with $\chi_{F^\vee}$ represented by $\Omega_K-\bar c_K$ on
$\mathfrak{sl}_{n_K}$. Applying Lemma~\ref{lem:sp-GL-block-calculus}
to the induced modules in the Franke filtration as in that proof gives
\[
 H^{q_K}(\mathfrak{sl}_{n_K},\O(n_K);
 \mathcal A_{\mathfrak c_K}^{K_{n_K,f}}\otimes F)\ne0
 \quad\Longrightarrow\quad d_{n_K}^A-q_K\ge J_K^0,
\]
where $J_K^0$ is defined by \eqref{eq:sp-GL-catalog-component}.

For the second assertion we follow the proof of
\cite[Lemma~5.1]{DengGL}, using the reflection $x\mapsto-x$.
The interval between $c$ and any $c_\nu\in K$
lies in $K$ by connectedness, even when $\Omega$ has gaps.
\end{proof}

Let $I\subset\Z$ be an interval of $s\ge1$ consecutive character weights.
As in \cite[\S7.1]{DengGL}, let $\ell\in\{1,2\}$ and let
$\pi_i$ be a full-level regular algebraic unitary cuspidal representation
of $\mathrm{PGL}_{k_i}(\A)$ for $1\le i\le\ell$, with $k_1=2h$ if
$\ell=1$ and $k_1=k_2=2$ if $\ell=2$. Write
$\lambda_{i,1}<\cdots<\lambda_{i,k_i}$ for the entries of the
Harish--Chandra parameter of $\pi_{i,\infty}$. Choose $c_i$ so that
$B_i=\{\lambda_{i,a}+c_i:1\le a\le k_i\}\subset\Z$.
By symmetry, $c_i$ is the centre of $B_i$.
Assume that $I,B_1,\ldots,B_\ell$ are pairwise disjoint and that
\[
 \min I\le c_\ell\le\cdots\le c_1\le\max I.
\]
Put $N=s+\sum_i k_i$ and let $\mathfrak c$ be the cuspidal support
on $\GL_N$ represented by
\[
 \left(\mathop{\boxtimes}_{x\in I}|\cdot|^{x-\bar c}\right)
 \boxtimes\left(\mathop{\boxtimes}_{i=1}^\ell
                  \pi_i|{\det}|^{c_i-\bar c}\right),\qquad
 \bar c=\frac{\sum_{x\in I}x+\sum_i k_ic_i}{N}.
\]
Let $\chi$ have parameter $(I\sqcup B_1\sqcup\cdots\sqcup B_\ell)-\bar c$
on $\mathfrak{sl}_N$. For every algebraic representation $F$ of $\GL_N$
with $\chi_{F^\vee}=\chi$ on $\mathfrak{sl}_N$,
\cite[Theorems~7.11 and~7.12]{DengGL} give
\[
 H^q(\mathfrak{sl}_N,\O(N);\mathcal A_{\mathfrak c}^{K_{N,f}}\otimes F)=0
 \qquad\text{if}\qquad d_N^A-q<
 \begin{cases}
 (h+2)s+h^2-3,&\ell=1,\\
 4s-4,&\ell=2.
 \end{cases}
\]
The second row includes the case $\pi_1\simeq\pi_2$ and $c_1-c_2=1$
\cite[(7.3)(ii)]{DengGL}.  For $\ell=1$ write $\pi=\pi_1$, $B=B_1$ and $c=c_1$.

\begin{lemma}\label{lem:sp-imported-GL-interval}
For $B=\{b,b+w\}$ with $c=b+w/2\in[\min I,\max I]$, the datum
\[
 \pi|\det|^{c-\bar c}\boxtimes
       \mathop{\boxtimes}_{x\in I}|\cdot|^{x-\bar c},\qquad
 \bar c=\frac{2c+\sum_{x\in I}x}{s+2},
\]
has bound $3s-2$.
\end{lemma}

\begin{proof}
The parameter is $(I\sqcup B)-\bar c$. The first row with $h=1$
gives $(1+2)s+1-3=3s-2$.
\end{proof}

\begin{lemma}\label{lem:sp-imported-GL-onecopy}
Let $\pi$ have elliptic weight $w+1$ with $w\ge3$ odd and full level.
Put $N=w+1$ and let $\mathfrak c$ be the cuspidal support represented
by $\pi$ and the characters $|\cdot|^{i-w/2}$, $1\le i<w$.
For every $e\in\Z$,
\begin{equation}\label{eq:sp-imported-GL-onecopy-bound}
 H^q(\mathfrak{sl}_N,\O(N);\mathcal A_{\mathfrak c}^{K_{N,f}}\otimes{\det}^e)=0
                    \qquad(d_N^A-q<3w-5).
\end{equation}
If $\Lambda(1/2,\pi)\ne0$, the bound is $3w-3$.
\end{lemma}

\begin{proof}
Here $B=\{0,w\}$, $I=\{1,\ldots,w-1\}$ and $\bar c=w/2$.
The union is consecutive, so Lemma~\ref{lem:sp-imported-GL-interval}
gives $3(w-1)-2$ for either parity. Put $s=w-1$.

Let $P\subset Q$ be the standard parabolics of $\GL_N$ with Levi
subgroups $\GL_1^s\times\GL_2$ and $\GL_s\times\GL_2$, respectively.
Both $I$ and $B$ have mean $\bar c=w/2$, so the two determinant
exponents on $M_Q$ vanish at the inducing point.
As in \cite[(7.28)]{DengGL}, take $y=y_\pi-y_I$ on
$sy_I+2y_\pi=0$. Thus $y_I=-2y/N$ and $y_\pi=sy/N$.
In the notation preceding
Lemma~\ref{lem:sp-GL-block-calculus}, put
\[
 \mathcal I_Q(y)=I_Q\!\left(
 \mathcal A_{s,1}^{K_{s,f}}|{\det}|^{y_I}\boxtimes
 \pi_\infty|{\det}|^{y_\pi}\right),\qquad
 \mathcal M=\mathcal I_Q(0)\otimes\D_y .
\]

On the $\GL_1$ factors of $M_P$ take the characters $|\cdot|^{t_j}$
and on $\GL_2$ take $\pi|{\det}|^{y_\pi}$, where
\[
 t_j=\frac{s+1-2j}{2}+z_j+y_I\quad(1\le j\le s),\qquad
 \sum_{j=1}^s z_j=0,\qquad u_j=z_j-z_{j+1}\quad(1\le j<s).
\]
Fix a nonzero vector in $\pi_f^{K_{2,f}}$ and induce in stages through
$Q$. On the $\GL_s$ factor apply the coefficient map
\[
 V_s\otimes\D_u\twoheadrightarrow\mathcal A_{s,1}^{K_{s,f}},
 \qquad g\otimes\xi\longmapsto\xi(H_s(u)g)
\]
and take the identity on $\pi_\infty$ and $\D_y$. By exactness of
normalized induction this gives the surjection
\[
 V_P\otimes\D_{u,y}\twoheadrightarrow\mathcal M,\qquad
 f\otimes\eta\longmapsto[f\otimes\eta].
\]

Put $r=\operatorname{ord}_{z=1/2}\Lambda(z,\pi)$. Exactly $s/2$ weights
in $I$ exceed $w/2$, and $y_\pi-t_{s/2+1}-1/2=y-z_{s/2+1}$. By
\cite[(7.5) and Lemma~7.3]{DengGL}, the family
\[
 H(u,y)=(y-z_{s/2+1})^r
 \left(\prod_{j=1}^{s-1}u_j\right)E_P^{\GL_N}(t_1,\ldots,t_s,y_\pi)
\]
is holomorphic at $(u,y)=0$. By \cite[Lemma~7.5, (7.12)--(7.13)]{DengGL},
its coefficient map induces the surjection
\[
 \Phi:\mathcal M\twoheadrightarrow\mathcal A_{\mathfrak c}^{K_{N,f}},
 \qquad [f\otimes\eta]\longmapsto\eta(H(u,y)f).
\]
Writing $\mathcal K=\ker\Phi$, we obtain
\begin{equation}\label{eq:sp-imported-GL-onecopy-exact}
 0\longrightarrow\mathcal K\longrightarrow\mathcal M
       \xrightarrow{\ \Phi\ }\mathcal A_{\mathfrak c}^{K_{N,f}}\longrightarrow0 .
\end{equation}
If $\Lambda(1/2,\pi)\ne0$, then $r=0$ and hence $\mathcal K=0$ by
\cite[Corollary~7.10(2)]{DengGL}. Since $0<x<w$ for each $x\in I$,
we have $\#\{(x,y)\in I\times B:x<y\}=s$.
Lemma~\ref{lem:sp-GL-block-calculus}(i) gives
\[
 d_{s+2}^A-q\ge(2s-2)+1+s+1=3s.\qedhere
\]
\end{proof}

\section{Constant terms and Eisenstein coefficient modules}\label{sec:symplectic-separation}

\subsection{Separation by the full constant term}
\label{eqn: subsection-separation-constant-term}
A \emph{terminal part} of a finite set listed in the order $u_1,\ldots,u_a$
is a subset $B_0=\{u_i:j<i\le a\}$ for some $0\le j\le a$.
Thus $B_0$ is the whole set when $j=0$ and is empty when $j=a$.

Let $P\subseteq Q$ be standard parabolic subgroups of $G_n$, with
\[
 M_P=\prod_{i=1}^a\GL_{r_i}\times\Sp_{2m},\qquad
 M_Q=\prod_{b=1}^s\GL_{n_b}\times\Sp_{2M}.
\]
Let $B_1,\ldots,B_s,B_0$ be the consecutive parts of
$\{1,\ldots,a\}$ determined by $Q$ in increasing order of the indices.
The terminal part $B_0$ consists of the indices of the $\GL_{r_i}$
factors of $M_P$ contained in the $\Sp_{2M}$ factor of $M_Q$. Thus
\[
 n_b=\sum_{i\in B_b}r_i\quad(1\le b\le s),\qquad
 M=m+\sum_{i\in B_0}r_i .
\]

For $1\le i\le a$ let $\pi_i$ be a full-level unitary cuspidal
representation of $\GL_{r_i}$. Let $\sigma$ be a full-level unitary
cuspidal representation of $\Sp_{2m}$, with $\sigma=1$ if $m=0$.
For $t=(t_1,\ldots,t_a)\in\C^a$ define the representation $\tau(t)$
of $M_P(\A)$ by
\begin{equation}\label{eq:sp-tau}
 \tau(t)=\left(\mathop{\boxtimes}_{i=1}^a
       \pi_i|{\det}|_\A^{t_i}\right)\boxtimes\sigma .
\end{equation}
Let $E_P(t)$ be the Eisenstein operator attached to $\tau(t)$.
Fix $t^0\in\C^a$ and let $\mathfrak c$ be the cuspidal support
represented by $(M_P,\tau(t^0))$. Write $\Lambda(t)$ for the
concatenation of the Harish--Chandra parameters of the factors of
$\tau(t)_\infty$, as before \eqref{eq:IC}. The twist $|{\det}|_\A^{t_i}$
adds $t_i$ to each of the $r_i$ entries of the parameter of $\pi_{i,\infty}$.
At $\Lambda(t^0)$ define $\mathcal A_{\mathfrak c}$
by the same coefficient span as in \S\ref{subsec:duality-cuspidal-support}.

For $b\ge1$ and $i\in B_b$ put
\[
 c_b=\frac1{n_b}\sum_{j\in B_b}r_jt_j^0,\qquad
 y_b=\frac1{n_b}\sum_{j\in B_b}r_j(t_j-t_j^0),\qquad
 x_i=t_i-t_i^0-y_b .
\]
Then $\sum_{i\in B_b}r_ix_i=0$. For $j_b=\max B_b$ take
\[
 x^{(b)}=(x_i)_{i\in B_b\setminus\{j_b\}},\qquad
 x_{j_b}=-\frac1{r_{j_b}}\sum_{i\in B_b\setminus\{j_b\}}r_ix_i .
\]
In particular, $x_{j_b}=0$ if $B_b=\{j_b\}$.
On $B_0$ put $x^{(0)}=(t_i-t_i^0)_{i\in B_0}$.
Write $x=(x^{(b)})_{b=0}^s$ and $y=(y_1,\ldots,y_s)$.
Since $G_n$ has no nontrivial rational characters, the $y_b$
are independent. The change of variables and its inverse are
\[
 \begin{aligned}
 \C^a&\xrightarrow{\ \sim\ }\C^{a-s}\times\C^s,\\
 t-t^0&\longmapsto(x,y),
 \end{aligned}
 \qquad
 t_i=\begin{cases}
 t_i^0+x_i+y_b,&i\in B_b,\ b\ge1,\\
 t_i^0+x_i,&i\in B_0 .
 \end{cases}
\]

For $b\ge1$ the weighted mean of the $t_i$ in $B_b$ is $c_b+y_b$.
Removing the common twist $|{\det}|_\A^{c_b+y_b}$ on $\GL_{n_b}$
leaves $t_i-c_b-y_b=t_i^0-c_b+x_i$ for each $i\in B_b$.
Write $R=P\cap M_Q$. For $0\le b\le s$ let $R_b\subseteq M_Q^{(b)}$
be the $b$-th factor of $R\subseteq M_Q$. Thus $R=\prod_b R_b$
and $M_P=\prod_b M_{R_b}$. Denote by $\tau_b(x^{(b)})$ the
representation of $M_{R_b}(\A)$ in the last column of the following table.
\[
 \begin{array}{c|c|c|c}
 &\text{ambient group}&\text{Levi subgroup}&
   \text{cuspidal representation of the Levi}\\ \hline
 b\ge1&\GL_{n_b}&\displaystyle\prod_{i\in B_b}\GL_{r_i}&\displaystyle
   \mathop{\boxtimes}_{i\in B_b}\pi_i|{\det}|_\A^{t_i^0-c_b+x_i}\\[5pt]
 b=0&\Sp_{2M}&\displaystyle
   \left(\prod_{i\in B_0}\GL_{r_i}\right)\times\Sp_{2m}&\displaystyle
   \left(\mathop{\boxtimes}_{i\in B_0}\pi_i|{\det}|_\A^{t_i^0+x_i}\right)
       \boxtimes\sigma
 \end{array}
\]
For $0\le b\le s$ write $K_\infty^{(b)}$ and $K_f^{(b)}$ for the $b$-th
factors of $K_\infty\cap M_Q(\R)$ and $K_f\cap M_Q(\A_f)$, respectively.
Let $V_b$ consist of families of $K_\infty^{(b)}$-finite, $K_f^{(b)}$-fixed sections
\[
 u_x\in\Ind_{R_b(\A)}^{M_Q^{(b)}(\A)}\tau_b(x^{(b)})
\]
whose restriction $u$ to $K_\infty^{(b)}K_f^{(b)}$ is independent
of $x^{(b)}$. We identify each flat section with $u$ and write
$E_b(x^{(b)})u$ for the Eisenstein series attached to $u_x$,
as in \S\S\ref{subsec:duality-cuspidal-support} and~\ref{sec:GL-inputs}.
\phantomsection\label{def:sp-block-coefficient-module}%
For any nonzero holomorphic scalar germ
$p_b(x^{(b)})$ such that $H_b=p_bE_b$ is holomorphic at $x^{(b)}=0$,
the full-level coefficient module is
\[
 \mathcal A_b=\operatorname{span}_{\C}\left\{
 \left.\frac{1}{\alpha!}\partial_{x^{(b)}}^\alpha
       \bigl(H_b(x^{(b)})u\bigr)\right|_{x^{(b)}=0}
 : u\in V_b,\ \alpha\in\Z_{\ge0}^{\ell_b}\right\},
\]
where $\ell_b=|B_b|-1$ for $b\ge1$ and $\ell_0=|B_0|$.
For $b\ge1$ we restrict $H_bu$ to $\GL_{n_b}(\A)^1$ and extend
each coefficient to $\GL_{n_b}(\A)$ by the product of the unitary
central characters in $B_b$ on positive scalars.
If there are no variables, $E_b=\mathrm{id}$ and only the term of
order zero occurs. Thus, taking $K_\infty^{(b)}$-finite vectors,
\[
 \mathcal A_b=\pi_i^{K_f^{(b)}}\quad(b\ge1,\ B_b=\{i\}),\qquad
 \mathcal A_0=\sigma^{K_f^{(0)}}\quad(B_0=\varnothing).
\]

Let $\mathcal I_Q(y)$ be the normalized induction from the corresponding
adelic modules with twist $|\det|^{c_b+y_b}$ on $\GL_{n_b}$.
Since $G_n(\A_f)=Q(\A_f)K_f$ and averaging commutes with taking
coefficients, Lemma~\ref{lem:compact-induction} gives
\begin{equation}\label{eq:sep-outer-induction}
 \mathcal I_Q(y)^{K_f}\simeq
 I_Q\left(\left(\mathop{\boxtimes}_{b=1}^s
       \mathcal A_b|\det|^{c_b+y_b}\right)\boxtimes\mathcal A_0\right).
\end{equation}

\begin{lemma}\label{lem:sp-coefficient-independence}
Let $p$ be a nonzero holomorphic scalar germ clearing the poles of $E_P$
at $t^0$. The span of the Taylor coefficients of $p(t)E_P(t)v_t$ over
all flat sections $v_t$ is independent of $p$ and of the representative
$(M_P,\tau(t^0))$ of $\mathfrak c$. The same holds for $K_f$-fixed sections.
In Lemma~\ref{lem:sp-final-fine-support-reduction} we may therefore
take the $c_\nu$ positive and in decreasing order.
\end{lemma}

\begin{proof}
Let $(M_{P'},w\tau(t^0))$ be another representative of $\mathfrak c$,
where $P'$ is standard and $w\in W(C_n)$ satisfies $wM_Pw^{-1}=M_{P'}$.
Write $wt$ for the corresponding signed permutation of the block exponents.
Let $E_{P'}(wt)$ be the Eisenstein operator attached to $w\tau(t)$
and choose $p'$ clearing its poles at $wt^0$. Put
\[
 z=t-t^0,\qquad H(z)=p(t)E_P(t),\qquad H'(z)=p'(wt)E_{P'}(wt).
\]
On any finite set of compact types, clearing denominators in the
functional equation \cite[\S8.6]{BL} gives
\[
 aH=H'B,\qquad 0\ne a\in R_z
\]
for some holomorphic operator $B$.
If only $p$ changes, take $a=p'$ and $B=p\,\mathrm{id}$.

Let $\ell$ be a linear functional on the sum of the two spans
vanishing on the coefficients of $H'v'$ for every $v'$. Then for each $v$,
\[
 a(z)\sum_\alpha\ell\bigl([z^\alpha](Hv)\bigr)z^\alpha
 =\sum_{\alpha,\beta}\ell\bigl(([z^\alpha]H')([z^\beta]B)v\bigr)
   z^{\alpha+\beta}=0.
\]
Since $\C[[z]]$ is an integral domain, $\ell$ also annihilates the
coefficients of $Hv$. By symmetry the two spans have the same
annihilator and hence coincide. Averaging over $K_f$ commutes with
taking coefficients.

Finally, a sign change on the $\nu$-th block sends
$\pi_\nu|{\det}|^{c_\nu}$ to $\pi_\nu^\vee|{\det}|^{-c_\nu}$.
Since $c_\nu\ne0$, we may change signs and permute the blocks as claimed.
\end{proof}

\begin{proposition}\label{prop:sp-common-constant-term}
Assume that $\Lambda(t^0)$ is regular. Suppose there are nonzero
holomorphic germs $p_b(x^{(b)})$ such that
\[
 H_b=p_bE_b\quad(0\le b\le s),\qquad
 H_{G_n}(x,y)=\Bigl(\prod_{b=0}^s p_b\Bigr)E_P(t)
\]
are holomorphic at the origin. For $f\in\mathcal I_Q(0)^{K_f}$ let
$f_y\in\mathcal I_Q(y)^{K_f}$ be the flat section through $f$,
characterized by $f_y(k)=f(k)$ for all $k\in K_\infty K_f$.
Then $E_Q(y)f_y$ is holomorphic at $y=0$ and
\[
 \Phi:\mathcal I_Q(0)^{K_f}\otimes\D_y\xrightarrow{\ \sim\ }
 \mathcal A_{\mathfrak c}^{K_f},\qquad
 f\otimes\eta\longmapsto\eta\bigl(E_Q(y)f_y\bigr)
\]
is an isomorphism for the differentiated inducing action.
\end{proposition}

\begin{proof}
\emph{(i) Summation through $Q$.}
We follow \cite[\S4.4, Propositions~4.9 and~4.10]{DengGL}.
Put $K=K_\infty K_f$, $L=K_\infty\cap M_Q(\R)=\prod_{b=0}^s K_\infty^{(b)}$
and $p=\prod_{b=0}^s p_b$.
Let $v_t$ be a $K_f$-fixed flat section of
$\Ind_{P(\A)}^{G_n(\A)}\tau(t)$, where $\tau(t)$ is defined in
\eqref{eq:sp-tau}. Put $v=v_t|_K$.
Right $K_f^{(b)}$-invariance identifies $V_b$ with its restriction to
$K_\infty^{(b)}$.
As in \cite[Remark~4.7]{DengGL}, define
\[
 v^\sharp:K\longrightarrow\bigotimes_{b=0}^s V_b,\qquad
 v^\sharp(k)(\ell)=v(\ell k)\quad(\ell\in L).
\]
For $h\in L\cap P(\R)=K_{P,\infty}$ we have
\[
 v^\sharp(k)(h\ell)=v(h\ell k)=\tau(t)_\infty(h)v^\sharp(k)(\ell).
\]
The determinant twists in $\tau(t)$ are trivial on $K_{P,\infty}$.
We further have
\[
 v^\sharp(hk)(\ell)=v(\ell h k)=v^\sharp(k)(\ell h)
 \qquad(h,\ell\in L).
\]
For fixed $k$ write $v^\sharp(k)=\sum_j\bigotimes_{b=0}^s u_{b,j}$
with $u_{b,j}\in V_b$. Define the sections for $Q$ by their compact values
\begin{equation}\label{eq:sp-block-coefficient-section}
 \begin{aligned}
 F_{x,y,v}(k)&=\left(\bigotimes_{b=0}^s H_b(x^{(b)})\right)v^\sharp(k)
 =\sum_j\bigotimes_{b=0}^s H_b(x^{(b)})u_{b,j},\\
 f_{\alpha,v}(k)&=[x^\alpha]F_{x,y,v}(k).
 \end{aligned}
\end{equation}
Only the extension from $K$ depends on $y$.

We compute the inner sum as in \cite[Lemma~4.8]{DengGL}.
For $u_{b,j}\in V_b$ the corresponding flat section is given by
\[
 u_{b,j,x}(na\ell)=\delta_{R_b}(a)^{1/2}
       \tau_b(x^{(b)})(a)\,u_{b,j}(\ell)
\]
for $n\in N_{R_b}(\A)$, $a\in M_{R_b}(\A)$ and
$\ell\in K_\infty^{(b)}K_f^{(b)}$. Put
\[
 \chi_y(z)=\prod_{b=1}^s|{\det} z_b|_\A^{c_b+y_b}
 \qquad(z=(z_b)_{b=0}^s\in M_Q(\A)).
\]
Since $N_P=N_Q\rtimes N_R$, we have $\delta_P=\delta_Q\delta_R$
on $M_P(\A)$. Since $t_i-c_b-y_b=t_i^0-c_b+x_i$ for $i\in B_b$,
$b\ge1$, and $\chi_y$ is trivial on $\Sp_{2M}(\A)$, we have
\[
 \tau(t)\otimes(\chi_y|_{M_P(\A)})^{-1}
 =\mathop{\boxtimes}_{b=0}^s\tau_b(x^{(b)}).
\]
Write $z=u_Ra\ell$ with $u_R\in N_R(\A)$, $a\in M_P(\A)$ and
$\ell\in K\cap M_Q(\A)$. Both $\delta_Q$ and $\chi_y$ are trivial
on $u_R$ and $\ell$. Since $v(\ell k)=v^\sharp(k)(\ell_\infty)$,
normalized induction gives
\[
 \begin{aligned}
 v_t(zk)
 &=\delta_P(a)^{1/2}\tau(t)(a)v(\ell k)\\
 &=\delta_Q(z)^{1/2}\chi_y(z)\,
   \delta_R(a)^{1/2}\chi_y(a)^{-1}\tau(t)(a)v^\sharp(k)(\ell_\infty)\\
 &=\delta_Q(z)^{1/2}\chi_y(z)
   \sum_j\bigotimes_{b=0}^s u_{b,j,x}(z_b).
 \end{aligned}
\]

Since $N_Q\subseteq P$, projection onto $M_Q$ gives
\[
 P(\Q)\backslash Q(\Q)\simeq R(\Q)\backslash M_Q(\Q)
 =\prod_{b=0}^s\bigl(R_b(\Q)\backslash M_Q^{(b)}(\Q)\bigr).
\]
Choose representatives $\delta=(\delta_b)_{b=0}^s\in M_Q(\Q)$.
For $g=um'k$ with $u\in N_Q(\A)$ and $m'=(m_b)_{b=0}^s\in M_Q(\A)$,
we have $v_t(\delta g)=v_t(\delta m'k)$ since
$\delta u\delta^{-1}\in N_Q(\A)\subseteq N_P(\A)$.
Taking $z=\delta m'$ and summing in the region of absolute convergence gives
\[
 \begin{aligned}
 \sum_\delta[v_t(\delta g)](1_{M_P})
 &=\delta_Q(m')^{1/2}\chi_y(m')\sum_j\prod_{b=0}^s
   \left(\sum_{\delta_b}[u_{b,j,x}(\delta_bm_b)](1_{M_{R_b}})\right)\\
 &=\delta_Q(m')^{1/2}\chi_y(m')\sum_j\prod_{b=0}^s
   [E_b(x^{(b)})u_{b,j}](m_b).
 \end{aligned}
\]
After meromorphic continuation, multiply by $p=\prod_b p_b$.
Since $H_b=p_bE_b$, the definition of $F_{x,y,v}$ gives
\begin{equation}\label{eq:sp-inner-sum}
 p\sum_{\delta\in P(\Q)\backslash Q(\Q)}[v_t(\delta g)](1_{M_P})
 =\delta_Q(m')^{1/2}
   \left(\prod_{b=1}^s|{\det} m_b|_\A^{c_b+y_b}\right)
   [F_{x,y,v}(k)](m').
\end{equation}
By normalized induction the right-hand side is $[F_{x,y,v}(g)](1_{M_Q})$.
Thus summing first over $P(\Q)\backslash Q(\Q)$ and then over
$Q(\Q)\backslash G_n(\Q)$ in the region of absolute convergence,
followed by meromorphic continuation and multiplication by $p$, gives
\[
 H_{G_n}(x,y)v=E_Q(y)F_{x,y,v}.
\]
The values $v^\sharp(k)$ span a finite-dimensional space. Thus the
moderate growth bound for the $H_b$ on a small closed polydisc in $x$
is uniform in $k$ \cite[\S8.6]{BL}. For $\Re y$ sufficiently far in
the positive chamber of $Q$, the outer sum converges normally in $x$
\cite[\S2.2]{BL}. Taking $[x^\alpha]$ and continuing in $y$ gives
\[
 E_Q(y)(f_{\alpha,v})_y=[x^\alpha]H_{G_n}(x,y)v .
\]

\emph{(ii) The image of $\Phi$.}
By definition the maps
\[
 C_b:V_b\otimes\D_{x^{(b)}}\twoheadrightarrow\mathcal A_b,\qquad
 u\otimes\eta\longmapsto\eta(H_bu)
\]
are onto. Put $C=\bigotimes_{b=0}^s C_b$.
For $f\in\mathcal I_Q(0)^{K_f}$ the space $W_f=\operatorname{span} f(K)$
is finite dimensional and stable under $L$. Choose a linear lift $r$ of
$W_f$ under $C$. Since $C$ is $L$-equivariant, the average
\[
 s_f(w)=\int_L\ell^{-1}r(\ell w)\,d\ell,\qquad \operatorname{vol}(L)=1,
\]
is an $L$-equivariant lift. Consider 
\[
 s_f(f(k))=\sum_\alpha v_\alpha^\sharp(k)\otimes
                  \frac{\partial_x^\alpha|_0}{\alpha!}.
\]
The sum is finite. Since $L$ acts trivially on $\D_x$,
$v_\alpha^\sharp(\ell k)=\ell v_\alpha^\sharp(k)$ for $\ell\in L$.
Put $v_\alpha(k)=v_\alpha^\sharp(k)(1)$. By $L$-equivariance,
\[
 v_\alpha(\ell k)=v_\alpha^\sharp(k)(\ell)\qquad(\ell\in L).
\]
Thus $v_\alpha$ is a compact section for $P$ with
$(v_\alpha)^\sharp=v_\alpha^\sharp$.
Applying $C$ gives $f=\sum_\alpha f_{\alpha,v_\alpha}$.

By \textup{(i)}, $E_Q(y)f_y$ is holomorphic at $0$ and
\begin{equation}\label{eq:sp-phi-coefficient}
 \Phi\left(f_{\alpha,v}\otimes\frac{\partial_y^\beta|_0}{\beta!}\right)
       =[x^\alpha y^\beta]H_{G_n}(x,y)v .
\end{equation}
By Lemma~\ref{lem:sp-coefficient-independence} applied to
$p=\prod_{b=0}^s p_b$, these coefficients span $\mathcal A_{\mathfrak c}^{K_f}$.
Differentiating the intertwining identity for $E_Q(y)$ gives
equivariance for the differentiated action.

\emph{(iii) Recovery of the coefficients.}
Use the normalized constant term
\[
 (\CT_Q\varphi)(m'k)=\delta_Q(m')^{-1/2}
 \int_{N_Q(\Q)\backslash N_Q(\A)}\varphi(um'k)\,du .
\]
By cuspidality and \cite[(6.17)]{BL}, as in
\cite[(4.2) and the proof of Proposition~4.10]{DengGL},
\[
 \CT_Q(H_{G_n}(x,y)v)=\sum_w I_w(t),\qquad
 W_Q=W_{M_Q}=\prod_{b=1}^s S_{n_b}\times W(C_M),
\]
where $w$ runs over the minimal representatives of
$W_Q\backslash W(C_n)/W_{M_P}$ with $wM_Pw^{-1}\subseteq M_Q$.
The Eisenstein term $I_w(t)$ on $M_Q$ is induced from
$w\tau(t)$ on $wM_Pw^{-1}$, with $\tau(t)$ as in \eqref{eq:sp-tau}.
By normalized induction, its infinitesimal character $\chi_w(t)$
is represented by $w\Lambda(t)$ modulo $W_Q$. As in \eqref{eqn: H-C-chi},
\[
 Z(U(\mathfrak m_Q))\simeq\C[x_1,\ldots,x_n]^{W_Q},\qquad
 \chi_w(t)(Z)=Z(w\Lambda(t)).
\]
Since $\Lambda(t^0)$ has trivial stabilizer in $W(C_n)$,
\[
 \chi_w(t^0)=\chi_{w'}(t^0)
 \ \Longrightarrow\ W_Qw\Lambda(t^0)=W_Qw'\Lambda(t^0)
 \ \Longrightarrow\ W_Qw=W_Qw'\ \Longrightarrow\ w=w'.
\]
Choose $Z\in Z(U(\mathfrak m_Q))$ such that the $z_w(t^0)$ are
distinct, where $z_w(t)=\chi_w(t)(Z)$. Then
\[
 I_w(t)=\left(\prod_{u\ne w}\frac{Z-z_u(t)}{z_w(t)-z_u(t)}\right)
                 \CT_Q(H_{G_n}(x,y)v)
\]
is holomorphic at $t^0$. Since
\[
 (Z-z_w(t^0))^{N+1}I_w(t)
   =(z_w(t)-z_w(t^0))^{N+1}I_w(t),
\]
every derivative of order at most $N$ at $t^0$ lies in the generalized
$z_w(t^0)$-eigenspace. Hence projection $\Pi_Q^0$ onto the generalized
$z_1(t^0)$-eigenspace retains exactly the derivatives of $I_1$.

For $T\in\R^s$ put
\[
 a(T)=\bigl((e^{T_b/n_b}I_{n_b})_{b=1}^s,1\bigr)\in M_Q(\R)\subset M_Q(\A),
\]
with trivial components at all finite places. Let $\omega$ be the
product of the unitary central characters on these scalars. For
\[
 m'=(m_b)_{b=0}^s\in
 M_Q(\A)^1=\prod_{b=1}^s\GL_{n_b}(\A)^1\times\Sp_{2M}(\A)
\]
we have $|{\det}(e^{T_b/n_b}I_{n_b}m_b)|_\A=e^{T_b}$ for $1\le b\le s$.
On the scalar $e^{T_b/n_b}I_{n_b}$ the determinant twists in
$\tau_b(x^{(b)})$ contribute the factor
\[
 \prod_{i\in B_b}e^{(T_b/n_b)r_i(t_i^0-c_b+x_i)}
 =e^{\frac{T_b}{n_b}\sum_{i\in B_b}r_i(t_i^0-c_b+x_i)}
 =1,
\]
since $\sum_{i\in B_b}r_it_i^0=n_bc_b$ and $\sum_{i\in B_b}r_ix_i=0$.
Thus only the unitary central characters contribute to the action
of $a(T)$ on $F_{x,y,v}(k)$, so
\[
 [F_{x,y,v}(k)](a(T)m')=\omega(a(T))[F_{x,y,v}(k)](m').
\]
For $w=1$ the intertwining operator is the identity. Applying
\eqref{eq:sp-inner-sum} with $g=a(T)m'k$, we obtain
\begin{equation}\label{eq:sp-identity-term}
 \begin{aligned}
 I_1(t)(a(T)m'k)
 &=\frac{p}{\delta_Q(a(T)m')^{1/2}}
   \sum_{\delta\in P(\Q)\backslash Q(\Q)}
   [v_t(\delta a(T)m'k)](1_{M_P})\\
 &=e^{\sum_{b=1}^s(c_b+y_b)T_b}[F_{x,y,v}(k)](a(T)m')\\
 &=\omega(a(T))e^{\sum_{b=1}^s(c_b+y_b)T_b}[F_{x,y,v}(k)](m').
 \end{aligned}
\end{equation}
Put $\partial_0^\beta=\left.\partial_y^\beta\right|_{y=0}$.
The constant term commutes with differentiation since its domain
of integration is compact. Applying $\Pi_Q^0\CT_Q$ to \eqref{eq:sp-phi-coefficient} gives
\[
 \Pi_Q^0\CT_Q\Phi(f_{\alpha,v}\otimes\partial_0^\beta)
 =\partial_0^\beta[x^\alpha]I_1(t).
\]
For $\xi=\sum_\beta F_\beta\otimes\partial_0^\beta$, the lift
$s_{F_\beta}$ of \textup{(ii)} gives
$F_\beta=\sum_\alpha f_{\alpha,v_{\alpha,\beta}}$.
Substituting \eqref{eq:sp-identity-term} and using
$[x^\alpha]F_{x,y,v}(k)=f_{\alpha,v}(k)$ from
\eqref{eq:sp-block-coefficient-section}, we obtain
\[
 \frac{(\Pi_Q^0\CT_Q\Phi(\xi))(a(T)m'k)}
      {\omega(a(T))e^{\sum_{b=1}^s c_bT_b}}
 =\sum_\beta\left.\partial_y^\beta e^{\langle y,T\rangle}\right|_{y=0}
                     [F_\beta(k)](m')
 =\sum_\beta T^\beta[F_\beta(k)](m').
\]
If $\Phi(\xi)=0$, comparison of the coefficients of $T^\beta$ gives
$F_\beta=0$ for every $\beta$.
\end{proof}

\subsection{The possible poles and the choice of Levi subgroup}

Fix full-level unitary cuspidal representations $\pi_i$ of $\GL_{r_i}$
and $\sigma$ of $\Sp_{2m}$. Assume that $\pi_{i,\infty}$ is tempered
and $\sigma_\infty$ is cohomological. Choose
\[
 t_1^0\ge\cdots\ge t_a^0>0
\]
such that $\Lambda(t^0)$, defined in
Subsection~\ref{eqn: subsection-separation-constant-term}, is regular and integral.
We allow nongeneric $\sigma$ and nontempered $\sigma_\infty$.
Write $\psi_\sigma=\boxplus_{(\rho,d)}\rho[d]$ for the standard
Arthur parameter of $\sigma$ (see Remark~\ref{rem: unique-global-Arthur}).
In each summand $\rho[d]$, $\rho$ is a full-level self-dual cuspidal
automorphic representation of $\GL_r(\A)$ for some $r\ge1$, and
$[d]=\operatorname{Sym}^{d-1}\C^2$ is the $d$-dimensional representation
of the Arthur $\SL_2(\C)$, as in the proof of
Lemma~\ref{lem:sp-final-fine-support-reduction}\textup{(ii)}.
For $m=0$ put $\sigma=1$ and $\psi_\sigma=1[1]$.

Let $S_i$ be the set of entries of the Harish--Chandra parameter of
$\pi_{i,\infty}$ and $A$ the set of positive coordinates of the
dominant parameter of $\sigma_\infty$. By regularity of
$\Lambda(t^0)=(\lambda_1,\ldots,\lambda_n)$, the set
\begin{equation}
\label{eqn: transfer-parameter}
 \{0,\pm\lambda_1,\ldots,\pm\lambda_n\}
 =\{0\}\sqcup A\sqcup(-A)\sqcup
 \bigsqcup_{i=1}^a\bigl((t_i^0+S_i)\sqcup(-t_i^0-S_i)\bigr)
\end{equation}
has $2n+1$ elements. Since $t_i^0+S_i\subset\Z$ and $\pi_i$ is unitary,
$\sum_{u\in S_i}u\in\R\cap\sqrt{-1}\R=\{0\}$.
Full level and $\A^\times=\Q^\times\R_{>0}\widehat\Z^\times$
give $\omega_{\pi_i}=1$ for every $i$. Thus for $b\ge1$ the character
$\prod_{i\in B_b}\omega_{\pi_i}$ is trivial, hence $\mathcal A_b$ extends trivially
to $\GL_{n_b}(\A)$.
By Lemma~\ref{lem:sp-fine-GL-archimedean},
\[
 S_i=-S_i\subset\tfrac12\Z,\qquad
 t_i^0\in\tfrac12\Z,\qquad r_i=1\ \Longrightarrow\ \pi_i=1 .
\]

For a standard parabolic $Q$ of $G_n$, write
$C_{G_n,Q}^{\mathrm{cusp}}\varphi$ for the cuspidal projection on $M_Q$
of the unnormalized constant term $\delta_Q^{1/2}\CT_Q\varphi$,
as in \cite[\S4.1 and (4.13)]{DengGL}.
An affine hyperplane $H\subset\C^a$ is a \emph{polar hyperplane}
of $C_{G_n,Q}^{\mathrm{cusp}}E_P(t)$ if
$C_{G_n,Q}^{\mathrm{cusp}}(E_P(t)v_t)$ has a pole at a general point
of $H$ for some $K_f$-fixed flat section $v_t$.

\begin{proposition}\label{prop:sp-nongeneric-candidate-walls}
For every standard parabolic $Q$ of $G_n$, the only possible polar
hyperplanes of $C_{G_n,Q}^{\mathrm{cusp}}E_P(t)$ through $t^0$ are
\begin{align}
 t_i-t_j&=1 &&(i<j,\ \pi_i\simeq\pi_j),
       \label{eq:sp-anchor-difference}\\
 2t_i&=1 &&(\pi_i\text{ self-dual of symplectic type}),
       \label{eq:sp-anchor-birth}\\
 t_i&=(d+1)/2 &&(\rho[d]\subset\psi_\sigma,\ \pi_i\simeq\rho).
       \label{eq:sp-anchor-existing}
\end{align}
Let $D$ be the set of pairs $(i,j)$ satisfying \eqref{eq:sp-anchor-difference}
at $t^0$ and $S$ the set of indices $i$ satisfying \eqref{eq:sp-anchor-birth}
or \eqref{eq:sp-anchor-existing} at $t^0$. Put
\[
 p(t)=\prod_{(i,j)\in D}(t_i-t_j-1)\prod_{i\in S}(t_i-t_i^0).
\]
Then $p(t)C_{G_n,Q}^{\mathrm{cusp}}(E_P(t)v_t)$ is holomorphic near
$t^0$ for every $K_f$-fixed flat section $v_t$.
\end{proposition}

\begin{proof}
By cuspidality and \cite[(6.18)]{BL}, as in \cite[(4.13)]{DengGL},
\[
 \bigl(C_{G_n,Q}^{\mathrm{cusp}}(E_P(t)v_t)\bigr)(g)
 =\sum_w [M(w,t)v_t](g)(1_{M_Q}),
\]
where $w$ runs over the minimal representatives of
$W_{M_Q}\backslash W(C_n)/W_{M_P}$ with $wM_Pw^{-1}=M_Q$
and $M(w,t)$ is the corresponding standard intertwining operator.
Each such $w$ permutes the general linear blocks and
may replace $(\pi_i,t_i)$ by $(\pi_i^\vee,-t_i)$.
For $R=P,Q$, let $\iota_R:\C^a\to\C^n$ repeat $t_i$ on the $i$-th
general linear block of $M_R$ and append $m$ zeros.
In the notation of \cite[\S\S2.2.3 and 6.6, after (6)]{MatringeOffen2022},
the induced signed permutation is $\bar w=j_{M_P}(w)\in W(C_a)$.
Restricting the block action to the split centres gives
\[
 w\iota_P(t)=\iota_Q(\bar w t)\qquad(t\in\C^a).
\]
Write $\bar w=s_{k_d}\cdots s_{k_1}$ in reduced form. Let $\alpha_k$
be the simple root corresponding to $s_k$. At step $j$ put
\[
 z=s_{k_{j-1}}\cdots s_{k_1}t,\qquad
 \beta_j=s_{k_1}\cdots s_{k_{j-1}}\alpha_{k_j},
 \qquad\beta_j(t)=\alpha_{k_j}(z).
\]
The following operations on the general linear blocks are possible
\[
 \begin{array}{c@{\quad}l@{\quad}c@{\quad}c}
  k_j & \text{operation}
      & \text{action} & \beta_j(t)\\[2pt]
  k<a & \text{exchange }k\text{ and }k+1
      & (z_k,z_{k+1})\mapsto(z_{k+1},z_k) & z_k-z_{k+1}\\
  a   & \text{reversal }
      & (\pi,z_a)\mapsto(\pi^\vee,-z_a) & 2z_a
 \end{array}
\]
By \cite[\S1.7, p.~14]{Humphreys1990},
\[
 \{\beta\in\Phi^+(C_a):\bar w\beta\in-\Phi^+(C_a)\}
 =\bigsqcup_{j=1}^d\{\beta_j\}.
\]
Let $M_j(t)$ denote the global standard intertwining operator for
step $j$, evaluated at $z=s_{k_{j-1}}\cdots s_{k_1}t$.
By \cite[\S2.3, Theorem, part~(5)]{BL},
\[
 M(w,t)=M_d(t)\circ\cdots\circ M_1(t).
\]
We compute the scalars of the corresponding intertwining operators
up to holomorphic units.  Denote by
$\Lambda(u,\cdot)$ the completed $L$-function.

\emph{(i) Exchanges.}
For the exchange of blocks $k$ and $k+1$ put $u=u(t)=z_k-z_{k+1}$
and $u^0=u(t^0)$. For $i<j$ the scalar is
\[
 \frac{\Lambda(u,\pi_i\times\tau)}
      {\Lambda(1+u,\pi_i\times\tau)},\quad
 (u,\tau)=
 \begin{cases}
 (t_i-t_j,\pi_j^\vee),&(z_k,z_{k+1})\in\{(t_i,t_j),(-t_j,-t_i)\},\\
 (t_i+t_j,\pi_j),&(z_k,z_{k+1})\in\{(t_i,-t_j),(t_j,-t_i)\}.
 \end{cases}
\]
At each place $v$ let $M_v(u)$ be the standard intertwining operator
exchanging these two blocks on $\GL_{r_i+r_j}(\Q_v)$ before further
induction to $G_n(\Q_v)$. Define the normalized operator by
\[
 N_v(u)=r_v(u)^{-1}M_v(u),\qquad
 r_v(u)=\frac{L(u,\pi_{i,v}\times\tau_v)}
              {L(1+u,\pi_{i,v}\times\tau_v)}.
\]
The quotient of completed $L$-functions above is the meromorphic
continuation of $\prod_v r_v(u)$. We omit the local
$\varepsilon$-factor, a holomorphic unit.
Since $\pi_{i,\infty}$ and $\tau_\infty$ are tempered and
$u^0\ge0$, $N_\infty(u)$ is holomorphic at $u^0$
by \cite[\S I.1, (2), p.~607]{MW}. At each finite place $v$,
$N_v(u)$ preserves the normalized spherical vector.

If $u^0>0$, then $1+u^0>1$. If $u^0=0$, then $t_i^0=t_j^0$
and $\pi_i\not\simeq\pi_j$ by regularity. In both cases the
denominator is a unit \cite[\S II.2, (1)--(3)]{MW}. A numerator pole requires
$u^0=1$ and $\pi_i\simeq\tau^\vee$. For the sum we would have
\[
 t_i^0+t_j^0=1,\quad \pi_i\simeq\pi_j^\vee
 \ \Longrightarrow\
 t_i^0=t_j^0=\tfrac12,\quad S_i=-S_j=S_j,
\]
contrary to regularity. This leaves \eqref{eq:sp-anchor-difference}.

\emph{(ii) Reversals.}
Suppose $k_j=a$ and let $i$ be the original index of the general
linear block now in position $a$. Since $z_a=\pm t_i$ and $\beta_j$
is a positive root, $\beta_j(t)=2z_a=2t_i$.
For the maximal parabolic of $\Sp_{2(r_i+m)}$ with Levi
$\GL_{r_i}\times\Sp_{2m}$, the standard intertwining operator is
\[
 \pi_i|{\det}|_\A^{t_i}\rtimes\sigma
 \longrightarrow \pi_i^\vee|{\det}|_\A^{-t_i}\rtimes\sigma .
\]
By \cite[Example~7.1(2)]{GanKyoto},
the dual Levi acts on the Lie algebra of the dual unipotent radical by
\[
 (g,h)\longmapsto (g\otimes h)\oplus\bigwedge\nolimits^2 g,\qquad
 (g,h)\in\GL_{r_i}(\C)\times\SO_{2m+1}(\C).
\]
The scalar is
\begin{equation}\label{eq:sp-nongeneric-general-sign-scalar}
 \left(\prod_{(\rho,d)}
 \frac{\Lambda(t_i-(d-1)/2,\pi_i\times\rho)}
      {\Lambda(t_i+(d+1)/2,\pi_i\times\rho)}\right)
 \frac{\Lambda(2t_i,\pi_i,\bigwedge^2)}
          {\Lambda(1+2t_i,\pi_i,\bigwedge^2)} .
\end{equation}
The last quotient is $1$ for $r_i=1$. Here at each finite place, we
use the Satake parameter of $\psi_\sigma$
\cite[Theorem~2.2.1 and Lemma~7.3.4]{Arthur} in the
Gindikin--Karpelevich formula. With $L(u)=\Lambda(u,\pi_i\times\rho)$,
the factors of $\rho[d]$ give
\[
 \prod_{j=0}^{d-1}
 \frac{L(t_i-\tfrac{d-1}{2}+j)}{L(t_i-\tfrac{d-1}{2}+j+1)}
 =\frac{L(t_i-\tfrac{d-1}{2})}{L(t_i+\tfrac{d+1}{2})}.
\]
At infinity the operator before further induction is
\[
 \pi_{i,\infty}|\det|^{t_i}\rtimes\sigma_\infty
 \longrightarrow
 \pi_{i,\infty}^\vee|\det|^{-t_i}\rtimes\sigma_\infty .
\]
Since $t_i^0>0$ and $(t_i^0+S_i,A)$ is regular integral,
the normalized operator is holomorphic and the real normalizing
factor has order zero \cite[\S\S6.1.4 and 6.2]{Moeglin2011}.
For $m=0$ use \cite[Proposition~1.1]{Grbac2009}.

All denominators in \eqref{eq:sp-nongeneric-general-sign-scalar}
have argument $>1$. The exterior-square factor can have a pole
only in \eqref{eq:sp-anchor-birth}. By \cite[\S II.2, (1)--(2)]{MW},
a pole of $\Lambda(t_i-\tfrac{d-1}{2},\pi_i\times\rho)$ at the real point $t_i^0$
requires
\[
 \pi_i\simeq\rho^\vee,\qquad
 t_i^0\in\left\{\frac{d-1}{2},\frac{d+1}{2}\right\}.
\]
Since $\rho[d]\subset\psi_\sigma$, we have $\rho^\vee\simeq\rho$
by \cite[\S3.18]{CR}. Thus $\rho\simeq\pi_i$. For each $s\in S_i$,
the summand $\rho[d]$ contributes the entries
$s+\tfrac{d-1}{2}-j$ for $0\le j<d$
to the infinitesimal character of $\operatorname{Std}\circ\psi_{\sigma,\infty}$.
Hence
\[
 \bigsqcup_{j=0}^{d-1}\left(S_i+\frac{d-1}{2}-j\right)
 \subseteq\{0\}\sqcup A\sqcup(-A).
\]
If $t_i^0=(d-1)/2$, the term $j=0$ repeats the entire block $t_i^0+S_i$
contradicting \eqref{eqn: transfer-parameter}.
Hence $t_i^0=(d+1)/2$, giving \eqref{eq:sp-anchor-existing}.

The Rankin--Selberg and exterior-square poles above are simple by
\cite[\S II.2, (2), p.~646]{MW} and
\cite[Corollary~1.6]{MillerSchmid2012}, respectively.
Suppose that both $\rho[d]$ and $\rho[d']$ occur in $\psi_\sigma$.
Since the dual group is $\SO_{2m+1}(\C)$, the sign condition in
\cite[\S3.18, (ii)]{CR} gives
\[
 (-1)^{d-1}=\operatorname{sgn}(\rho)=(-1)^{d'-1},
 \qquad\text{hence}\qquad d\equiv d'\pmod 2,
\]
where $\operatorname{sgn}(\rho)$ is $1$ for orthogonal type and
$-1$ for symplectic type. For each $s\in S_i$, the entry $s$ (for odd $d$)
or $s+\tfrac12$ (for even $d$) then occurs at least twice in the
infinitesimal character of $\operatorname{Std}\circ\psi_{\sigma,\infty}$,
contrary to regularity. Moreover,
$(d+1)/2\ge1$ excludes $2t_i^0=1$ for the same $i$.
For each $w$, the $\beta_j$ are distinct, so each factor of $p(t)$
occurs at most once in the denominator of the scalar of $M(w,t)$.
Let $N(w,t)$ be the normalized operator corresponding to $M(w,t)$.
By \textup{(i)} and
\textup{(ii)}, $N(w,t)v_t$ is holomorphic near $t^0$ for every
$K_f$-fixed flat section $v_t$. Hence
\[
 p(t)[M(w,t)v_t](g)(1_{M_Q})
\]
is holomorphic near $t^0$ for every $w$. Summing over $w$
gives $p(t)\bigl(C_{G_n,Q}^{\mathrm{cusp}}(E_P(t)v_t)\bigr)(g)$, which
proves the claim.
\end{proof}

\begin{theorem}\label{thm:sp-nongeneric-anchored-separation}
Let $\mathfrak c$ be the cuspidal support of
$\bigl(\boxtimes_{i=1}^a\pi_i|\det|^{t_i^0}\bigr)\boxtimes\sigma$.
For a standard parabolic $Q\supseteq P$, let $B_1,\ldots,B_s,B_0$
be the consecutive parts of $\{1,\ldots,a\}$ determined by $Q$,
with terminal part $B_0$ as in \S\ref{eqn: subsection-separation-constant-term}.
Assume that at $t^0$
\begin{enumerate}[label=\textup{(\roman*)}]
 \item each pair in \eqref{eq:sp-anchor-difference} lies in one part,
 \item each index in \eqref{eq:sp-anchor-birth} or
       \eqref{eq:sp-anchor-existing} lies in $B_0$.
\end{enumerate}
Take the full-level coefficient modules $\mathcal A_b$ of
Subsection~\ref{eqn: subsection-separation-constant-term}.
For $b\ge1$ the exponent of $\pi_i$ in $\tau_b(x^{(b)})$ is
\[
 t_i-(c_b+y_b)=t_i^0-c_b+x_i\quad(i\in B_b),\qquad
 c_b+y_b=\frac{1}{n_b}\sum_{j\in B_b}r_jt_j .
\]
For $B_0$ we retain the exponents $t_i$ and the factor $\sigma$.
With $\mathcal I_Q(y)$ as defined immediately before
\eqref{eq:sep-outer-induction}, we have
\[
 \mathcal A_{\mathfrak c}^{K_f}\simeq
 \mathcal I_Q(0)^{K_f}\otimes\D_y
\]
as $(\mathfrak g,K_\infty)$-modules.
\end{theorem}

\begin{proof}
With $D$ and $S$ as in Proposition~\ref{prop:sp-nongeneric-candidate-walls},
\textup{(i)} and \textup{(ii)} give
\[
 t_i-t_j-1=x_i-x_j\quad((i,j)\in D),\qquad
 t_i-t_i^0=x_i\quad(i\in S).
\]
Thus we may take
\[
 p_b=\prod_{(i,j)\in D\cap B_b^2}(x_i-x_j)\quad(b\ge1),\qquad
 p_0=\prod_{(i,j)\in D\cap B_0^2}(x_i-x_j)\prod_{i\in S}x_i .
\]
By Proposition~\ref{prop:sp-nongeneric-candidate-walls}, $p(t)=\prod_b p_b$
removes the poles in the cuspidal constant terms of $E_P(t)$. The same calculation
on $B_b$ uses only exchanges for $b\ge1$, and both exchanges and
reversals for $b=0$. Hence $p_b$ removes the poles in the cuspidal
constant terms of $E_b$.

By \cite[\S8.6, p.~226]{BL}, every pole of an Eisenstein series
occurs in one of its cuspidal constant terms. Thus
\[
 H_b(x^{(b)})=p_b(x^{(b)})E_b(x^{(b)})\quad(0\le b\le s),\qquad
 H_{G_n}(x,y)=p(t)E_P(t)
\]
are holomorphic at the origin on full-level flat sections.
Since $\Lambda(t^0)$ is regular, Proposition~\ref{prop:sp-common-constant-term}
applies. The inverse of its map $\Phi$ gives the required
$(\mathfrak g,K_\infty)$-isomorphism.
\end{proof}

\begin{remark}
If $i\in S$, then $i,i+1,\ldots,a\in B_0$. If a pair in $D$
meets $B_0$, both indices lie in $B_0$. All factors in $B_0$
enter $\mathcal A_0$.
\end{remark}

Let $D_d$ denote the unitary discrete-series representation of
$\GL_2(\R)$ with Harish--Chandra parameter $(d/2,-d/2)$, $d>0$.

\begin{lemma}[{\cite[Lemma~7.1]{DengGL}}]\label{lem:sp-gap-interchange}
Let $\pi$ be a full-level regular algebraic unitary cuspidal
representation of $\mathrm{PGL}_k(\A)$, where $k=2h$, and write
$\pi_\infty\simeq\mathop{\times}_{i=1}^hD_{d_i}$, with $d_i>0$.
Suppose $|t^0-s^0|<d_i/2$ for every $i$, with $t^0,s^0\in\R$.
Then the normalized intertwining operator
\[
 N(t,s):\pi|{\det}|^s\times|\cdot|^t
       \longrightarrow|\cdot|^t\times\pi|{\det}|^s
\]
and its inverse are holomorphic near $(t^0,s^0)$ on the
$K_{k+1,f}$-fixed sections in the compact realizations.
\end{lemma}

\subsection{Induction from characters and a cuspidal representation of \texorpdfstring{$\Sp_{2m}$}{Sp(2m)}}

Fix a full-level cuspidal realization of $\sigma$ as above, with $m>0$.
Let $(A_1,\ldots,A_m)$ be the dominant representative of the
infinitesimal character of $\sigma_\infty$, with $A_1>\cdots>A_m>0$.
Thus $A=\{A_1,\ldots,A_m\}$ in \eqref{eqn: transfer-parameter}.
Consider an Arthur parameter $\psi_\sigma=\boxplus_{a=1}^s\rho_a[d_a]$,
where $\rho_a$ is a full-level self-dual cuspidal representation
of $\GL_{r_a}(\A)$. If $\rho_a=1$, the sign condition in the proof of
Proposition~\ref{prop:sp-nongeneric-candidate-walls} gives
$(-1)^{d_a-1}=\operatorname{sgn}(1)=1$. Thus $d_a=2z+1$ for some
$z\in\Z_{\ge0}$. The coordinates of $1[2z+1]$ are
$z,z-1,\ldots,-z$. Thus $\{1,\ldots,z\}\subseteq A$, and there is
at most one such summand since $0$ occurs with multiplicity one.

For the standard maximal parabolic of $\Sp_{2m+2}$ with Levi
$\GL_1\times\Sp_{2m}$, take $\pi_i=1$ and $t_i=t$ in part \textup{(ii)}
of the proof of Proposition~\ref{prop:sp-nongeneric-candidate-walls}.
Write $M(t,\sigma)$ for the standard intertwining operator and
$N_\infty(t,\sigma)$ for the normalized operator at infinity.
By \eqref{eq:sp-nongeneric-general-sign-scalar}, the global normalizing factor is
\begin{equation}\label{eq:sp-nongeneric-character-scalar}
 r(t,\sigma)=\prod_{a=1}^s
 \frac{\Lambda(t-(d_a-1)/2,\rho_a)}
      {\Lambda(t+(d_a+1)/2,\rho_a)} .
\end{equation}

\begin{lemma}\label{lem:sp-nongeneric-character-normalizer}
Let $t_0\in\Z_{>0}\setminus A$. We have 
\begin{enumerate}[label=\textup{(\roman*)}]
\item $N_\infty(t,\sigma)$ is holomorphic at $t_0$.
\item On $\Sp_{2m+2}(\widehat\Z)$-fixed sections, $M(t,\sigma)$ is
holomorphic at $t_0$ except for a possible simple pole when
$1[2z+1]\subset\psi_\sigma$ and $t_0=z+1$.
\item If $t_0>A_1$, then $r(t,\sigma)$ is holomorphic and nonzero
at $t_0$, and the image of $N_\infty(t_0,\sigma)$ is nonzero and
irreducible.
\end{enumerate}
\end{lemma}

\begin{proof}
\textup{(i)} Since $t_0>0$ and $(t_0,A_1,\ldots,A_m)$ is regular
integral, \cite[\S6.2]{Moeglin2011} gives both holomorphy and
the assertion about the image in \textup{(iii)}.

\textup{(ii)} The normalized operators at the finite primes preserve
the spherical vectors. By \textup{(i)} it suffices to consider
\eqref{eq:sp-nongeneric-character-scalar}. For every $a$ we have
$t_0+(d_a+1)/2>1$, so the denominator is holomorphic and nonzero
at $t_0$. If $\rho_a\ne1$, the numerator is entire
\cite[\S II.2, (1)--(3)]{MW}. If $\rho_a=1$, then $d_a=2z+1$ and
the $a$-th factor is $\Lambda(t-z)/\Lambda(t+z+1)$. Its numerator has simple
poles at $z$ and $z+1$. Since $t_0\in\Z_{>0}\setminus A$ and
$\{1,\ldots,z\}\subseteq A$, only $t_0=z+1$ is possible.

\textup{(iii)} Since $\sum_{a=1}^s r_a d_a=2m+1$, the inequality
$d_a>2m$ for some $a$ forces $s=1$, $r_1=1$ and $d_1=2m+1$.
The only full-level self-dual character is $1$, so
$\psi_\sigma=1[2m+1]$, the parameter of the trivial representation
\cite[Theorem~3.19 and the example after Definition~3.20]{CR}.
Since $\sigma$ has full level, $\sigma_p=1$ at every finite prime $p$
by the Satake isomorphism. By strong approximation, as in
\cite[proof of Proposition~8.2]{MagaardSavin2020},
$\sigma$ is trivial, contrary to cuspidality.

Thus $d_a\le 2m$ for every $a$. Since $A$ consists of $m$ distinct
positive integers, $t_0>A_1$ implies $t_0\ge m+1$. Hence
\[
 t_0-\frac{d_a-1}{2}\ge m+1-\frac{2m-1}{2}=\frac32
 \qquad(1\le a\le s).
\]
Every factor in \eqref{eq:sp-nongeneric-character-scalar} is therefore
holomorphic and nonzero at $t_0$.
\end{proof}

\begin{theorem}\label{thm:sp-nongeneric-character-separation}
Let $T\subset\Z_{>0}\setminus A$ be finite, in decreasing order,
and put $n=m+|T|$.
Let $\mathfrak c$ be the cuspidal support of
$\bigl(\boxtimes_{t\in T}|\cdot|^{t+\delta_t}\bigr)\boxtimes\sigma$
at $\delta=0$. Divide $T$ into consecutive parts
$B_1,\ldots,B_s,B_0$, with terminal part $B_0$ as in
\S\ref{eqn: subsection-separation-constant-term}. Assume that
\begin{enumerate}[label=\textup{(\roman*)}]
 \item each pair $t,t-1\in T$ lies in one part,
 \item $1[2z+1]\subset\psi_\sigma$ and $z+1\in T$ imply $z+1\in B_0$.
\end{enumerate}
For $b\ge1$ put
\[
 h_b=|B_b|,\qquad c_b=\frac1{h_b}\sum_{t\in B_b}t,\qquad
 y_b=\frac1{h_b}\sum_{t\in B_b}\delta_t .
\]
Let $Q$ be the standard parabolic of $G_n$ with Levi subgroup
$M_Q=\prod_{b=1}^s\GL_{h_b}\times\Sp_{2(m+|B_0|)}$.
With $\mathcal A_b$, $\mathcal I_Q(y)$ and $\D_y$ as in
Theorem~\ref{thm:sp-nongeneric-anchored-separation} for $\pi_i=1$
and $n_b=h_b$, we have
\begin{equation}\label{eq:sp-nongeneric-character-separation}
 \mathcal A_{\mathfrak c}^{K_f}\simeq
 \mathcal I_Q(0)^{K_f}\otimes\D_y
\end{equation}
as $(\mathfrak g,K_\infty)$-modules.
\end{theorem}

\begin{proof}
Write
\[
 \delta_t=\begin{cases}
 x_t+y_b,&t\in B_b,\ b\ge1,\quad\sum_{u\in B_b}x_u=0,\\
 x_t,&t\in B_0 .
 \end{cases}
\]
For $\pi_i=1$ the exterior-square factor is absent. The remaining
factors in Theorem~\ref{thm:sp-nongeneric-anchored-separation} give
\begin{equation}\label{eq:sp-nongeneric-internal-regularizer}
 p(x)=\prod_{\substack{t,t'\in T\\t-t'=1}}(x_t-x_{t'})
 \cdot
 \begin{cases}
 x_{z+1},&1[2z+1]\subset\psi_\sigma,\ z+1\in T,\\
 1,&\text{otherwise}.
 \end{cases}
\end{equation}
By \textup{(i)} and \textup{(ii)} every factor involves only the
$x$-coordinates of one part. The theorem gives
\eqref{eq:sp-nongeneric-character-separation}.
\end{proof}

\subsection{The terminal block}

Suppose first that $m>0$. Recall that $\sigma$ is a full-level unitary
cuspidal representation of $\Sp_{2m}(\A)$. Since $\Lambda(t^0)$ is
regular and integral, so is the infinitesimal character of $\sigma_\infty$
by \eqref{eqn: transfer-parameter}. Its dominant representative
$(A_1,\ldots,A_m)$ satisfies $A_1>\cdots>A_m>0$ with $A_i\in\Z$.
Thus $\psi_\sigma$ belongs to
$\Psi_{\mathrm{alg}}(\Sp_{2m})$ in the notation of
\cite[Theorem~3.19 and Definition~3.22]{CR}.

Let $I_w$ be as in the proof of Lemma~\ref{lem:sp-fine-GL-archimedean}
and put $\nu_d=\operatorname{Sym}^{d-1}\C^2$.
By \cite[\S3.21, proof of Lemma~3.23]{CR}, each irreducible summand
of $\operatorname{Std}\circ\psi_{\sigma,\infty}$ is of the form
$I_w\boxtimes\nu_d$ with $w>0$ or $\eta\boxtimes\nu_d$ with
$\eta\in\{1,\operatorname{sgn}\}$.
Since $2m+1$ is odd, at least one summand is of the second form.
Its entries $(d-1)/2-j$ for $0\le j<d$ lie in
$\{0,\pm A_1,\ldots,\pm A_m\}$. Thus $d$ is odd and one entry is $0$.
Since $0$ occurs only once, we may write
\begin{equation}\label{eq:sp-real-parameter}
 \operatorname{Std}\circ\psi_{\sigma,\infty}
 \simeq\eta\boxtimes\nu_{2z+1}\oplus
             \bigoplus_i I_{w_i}\boxtimes\nu_{d_i}.
\end{equation}
Let $\kappa$ be the number of two-dimensional irreducible constituents
of $(\operatorname{Std}\circ\psi_{\sigma,\infty})|_{W_\R}$, counted
with multiplicity. Each $I_{w_i}\boxtimes\nu_{d_i}$ restricts to
$d_i$ copies of $I_{w_i}$. Hence
\[
 \kappa=\sum_i d_i,\qquad 2m+1=(2z+1)+2\kappa,\qquad \kappa=m-z.
\]
For $m=0$ we have $\psi_\sigma=1[1]$, so \eqref{eq:sp-real-parameter}
holds with $\eta=1$ and $z=\kappa=0$.

Let $D$ be the set of pairs in \eqref{eq:sp-anchor-difference} at $t^0$.
As in \S\ref{sec:GL-inputs}, form the subset of $\R$
\[
 \{t_1^0,\ldots,t_a^0\}\ \cup\
                 \bigcup_{(i,j)\in D}[t_j^0,t_i^0].
\]
In particular, two consecutive character exponents $t,t-1$ are
joined by $[t-1,t]$.

\begin{lemma}\label{lem:sp-general-tail-anchor}
If $t_i^0=1/2$ as in \eqref{eq:sp-anchor-birth} or
$t_i^0=(d+1)/2$ as in \eqref{eq:sp-anchor-existing}, then the
exponent $t_i^0$ belongs to the interval
\[
 I=\left[0,\max\left\{z+1,\frac{\kappa+1}{2}\right\}\right].
\]
Adjoin $I$ to the above subset of $\R$. Let $K_0$ be the component containing
$0$ and $K_1,\ldots,K_s$ the other components in decreasing order.
Then
\[
 B_b=\{i:t_i^0\in K_b\}\qquad(0\le b\le s)
\]
satisfy the hypotheses of Theorem~\ref{thm:sp-nongeneric-anchored-separation}.
\end{lemma}

\begin{proof}
For $\rho[d]\subset\psi_\sigma$ let $\phi_{\rho_\infty}$ be the real Langlands
parameter of $\rho_\infty$. By \cite[\S3.21]{CR},
$\phi_{\rho_\infty}\boxtimes\nu_d$ is a direct summand of
$\operatorname{Std}\circ\psi_{\sigma,\infty}$. Comparing with
\eqref{eq:sp-real-parameter}, proved above for $\sigma_\infty$
of regular integral infinitesimal character, we obtain
\[
 \begin{aligned}
 \phi_{\rho_\infty}\text{ has a one-dimensional constituent}
   &\ \Longrightarrow\ d=2z+1
      &&\ \Longrightarrow\ (d+1)/2=z+1,\\
 \phi_{\rho_\infty}\text{ has a two-dimensional constituent}
   &\ \Longrightarrow\ d=d_i\le\kappa\ \text{for some }i
      &&\ \Longrightarrow\ (d+1)/2\le(\kappa+1)/2 .
 \end{aligned}
\]
Thus $(d+1)/2$ and $1/2$ belong to $I$. Each pair in $D$ lies in
one component since the whole interval $[t_j^0,t_i^0]$ was included.
The components are intervals and $t_1^0\ge\cdots\ge t_a^0>0$.
Hence the parts are consecutive and $B_0$ is terminal.
\end{proof}

\section{Residue quotients and kernels of coefficient maps}\label{sec:coefficient-kernels}

\subsection{The coefficient map and the centre}

Use the notation of \eqref{eq:sp-tau} for a proper standard parabolic
$P$ of $G_n$. Let $\mathfrak c$ be represented by $(M_P,\tau(t^0))$.
As in \S\ref{sec:GL-inputs}, let $V_P$ be the space of
$K_\infty$-finite, $K_f$-fixed flat sections of
\[
 I_P(t)=\Ind_{P(\A)}^{G_n(\A)}\tau(t)
\]
in the compact realization. Put $z=t-t^0$ and use $R_z$ and $\D_z$
as in \S\ref{subsec:duality-cuspidal-support}. For an ideal $J$ of
$R_z$ write
\[
 \operatorname{Ann}_{\D_z}(J)=\{\delta\in\D_z:J\delta=0\}.
\]
Choose a nonzero holomorphic germ $p(t)$ clearing the poles of $E_P(t)$
at $t^0$ and put $H(z)=p(t)E_P(t)$. As in
\cite[Definition~2.3 and (4.22)]{DengGL}, put
\[
 \mathcal T=V_P\otimes\D_z,\qquad
 \delta_\alpha(g)=[z^\alpha]g,\qquad
 \Xi_H(f\otimes\delta_\alpha)=[z^\alpha]\bigl(H(z)f\bigr).
\]
With the differentiated action on $\mathcal T$ and
$\mathcal K=\ker\Xi_H$, we have the exact sequence
\begin{equation}\label{eq:sp-coefficient-kernel-sequence}
 0\longrightarrow\mathcal K\longrightarrow\mathcal T
 \xrightarrow{\ \Xi_H\ }\mathcal A_{\mathfrak c}^{K_f}\longrightarrow0 .
\end{equation}
By Lemma~\ref{lem:sp-coefficient-independence}, the image is
independent of $p$ and of the representative of $\mathfrak c$.
The kernel $\mathcal K$ may depend on $p$.

For a holomorphic family $T(z)=\sum_\gamma T_\gamma z^\gamma:V\to V'$
in the compact realizations, use the notation of
\cite[\S4, before (4.21)]{DengGL},
\[
 T_{\D}:V\otimes\D_z\longrightarrow V'\otimes\D_z,\qquad
 T_{\D}(f\otimes\delta_\alpha)
 =\sum_{\gamma\le\alpha}T_\gamma f\otimes\delta_{\alpha-\gamma}.
\]
For each standard parabolic $Q'$ and each minimal representative
$w\in W_{M_{Q'}}\backslash W(C_n)/W_{M_P}$ with $wM_Pw^{-1}=M_{Q'}$, put
\[
 T_{Q',w}(z)=p(t)M(w,t).
\]
These are the operators in $C_{G_n,Q'}^{\mathrm{cusp}}H(z)$, as in
the proof of Proposition~\ref{prop:sp-nongeneric-candidate-walls}.

\begin{lemma}\label{lem:sp-critical-projected-ideal}
Suppose $\Lambda(t^0)$ is regular. Then the $T_{Q',w}$ are holomorphic
at $z=0$ and
\[
 \mathcal K=\bigcap_{Q',w}\ker (T_{Q',w})_{\D}.
\]
\end{lemma}

\begin{proof}
We follow \cite[proof of Proposition~4.11]{DengGL}. By
\cite[(6.18)]{BL} and cuspidality, for every standard $Q'$ we have
\[
 \delta_{Q'}^{-1/2}C_{G_n,Q'}^{\mathrm{cusp}}(H(z)f)
 =\sum_w I_w(t,f)\qquad(f\in V_P),
\]
where the sum is empty if no $w$ satisfies $wM_Pw^{-1}=M_{Q'}$.
By the bounds in \cite[\S8.6, Corollary]{BL}, the left-hand side
is holomorphic and we may take Taylor coefficients under the cuspidal projection.

Since $\Lambda(t^0)$ is regular, the $W_{M_{Q'}}$-orbits of
$w\Lambda(t^0)$ are distinct. As in the proof of
Proposition~\ref{prop:sp-common-constant-term}\textup{(iii)}, choose
$Z\in Z(U(\mathfrak m_{Q'}))$ such that the eigenvalues
$z_w(t)=\chi_w(t)(Z)$ are distinct at $t^0$. Applying
$\prod_{u\ne w}\frac{Z-z_u(t)}{z_w(t)-z_u(t)}$ to the sum shows that
each $I_w(t,f)$ is holomorphic at $t^0$.

For $\eta=\sum_{|\alpha|\le N}f_\alpha\otimes\delta_\alpha$ we obtain
\[
 \delta_{Q'}^{-1/2}C_{G_n,Q'}^{\mathrm{cusp}}\Xi_H(\eta)
 =\sum_w\Phi_{Q',w},\qquad
 \Phi_{Q',w}=\sum_\alpha[z^\alpha]I_w(t,f_\alpha).
\]
The identity $ZI_w(t,f)=z_w(t)I_w(t,f)$ gives
\[
 (Z-z_w(t^0))^{N+1}\Phi_{Q',w}
 =\sum_\alpha[z^\alpha]\bigl((z_w(t)-z_w(t^0))^{N+1}I_w(t,f_\alpha)\bigr)=0
\]
since $z_w(t)-z_w(t^0)$ vanishes at $t^0$ and $|\alpha|\le N$.
The generalized eigenspaces for distinct eigenvalues are in direct sum.
Hence $\sum_w\Phi_{Q',w}=0$ if and only if every $\Phi_{Q',w}=0$.

Fix $w$ and write $M_{Q'}=\prod_{b=1}^a\GL_{n_b}\times\Sp_{2m}$.
As in \eqref{eq:sp-identity-term}, for $Y\in\R^a$ put
\[
 a(Y)=\bigl((e^{Y_b/n_b}I_{n_b})_{b=1}^a,1\bigr),\qquad
 \log|{\det}(e^{Y_b/n_b}I_{n_b})|_\A=Y_b,
\]
with trivial components at the finite places. Let $\bar w$ act on
the block exponents as in the proof of
Proposition~\ref{prop:sp-nongeneric-candidate-walls} and let $\omega_w$
be the central character of $w\tau(0)$. For $m'\in M_{Q'}(\A)^1$
and $k\in K_\infty K_f$ we have
\[
 I_w(t,f)(a(Y)m'k)=\omega_w(a(Y))e^{\langle\bar w t,Y\rangle}
 [(T_{Q',w}(z)f)(k)](m').
\]
Taking $Y=0$ proves the holomorphy of $T_{Q',w}$ in the compact realization. Consider
\[
 (T_{Q',w})_{\D}\eta=\sum_\beta F_\beta\otimes\delta_\beta,\qquad
 F_\beta=\sum_{\alpha\ge\beta}[z^{\alpha-\beta}]
             \bigl(T_{Q',w}(z)f_\alpha\bigr).
\]
For $X=\bar w^{-1}Y$ we have $\langle\bar w z,Y\rangle=\langle z,X\rangle$.
Thus $[z^\beta]e^{\langle z,X\rangle}=X^\beta/\beta!$ gives
\[
\begin{aligned}
 \frac{\Phi_{Q',w}(a(Y)m'k)}{\omega_w(a(Y))e^{\langle\bar w t^0,Y\rangle}}
 &=\sum_\alpha[z^\alpha]\!
 \left(e^{\langle z,X\rangle}[(T_{Q',w}(z)f_\alpha)(k)](m')\right)\\
 &=\sum_\beta\frac{X^\beta}{\beta!}[F_\beta(k)](m').
\end{aligned}
\]
As $X$ runs over $\R^a$, comparison of coefficients gives
\[
 \Phi_{Q',w}=0
 \iff F_\beta=0\ \text{for all }\beta
 \iff (T_{Q',w})_{\D}\eta=0.
\]
Here $F_\beta(k)$ is determined by its restriction to $M_{Q'}(\A)^1$
and its central character $\omega_w$.

Finally, by \cite[Proposition~6.2]{BL} the cuspidal constant terms
determine $\Xi_H(\eta)$. Hence
\[
\begin{aligned}
 \Xi_H(\eta)=0
 &\iff C_{G_n,Q'}^{\mathrm{cusp}}\Xi_H(\eta)=0
                 &&\text{for every standard }Q'\\
 &\iff \Phi_{Q',w}=0 &&\text{for every }Q',w\\
 &\iff (T_{Q',w})_{\D}\eta=0 &&\text{for every }Q',w.
\end{aligned}
\]
This proves $\mathcal K=\ker\Xi_H=\bigcap_{Q',w}\ker(T_{Q',w})_{\D}$.
\end{proof}

\begin{lemma}\label{lem:sp-central-homotopy-coefficients}
Let $(\mathfrak g,K)$ be a Harish--Chandra pair with $\mathfrak g$
complex and $K$ compact. Put $\mathfrak k=\Lie(K)_\C$.
Let $W$ be a $(\mathfrak g,K)$-module and $F$ an
irreducible finite-dimensional representation of $(\mathfrak g,K)$.
For $Z\in Z(U(\mathfrak g))^K$ let $\chi_{F^\vee}(Z)$ be the scalar
by which $Z$ acts on $F^\vee$. On
$C^\bullet=C^\bullet(\mathfrak g,K;W\otimes F)$ there is a homotopy
$h_Z$ natural in $W$ such that
\[
 dh_Z+h_Zd=c_Z\otimes\operatorname{id}_F,\qquad
 c_Z=Z|_W-\chi_{F^\vee}(Z)\operatorname{id}_W.
\]
Thus $h_Z$ preserves submodules and commutes with central endomorphisms.
\end{lemma}

\begin{proof}
For $\mathfrak p=\mathfrak g/\mathfrak k$ put
\[
 P_j=U(\mathfrak g)\otimes_{U(\mathfrak k)}\textstyle\bigwedge^j\mathfrak p,
 \qquad P_j^F=P_j\otimes F^\vee .
\]
Augment $P_\bullet$ by $P_0\to\C$, $u\otimes1\mapsto\varepsilon(u)$,
where $\varepsilon$ is the augmentation of $U(\mathfrak g)$. Give
$\C$ the filtration concentrated in degree zero.
Let $U_{\le d}$ be the span of products of at most $d$ elements of
$\mathfrak g$, with $U_{\le d}=0$ for $d<0$. Put
\[
 \operatorname{Fil}_r P_j
 =\operatorname{im}\left(U_{\le r-j}\otimes_\C
   \textstyle\bigwedge^j\mathfrak p\longrightarrow P_j\right).
\]
Order a basis of $\mathfrak g$ by taking lifts of a basis of
$\mathfrak p$ before a basis of $\mathfrak k$. By the PBW theorem,
the ordered monomials in the lifts form a basis of $U(\mathfrak g)$
as a right $U(\mathfrak k)$-module. Hence
\[
 \operatorname{gr}_r P_j
 \simeq S^{r-j}(\mathfrak p)\otimes_\C\textstyle\bigwedge^j\mathfrak p
 \qquad(r\ge j).
\]
For $X_i\in\mathfrak g$ write $x_i=X_i\bmod\mathfrak k$ and
$\xi=x_1\wedge\cdots\wedge x_j$. Let $\xi_{\widehat i}$ denote
the wedge with $x_i$ omitted. For $u\in U_{\le r-j}$ the relative
Chevalley--Eilenberg differential satisfies
\[
 \partial_j(u\otimes\xi)
 \equiv\sum_{i=1}^j(-1)^{i-1}uX_i\otimes\xi_{\widehat i}
 \pmod{\operatorname{Fil}_{r-1}P_{j-1}},
\]
since the bracket terms leave $u$ unchanged and $(r-1)-(j-1)=r-j$.
Thus for $f\in S^{r-j}(\mathfrak p)$,
\[
 \operatorname{gr}_r\partial_j(f\otimes\xi)
 =\sum_{i=1}^j(-1)^{i-1}fx_i\otimes\xi_{\widehat i}.
\]
For a basis $y_1,\ldots,y_d$ of $\mathfrak p$, this is the differential
in total degree $r$ of the Koszul complex of $y_1,\ldots,y_d$ over
$S(\mathfrak p)$. In fact, this complex is the tensor product over $\C$ of
\[
 0\longrightarrow\C[y_i]\xrightarrow{\ \cdot y_i\ }\C[y_i]
 \longrightarrow0\qquad(1\le i\le d).
\]
The generator of the source has total degree one and that of the
target degree zero. Each complex has homology $\C$ in degree zero
only. By the K\"unneth formula the associated graded complex therefore
resolves $S(\mathfrak p)/(y_1,\ldots,y_d)\simeq\C$.

If $v\in\operatorname{Fil}_rP_j$ is a cycle in the augmented complex,
exactness of $\operatorname{gr}_r P_\bullet$ gives
$b\in\operatorname{Fil}_rP_{j+1}$ with
$v-\partial_{j+1}b\in\operatorname{Fil}_{r-1}P_j$. Repeating this
until $\operatorname{Fil}_{j-1}P_j=0$ shows that $v$ is a boundary.
Tensoring over $\C$ with $F^\vee$
gives the exact complex $P_\bullet^F\to F^\vee$.
Recall that the space of relative $j$-cochains is
\[
 C^j=C^j(\mathfrak g,K;W\otimes F)
 =\operatorname{Hom}_K(\textstyle\bigwedge^j\mathfrak p,W\otimes F)
 \simeq\operatorname{Hom}_{\mathfrak g,K}(P_j^F,W).
\]
Since $K$ is compact, this functor is exact in $W$, so each $P_j^F$
is projective.

Write $D=Z-\chi_{F^\vee}(Z)$ on the resolution and let
$\partial_0:P_0^F\to F^\vee$ be the augmentation. Put $s_{-1}=0$.
We construct $(\mathfrak g,K)$-maps $s_j:P_j^F\to P_{j+1}^F$ satisfying
\[
 \partial_{j+1}s_j=D-s_{j-1}\partial_j\qquad(j\ge0).
\]
In fact, $\operatorname{im}\partial_{j+1}=\ker\partial_j$ by exactness,
so projectivity of $P_j^F$ gives a surjection
\[
 \operatorname{Hom}_{\mathfrak g,K}(P_j^F,P_{j+1}^F)
 \twoheadrightarrow\operatorname{Hom}_{\mathfrak g,K}(P_j^F,\ker\partial_j),
 \qquad s\longmapsto\partial_{j+1}s.
\]
For $j=0$ we have $\partial_0D=D\partial_0=0$ since $D$ acts by zero
on $F^\vee$. Thus we may choose $s_0$ with $\partial_1s_0=D$.
For $j\ge1$, the induction hypothesis and $\partial_{j-1}\partial_j=0$ give
\[
 \partial_j(D-s_{j-1}\partial_j)
 =D\partial_j-(D-s_{j-2}\partial_{j-1})\partial_j=0.
\]
Hence $D-s_{j-1}\partial_j$ takes values in $\ker\partial_j$, and we
choose $s_j$ mapping to it under the above surjection.

For $f\in C^j$ viewed as a map $P_j^F\to W$, put $h_Z(f)=f\circ s_{j-1}$
for $j\ge1$ and $h_Z(f)=0$ for $j=0$. Then
\[
 (dh_Z+h_Zd)f=f\circ(s_{j-1}\partial_j+\partial_{j+1}s_j)=fD=c_Zf.\qedhere
\]
\end{proof}

\begin{lemma}\label{lem:sp-two-central-endpoint}
Suppose $C^{q+1}=0$. For $i=2,4$ put $c_i=c_{Z_i}$ and
$h_i=h_{Z_i}$ for two central elements $Z_i$ as in
Lemma~\ref{lem:sp-central-homotopy-coefficients}. Then
\begin{align*}
 c_2C^q=C^q &\quad\Longrightarrow\quad H^q=0,\\
 c_2C^{q-1}=C^{q-1},\quad c_4D=D,\quad D=\ker(c_2|_{C^q})
 &\quad\Longrightarrow\quad H^{q-1}=0.
\end{align*}
\end{lemma}

\begin{proof}
For $\alpha\in C^q$ we have $d\alpha=0$ since $C^{q+1}=0$.
Thus Lemma~\ref{lem:sp-central-homotopy-coefficients} gives
\[
 c_i\alpha=d(h_i\alpha)+h_i(d\alpha)=d(h_i\alpha).
\]
If $c_2C^q=C^q$, every $q$-cochain is therefore a coboundary.

For the second assertion, let $\eta\in C^{q-1}$ be a cocycle and
choose $\xi\in C^{q-1}$ and $\zeta\in D$ with
\[
 c_2\xi=\eta,\qquad d\xi\in D,\qquad c_4\zeta=d\xi .
\]
Then $d(\xi-h_4\zeta)=0$ and
$\eta=c_2(\xi-h_4\zeta)=dh_2(\xi-h_4\zeta)$.
\end{proof}

\subsection{One elliptic cuspidal factor}\label{sec:sp-one-elliptic-factor}

Let $r,s\ge0$ and $m\ge s+1$ be integers. Put
\[
 a=m+r+2s+2,\qquad b=m+r+1,\qquad
 \lambda=(r+2s,r,0^m).
\]
Let $F=E_\lambda$ be the irreducible algebraic representation of
$G_{m+2}=\Sp_{2m+4}$ of highest weight $\lambda=(r+2s)e_1+re_2$
with respect to the positive roots in \eqref{eq:roots}.
Let $\pi$ correspond to a level-one elliptic cuspidal eigenform of weight
$w(\pi)+1$, where $w(\pi)=a+b=2(m+r+s)+3$.
Thus $\pi_\infty=D_{w(\pi)}$. As in
\cite[proof of Theorem~7.11]{DengGL}, write $t_\pi$ for the exponent of
$\pi$. Put
\[
 \chi_j=|\cdot|_\A^{t_j},\qquad
 \Pi=\pi|{\det}|_\A^{t_\pi},\qquad
 t_j^0=m+1-j\quad(1\le j\le m),\qquad t_\pi^0=s+\tfrac12 .
\]
For $j_0=m-s$, let $P$ be the standard parabolic of $G_{m+2}$ with Levi
$\GL_1^{j_0}\times\GL_2\times\GL_1^{m-j_0}$. In \eqref{eq:sp-tau} take
\[
 \begin{aligned}
 t&=(t_1,\ldots,t_{j_0},t_\pi,t_{j_0+1},\ldots,t_m),\\
 \tau(t)&=\chi_1\boxtimes\cdots\boxtimes\chi_{j_0}\boxtimes\Pi
              \boxtimes\chi_{j_0+1}\boxtimes\cdots\boxtimes\chi_m .
 \end{aligned}
\]
For $s=0$ the product ends with $\Pi$. The exponents at $t^0$
are in decreasing order. Let $\mathfrak c$ be the cuspidal support
represented by $(M_P,\tau(t^0))$. Since
\[
 \{t_\pi^0-w(\pi)/2,t_\pi^0+w(\pi)/2\}=\{-b,a\},
\]
the dominant representative of $\Lambda(t^0)$ is
$(a,b,m,\ldots,1)=\lambda+\rho$, with $\rho=(m+2,\ldots,1)$
as in \eqref{eq:roots}.

Write $\Lambda(v,\pi)$ as in Proposition~\ref{prop:sp-weighted-SK-residual}.
Adapting the notation of \cite[(7.5)]{DengGL}, put
\[
 \begin{gathered}
 r_\pi=\operatorname{ord}_{v=1/2}\Lambda(v,\pi),\qquad
 u_j=t_j-t_{j+1}-1\quad(1\le j<m),\qquad u_m=t_m-1,\\
 g_+=t_{j_0}-t_\pi-\tfrac12,\qquad
 g_-=\begin{cases}
 t_\pi-\tfrac12 & s=0,\\
 t_\pi-t_{j_0+1}-\tfrac12 & s\ge1 .
 \end{cases}
 \end{gathered}
\]
Thus $g_++g_-=u_{j_0}$ and $(u_1,\ldots,u_m,g_-)$ are coordinates
centred at $t^0$. In \eqref{eq:sp-coefficient-kernel-sequence} take
\[
 p(t)=\begin{cases}
 2g_-\prod_{j=1}^m u_j & s=0,\\
 \prod_{j=1}^m u_j & s\ge1 .
 \end{cases}
\]
Here $K_\infty=\U(m+2)$, $K_f=G_{m+2}(\widehat\Z)$ and
$\mathfrak p=\mathfrak p_{G_{m+2}}$.
Denote by $C^q(W)$ and $H^q(W)$ the relative cochains and cohomology
of $(\mathfrak{sp}_{2m+4},\U(m+2))$ with values in $W\otimes F$.
Put $q_{\min}=2m+2$ and recall that $d^C_{m+2}=(m+2)(m+3)$
by \eqref{eq:Levi-dimensions}.

Choose an orthonormal basis $b_1,\ldots,b_{m+2}$ of $\C^{m+2}$
in which the rotations in the $\O(2)$-factor of $K_{P,\infty}$ are
\[
 k_\theta=\operatorname{diag}(e^{i\theta},I_m,e^{-i\theta})
          =\exp(i\theta H_0),\qquad H_0=\operatorname{diag}(1,0^m,-1).
\]
Embed $\U(m)$ in $\U(m+2)$ by $h\mapsto\operatorname{diag}(1,h,1)$.
The $\O(1)^m$-factor of $K_{P,\infty}$ acts by independent signs
on $b_2,\ldots,b_{m+1}$.
Write $U_\mu$ for the irreducible representation of $K_\infty=\U(m+2)$
of highest weight $\mu$.

\begin{lemma}\label{lem:sp-elliptic-source}
We have
\[
 C^q(\mathcal T)=0\quad(q\notin[q_{\min},d^C_{m+2}-q_{\min}]),\qquad
 H^q(\mathcal T)=0\quad(d^C_{m+2}-q<3m+3).
\]
For $q=d^C_{m+2}-q_{\min}$ the common $\U(m+2)$-types of
$\bigwedge^q\mathfrak p\otimes F^\vee$ and $V_P$ are precisely
$U_{\mu_j}$ with
\begin{equation}\label{eq:sp-weighted-higher-critical-types}
 \mu_j=(a-j,0^m,-b-1-j),\qquad 0\le j\le2s.
\end{equation}
Each $U_{\mu_j}$ occurs with multiplicity one in both spaces.
For a highest weight vector $v$ of $U_{\mu_j}$,
\[
 \operatorname{diag}(1,h,1)v=v\qquad(h\in\U(m)).
\]
\end{lemma}

\begin{proof}
For an $\O(2)$-module $U$, define
\[
 U[\ell]=\{u\in U:k_\theta u=e^{i\ell\theta}u\ \text{for all }\theta\}.
\]
By assumption, $H_0b_i=h_ib_i$, where $(h_1,\ldots,h_{m+2})=(1,0^m,-1)$.
Let $(b_i^\vee)_i$ be the dual basis. In
$\mathfrak p=\operatorname{Sym}^2\C^{m+2}\oplus
\operatorname{Sym}^2((\C^{m+2})^\vee)$ we have
\[
 H_0(b_ib_j)=(h_i+h_j)b_ib_j,\qquad
 H_0(b_i^\vee b_j^\vee)=-(h_i+h_j)b_i^\vee b_j^\vee .
\]
Direct computation gives 
\[
 \renewcommand{\arraystretch}{1.2}
 \begin{array}{c|c|c}
 &\text{basis}&\text{dimension}\\ \hline
 \mathfrak p[2]&b_1^2,\ (b_{m+2}^\vee)^2&2\\
 \mathfrak p[1]&b_1b_i,\ b_i^\vee b_{m+2}^\vee\quad(2\le i\le m+1)&2m
 \end{array}
\]
Thus
\[
 \sum_{\ell>0}\ell\dim\mathfrak p[\ell]=2\cdot2+2m,\qquad
 \dim\mathfrak p[0]=d^C_{m+2}-2q_{\min} .
\]
Let $\xi$ be the wedge of the $q_{\min}=2+2m$ vectors in the table. Then
\[
 (\textstyle\bigwedge^q\mathfrak p)[\ell]=
 \begin{cases}
 0 & \ell>2m+4,\\
 \xi\wedge\bigwedge^{q-q_{\min}}(\mathfrak p[0]) & \ell=2m+4,
 \end{cases}
 \qquad (\textstyle\bigwedge^i=0\text{ for }i<0).
\]

Consider $H'=\operatorname{diag}(1,1,0^m)$, which is in the same
$W(C_{m+2})$-orbit as $H_0$. Since $H'$ is dominant and $F^\vee\simeq F$,
\[
 \max\{\ell\in\Z:F^\vee[\ell]\ne0\}=\lambda(H')=(r+2s)+r=2r+2s .
\]
The lowest positive $\SO(2)$-weight of the discrete series representation $D_{w(\pi)}$ is
\[
 L=w(\pi)+1=(2m+4)+(2r+2s).
\]
Hence for $E^q=\bigwedge^q\mathfrak p\otimes F^\vee$,
\[
 E^q[\ell]=0\quad(\ell>L),\qquad
 E^q[L]=(\xi\wedge\textstyle\bigwedge^{q-q_{\min}}(\mathfrak p[0]))\otimes F^\vee[2r+2s].
\]

In the standard real basis of the $\GL_2(\R)$-block in $P$, take the reflection
$\gamma=\operatorname{diag}(1,-1)\in\O(2)\subset K_{P,\infty}$.
Since $\gamma^2=1$,
\[
 k_\theta\gamma u=\gamma k_{-\theta}u=e^{-i\ell\theta}\gamma u
 \quad(u\in U[\ell])
 \quad\Longrightarrow\quad \gamma U[\ell]=U[-\ell].
\]
For $D_{w(\pi)}$ we have
\[
 D_{w(\pi)}[\ell]=0\quad(|\ell|<L),\qquad \dim D_{w(\pi)}[L]=1 .
\]
For a finite-dimensional $K_\infty$-module $U$ with $U[\ell]=0$
for $\ell>L$, Frobenius reciprocity gives
\[
 \dim\operatorname{Hom}_{K_\infty}(U,V_P)
 =\dim\operatorname{Hom}_{\O(2)\times\O(1)^m}(U,D_{w(\pi)}\boxtimes\mathbf1)
 =\dim U[L]^{\O(1)^m}.
\]
Taking $U=E^q$, we obtain
\[
 0\ne C^q(\mathcal T)\simeq\operatorname{Hom}_{K_\infty}(E^q,V_P)\otimes\D_z
 \ \Longrightarrow\ E^q[L]\ne0
 \ \Longrightarrow\ 0\le q-q_{\min}\le d^C_{m+2}-2q_{\min} .
\]

The two summands of $\mathfrak p$ are dual as $K_\infty=\U(m+2)$-modules.
Thus
$\mathfrak p^\vee\simeq\mathfrak p$ and
$\bigwedge^{d^C_{m+2}}\mathfrak p\simeq\mathbf1$.
Exterior duality gives the $K_\infty$-equivariant isomorphisms
\[
 E^{d^C_{m+2}-q_{\min}}
 \simeq(\textstyle\bigwedge^{q_{\min}}\mathfrak p)^\vee
       \otimes\textstyle\bigwedge^{d^C_{m+2}}\mathfrak p\otimes F^\vee
 \simeq E^{q_{\min}} .
\]
For $E^{q_{\min}}[L]=\C\xi\otimes F^\vee[2r+2s]$, the table gives
\[
 \mathfrak p[1]\simeq\C^m\oplus(\C^m)^\vee,\qquad
 h\xi=\det(h)\det(h^{-1})\xi=\xi\quad(h\in\U(m)).
\]
Let $v_\lambda$ be a highest weight vector of $F^\vee\simeq F$.
By the PBW theorem,
\[
 \ker(H'-\lambda(H')\mid F^\vee)=U(\mathfrak{gl}_2\oplus\mathfrak{sp}_{2m})v_\lambda \simeq(\operatorname{Sym}^{2s}\C^2\otimes{\det}^r)\boxtimes\mathbf1 .
\]
Conjugating $H'$ to $H_0$ by $(e_1,e_2)\mapsto(e_1,-e_{m+2})$ gives
\[
 F^\vee[2r+2s]=\bigoplus_{j=0}^{2s}\C f_j,\qquad
 \operatorname{wt}(f_j)=(r+2s-j)e_1-(r+j)e_{m+2}.
\]
Put $v_j=\xi\otimes f_j$. Then
\[
 \begin{aligned}
 E^{q_{\min}}[L]&=\bigoplus_{j=0}^{2s}\C v_j,\qquad
 h v_j=\xi\otimes h f_j=v_j\quad(h\in\U(m)),\\
 \operatorname{wt}(v_j)&=(m+2)(e_1-e_{m+2})+\operatorname{wt}(f_j)
   =(a-j,0^m,-b-1-j)=\mu_j .
 \end{aligned}
\]
For $1\le i<k\le m+2$, let $E_{ik}\in\mathfrak k_\C=\mathfrak{gl}_{m+2}(\C)$
be the matrix unit defined by
\[
 E_{ik}b_k=b_i,\qquad E_{ik}b_t=0\quad(t\ne k).
\]
Since $[H_0,E_{ik}]=(h_i-h_k)E_{ik}$ and $\U(m)$ fixes $v_j$,
\[
 E_{ik}v_j\in
 \begin{cases}
 \mathfrak{gl}_m v_j=\{0\} & (2\le i<k\le m+1),\\
 E^{q_{\min}}[L+h_i-h_k]=\{0\} & (i=1\ \text{or}\ k=m+2).
 \end{cases}
\]
Thus $v_j$ generates a copy of $U_{\mu_j}$ with highest weight line $\C v_j$.
In this copy,
\[
 k_\theta v_j=e^{i((a-j)-(-b-1-j))\theta}v_j=e^{iL\theta}v_j,\qquad
 U_{\mu_j}[L]=\C v_j=U_{\mu_j}[L]^{\O(1)^m}.
\]
By Frobenius reciprocity,
\[
 \begin{aligned}
 \dim\operatorname{Hom}_{K_\infty}(U_{\mu_j},E^{q_{\min}})
 &=\dim\operatorname{Hom}_{K_\infty}(U_{\mu_j},V_P)=1,\\
 \dim\operatorname{Hom}_{K_\infty}(E^{q_{\min}},V_P)&=\dim E^{q_{\min}}[L]=2s+1 .
 \end{aligned}
\]

For $j_0<i\le m$, Lemma~\ref{lem:sp-gap-interchange} gives
\[
 |t_i^0-t_\pi^0|\le m+s+\tfrac12<w(\pi)/2
 \quad\Longrightarrow\quad
 \Pi\times\chi_i\xrightarrow[\sim]{N(t_i,t_\pi)}\chi_i\times\Pi .
\]
Let $P'$ be the resulting parabolic with Levi $\GL_1^m\times\GL_2$.
For each contributing $v\in W^{P'}$ in \eqref{eq:Kostant},
Lemma~\ref{lem:sp-derivative-matching} and \eqref{eq:sp-levi-matching} give
\[
 v^{-1}(\lambda+\rho)
 =(-t_1^0,\ldots,-t_m^0;\,-t_\pi^0+w(\pi)/2,-t_\pi^0-w(\pi)/2)
 =(-m,\ldots,-1;\ b,-a).
\]
With $x=v^{-1}(\lambda+\rho)$, \eqref{eq:length} gives
\[
 \ell_W(v)=
 \underbrace{\binom{m+1}{2}}_{x_i<x_j}
 +\underbrace{\left(\binom{m+1}{2}+1\right)}_{x_i+x_j<0}
 +\underbrace{(m+1)}_{x_i<0}=(m+1)^2+1 .
\]
By \eqref{eq:HS}, \eqref{eq:GL-cusp} and Lemma~\ref{lem:jets} in the
$m+1$ split variables,
\[
 H^q(\mathcal T)\ne0\ \Longrightarrow\
 q\le\ell_W(v)+\underbrace{1}_{\mathfrak{sl}_2}
              +\underbrace{0}_{\text{split centre}}
 \ \Longrightarrow\ d^C_{m+2}-q\ge3m+3 .\qedhere
\]
\end{proof}

The long exact sequence of \eqref{eq:sp-coefficient-kernel-sequence} gives
\begin{equation}\label{eq:sp-elliptic-transfer}
 H^q(\mathcal A_{\mathfrak c}^{K_f})\simeq H^{q+1}(\mathcal K)
 \qquad(d^C_{m+2}-q<3m+3).
\end{equation}
For $m\ge2$ this applies whenever $q\ge d^C_{m+2}-q_{\min}-2=(m+1)(m+2)$,
since $q_{\min}+2=2m+4<3m+3$.
For $j=2,4$, let $Z_j\in\mathfrak Z_{G_{m+2}}$ be the element corresponding
to $\sum_{i=1}^{m+2}x_i^j$ under the Harish--Chandra isomorphism
\eqref{eqn: H-C-chi}. On $\mathcal T$ and $\mathcal K$,
$c_j=Z_j-\chi_{F^\vee}(Z_j)$ acts by multiplication by
\[
 c_j(z)=\sum_{i=1}^{m+2}\bigl(\Lambda_i(t)^j-\Lambda_i(t^0)^j\bigr).
\]
In particular,
\[
 c_2(z)=\sum_{i=1}^m\bigl(t_i^2-(t_i^0)^2\bigr)
           +2\bigl(t_\pi^2-(t_\pi^0)^2\bigr).
\]

\subsection{The half-shift}

Let $s=0$, so $j_0=m$, $a=m+r+2$ and $F=E_{(r,r,0^m)}$. Write
\[
 u=u_m=t_m-1,\qquad x=g_-=t_\pi-\tfrac12,\qquad y=g_+=u-x.
\]
In \eqref{eq:sp-weighted-higher-critical-types} only $\mu_0=(a,0^m,-a)$ occurs.

For $k\in\Z_{\ge0}$, let $\mathfrak j_k$ be the ideal of
$R_z=\C\{u_1,\ldots,u_{m-1},u,x\}$ generated by $ux$ and $x^k$. Then
\[
 \mathfrak j_k=(ux,x^k),\qquad
 \operatorname{Ann}_{\D_z}(\mathfrak j_k)
 =\{\eta\in\D_z:ux\eta=0,\ x^k\eta=0\}.
\]
In particular, $\mathfrak j_0=R_z$ and $\operatorname{Ann}_{\D_z}(\mathfrak j_0)=0$.

\begin{lemma}\label{lem:sp-halfshift-types}
For $q=d^C_{m+2}-q_{\min}$ or $q=d^C_{m+2}-q_{\min}-1$, the common $K_\infty$-types
of $\bigwedge^q\mathfrak p\otimes F^\vee$ and $V_P$ are the $U_\mu$
with highest weights listed below.
\[
\renewcommand{\arraystretch}{1.2}
\begin{array}{c|c|c}
 q&\text{highest weight }\mu&\text{multiplicity in }V_P\\ \hline
 d^C_{m+2}-q_{\min}&\mu_0&1\\
 d^C_{m+2}-q_{\min}-1&\mu_\pm:=(a\pm1,0^m,-a\pm1)&1\\
 d^C_{m+2}-q_{\min}-1&\nu_+:=(a,2,0^{m-1},-a)&m\\
 d^C_{m+2}-q_{\min}-1&\nu_-:=(a,0^{m-1},-2,-a)&m
\end{array}
\]
Each $U_\mu$ occurs with multiplicity one in $\bigwedge^q\mathfrak p\otimes F^\vee$.
For $\mu\in\{\mu_0,\mu_+,\mu_-\}$, the highest weight line of $U_\mu$
is fixed by $\U(m)$.
\end{lemma}

\begin{proof}
Use the notation of the proof of Lemma~\ref{lem:sp-elliptic-source}.
For $s=0$ we have $L=2a$ and
\[
 E^{d^C_{m+2}-q_{\min}}[L]\simeq\C v_0,\qquad
 v_0=\xi\otimes f_0,\qquad \operatorname{wt}(v_0)=a(e_1-e_{m+2}).
\]
For $q=d^C_{m+2}-q_{\min}-1$, exterior duality gives
\[
 E^q[L]\simeq E^{q_{\min}+1}[L]
 =(\xi\wedge\mathfrak p[0])\otimes\C f_0.
\]
Put $W=\langle b_2,\ldots,b_{m+1}\rangle$. Then
\[
 \mathfrak p[0]=\C b_1b_{m+2}\oplus\C b_1^\vee b_{m+2}^\vee
   \oplus\operatorname{Sym}^2W\oplus\operatorname{Sym}^2(W^\vee).
\]
For $i<k$ with $i=1$ or $k=m+2$,
\[
 E_{ik}E^{q_{\min}+1}[L]\subseteq E^{q_{\min}+1}[L+h_i-h_k]=0 .
\]
For the four summands of $\mathfrak p[0]$ we obtain
\[
 \renewcommand{\arraystretch}{1.2}
 \begin{array}{c|c|c}
 \U(m)\text{-highest weight vector }Y&
 \operatorname{wt}((\xi\wedge Y)\otimes f_0)&
 \text{basis of the }\O(1)^m\text{-invariants}\\ \hline
 b_1b_{m+2}&\mu_0+e_1+e_{m+2}=\mu_+&b_1b_{m+2}\\
 b_1^\vee b_{m+2}^\vee&\mu_0-e_1-e_{m+2}=\mu_-&b_1^\vee b_{m+2}^\vee\\
 b_2^2&\mu_0+2e_2=\nu_+&b_i^2\quad(2\le i\le m+1)\\
 (b_{m+1}^\vee)^2&\mu_0-2e_{m+1}=\nu_-&(b_i^\vee)^2\quad(2\le i\le m+1)
 \end{array}
\]
Since $\U(m)$ fixes $\xi$ and $f_0$, it fixes the highest weight
lines for $\mu_0,\mu_+,\mu_-$.
Each $U_\mu$ occurs with multiplicity one in $E^q$. By Frobenius reciprocity,
\[
 \dim\operatorname{Hom}_{K_\infty}(U_\mu,V_P)=\dim U_\mu[L]^{\O(1)^m}.\qedhere
\]
\end{proof}

Write $\Lambda(v)$ for the completed Riemann zeta function.
Recall that $r_\pi=\operatorname{ord}_{v=1/2}\Lambda(v,\pi)$, where
$\Lambda(v,\pi)$ is the completed $L$-function of $\pi$.
For meromorphic germs $f,g$ at $t^0$, write $f\sim g$ if
$f=hg$ for some $h\in R_z$ with $h(0)\ne0$.

As in the proof of Proposition~\ref{prop:sp-nongeneric-candidate-walls},
consider $\bar w=s_{k_d}\cdots s_{k_1}\in W(C_{m+1})$ in reduced expression.
Let $\alpha_k$ be the simple root corresponding to $s_k$. For $1\le j\le d$ put
\[
 \beta_j=s_{k_1}\cdots s_{k_{j-1}}\alpha_{k_j},\qquad
 \beta_j(t)=\alpha_{k_j}(s_{k_{j-1}}\cdots s_{k_1}t).
\]
Let $M_j(t)$ and $N_j(t)$ be the standard and normalized intertwining
operators for $s_{k_j}$ at $s_{k_{j-1}}\cdots s_{k_1}t$, respectively.
With $r_{\beta_j}(t)$ the global normalizing factor, we have
\[
 M(w,t)=M_d(t)\circ\cdots\circ M_1(t),\qquad
 M_j(t)=r_{\beta_j}(t)N_j(t).
\]
For each $K_\infty$-type $U_\mu$, let $(a_{ij}(z))$ be the
matrix of $T_{Q',w}(z)=p(t)M(w,t)$ in fixed bases of the $U_\mu$-isotypic
components of the source and target in the compact realizations.
In the target coordinates $t'_1,\ldots,t'_{m+1}$ write
\[
 \bar w(t_\pi)=\varepsilon_\pi t'_k,\qquad
 \bar w(t_m)=\varepsilon_m t'_\ell,\qquad
 \varepsilon_\pi,\varepsilon_m\in\{\pm1\},\quad k\ne\ell .
\]

\begin{lemma}\label{lem:sp-halfshift-divisibility}
On $V_P$, the operators $p(t)M(w,t)$ and $p(t)E_P(t)$ are holomorphic at $t^0$.
For every $i,j$ we have
\[
 a_{ij}(z)\in\mathfrak j_{r_\pi},\qquad
 \varepsilon_\pi=+\ \Longrightarrow\
 a_{ij}(z)\in\mathfrak j_{r_\pi+1}.
\]
\end{lemma}

\begin{proof}
Since each positive root sent to a negative root by $\bar w$ occurs
with multiplicity one among the $\beta_j$,
\[
 M(w,t)=
 \left(\prod_{\substack{\beta\in\Phi^+(C_{m+1})\\
                        \bar w\beta\in-\Phi^+(C_{m+1})}}r_\beta(t)\right)N(w,t),
 \qquad N(w,t)=N_d(t)\circ\cdots\circ N_1(t).
\]
Only the following factors can have a zero or a pole at $t^0=(m,\ldots,1,\tfrac12)$.
\[
 \renewcommand{\arraystretch}{1.35}
 \begin{array}{c|c}
 \beta(t)&\text{scalar factor }r_\beta(t)\\ \hline
 t_i-t_{i+1}\ (i<m)&
 \Lambda(t_i-t_{i+1})/\Lambda(1+t_i-t_{i+1})\sim u_i^{-1}\\
 2t_m&\Lambda(t_m)/\Lambda(1+t_m)\sim u^{-1}\\
 2t_\pi&
 \dfrac{\Lambda(t_\pi,\pi)}{\Lambda(1+t_\pi,\pi)}
 \dfrac{\Lambda(2t_\pi)}{\Lambda(1+2t_\pi)}\sim x^{r_\pi-1}\\[5pt]
 t_m-t_\pi&
 \dfrac{\Lambda(t_m-t_\pi,\pi)}{\Lambda(1+t_m-t_\pi,\pi)}\sim y^{r_\pi}
 \end{array}
\]
All other mixed arguments are at least $3/2$ at $t^0$.
The normalized operators are holomorphic at infinity
\cite[Proposition~1.1]{Grbac2009} and preserve the spherical vectors at
finite places. Thus $p(t)=2x\prod_{i=1}^m u_i$ clears the poles of
$M(w,t)$ and hence of $E_P(t)$ by \cite[\S8.6]{BL}.

For $h<m$, the factor $u_h$ in $p(t)$ cancels the factor $u_h^{-1}$
if it occurs. Since the normalized operators are holomorphic,
\[
 a_{ij}(z)\in ux
 \prod_{\substack{\beta\in\{2t_m,\,2t_\pi,\,t_m-t_\pi\}\\
                  \bar w\beta\in-\Phi^+(C_{m+1})}}r_\beta(t)\,R_z .
\]
Thus $u^{-1}$ occurs precisely when $\varepsilon_m=-$, and
$x^{r_\pi-1}$ precisely when $\varepsilon_\pi=-$. Since $y^{r_\pi}\in R_z$,
\[
 \renewcommand{\arraystretch}{1.2}
 \begin{array}{c|c|c}
 (\varepsilon_\pi,\varepsilon_m)&\text{root images}&\text{divisibility in }R_z\\ \hline
 (-,\pm)&\bar w(2t_\pi)=-2t'_k
    &a_{ij}(z)\in x\cdot x^{r_\pi-1}R_z=x^{r_\pi}R_z\\
 (+,+)&\bar w(2t_\pi)=2t'_k,\ \bar w(2t_m)=2t'_\ell
    &a_{ij}(z)\in uxR_z\\
 (+,-)&\bar w(t_m-t_\pi)=-t'_\ell-t'_k<0
    &a_{ij}(z)\in ux\cdot u^{-1}y^{r_\pi}R_z=xy^{r_\pi}R_z
 \end{array}
\]
The assertions follow from
\[
 xy^{r_\pi}=x(u-x)^{r_\pi}\equiv(-1)^{r_\pi}x^{r_\pi+1}\pmod{ux}.\qedhere
\]
\end{proof}

Let $P_{\mathrm S}$ be the Siegel parabolic of $\Sp_4$ with Levi $\GL_2$.
Since $\Pi$ is the last block, the standard parabolic $Q$ with Levi
$\GL_1^m\times\Sp_4$ satisfies
\[
 P\subset Q,\qquad P\cap M_Q=\GL_1^m\times P_{\mathrm S}.
\]
Put $\chi_\infty=\mathop{\boxtimes}_{i=1}^m\chi_{i,\infty}$ and let
$\U(2)$ act on $\langle b_1,b_{m+2}\rangle$.
Let $N_\infty(t_\pi)$ be the normalized  intertwining operator
\[
 N_\infty(t_\pi)\colon I_{P_{\mathrm S}}(\Pi_\infty)
 \longrightarrow I_{P_{\mathrm S}}(\Pi_\infty^\vee).
\]

\begin{lemma}\label{lem:sp-halfshift-siegel}
If $\varepsilon_\pi=-$, there is a reduced expression
$\bar w=s_{k_d}\cdots s_{k_1}$ with $k_1=m+1$.
The rightmost reflection $s_{m+1}$ acts first on the inducing data by
\[
 (\chi_1,\ldots,\chi_m,\Pi)\longmapsto
 (\chi_1,\ldots,\chi_m,\Pi^\vee),\qquad
 \Pi^\vee=\pi^\vee|{\det}|_\A^{-t_\pi}.
\]
The real component of $N_1(t)$ is
\[
 N_{1,\infty}(t)=I_Q\bigl(\operatorname{id}_{\chi_\infty}\boxtimes
 N_\infty(t_\pi)\bigr).
\]
\end{lemma}

\begin{proof}
The last simple reflection $s_{m+1}\in W(C_{m+1})$ changes the sign
of $t_\pi$ and fixes $t_1,\ldots,t_m$. It sends $2t_\pi$ to $-2t_\pi$
and permutes the other positive roots. Counting negative images as in
the proof of Lemma~\ref{lem:length}, we obtain
\[
 \varepsilon_\pi=-
 \quad\Longrightarrow\quad \bar w(2t_\pi)=-2t'_k<0
 \quad\Longrightarrow\quad
 \ell_W(\bar w s_{m+1})=\ell_W(\bar w)-1.
\]
Appending $s_{m+1}$ on the right of a reduced expression for
$\bar w s_{m+1}$ therefore gives a reduced expression for $\bar w$.
The element of minimal length in $W(C_{m+2})$ inducing this action on the blocks
sends $(e_{m+1},e_{m+2})$ to $(-e_{m+2},-e_{m+1})$
and fixes $e_1,\ldots,e_m$. Its inverted roots are precisely the roots
of the unipotent radical of $P_{\mathrm S}$,
\[
 2e_{m+1},\qquad e_{m+1}+e_{m+2},\qquad 2e_{m+2}.
\]
Hence the intertwining integral is over $N_{P_{\mathrm S}}(\R)$ and
the normalizing factor is that of the Siegel parabolic.
As in the proof of Proposition~\ref{prop:sp-common-constant-term},
induction in stages gives
\[
 \begin{aligned}
 I_P(\tau(t)_\infty)&\xrightarrow{\ \sim\ }
 I_Q\bigl(\chi_\infty\boxtimes I_{P_{\mathrm S}}(\Pi_\infty)\bigr),\\
 v&\longmapsto v^\sharp,\qquad
 v^\sharp(k)(h)=v(hk)\quad(k\in K_\infty,\ h\in\U(2)).
 \end{aligned}
\]
Thus
\[
 (N_{1,\infty}(t)v)^\sharp(k)=N_\infty(t_\pi)v^\sharp(k).\qedhere
\]
\end{proof}

\begin{lemma}\label{lem:sp-halfshift-reversal}
$N_\infty(\tfrac12)$ is invertible on the $\U(2)$-type of highest
weight $(a,-a)$ and zero on the two types of highest weights
$(a\pm1,-a\pm1)$. Moreover,
\[
 \varepsilon_\pi=-,\quad \mu\in\{\mu_+,\mu_-\}
 \quad\Longrightarrow\quad
 a_{ij}(z)\in x^{r_\pi+1}R_z\quad\text{for all }i,j .
\]
\end{lemma}

\begin{proof}
The image of $N_\infty(\tfrac12)$ is the Langlands quotient of
$I_{P_{\mathrm S}}(\pi_\infty|{\det}|^{1/2})$ \cite[\S6.2]{Moeglin2011}.

Let $\mu=(\ell_1,\ldots,\ell_{m+2})\in\{\mu_0,\mu_+,\mu_-,\nu_+,\nu_-\}$.
For a highest weight vector $v$ of $U_\mu$, we have
\[
 E_{1,m+2}v=0,\qquad
 \operatorname{wt}_{\U(2)}(v)=(\ell_1,\ell_{m+2}),\qquad
 \ell_1-\ell_{m+2}=2a=w(\pi)+1=L.
\]
Let $V$ be the $\U(2)$-type generated by $v$. Since $V[L]=\C v$
and $V[\ell]=0$ for $\ell>L$, Frobenius reciprocity gives
\[
 \dim\operatorname{Hom}_{\U(2)}(V,I_{P_{\mathrm S}}(\Pi_\infty))
 =\dim\operatorname{Hom}_{\O(2)}(V,D_{w(\pi)})=1 .
\]
Taking $(p',t')=(a,a-1)$ in
\cite[\S8, (dis), Theorem~10.1, (10.1), and Corollary~10.2(v)]{Muic2009}
gives the following multiplicities of $V$ in the kernel and image of
$N_\infty(\tfrac12)$.
\[
 \renewcommand{\arraystretch}{1.15}
 \begin{array}{c|c|c|c}
 \text{highest weight }\mu\text{ of }U_\mu&\text{highest weight of }V&\ker N_\infty(\tfrac12)&
 \operatorname{im}N_\infty(\tfrac12)\\ \hline
 \mu_0,\ \nu_\pm &(p',-t'-1)=(a,-a)&0&1\\
 \mu_+ &(p'+1,-t')=(a+1,-a+1)&1&0\\
 \mu_- &(t',-p'-1)=(a-1,-a-1)&1&0
 \end{array}
\]

Suppose $\varepsilon_\pi=-$ and $\mu\in\{\mu_+,\mu_-\}$.
Choose the reduced expression of Lemma~\ref{lem:sp-halfshift-siegel}.
By Lemma~\ref{lem:sp-halfshift-types}, $\O(1)^m$ fixes $v$.
Since it commutes with $\U(2)$, it fixes $V$
pointwise. Let $P_V\colon U_\mu\to V$ be the orthogonal projection
for a $K_\infty$-invariant inner product. Choose a $\U(2)$-embedding
$\iota\colon V\hookrightarrow I_{P_{\mathrm S}}(\Pi_\infty)$ in the
compact realization. By Frobenius reciprocity the unique copy of
$U_\mu$ in $V_P$ is given by
\[
 v'\longmapsto f_{v'},\qquad
 f_{v'}^\sharp(k)=\iota(P_V(kv'))\qquad(v'\in U_\mu,\ k\in K_\infty).
\]
For $\mu=\mu_\pm$ the table gives $\iota(V)\subseteq\ker N_\infty(\tfrac12)$.
Since $t_\pi=\tfrac12+x$, Lemma~\ref{lem:sp-halfshift-siegel} gives,
for all $t_1,\ldots,t_m$ near their base values,
\[
 \left.(N_{1,\infty}(t)f_{v'})^\sharp(k)\right|_{x=0}
 =\left.N_\infty(\tfrac12+x)\iota(P_V(kv'))\right|_{x=0}
 =N_\infty(\tfrac12)\iota(P_V(kv'))=0.
\]
Since $N(w,t)=N_d(t)\circ\cdots\circ N_1(t)$ and all factors are
holomorphic, every matrix entry $b_{ij}(z)$ of $N(w,t)$ on $U_\mu$
vanishes on the hyperplane $x=0$. Thus $b_{ij}(z)\in xR_z$.
Since $\bar w(2t_\pi)<0$, we have $r_{2t_\pi}(t)\sim x^{r_\pi-1}$,
and $\prod_{h=1}^m u_h$ cancels all remaining poles as in the proof of
Lemma~\ref{lem:sp-halfshift-divisibility}. Hence
\[
 a_{ij}(z)=
 \underbrace{2x\,r_{2t_\pi}(t)}_{\in\,x^{r_\pi}R_z}
 \ \underbrace{\left(\prod_{h=1}^m u_h\right)
 \prod_{\substack{\beta>0,\,\bar w\beta<0\\ \beta\ne 2t_\pi}}r_\beta(t)}_{\in\,R_z}
 \ \underbrace{b_{ij}(z)}_{\in\,xR_z}
 \ \in x^{r_\pi+1}R_z .\qedhere
\]
\end{proof}

For $\mu\in\{\mu_0,\mu_+,\mu_-\}$ let $J_\mu\subseteq R_z$ be the ideal
generated by the entries $a_{ij}(z)$ of $T_{Q',w}(z)$ on the
$U_\mu$-isotypic component as $Q',w,i,j$ vary.

\begin{lemma}\label{lem:sp-halfshift-lines}
We have
\[
 J_{\mu_0}=\mathfrak j_{r_\pi},\qquad
 J_{\mu_+}=J_{\mu_-}=\mathfrak j_{r_\pi+1}.
\]
For $\mu\in\{\mu_0,\mu_+,\mu_-\}$,
\[
 \operatorname{Hom}_{K_\infty}(U_\mu,\mathcal K)
 \simeq\operatorname{Ann}_{\D_z}(J_\mu).
\]
\end{lemma}

\begin{proof}
By Lemmas~\ref{lem:sp-halfshift-divisibility} and~\ref{lem:sp-halfshift-reversal},
we have $J_{\mu_0}\subseteq\mathfrak j_{r_\pi}$ and
$J_{\mu_\pm}\subseteq\mathfrak j_{r_\pi+1}$.
For the reverse inclusions let $P'$ be the standard parabolic with
Levi $\GL_2\times\GL_1^m$. Let $w_A,w_*,w_+$ be the minimal representatives
in $W_{M_{Q'}}\backslash W(C_{m+2})/W_{M_P}$ with the following actions
on the inducing data.
\[
 \begin{aligned}
 w_A\tau(t)&=\chi_m\boxtimes\cdots\boxtimes\chi_1\boxtimes\Pi
    &&(Q'=P),\\
 w_*\tau(t)&=\Pi^\vee\boxtimes\chi_1^{-1}\boxtimes\cdots\boxtimes\chi_m^{-1}
    &&(Q'=P'),\\
 w_+\tau(t)&=\Pi\boxtimes\chi_1^{-1}\boxtimes\cdots\boxtimes\chi_m^{-1}
    &&(Q'=P').
 \end{aligned}
\]
As in the proof of Lemma~\ref{lem:sp-halfshift-divisibility}, we obtain
\[
 \renewcommand{\arraystretch}{1.25}
 \begin{array}{c|c|c|c}
 w&\bar w t&\text{scalar of }T_{Q',w}\text{ up to a unit}&\text{highest weight }\mu\\ \hline
 w_A&(t_m,\ldots,t_1,t_\pi)&p(t)/\prod_{i<m}u_i\sim ux&\mu_0,\mu_\pm\\
 w_*&(-t_\pi,-t_1,\ldots,-t_m)&p(t)x^{r_\pi-1}/\prod_{i\le m}u_i\sim x^{r_\pi}&\mu_0\\
 w_+&(t_\pi,-t_1,\ldots,-t_m)&p(t)y^{r_\pi}/\prod_{i\le m}u_i\sim xy^{r_\pi}&\mu_\pm
 \end{array}
\]
The normalized character operators fix the highest weight lines of
$U_{\mu_0},U_{\mu_+},U_{\mu_-}$ by $\U(m)$-invariance
(Lemma~\ref{lem:sp-halfshift-types}). In $w_*$ the normalized intertwining
operator for $\Pi\mapsto\Pi^\vee$ is invertible on the $\U(2)$-type
of highest weight $(a,-a)$ by
Lemma~\ref{lem:sp-halfshift-reversal}.
The exchanges are invertible by
Lemma~\ref{lem:sp-gap-interchange} since
$|t_i^0\pm t_\pi^0|\le m+\tfrac12<w(\pi)/2$.
Consequently
\[
 J_{\mu_0}=(ux,x^{r_\pi})=\mathfrak j_{r_\pi},\qquad
 J_{\mu_\pm}=(ux,xy^{r_\pi})=\mathfrak j_{r_\pi+1}.
\]

Identify $U_\mu$ with its unique copy in $V_P$. Under
\[
 \D_z\xrightarrow{\ \sim\ }\operatorname{Hom}_{K_\infty}(U_\mu,\mathcal T),
 \qquad \delta\longmapsto\bigl(v\mapsto v\otimes\delta\bigr),
\]
Lemma~\ref{lem:sp-critical-projected-ideal} gives
\[
 \operatorname{Hom}_{K_\infty}(U_\mu,\mathcal K)
 =\{\delta\in\D_z:J_\mu\delta=0\}
 =\operatorname{Ann}_{\D_z}(J_\mu).\qedhere
\]
\end{proof}

Let $w_\pi$ be the minimal representative with
\[
 w_\pi\tau(t)=\Pi\boxtimes\chi_1\boxtimes\cdots\boxtimes\chi_m,
 \qquad t'=\bar w_\pi t=(t_\pi,t_1,\ldots,t_m).
\]
For $i=m,\ldots,1$, induce the isomorphisms
$N(t_i,t_\pi)^{-1}\colon\chi_i\times\Pi\to\Pi\times\chi_i$
of Lemma~\ref{lem:sp-gap-interchange} with the identity on the other factors.
By induction in stages,
\[
 N(w_\pi,t)=N(t_1,t_\pi)^{-1}\circ\cdots\circ N(t_m,t_\pi)^{-1}
 \colon V_P\xrightarrow{\ \sim\ }V_{P'}.
\]
Among the roots $t_i-t_\pi$ only $t_m-t_\pi$ has value $\tfrac12$ at $t^0$.
Thus the proof of Lemma~\ref{lem:sp-halfshift-divisibility} gives
\[
 M(w_\pi,t)=\gamma(z)y^{r_\pi}N(w_\pi,t),\qquad \gamma(z)\in R_z^\times.
\]
Use $N(w_\pi,t)_{\D}$ to identify $\mathcal T$ with $V_{P'}\otimes\D_z$.

Number the $\GL_1$-factors of each inducing Levi subgroup from left to
right, omitting the $\GL_2$-factor. Choose $b_2,\ldots,b_{m+1}$ so that
$-1$ in the $j$th $\GL_1$-factor negates $b_{j+1}$ and fixes the other
basis vectors. For $\mu\in\{\nu_+,\nu_-\}$, identify
$(\xi\wedge Y)\otimes f_0$ with $Y$ as in the proof of
Lemma~\ref{lem:sp-halfshift-types}. Put $L=w(\pi)+1$ and fix
$D_{w(\pi)}[L]\simeq\C$. Frobenius reciprocity gives
\[
 \operatorname{Hom}_{K_\infty}(U_\mu,V_{P'})
 \simeq\bigl(U_\mu[L]^{\O(1)^m}\bigr)^\vee
 =\Bigl(\bigoplus_{i=1}^m\C Y_i\Bigr)^\vee.
\]
The basis $Y_1,\ldots,Y_m$ and its dual basis $f_1,\ldots,f_m$ are given by
\begin{equation}\label{eq:sp-halfshift-square-basis}
 Y_i=\begin{cases}
 b_{i+1}^2&\mu=\nu_+,\\
 (b_{i+1}^\vee)^2&\mu=\nu_-,
 \end{cases}
 \qquad f_j\left(\sum_{i=1}^m a_iY_i\right)=a_j
 \quad(1\le j\le m).
\end{equation}
Put $v_i=f_i-f_{i+1}$ for $i<m$ and $v_m=f_m$.

\begin{lemma}\label{lem:sp-halfshift-squares}
For $\mu\in\{\nu_+,\nu_-\}$ we have
\[
 \operatorname{Hom}_{K_\infty}(U_\mu,\mathcal K)\simeq
 \bigoplus_{i<m}v_i\operatorname{Ann}_{\D_z}(u_i\mathfrak j_{r_\pi})
 \ \oplus\ v_m\operatorname{Ann}_{\D_z}(ux,ux^{r_\pi}).
\]
\end{lemma}

\begin{proof}
For each pair $(Q',w)$ in Lemma~\ref{lem:sp-critical-projected-ideal}, consider
the composition in the compact realizations
\[
 V_{P'}\xrightarrow{\ N(w_\pi,t)^{-1}\ }V_P
 \xrightarrow{\ T_{Q',w}(z)\ }
 \left(\Ind_{Q'(\A)}^{G_{m+2}(\A)} w\tau(t)\right)^{K_f}_{K_\infty\text{-finite}}.
\]
For $w'=ww_\pi^{-1}$, \cite[\S2.3, Theorem, part~(5)]{BL} gives
\[
 T_{Q',w}(z)\circ N(w_\pi,t)^{-1}
 =\gamma(z)p(t)y^{r_\pi}M(w',t').
\]
Let $T'_{Q',w}(z)$ be the matrix induced by this composition on the
multiplicity spaces of $U_\mu$, with source basis $f_1,\ldots,f_m$.
By Lemma~\ref{lem:sp-critical-projected-ideal},
\begin{equation}\label{eq:sp-halfshift-square-kernels}
 \operatorname{Hom}_{K_\infty}(U_\mu,\mathcal K)
 \simeq\bigcap_{Q',w}\ker\bigl((T'_{Q',w}(z))_{\D}\bigr).
\end{equation}

For an exchange of adjacent characters $|\cdot|_\A^c,|\cdot|_\A^{c'}$,
put $d=c-c'$. For $|\cdot|_\A^c\mapsto|\cdot|_\A^{-c}$ when the last
block is $\GL_1$, put $d=c$. In $M_{P'}=\GL_2\times\GL_1^m$, the character
$\chi_i$ occupies position $i+1$. The simple reflections below fix
all other coordinates of $t'=(t_\pi,t_1,\ldots,t_m)$.
\[
 \begin{array}{c|c|c|c|c}
 i&\text{reflection}&\text{action on }t'&\alpha_{i+1}(t')&d\\ \hline
 1\le i<m&s_{i+1}&(t_i,t_{i+1})\mapsto(t_{i+1},t_i)
    &t_i-t_{i+1}&t_i-t_{i+1}=1+u_i\\
 i=m&s_{m+1}&t_m\mapsto-t_m&2t_m&t_m=1+u_m
 \end{array}
\]
With $f_j$ indexed by position as in \eqref{eq:sp-halfshift-square-basis},
the normalized intertwining operator for $s_{i+1}$ acts by
\[
 v_i\longmapsto\frac{1-d}{1+d}v_i,\qquad
 f_i+f_{i+1}\longmapsto f_i+f_{i+1}\quad(i<m),\qquad
 f_j\longmapsto f_j\quad(j\notin\{i,i+1\}).
\]
Indeed, let $\varphi_d$ be the spherical vector in the normalized
$\mathrm{SL}_2(\R)$ principal series given by
\[
 \varphi_d\!\left(\begin{pmatrix}a&b\\0&a^{-1}\end{pmatrix}k\right)
 =|a|^{1+d}\qquad(a\in\R^\times,\ b\in\R,\ k\in\SO(2)).
\]
For the rotation $r_\theta$ we obtain
\[
 \varphi_d(r_\theta\operatorname{diag}(e^\delta,e^{-\delta}))
 =(e^{2\delta}\sin^2\theta+e^{-2\delta}\cos^2\theta)^{-(1+d)/2}
 =1+\delta(1+d)\cos(2\theta)+O(\delta^2).
\]
The normalized intertwining operator sends $\varphi_d$ to $\varphi_{-d}$.
Comparing coefficients of $\delta$ and using $\SO(2)$-equivariance
gives the scalar $(1-d)/(1+d)$ on both weight spaces
$\C e^{2\mathrm i\theta}$ and $\C e^{-2\mathrm i\theta}$.
For $i<m$, $f_i+f_{i+1}$ is invariant under rotation of the two
coordinates and $v_i=f_i-f_{i+1}$ lies in the sum of these weight spaces.
For $i=m$, $v_m=f_m$ has weight $2$ or $-2$.

Fix $i$. As in the proof of Proposition~\ref{prop:sp-nongeneric-candidate-walls},
the roots $\beta_j$ corresponding to the factors $M_j(t')$ are precisely
the positive roots sent to negative roots by $\bar w'$, each with
multiplicity one.
If $\bar w'\alpha_{i+1}>0$, the root $\alpha_{i+1}$ does not occur.
Otherwise take $s_{i+1}$ first as in the proof of
Lemma~\ref{lem:sp-halfshift-siegel}. Since $d=1+u_i$, the proof of
Lemma~\ref{lem:sp-halfshift-divisibility} gives
\[
 u_i r_{\alpha_{i+1}}(t')\in R_z^\times,\qquad
 M_1(t')\circ v_i=-\frac{u_i r_{\alpha_{i+1}}(t')}{2+u_i}v_i.
\]
By \cite[pp.~225--226]{BL}, we can choose a product $g(z)$ of powers of
the linear forms $\beta_j(\bar w_\pi z)$ with $\beta_j\ne\alpha_{i+1}$
such that $g(z)M(w',t')\circ v_i$ is holomorphic at $z=0$.
Since $u_i\mid p(t)$, the formula for $T'_{Q',w}(z)$ gives
\[
 g(z)T'_{Q',w}(z)v_i\in u_iR_z^m.
\]
By Lemma~\ref{lem:sp-halfshift-divisibility} and the holomorphy of
$N(w_\pi,t)^{-1}$, the entries of $T'_{Q',w}(z)$ lie in
$\mathfrak j_{r_\pi}$. No linear factor of $g(z)$ is proportional to
$u_i$, so $g(z)\notin(u_i)$. Since $(u_i)$ is prime,
\[
 T'_{Q',w}(z)v_i\in u_iR_z^m\cap\mathfrak j_{r_\pi}R_z^m
 =\begin{cases}
 u_i\mathfrak j_{r_\pi}R_z^m&i<m,\\
 (ux,ux^{r_\pi})R_z^m&i=m.
 \end{cases}
\]
For $\sum_i v_i\eta_i$ in the stated direct sum, each entry of
$T'_{Q',w}(z)v_i$ therefore annihilates $\eta_i$.
Thus for every $(Q',w)$ in \eqref{eq:sp-halfshift-square-kernels} and $1\le k\le m$,
\[
 \left[(T'_{Q',w}(z))_{\D}\left(\sum_{i=1}^m v_i\eta_i\right)\right]_k
 =\sum_{i=1}^m\bigl(T'_{Q',w}(z)v_i\bigr)_k\,\eta_i=0.
\]

For the reverse inclusion use $w_A,w_*$ from the proof of
Lemma~\ref{lem:sp-halfshift-lines}. The exchanges involving $\Pi$ or
$\Pi^\vee$ are invertible by Lemma~\ref{lem:sp-gap-interchange}.
Each $Y_i$ in \eqref{eq:sp-halfshift-square-basis} is obtained from
$b_2^2$ or $(b_{m+1}^\vee)^2$ by a permutation commuting with $\U(2)$.
Thus each generates the $\U(2)$-type $(a,-a)$ on which the normalized
operator for $\Pi\mapsto\Pi^\vee$ is invertible by Lemma~\ref{lem:sp-halfshift-reversal}.

Each normalized exchange or inversion of characters contributes
$(1-d)/(1+d)$ to the determinant.
Since $t_i^0-t_j^0=j-i$ and $t_i^0=m+1-i$, the scalars in the proof
of Lemma~\ref{lem:sp-halfshift-lines} give
\[
 \begin{array}{c|c|c|c}
 w&\text{values of }d&\text{entries of }T'_{Q',w}(z)&\det T'_{Q',w}(z)\text{ up to a unit}\\ \hline
 w_A&t_i-t_j\ (i<j)&\in uxR_z&(ux)^m\prod_{i<m}u_i\\
 w_*&t_i\pm t_j\ (i<j),\ t_i\ (1\le i\le m)&\in x^{r_\pi}R_z&x^{mr_\pi}\prod_{i\le m}u_i
 \end{array}
\]
Put $D=(v_1,\ldots,v_m)$. The $i$th column of $T'_{Q',w}(z)D$ is
$T'_{Q',w}(z)v_i\in u_iR_z^m$, so each of its entries is divisible by $u_i$.
Since $u_1,\ldots,u_m,x$ are independent coordinates and $u_m=u$,
the table gives
\[
 \begin{aligned}
 T'_{P,w_A}(z)v_i
 &\in u_iR_z^m\cap uxR_z^m
 =\begin{cases}
 u_iuxR_z^m&i<m,\\
 uxR_z^m&i=m,
 \end{cases}\\
 T'_{P',w_*}(z)v_i
 &\in u_iR_z^m\cap x^{r_\pi}R_z^m
 =u_ix^{r_\pi}R_z^m\qquad(1\le i\le m).
 \end{aligned}
\]
Factoring these scalars out of the columns gives
\[
 \begin{aligned}
 T'_{P,w_A}(z)D&=ux\,C_1\operatorname{diag}(u_1,\ldots,u_{m-1},1),\\
 T'_{P',w_*}(z)D&=x^{r_\pi}C_2\operatorname{diag}(u_1,\ldots,u_m),
 \end{aligned}
 \qquad C_1,C_2\in\operatorname{Mat}_m(R_z).
\]
Since $\det D=1$, the last table gives $C_1,C_2\in\GL_m(R_z)$.
Hence for $\eta_i\in\D_z$,
\[
 \sum_i v_i\eta_i\in\ker\bigl((T'_{P,w_A}(z))_{\D}\bigr)
 \cap\ker\bigl((T'_{P',w_*}(z))_{\D}\bigr)
 \iff
 \begin{cases}
 u_i\mathfrak j_{r_\pi}\eta_i=0&i<m,\\
 (ux,ux^{r_\pi})\eta_m=0&i=m.
 \end{cases}\qedhere
\]
\end{proof}

\begin{theorem}\label{thm:sp-weighted-halfshift-nextdegree}
For $s=0$ and $m\ge3$ we have
\begin{equation}\label{eq:sp-weighted-halfshift-nextdegree}
 H^q(\mathfrak{sp}_{2m+4},\U(m+2);\mathcal A_{\mathfrak c}^{K_f}\otimes F)=0
 \qquad(q\ge (m+1)(m+2)).
\end{equation}
The assertion also holds for $m=2$ if $\Lambda(1/2,\pi)\ne0$.
\end{theorem}

\begin{proof}
For $j\ge(m+1)(m+2)=d^C_{m+2}-q_{\min}-2$, \eqref{eq:sp-elliptic-transfer} gives
\[
 H^j(\mathcal A_{\mathfrak c}^{K_f})\simeq H^{j+1}(\mathcal K),
 \qquad j+1\ge d^C_{m+2}-q_{\min}-1.
\]
By \eqref{eq:sp-coefficient-kernel-sequence} and Lemma~\ref{lem:sp-elliptic-source},
\[
 C^q(\mathcal K)\subseteq C^q(\mathcal T)=0
 \qquad(q>d^C_{m+2}-q_{\min}).
\]
Thus it suffices to prove
\[
 H^{d^C_{m+2}-q_{\min}-1}(\mathcal K)
 =H^{d^C_{m+2}-q_{\min}}(\mathcal K)=0.
\]

To apply Lemma~\ref{lem:sp-two-central-endpoint}, we check surjectivity
on the summands in Lemmas~\ref{lem:sp-halfshift-lines} and~\ref{lem:sp-halfshift-squares}.
By Lemma~\ref{lem:sp-halfshift-types}, these are all the summands in the two degrees.
Recall from the paragraph following \eqref{eq:sp-elliptic-transfer} that
$Z_j-\chi_{F^\vee}(Z_j)$ acts on $\mathcal K$ by multiplication by
\[
 c_j(z)=\sum_{i=1}^{m+2}\bigl(\Lambda_i(t)^j-\Lambda_i(t^0)^j\bigr)
 \qquad(j=2,4).
\]
Here $z=t-t^0$. Since $\partial_{t_1}c_j\big|_{z=0}=j(t_1^0)^{j-1}=jm^{j-1}\ne0$, we may
take local coordinates $(c,z')$ with $c=c_2(z)$ or $c=c_4(z)$.
As in the proof of Lemma~\ref{lem:jets}, put $e_k(f)=[c^k]f$ for
$k\ge0$ and $f\in\C\{c\}$.
If $J=(g_1(z'),\ldots,g_h(z'))\subseteq R_z$, then
\[
 \operatorname{Ann}_{\D_z}(J)
 =\bigoplus_{k\ge0}\C e_k\otimes
   \{\eta\in\D_{z'}:g_i(z')\eta=0\ \text{for all }i\}.
\]
We have
\[
 c(e_0\otimes\eta)=0,\qquad
 c(e_{k+1}\otimes\eta)=e_k\otimes\eta\quad(k\ge0).
\]
Hence
\begin{equation}\label{eq:sp-coordinate-surjectivity}
 c\operatorname{Ann}_{\D_z}(J)=\operatorname{Ann}_{\D_z}(J).
\end{equation}

Suppose $r_\pi\ge1$, so $m\ge3$ under the hypotheses.
We can replace $t_1,t_2$ by
$c_2,c_4$ while fixing $u,x$, since
\[
 \det\frac{\partial(c_2,c_4)}{\partial(t_1,t_2)}
   =8t_1t_2(t_2^2-t_1^2)\ne0
\]
at $t=t^0$. For $q=d^C_{m+2}-q_{\min}$,
Lemmas~\ref{lem:sp-halfshift-types} and~\ref{lem:sp-halfshift-lines} give
\[
 C^q(\mathcal K)\simeq\operatorname{Ann}_{\D_z}(ux,x^{r_\pi}),\qquad
 \ker(c_2\mid C^q(\mathcal K))\simeq\operatorname{Ann}_{\D_z}(ux,x^{r_\pi},c_2).
\]
By \eqref{eq:sp-coordinate-surjectivity}, $c_2$ is surjective on the first
space and $c_4$ on the second.
In degree $d^C_{m+2}-q_{\min}-1$, each derivation $D$ of $R_z$ in the
table annihilates the indicated generators of $J$ and satisfies
$Dc_2\big|_{z=0}\ne0$.
\[
 \begin{array}{c|c|c}
 J&D&Dc_2\big|_{z=0}\\[3pt] \hline
 \mathfrak j_{r_\pi+1},\ (ux),\ u_{m-1}\mathfrak j_{r_\pi} &\partial_{t_1}&2t_1^0\\
 u_i\mathfrak j_{r_\pi}\ (i<m-1)&\partial_{t_i}+\partial_{t_{i+1}}&2(t_i^0+t_{i+1}^0)
 \end{array}
\]
For $r_\pi=0$ we have $\mathfrak j_0=R_z$ and $C^{d^C_{m+2}-q_{\min}}(\mathcal K)=0$.
For the remaining ideals we use the following derivations.
\[
 (x):\ \partial_{t_1}c_2\big|_{z=0}=2t_1^0,\qquad
 (u_i):\ \partial_{t_\pi}c_2\big|_{z=0}=4t_\pi^0 .
\]
Both are nonzero already for $m\ge2$.

In each case let $z'$ be a basis of the linear forms in $z$ annihilated by $D$.
Since $Dc_2\big|_{z=0}\ne0$, $(c_2,z')$ are local coordinates and the displayed
generators depend only on $z'$. Thus \eqref{eq:sp-coordinate-surjectivity} gives
\[
 c_2 C^{d^C_{m+2}-q_{\min}-1}(\mathcal K)=C^{d^C_{m+2}-q_{\min}-1}(\mathcal K).
\]
Lemma~\ref{lem:sp-two-central-endpoint} gives the two vanishings.
\end{proof}

\subsection{Higher half-integral shifts}

\begin{theorem}\label{thm:sp-weighted-higher-shift-endpoint}
For $s\ge1$, $r\ge0$, $m\ge s+1$ and $F=E_{(r+2s,r,0^m)}$, we have
\begin{equation}\label{eq:sp-weighted-higher-shift-endpoint}
 H^q(\mathfrak{sp}_{2m+4},\U(m+2);\mathcal A_{\mathfrak c}^{K_f}\otimes F)=0
 \qquad(q\ge (m+1)(m+2)+1).
\end{equation}
Thus the complementary degree is at least $2m+4$.
\end{theorem}

\begin{proof}
Here $j_0=m-s<m$ and
\[
 t_{j_0}^0=s+1,\qquad t_\pi^0=s+\tfrac12,\qquad t_{j_0+1}^0=s.
\]
Recall from \S\ref{sec:sp-one-elliptic-factor} that the $(j_0+1)$st
factor of $\tau(t)$ is the representation $\Pi=\pi|{\det}|_\A^{t_\pi}$
of $\GL_2(\A)$, with contragredient
$\Pi^\vee=\pi^\vee|{\det}|_\A^{-t_\pi}$.
By part~\textup{(ii)} of the proof of
Proposition~\ref{prop:sp-nongeneric-candidate-walls}, the standard
intertwining operator for $\Pi\mapsto\Pi^\vee$ is holomorphic at $t^0$.
Indeed, the symplectic factor is $\Sp_0$, so $\psi_\sigma=1[1]$.
Since $t_\pi^0\ge3/2$, neither \eqref{eq:sp-anchor-birth} nor
\eqref{eq:sp-anchor-existing} holds for $\pi$.
Thus $p(t)=\prod_{j=1}^m u_j$ clears the poles as in the
proof of Lemma~\ref{lem:sp-halfshift-divisibility}.

Fix $\mu_j$ in \eqref{eq:sp-weighted-higher-critical-types}.
By Lemma~\ref{lem:sp-elliptic-source}, $U_{\mu_j}$ occurs with multiplicity
one in $V_P$. The same holds in the target of $T_{Q',w}(z)$ since,
after reordering the blocks, the inducing representations restrict to
the same $\O(2)\times\O(1)^m$-module
$D_{w(\pi)}|_{\O(2)}\boxtimes\mathbf1$.
In the compact realizations fix $K_\infty$-embeddings
\[
 \iota:U_{\mu_j}\hookrightarrow V_P,\qquad
 \iota_{Q',w}:U_{\mu_j}\hookrightarrow
 \left(\Ind_{Q'(\A)}^{G_{m+2}(\A)}w\tau(t)\right)^{K_f}_{K_\infty\text{-finite}}.
\]
For each $(Q',w)$ in Lemma~\ref{lem:sp-critical-projected-ideal}, define
$a_{Q',w}(z)\in R_z$ by
\[
 T_{Q',w}(z)\circ\iota=a_{Q',w}(z)\,\iota_{Q',w}.
\]
Let $J_{\mu_j}\subseteq R_z$ be the ideal generated by these scalars.
We claim that
\begin{equation}\label{eq:sp-weighted-higher-critical-ideal}
 J_{\mu_j}=(u_{j_0},g_+^{r_\pi})=(u_{j_0},g_-^{r_\pi}).
\end{equation}
The last equality follows from $g_++g_-=u_{j_0}$.

To prove $J_{\mu_j}\subseteq(u_{j_0},g_+^{r_\pi})$, fix $(Q',w)$ and
write $a(z)=a_{Q',w}(z)$. By part~\textup{(i)} of the
proof of Proposition~\ref{prop:sp-nongeneric-candidate-walls}, if
$\bar w(t_{j_0}-t_{j_0+1})>0$, the factor $u_{j_0}^{-1}$ does not
occur in $M(w,t)$. Thus $a(z)\in u_{j_0}R_z$.
Otherwise, since
\[
 t_{j_0}-t_{j_0+1}=(t_{j_0}-t_\pi)+(t_\pi-t_{j_0+1}),
\]
$\bar w$ sends at least one of the two positive roots on the right
to a negative root. The corresponding scalar factor is
$g_+^{r_\pi}$ or $g_-^{r_\pi}$ up to a unit. Since $p(t)$ clears
the poles of the other factors, $a(z)\in g_+^{r_\pi}R_z$ or
$a(z)\in g_-^{r_\pi}R_z$.

For the reverse inclusion, we show that $u_{j_0},g_+^{r_\pi}\in J_{\mu_j}$.
Let $N$ be the normalized intertwining operator exchanging two adjacent
characters or inverting the last character. Identify the source and
target in the compact realization. Put $L=w(\pi)+1$ and let $v$ be a
highest weight vector of $U_{\mu_j}$. As in the proof of
Lemma~\ref{lem:sp-elliptic-source}, $U_{\mu_j}[L]=\C v$ and Frobenius
reciprocity gives
\[
 \operatorname{Hom}_{K_\infty}(U_{\mu_j},V_P)
 \xrightarrow{\ \sim\ }D_{w(\pi)}[L],\qquad
 \iota\longmapsto\iota(v)(1).
\]
The rotation subgroup $\SO(2)$ for either operation lies in the
$\U(m)$ acting on the character coordinates. By
Lemma~\ref{lem:sp-elliptic-source},
\[
 \iota(v)(h)=\iota(hv)(1)=\iota(v)(1)\qquad(h\in\SO(2)).
\]
At finite places $N$ preserves the spherical vectors. At infinity,
in the notation of the proof of Lemma~\ref{lem:sp-halfshift-squares},
\[
 \iota(v)|_{\mathrm{SL}_2(\R)}=\varphi_d\,\iota(v)(1),\qquad
 N_\infty\varphi_d=\varphi_{-d},\qquad \varphi_{\pm d}(1)=1.
\]
Hence $(N\circ\iota)(v)(1)=\iota(v)(1)$, so $N\circ\iota=\iota$ by
the isomorphism above.

The following two choices of $w$ give the two generators up to units.
\begin{enumerate}[label=\textup{(\roman*)}]
\item Take $\bar w_1t=(t_{j_0},\ldots,t_1,t_\pi,-t_{j_0+1},\ldots,-t_m)$.
Reversing the order of $t_1,\ldots,t_{j_0}$
in $\GL_{j_0}$ gives the poles $u_i=0$ for $1\le i<j_0$.
The longest element of $W(C_s)$ sends $t_i$ to $-t_i$ for
$j_0<i\le m$ and gives the poles $u_i=0$ for these same indices.
Thus, as in the proof of Lemma~\ref{lem:sp-halfshift-lines},
\[
 a_{P,w_1}(z)\sim\frac{p(t)}{\prod_{i<j_0}u_i\prod_{j_0<i\le m}u_i}=u_{j_0}.
\]
\item Take $\bar w_2t=(t_\pi,-t_1,\ldots,-t_m)$.
Move $\Pi$ first across $t_{j_0},\ldots,t_1$. The normalized
exchanges are invertible by Lemma~\ref{lem:sp-gap-interchange}.
Then apply the longest element of $W(C_m)$ to the characters, using
the preceding argument in the new block order. All character poles
cancel, and among the differences $t_i-t_\pi$ for $i\le j_0$, only
$t_{j_0}-t_\pi$ equals $1/2$ at $t^0$.
For $Q'$ with Levi $\GL_2\times\GL_1^m$ we therefore have
\[
 a_{Q',w_2}(z)\sim\frac{p(t)}{\prod_{i=1}^m u_i}
 \frac{\Lambda(t_{j_0}-t_\pi,\pi)}{\Lambda(1+t_{j_0}-t_\pi,\pi)}
 \sim g_+^{r_\pi}.
\]
\end{enumerate}
Hence $(u_{j_0},g_+^{r_\pi})=(a_{P,w_1}(z),a_{Q',w_2}(z))\subseteq J_{\mu_j}$,
proving \eqref{eq:sp-weighted-higher-critical-ideal}.
Applying Lemma~\ref{lem:sp-critical-projected-ideal} as in the proof of
Lemma~\ref{lem:sp-halfshift-lines}, we obtain
\[
 \operatorname{Hom}_{K_\infty}(U_{\mu_j},\mathcal K)
 \simeq\operatorname{Ann}_{\D_z}(u_{j_0},g_-^{r_\pi})
 \qquad(0\le j\le2s).
\]
This space is zero for $r_\pi=0$.
For $r_\pi\ge1$ put
$D=\partial_{t_{j_0}}+\partial_{t_{j_0+1}}+\partial_{t_\pi}$. Then
\[
 Du_{j_0}=Dg_-=0,\qquad
 Dc_2\big|_{z=0}=2(s+1)+2s+4(s+1/2)=8s+4.
\]
As in the proof of Theorem~\ref{thm:sp-weighted-halfshift-nextdegree},
take local coordinates $(c_2,z')$ with $Dz'=0$.
Since $u_{j_0}$ and $g_-$ depend only on $z'$,
\eqref{eq:sp-coordinate-surjectivity} gives
\[
 c_2 C^{d^C_{m+2}-q_{\min}}(\mathcal K)=C^{d^C_{m+2}-q_{\min}}(\mathcal K).
\]
By Lemmas~\ref{lem:sp-elliptic-source} and~\ref{lem:sp-two-central-endpoint},
$H^j(\mathcal K)=0$ for $j\ge d^C_{m+2}-q_{\min}$.
Apply \eqref{eq:sp-elliptic-transfer} with
$q\ge d^C_{m+2}-q_{\min}-1=(m+1)(m+2)+1$.
\end{proof}

\section{The degree bound and proof of the main theorem}\label{sec:remaining}

We first estimate the contributions of the outer blocks and the
central block in Theorem~\ref{thm:sp-nongeneric-anchored-separation}.
We use Section~\ref{sec:mixed-cohomology} for the exceptional cases.

Write $P$ for the parabolic $Q$ in Theorem~\ref{thm:sp-nongeneric-anchored-separation},
with $M_P=\prod_{i=1}^b\GL_{a_i}\times\Sp_{2M}$.
We call $\Sp_{2M}$ the \emph{central block} and the $\GL_{a_i}$
the \emph{outer blocks}. As in \S\ref{eqn: subsection-separation-constant-term},
the cuspidal support of $\mathcal A_0$ on $\Sp_{2M}$ is represented by
\[
 \tau_0(0)=\left(\mathop{\boxtimes}_{j\in B_0}
 \pi_j|{\det}|_\A^{t_j^0}\right)\boxtimes\sigma,\qquad
 M=m+\sum_{j\in B_0}r_j .
\]
For the part $B_i$ corresponding to $\GL_{a_i}$, the change of
variables in \S\ref{eqn: subsection-separation-constant-term} gives
\[
 a_i=\sum_{j\in B_i}r_j,\qquad
 y_i=\frac{1}{a_i}\sum_{j\in B_i}r_j(t_j-t_j^0)
 \qquad(1\le i\le b).
\]

\begin{lemma}\label{lem:sp-degree-after-separation}
Let $F=\C$ and $v\in W^P$. In the spectral sequence \eqref{eq:HS}
for $\mathcal I_P(0)^{K_f}\otimes\D_y$, consider a nonzero term of
$E_2^{q-\ell_W(v),\ell_W(v)}$ arising from the summand indexed by $v$
in \eqref{eq:Kostant}.
As in Proposition~\ref{prop:degree}, let $a$ be its degree on the
split centre, $q_0$ its degree on $\Sp_{2M}$ and $q_i$ its degree
on $(\mathfrak{sl}_{a_i},\O(a_i))$. Then
\[
 a=0,\qquad q=\ell_W(v)+q_0+\sum_{i=1}^b q_i.
\]
Put $E_C=\dim N_P-\ell_W(v)$ and choose integral lower bounds
$J_i\le d^A_{a_i}-q_i$ and $J_0^C\le M(M+1)-q_0$. Then
\begin{equation}\label{eq:sp-remaining-mixed-implication}
 d_n-q\ge J_C:=J_0^C+\sum_{i=1}^b J_i+E_C+b .
\end{equation}
\end{lemma}

\begin{proof}
Adding $u$ to every $t_j$ with $j\in B_i$ adds $u$ to $y_i$ and
leaves all other coordinates unchanged. Thus $y_1,\ldots,y_b$ are
independent.

Let $I_{a_i}$ be the $a_i\times a_i$ identity matrix.
Choose $H_i\in\mathfrak a_P$ with $i$-th Levi component
$\frac{1}{a_i}I_{a_i}$ and all other components zero. Since
$\det(e^{u/a_i}I_{a_i})=e^u$ for $u\in\R$, the differential of
$|{\det}|^{c_i+y_i}$ in \eqref{eq:sep-outer-induction} takes the value
$c_i+y_i$ on $H_i$. Including the factors $\C_{\rho_P}$ and
$V_{\mu_v}^{M_P}$ in the $v$-summand of \eqref{eq:HS}, we obtain
\[
 H_i\xi=\bigl(y_i+c_i+\rho_P(H_i)+\mu_v(H_i)\bigr)\xi
 \qquad(\xi\in\D_y).
\]
Since the $H_i$ form a basis of $\mathfrak a_P$,
Lemma~\ref{lem:jets} gives $a=0$. Thus
$q=\ell_W(v)+q_0+\sum_i q_i$ and \eqref{eq:degree} gives
\[
 d_n-q=M(M+1)-q_0+\sum_{i=1}^b(d^A_{a_i}-q_i)+E_C+b
 \ge J_C .\qedhere
\]
\end{proof}

As in Lemma~\ref{lem:sp-exact-folding}, let $p$ be the number of
positive entries of $x=v^{-1}\rho$ in the outer blocks. Thus
\[
 p=\#\{1\le j\le n-M:x_j>0\},\qquad n-M=\sum_{i=1}^b a_i.
\]
Under the hypotheses of Lemma~\ref{lem:sp-score-transfer},
\eqref{eq:sp-score-transfer} gives
\[
 2J_C-4n=(J_A-4n)-p+2J_0^C-J_0^A .
\]
If $m=0$ and the factors indexed by $B_0$ are the characters
$|\cdot|_\A^t$ for $1\le t\le M$,
we may take $J_0^C=2M$ by Theorem~\ref{thm:trivial} and $J_0^A=4M$
by Corollary~\ref{cor:sp-consecutive-character-block} applied to
the exponents $-M,\ldots,M$.
Thus $J_A\ge4n+p-1$ implies $J_C\ge2n$ by \eqref{eq:sp-score-consequence}.

Let $\mathfrak c$ be a full-level cuspidal support compatible with
$J_0$. By Lemma~\ref{lem:sp-coefficient-independence}, we may choose
a representative with $t_1^0\ge\cdots\ge t_a^0>0$ if $a>0$.
In the notation of \S\ref{sec:GL-inputs}, let
$\Omega=C\sqcup\bigsqcup_\nu B_\nu$ be the set of weights of its
general linear factors.

Suppose first that $m=0$. By \eqref{eq:IC},
\[
 [-n,n]\cap\Z
 =\Omega\sqcup\{0\}\sqcup(-\Omega)
 =C\sqcup\{0\}\sqcup(-C)\sqcup
   \bigsqcup_\nu\bigl(B_\nu\sqcup(-B_\nu)\bigr).
\]
The corresponding cuspidal support on $\GL_{2n+1}$ is represented by
\[
 \left(\mathop{\boxtimes}_{t\in C\sqcup\{0\}\sqcup(-C)}
       |\cdot|_\A^t\right)
 \boxtimes\left(\mathop{\boxtimes}_\nu
       \left(\pi_\nu|{\det}|_\A^{c_\nu}\boxtimes
             \pi_\nu^\vee|{\det}|_\A^{-c_\nu}\right)\right).
\]
Put $\widetilde C=C\sqcup\{0\}\sqcup(-C)$. As in \S\ref{sec:GL-inputs},
consider the subset of $\R$
\[
 \widetilde C\cup\{\pm c_\nu\}_\nu
   \cup\bigcup_{a,a+1\in\widetilde C}[a,a+1]\cup
   \bigcup_{\substack{\pi_\nu\simeq\pi_\mu\\c_\mu=c_\nu+1}}
      \bigl([c_\nu,c_\mu]\cup[-c_\mu,-c_\nu]\bigr)
   \cup\bigcup_{\substack{\pi_\nu^\vee\simeq\pi_\mu\\c_\nu+c_\mu=1}}
      [-c_\nu,c_\mu].
\]
The last union includes the case $\nu=\mu$.
We call the intervals $[a,a+1]$ with $a,a+1\in\widetilde C$
\emph{character edges} and the intervals in the last two unions
\emph{cuspidal edges}.
Each isolated exponent forms a singleton connected component.
We call the component containing $0$ the \emph{central component}.

For $\psi_\sigma=1[1]$, the three conditions in
Proposition~\ref{prop:sp-nongeneric-candidate-walls} give the following edges
\[
 \begin{array}{c|c}
 \text{condition}&\text{edge}\\ \hline
 t_i^0-t_j^0=1,\ \pi_i\simeq\pi_j &[t_j^0,t_i^0]\\
 2t_i^0=1,\ \pi_i\text{ symplectic}&[-1/2,1/2]\\
 t_i^0=1,\ \pi_i=1 &[0,1].
 \end{array}
\]
In the second row $\pi_i^\vee\simeq\pi_i$, and in the third row
the exponent $0$ corresponds to the trivial character.
The last two edges contain $0$. The indices $i$ with $t_i^0$ in the central component
form $B_0$. The positive components outside the central one
give the ordered outer blocks in
Theorem~\ref{thm:sp-nongeneric-anchored-separation}.

For $m>0$ use the components of Lemma~\ref{lem:sp-general-tail-anchor}
with the same terminology for the edges.
We call $K_0$ the central component and $K_1,\ldots,K_s$ the positive
outer components. In both cases Theorem~\ref{thm:sp-nongeneric-anchored-separation}
gives the isomorphism of $(\mathfrak g,K_\infty)$-modules
\[
 \mathcal A_{\mathfrak c}^{K_f}\simeq
 \mathcal I_P(0)^{K_f}\otimes\D_y .
\]

For a positive outer component $K$ use the notation of
\S\ref{sec:GL-inputs}. In the estimates for $K$ put
$m=|C\cap K|$, $r=r_K$,
$t=t_K$, $G=G_K$, $H=\sum_{\nu\in K}h_\nu$. Define
\[
 T_\nu=\sum_{i=1}^{h_\nu}(b_{\nu,k_\nu+1-i}-b_{\nu,i}),\qquad
 A_\nu=(b_\nu+T_\nu)/2-2k_\nu,\qquad p_\nu=\#\{b\in B_\nu:b<0\}.
\]
As in \cite[(5.5)]{DengGL}, for disjoint cuspidal weight sets $A,B$ put
\[
 I(A,B)=\sum_{a\in A}d_B(a)+\sum_{b\in B}d_A(b),\qquad
 \sigma(A,B)=p(A,B)-\tfrac12 I(A,B).
\]
By \cite[(5.6)]{DengGL}, each sum in $I(A,B)$ is at most $p(A,B)$,
so $\sigma(A,B)\ge0$. For a component with a cuspidal factor
choose $B_K=J_K^0+\delta_K$ with $\delta_K\ge0$, and put
\begin{equation}\label{eq:sp-mixed-component-score}
 \begin{aligned}
 F_K&=\Phi_K+\delta_K,\\
 \Phi_K&=\frac G2-2m+\sum_{\nu\in K} A_\nu
      +\sum_{\substack{\nu<\mu\\\nu,\mu\in K}}\sigma(B_\nu,B_\mu)
      +2r-\sum_{\rho\subset K}(k_\rho-1).
 \end{aligned}
\end{equation}
The last sum is over the $t_K$ cuspidal runs $\rho$ in $K$ defined
in \S\ref{sec:GL-inputs}, and $k_\rho=k_\nu$ for any $\nu\in\rho$.
For a character component put $B_K=2m-2$, $F_K=0$.

\begin{lemma}\label{lem:sp-outer-arithmetic}
We have $A_\nu\ge k_\nu+\max(p_\nu-1,0)$.
If $m>0$ and $1\le H\le3$, all cuspidal ranks are even, the
characters form one interval $I$, and $G=mH$.
\end{lemma}

\begin{proof}
For $1\le i\le h_\nu=\lfloor k_\nu/2\rfloor$, symmetry of $B_\nu$
about $c_\nu$ gives
\[
 b_{\nu,k_\nu+1-i}-b_{\nu,i}=2c_\nu-2b_{\nu,i}>0.
\]
Since the $b_{\nu,i}$ are strictly increasing integers, the summands
of $T_\nu$ decrease strictly and are all congruent to $2c_\nu$ modulo $2$.
No summand equals $2c_\nu$ since $0\notin B_\nu$. For $i>h_\nu$ we have
$b_{\nu,i}\ge c_\nu>0$, so $p_\nu\le h_\nu$. Thus for $1\le i\le h_\nu$,
\[
 b_{\nu,k_\nu+1-i}-b_{\nu,i}>2c_\nu
 \quad\Longleftrightarrow\quad b_{\nu,i}<0
 \quad\Longleftrightarrow\quad i\le p_\nu.
\]

Omit the largest summand $b_{\nu,k_\nu}-b_{\nu,1}=w(\pi_\nu)$.
Subtract $2$ from each of the $v=\max(p_\nu-1,0)$ remaining summands
above $2c_\nu$. Since $2c_\nu$ is positive and is not a summand,
the resulting integers are still positive and distinct. If $k_\nu$ is odd,
$c_\nu=b_{\nu,h_\nu+1}\in\Z$, so they are even. Thus
\[
 T_\nu-w(\pi_\nu)-2v\ge
 \begin{cases}
 \displaystyle\sum_{i=1}^{h_\nu-1}(2i-1)=(h_\nu-1)^2 & k_\nu=2h_\nu,\\[4pt]
 \displaystyle\sum_{i=1}^{h_\nu-1}2i=h_\nu(h_\nu-1) & k_\nu=2h_\nu+1.
 \end{cases}
\]
Since $b_\nu=\lfloor k_\nu^2/4\rfloor$, we obtain
\[
 \begin{aligned}
 2(A_\nu-k_\nu-v)
 &=b_\nu+T_\nu-6k_\nu-2v\\
 &\ge\begin{cases}
 w(\pi_\nu)-23+2(h_\nu-3)(h_\nu-4) & k_\nu=2h_\nu,\\
 w(\pi_\nu)-24+2(h_\nu-3)^2 & k_\nu=2h_\nu+1.
 \end{cases}
 \end{aligned}
\]
For $k_\nu=2,3,4$ the required lower bounds $11,16,19$ for $w(\pi_\nu)$
follow from \eqref{eq:CL}. For $k_\nu\ge5$ the same estimate gives
$w(\pi_\nu)\ge23$, hence $w(\pi_\nu)\ge24$ in odd rank.

Suppose now that $m>0$ and $1\le H\le3$.
For each $c\in C\cap K$, Lemma~\ref{par:sp-sparse-GL-component} gives
\[
 H=\min(4,H)\le\sum_{\nu\in K}d_\nu(c)\le\sum_{\nu\in K}h_\nu=H,
 \qquad G=\sum_{c\in C\cap K}H=mH.
\]

For any cuspidal edge $[c_\nu,c_\mu]\subseteq K$ we have
\[
 2h_\nu=h_\nu+h_\mu\le H\le3
 \quad\Longrightarrow\quad k_\nu=k_\mu\in\{2,3\}.
\]
If $k_\nu=3$, then $c_\nu=b_{\nu,2}\in\Z\setminus C$. If $k_\nu=2$,
$2c_\nu=2b_{\nu,1}+w(\pi_\nu)$ is odd by the proof of
Lemma~\ref{lem:sp-cuspidal-degrees}.

Suppose $a,a+1\in K\cap\Z$ and exactly one belongs to $C$.
Then $[a,a+1]$ is neither a character edge nor a cuspidal edge.
Hence every edge meeting $(a,a+1)$ has endpoints in $\Z+\tfrac12$
and comes from two $\GL_2$ factors. Since $K$ is connected, it must
contain both intervals
\[
 [a-\tfrac12,a+\tfrac12],\qquad [a+\tfrac12,a+\tfrac32].
\]
These three distinct centres already contribute $3$ to $H$.
Thus all cuspidal factors in $K$ have rank two and
$a=\min_{\nu\in K}c_\nu+\tfrac12$ is unique.

An odd-rank factor would give $c_\nu=b_{\nu,h_\nu+1}\in\Z\setminus C$.
Since $m>0$, there would be such a pair between $c_\nu$ and a character
in $K$, forcing all factors to have rank two. Hence all ranks are even.
A gap in $C\cap K$ would give two distinct values of $a$, one at each
end of the gap. Thus $C\cap K$ is one interval.
\end{proof}

\begin{theorem}\label{thm:sp-toral-central-surplus}
For each positive outer component containing a cuspidal factor,
$B_K$ can be chosen so that
\[
 2F_K-p_K\ge1,\qquad p_K=\sum_{\nu\in K}p_\nu .
\]
\end{theorem}

\begin{proof}
Lemma~\ref{par:sp-sparse-GL-component} gives the bound $J_K^0$.
Take $B_K=J_K^0$ unless we obtain a better bound below.
Thus $F_K=\Phi_K+B_K-J_K^0\ge\Phi_K$.

By Lemma~\ref{lem:sp-outer-arithmetic},
$2A_\nu-p_\nu\ge 2(k_\nu-1)+1$.
Since each cuspidal run contains at least one factor,
\[
 \sum_{\rho\subset K}(k_\rho-1)\le\sum_{\nu\in K}(k_\nu-1).
\]
Using $\sigma(B_\nu,B_\mu)\ge0$ in \eqref{eq:sp-mixed-component-score} gives
\[
 2F_K-p_K\ge G-4m+4r+\#\{\nu:c_\nu\in K\}.
\]
By Lemma~\ref{par:sp-sparse-GL-component}, $G\ge m\min(4,H)$.
This proves the assertion if $m=0$ or $H\ge4$.

Suppose $m>0$ and $1\le H\le3$. By Lemma~\ref{lem:sp-outer-arithmetic},
all $k_\nu$ are even and $G=mH$. The character weights form a single
interval $I=C\cap K$, so $r=1$.

Since $b_{\nu,i}+b_{\nu,k_\nu+1-i}=2c_\nu>0$, at most one entry
of each pair is negative. Hence
\[
 p_K=\sum_{\nu\in K}p_\nu\le\sum_{\nu\in K}h_\nu=H.
\]
By the proof of Lemma~\ref{lem:sp-outer-arithmetic}, every paired
interval contains $I$. In particular,
\[
 b_{\nu,k_\nu+1-i}-b_{\nu,i}\ge m+1
 \qquad(1\le i\le h_\nu).
\]

\emph{A cuspidal factor of rank greater than two.}
Since $\sum_{\nu\in K}k_\nu=2H\le6$, the possibilities are
$(4),(6),(4,2)$.

For a single factor of rank $k_\nu=2H$, connectedness gives
$c_\nu\in[\min I,\max I]$. By \eqref{eq:sp-GL-catalog-component}
and \cite[Theorem~7.11]{DengGL} as recalled in \S\ref{sec:GL-inputs},
\[
 J_K^0=Hm+H^2+1,\qquad
 B_K=\max\{J_K^0,(H+2)m+H^2-3\}.
\]
For $H=2,3$ the minimum in $m$ occurs at $m=2$, so
\[
 F_K=A_\nu+3-2H+(\tfrac H2-2)m+\max\{0,2m-4\}
 \ge A_\nu-H-1.
\]
Hence $2F_K-p_K\ge 2H-3\ge1$.

For $(k_\nu,k_\mu)=(4,2)$ we have
\[
 T_\nu=w(\pi_\nu)+b_{\nu,3}-b_{\nu,2}\ge w(\pi_\nu)+m+1,
 \qquad T_\mu=w(\pi_\mu).
\]
By \eqref{eq:sp-mixed-component-score} and \eqref{eq:CL},
\[
 2F_K\ge T_\nu+T_\mu-23-m\ge19+11-22=8>p_K.
\]

\emph{All cuspidal factors of rank two.}
There are $H$ such factors. Put $W=\sum_{\nu\in K}w(\pi_\nu)$
and let $N$ count the unordered
pairs of intervals $(b_{\nu,1},b_{\nu,2})$ for which one contains the other.
Since all intervals contain $I$, the only endpoint orders, up to
interchanging $B_\nu=\{a,b\}$ and $B_\mu=\{c,d\}$, are
\[
 \begin{array}{c|ccc}
 &p(B_\nu,B_\mu)&I(B_\nu,B_\mu)&\sigma(B_\nu,B_\mu)\\ \hline
 a<c<d<b&2&2&1\\
 a<c<b<d&1&2&0
 \end{array}
\]
as in the proof of \cite[Lemma~5.6(ii)]{DengGL}.
Thus $P_K=\binom H2+N$ and $2A_\nu=w(\pi_\nu)-7$.
Substitution in \eqref{eq:sp-GL-catalog-component} and
\eqref{eq:sp-mixed-component-score} gives
\[
 \begin{aligned}
 J_K^0&=Hm+H+\tbinom H2+N+t,\\
 2\Phi_K&=(H-4)m+W-7H+2N+4-2t.
 \end{aligned}
\]

\emph{Suppose first that $\pi_\nu\simeq\Delta_{11}$ for every $\nu\in K$.}
Arrange the factors of $\mathfrak c_K$ from \S\ref{sec:GL-inputs},
\[
 |\cdot|^{x-\bar c_K}\quad(x\in I),\qquad
 \Delta_{11}|{\det}|^{c_\nu-\bar c_K}\quad(\nu\in K),
\]
in a single list in decreasing order of $x-\bar c_K$ and $c_\nu-\bar c_K$.
Take one block for $I$ and one for each of the $t$ cuspidal runs. Each pair in
\cite[(4.10)]{DengGL} lies in a single block.
Move the characters to the front, preserving their order and that of
the cuspidal factors. This exchanges precisely the pairs $(x,c_\nu)$
with $c_\nu>x$. For each such pair,
\[
 |x-c_\nu|<\tfrac{11}2,\qquad
 \frac{\Lambda(c_\nu-x,\Delta_{11})}
      {\Lambda(1+c_\nu-x,\Delta_{11})}>0
\]
by $I\subset(c_\nu-11/2,c_\nu+11/2)$ and
\eqref{eq:sp4-delta-positive-mellin}. The scalar is therefore a unit,
and Lemma~\ref{lem:sp-gap-interchange} gives holomorphy of the normalized
operator and its inverse. Thus \cite[Propositions~4.9 and~4.10]{DengGL}
identify $\mathcal A_{\mathfrak c_K}^{K_{n_K,f}}$ with the module
$\mathcal M$ of \S\ref{sec:GL-inputs} for these $t+1$ blocks.

Use the bound $2m-2$ for the character block
(Corollary~\ref{cor:sp-consecutive-character-block}) and $0$ for each
cuspidal block. Since each $x\in I$ lies between the two elements of
each $B_\nu$, Lemma~\ref{lem:sp-GL-block-calculus}\textup{(i)} gives
\[
 B_K\ge (2m-2)+\sum_{\nu\in K}
 \#\{(x,y)\in I\times B_\nu:x<y\}+t=(H+2)m-2+t.
\]
All intervals have length $11$, so $W=11H$ and $N=0$. Hence
\[
 \Phi_K=2H+2-t-\tfrac{4-H}{2}m,\qquad
 B_K-J_K^0\ge\max\{0,2m-2-H-\tbinom H2\}.
\]
Using $t\le H$ gives
\[
 \begin{array}{c|c|c}
 H&\text{lower bound for }F_K&\text{minimum for integral }m\ge1\\ \hline
 1&\max\{3-3m/2,m/2\}&1\\
 2&\max\{4-m,m-1\}&2\\
 3&\max\{5-m/2,3m/2-3\}&3
 \end{array}
\]
Hence $2F_K-p_K\ge H\ge1$.

\emph{Suppose now that $\pi_\nu\not\simeq\Delta_{11}$ for some $\nu\in K$.}
By the proof of \cite[Lemma~3.2]{DengGL},
$\max_{\nu\in K}w(\pi_\nu)\ge15$ and $\min_{\nu\in K}w(\pi_\nu)\ge11$.

For $H=3$, use $t\le3$ and $m\le\min_{\nu\in K}w(\pi_\nu)-1$ to obtain
\[
 2F_K\ge W-m-23\ge W-\min_{\nu\in K}w(\pi_\nu)-22
 \ge15+11-22=4.
\]

For $H=1$, connectedness gives $c_\nu\in[\min I,\max I]$.
Since $c_\nu\in\Z+\tfrac12$, we have $m\ge2$.
Lemma~\ref{lem:sp-imported-GL-interval} gives $B_K\ge3m-2$. Thus
\[
 2F_K\ge W-5-3m+2(3m-2-(m+2))=W+m-13\ge4.
\]

Let $H=2$, so $W\ge26$. If both centres lie in $[\min I,\max I]$,
then $B_K\ge4m-4$ by \cite[Theorem~7.12]{DengGL} as recalled
in \S\ref{sec:GL-inputs}. Since $t\le2$,
\[
 \begin{aligned}
 2F_K&\ge 2\Phi_K+2\max\{0,4m-4-J_K^0\}\\
     &\ge\max\{W-2m-14,W+2m-32\}\ge W-23\ge3.
 \end{aligned}
\]

Otherwise the two centres must be joined by a cuspidal edge,
since $K$ is connected. Thus $t=1$, $\pi_1\simeq\pi_2$ and
the centres are $a\pm\tfrac12$ for some $a\in\Z$.
The edge meets $[\min I,\max I]$ but is not contained in it.
Since the endpoints of $I$ are integers, $a=\min I$ or $a=\max I$.
Intersecting the two paired intervals as in the proof of
\cite[Lemma~5.7]{DengGL} gives
\[
 I\subset\left(a-\tfrac{w(\pi_1)-1}{2},a+\tfrac{w(\pi_1)-1}{2}\right),
 \qquad m\le\tfrac{w(\pi_1)-1}{2}.
\]
Hence $2F_K\ge 2w(\pi_1)-2m-12\ge w(\pi_1)-11\ge4$.
Thus for $H=1,2,3$ we have $2F_K\ge H+1\ge p_K+1$.
\end{proof}

In Theorem~\ref{thm:sp-nongeneric-character-separation}, if no $t\in T$
satisfies \eqref{eq:sp-anchor-existing}, we may take $B_0=\varnothing$
and $B_1,\ldots,B_s$ to be the maximal intervals of consecutive integers
in $T$. For each $b\ge1$, successive exponents $t-c_b$ with $t\in B_b$
differ by one. Hence Corollary~\ref{cor:sp-consecutive-character-block}
gives the bound $2h_b-2$ for $\mathcal A_b$.

Recall from Lemma~\ref{lem:sp-degree-after-separation} that $J_0^C$ is
an integral lower bound for $M(M+1)-q_0$, where $q_0$ is the
cohomological degree on $\Sp_{2M}$.

\begin{lemma}\label{lem:sp-central-block-exterior-slack}
In Lemma~\ref{lem:sp-degree-after-separation}, take $J_i=B_{K_i}$ for
each positive outer component $K_i$ as in
Theorem~\ref{thm:sp-toral-central-surplus} and
Corollary~\ref{cor:sp-consecutive-character-block}.
Write the last $M$ coordinates of $v^{-1}\rho$ in increasing order
$z_1<\cdots<z_M$ and put $|\lambda|=\sum_{i=1}^M(z_i-i)$.
Then $J_C\ge2n$ if
\[
 2(J_0^C-2M)+|\lambda|\ge2,
\]
or if $J_0^C=2M$ and some outer component contains a cuspidal factor.
\end{lemma}

\begin{proof}
\emph{The outer blocks.}
Let $K$ range over the positive outer components $K_1,\ldots,K_s$.
As in \cite[(5.8)]{DengGL},
$\sum_{x\in\Z\setminus B_\nu}d_\nu(x)=T_\nu-b_\nu$.
Subtracting the terms with $x\in\Omega_K\setminus B_\nu$ gives
\[
 D_K:=\sum_{\nu\in K}\sum_{x\in\Z\setminus\Omega_K}d_\nu(x)
 =\sum_{\nu\in K}(T_\nu-b_\nu)-G_K
     -\sum_{\substack{\nu<\mu\\\nu,\mu\in K}}I(B_\nu,B_\mu).
\]
By \eqref{eq:sp-GL-catalog-component} and \eqref{eq:sp-mixed-component-score},
\[
 2(B_K+1-2n_K)=2F_K-D_K-2r_K+2\sum_{\rho\subset K}k_\rho .
\]
If $K$ contains only characters, they form one run. Then $B_K=2n_K-2$,
$F_K=D_K=0$ and the sum over cuspidal runs is empty, giving
$2(2n_K-2+1-2n_K)=-2r_K=-2$.

Put $R=\sum_K r_K$ and $L=\sum_K\sum_{\rho\subset K}k_\rho$.
Each cuspidal run of $\GL_k$ factors contributes $k$ to $L$,
regardless of its length.
Let $u$ count the positive outer components with a cuspidal factor.
Put $Z=E_A-\sum_K D_K$.
By \eqref{eq:sp-levi-matching} and \eqref{eq:sp-folding-exact},
$2E_C=E_A-\sum_K p_K$. Since $n-M=\sum_K n_K$,
\eqref{eq:sp-remaining-mixed-implication} and
Theorem~\ref{thm:sp-toral-central-surplus} give
\[
 \begin{aligned}
 2J_C-4n
 &=2(J_0^C-2M)+2E_C+2\sum_K(B_K+1-2n_K)\\
 &=2(J_0^C-2M)+\sum_K(2F_K-p_K)+Z-2R+2L\\
 &\ge2(J_0^C-2M)+u+Z-2R+2L.
 \end{aligned}
\]

\emph{Counting pairs in $E_A$.}
By \eqref{eq:sp-levi-matching}, the blocks in the proof of
Lemma~\ref{lem:sp-exact-folding} are, from left to right,
\[
 -\Omega_{K_1},\ldots,-\Omega_{K_s},\quad
 \Omega_0=\{0,\pm z_1,\ldots,\pm z_M\},\quad
 \Omega_{K_s},\ldots,\Omega_{K_1}.
\]
Here $u_A$ counts all pairs $(a,b)$ with $a$ in block $i$ and $b$
in block $j$ for $1\le i<j\le 2s+1$. Of these, $\ell_W(\widetilde v)$
counts those with $a<b$, so $E_A=u_A-\ell_W(\widetilde v)$ counts
those with $a>b$. Let $N(x)$ count the latter pairs containing $x$.
Thus $\sum_{x=-n}^n N(x)=2E_A$.

For $B_\nu\subset\Omega_K$, each entry $x$ outside $\Omega_K$ pairs
with all $b\in B_\nu$ below $x$ or all those above $x$, hence with
at least $d_\nu(x)$ entries. As $d_{-B_\nu}(-x)=d_\nu(x)$ and $d_\nu(x)=0$ for $|x|>n$,
\[
 \sum_{\nu\in K}\sum_{b\in B_\nu}\bigl(N(b)+N(-b)\bigr)
 \ge 2\sum_{\nu\in K}\sum_{x\in\Z\setminus\Omega_K}d_\nu(x)=2D_K .
\]

By \eqref{eq:IC}, exactly $(z_i-1)-(i-1)=z_i-i$ entries
$b\in\bigsqcup_K\Omega_K$ satisfy $|b|<z_i$.
Let $C_i$ be the set of character exponents among them.
For each such $b$, the pairs $(-b,-z_i)$ and $(z_i,b)$ contribute
two to $N(-z_i)+N(z_i)$ and, if $b\in C_i$, two to the sum over
character entries. Hence
\[
 Z=E_A-\sum_K D_K\ge\sum_i(z_i-i+|C_i|)
 =|\lambda|+\sum_i|C_i|,\qquad |\lambda|\ge\sum_i|C_i|.
\]

\emph{Gaps between character runs.}
Let $\rho=(\nu_1,\ldots,\nu_\ell)$ be a cuspidal run in a positive
outer component $K$. By definition in \S\ref{sec:GL-inputs},
$\pi_{\nu_j}\simeq\pi_{\nu_1}$ and $c_{\nu_j}=c_{\nu_1}+j-1$. Hence
\[
 B_{\nu_j}=B_{\nu_1}+j-1,\qquad
 \bigcup_{j=1}^\ell B_{\nu_j}
 =\bigcup_{b\in B_{\nu_1}}\bigl([b,b+\ell-1]\cap\Z\bigr).
\]
By \eqref{eq:IC}, these $k_\rho$ intervals avoid $0$ and
$\pm c$ for every character exponent $c$. After taking absolute
values, each interval meets at most one gap between successive outer
character runs. Thus the number of gaps containing $|b|$ for some
outer cuspidal weight $b$ is at most $L=\sum_K\sum_{\rho\subset K}k_\rho$.

Let $g$ count the remaining gaps, so $R-1\le L+g$.
By \eqref{eq:IC} we may choose one $z_i$ from each of them.
For the $j$th choice $z_{i_j}$ from the left, at least $j$
character runs lie below $z_{i_j}$. Thus $|C_{i_j}|\ge j$ and
\[
 \sum_i|C_i|\ge\sum_{j=1}^g j\ge\max(g,2g-1),\qquad
 Z\ge\max(2g,|\lambda|+2g-1).
\]
Hence $Z-2R+2L\ge Z-2g-2\ge-2+\max(0,|\lambda|-1)$, also for
$R=0$. We obtain
\begin{equation}\label{eq:sp-exterior-weight-bound}
 2J_C-4n\ge2(J_0^C-2M)+u-2+\max(0,|\lambda|-1).
\end{equation}
In the first case the right-hand side is at least
$2(J_0^C-2M)+|\lambda|-3\ge-1$, and in the second it is at least
$u-2\ge-1$. Since $J_C$ is integral, $J_C\ge2n$.
\end{proof}

We now consider the central block of rank $M$. Write $m$ again for
the rank of the symplectic cuspidal factor $\sigma$. For $m>0$,
Lemma~\ref{lem:sp-final-fine-support-reduction}\textup{(ii)} gives
an Adams--Johnson packet containing $\sigma_\infty$. Write
$\sigma_\infty=A_{\mathfrak q}(\eta_\sigma)$, where $\eta_\sigma$
is a unitary character of the Levi subgroup
\[
 L_\sigma=\Sp_{2z}(\R)\times\prod_i\U(p_i,q_i),\qquad
 p_i+q_i=d_i,\qquad \kappa=\sum_i d_i=m-z ,
\]
where $z$ and $d_i$ are as in \eqref{eq:sp-real-parameter}.
Let $d\eta_\sigma:\Lie(L_\sigma)_\C\to\C$ be the complexified
differential of $\eta_\sigma$ as in \cite[(5.1)]{VZ}.
Suppose the real general linear factors in the central component
supply $t$ discrete-series pairs $D_{w_i}$ and $r$ character
coordinates, including the middle coordinates in odd rank.
Put
\[
 p_\sigma=\sum_i p_i,\quad q_\sigma=\sum_i q_i,\quad
 \kappa=p_\sigma+q_\sigma=m-z,\quad
 d=\kappa+2t,\quad v=z+r,\quad N=d+v=M .
\]
For $m=0$ take $p_\sigma=q_\sigma=z=0$. Let $x_1>\cdots>x_N>0$
be the absolute values of the entries of the Harish--Chandra parameter
of $\tau_0(0)_\infty$, in decreasing order. In the factor indexed by
$j\in B_0$, a pair $D_{w_i}$ contributes $|t_j^0+w_i/2|$ and
$|t_j^0-w_i/2|$. The coefficient $F=E_\lambda$ is the irreducible
algebraic representation of $G_N$ of highest weight
\[
 \lambda=(x_1,\ldots,x_N)-\rho_N,\qquad
 \lambda_j=x_j-(N-j+1)\quad(1\le j\le N).
\]
Select the $2t$ paired coordinates and the $\kappa$ coordinates
of $\sigma$ outside $1,\ldots,z$. Let $W$ be their sum. Define
\[
 D=\sum_{j=1}^d x_j-W,\qquad
 B_+=\sum_{\substack{\text{same-sign pairs}\\ a>b>0}} b,\qquad
 A=\binom{p_\sigma+t+1}{2}+\binom{q_\sigma+t+1}{2},
\]
where $a>b$ are the absolute values of the two entries of the pair.

Recall from \S\ref{eqn: subsection-separation-constant-term} that
$V_0$ is the space of $\U(N)$-finite, $K_f^{(0)}$-fixed flat sections
induced from $\tau_0(x^{(0)})$, where $x^{(0)}=(t_j-t_j^0)_{j\in B_0}$.
The Taylor coefficient map
$C_0:V_0\otimes\D_{x^{(0)}}\twoheadrightarrow\mathcal A_0$
in part~\textup{(ii)} of the proof of
Proposition~\ref{prop:sp-common-constant-term} is $\U(N)$-equivariant.

\begin{proposition}\label{prop:sp-general-tail-compact}
Let $V$ be a $\U(N)$-subquotient of $V_0\otimes\D_{x^{(0)}}$.
In particular, we may take $V=\mathcal A_0$. For $F=E_\lambda$ as above,
\begin{equation}\label{eq:sp-general-tail-displacement}
 \operatorname{Hom}_{\U(N)}
 \bigl(\textstyle\bigwedge^q\mathfrak p_{G_N},V\otimes F\bigr)\ne0
 \quad\Longrightarrow\quad
 \min\{q,N(N+1)-q\}\ge A+dv-D-2B_+ .
\end{equation}
\end{proposition}

\begin{proof}
Since $\U(N)$ acts trivially on $\D_{x^{(0)}}$, every $\U(N)$-type
of $V$ occurs in $V_0$.
For $m>0$, up to $\U(m)$-conjugacy, choose
$X=\operatorname{diag}(X_1,\ldots,X_m)\in i\Lie(\U(m))$ with
$X_1\ge\cdots\ge X_m$ such that on $\mathfrak{sp}_{2m}(\C)$
we have \cite[(2.2)]{VZ}
\[
 \mathfrak q=\bigoplus_{c\ge0}\ker(\operatorname{ad}(X)-c\,\mathrm{id}),
 \qquad
 \mathfrak u=\bigoplus_{c>0}\ker(\operatorname{ad}(X)-c\,\mathrm{id}).
\]
The $z$ zero entries correspond to $\Sp_{2z}(\R)$ in $L_\sigma$.
For each distinct positive value $\xi_i$ of $|X_j|$, the multiplicities
of $\xi_i$ and $-\xi_i$ give $p_i$ and $q_i$ in $\U(p_i,q_i)$.
Thus $Y=(\operatorname{sgn}X_j)_{j=1}^m=(1^{p_\sigma},0^z,(-1)^{q_\sigma})$.
For $\beta=\pm(e_i+e_j)$, including $i=j$,
$\beta(X)>0$ implies $\beta(Y)\ge0$. By
\cite[Theorem~5.3(c)]{VZ}, every $\U(m)$-type of $\sigma_\infty$
has highest weight of the form
\[
 d\eta_\sigma+2\rho(\mathfrak u\cap\mathfrak p)
   +\sum_{\beta\in\Delta(\mathfrak u\cap\mathfrak p)}n_\beta\beta,
 \qquad n_\beta\ge0 .
\]
Let $W_\sigma$ be the sum of the selected coordinates of $\sigma$.
Since $Y$ lies in the closed chamber of $X$, $d\eta_\sigma(Y)$ is the
sum of the first $\kappa$ dominant coefficient entries. Thus
\[
 d\eta_\sigma(Y)=W_\sigma-\kappa m+\kappa(\kappa-1)/2.
\]
Set 
\[
 T_\sigma:=d\eta_\sigma(Y)+p_\sigma(p_\sigma+1)+q_\sigma(q_\sigma+1)+\kappa z
          =W_\sigma+\bigl((p_\sigma-q_\sigma)^2+\kappa\bigr)/2 .
\]
Then each highest weight takes value at least $T_\sigma$ on $Y$.
The positive tangent weights take value $2$ on pairs of like sign
and $1$ on pairs with exactly one zero.
For $m=0$ take $X=Y=0$ and $W_\sigma=T_\sigma=0$.

In the compact realization of $V_0$, the factors of the block diagonal
subgroup $\O(2)^t\times\O(1)^r\times\U(m)\subset\U(N)$ correspond
to the $t$ discrete series $D_{w_i}$, the $r$ characters and
$\sigma_\infty$, respectively.
On each $\C^2$ choose a unitary basis in which rotation through
$\theta$ acts by $\operatorname{diag}(e^{i\theta},e^{-i\theta})$,
as before Lemma~\ref{lem:sp-elliptic-source}.
Regarding $Y$ as a diagonal matrix, put
\[
 \begin{aligned}
 H&=\operatorname{diag}(1,-1)^{\oplus t}\oplus 0_r\oplus Y
     \in i\Lie(\U(N)),\\
 \exp(i\theta H)&=\operatorname{diag}(e^{i\theta},e^{-i\theta})^{\oplus t}
                    \oplus I_r\oplus\exp(i\theta Y).
 \end{aligned}
\]
Each $\O(2)$-type of $D_{w_i}$ has rotation weights $\pm\ell_i$
with $\ell_i\ge w_i+1$. Taking $+\ell_i$ in each factor adds
$\sum_{i=1}^t\ell_i$ to the $Y$-weight, while the characters
contribute zero. Thus induction in stages and Frobenius reciprocity
give an $H$-weight at least $S$ in every $\U(N)$-type of $V_0$, where
\[
 \begin{aligned}
 S&=T_\sigma+\sum_i(w_i+1)
    =W-2B_++\bigl((p_\sigma-q_\sigma)^2+d\bigr)/2,\\
 L&=\max H(F^\vee)=\sum_{j=1}^d\lambda_j
    =W+D-dN+d(d-1)/2,\\
 S-L&=2A+dv-D-2B_+ .
 \end{aligned}
\]
Here $w_i=a+b$ for opposite signs and $a-b$ for equal signs.
The diagonal of $H$ has $p_\sigma+t$ ones, $q_\sigma+t$ minus ones
and $z+r$ zeros, so it is conjugate to $(1^d,0^v)$ under $W(C_N)$.
On $\mathfrak p_{G_N}=\operatorname{Sym}^2\C^N\oplus
(\operatorname{Sym}^2\C^N)^*$ the positive $H$-weights are $2$ and $1$
with multiplicities $A$ and $dv$.
If the Hom space in \eqref{eq:sp-general-tail-displacement} is nonzero, $V$ and
$\bigwedge^q\mathfrak p_{G_N}\otimes F^\vee$ have a common
$\U(N)$-type. Hence by exterior duality,
\[
 A+dv-D-2B_+=S-L-A
 \le \max H(\textstyle\bigwedge^q\mathfrak p_{G_N})-A
 \le \min\{q,N(N+1)-q\}.\qedhere
\]
\end{proof}

Let $k$ count the same-sign pairs. Choose an integer $q\ge z$ so that
$[1,q]$ contains the $r$ character coordinates and the $k$ lower
endpoints of these pairs. In $[1,q]$ let $h$ count the selected
coordinates and $b=q-z-r-h$ the integers missing from
$\{x_1,\ldots,x_N\}$. For $H,\delta\in\Z$ put
\[
 f_\delta(h,k;H)=h(H-h)+k(H+h-k+1-\delta).
\]

\begin{lemma}\label{lem:sp-coordinate-cost}
If $H\ge h+b$ and each of the $k$ lower endpoints is at most
$q-\delta$, then
\begin{equation}\label{eq:sp-tail-cost-remove-zero-string}
 D+2B_+\le(h+k)r+2kz+f_\delta(h,k;H).
\end{equation}
\end{lemma}

\begin{proof}
For $x_1>\cdots>x_N$ as defined before
Proposition~\ref{prop:sp-general-tail-compact},
\eqref{eq:IC} and \eqref{eq:sp-real-parameter} give
$x_{N+1-j}=j$ for $1\le j\le z$. Thus $x_1,\ldots,x_{N-z}$ are the
$d$ selected coordinates and the $r$ character coordinates.
Replace $x_j$ by $x_j-z$ for $1\le j\le N-z$. Then
\[
 D=\sum_{j=1}^d(x_j-z)-(W-dz),\qquad
 B_+-kz=\sum_{\substack{\text{same-sign pairs}\\a>b>0}}(b-z).
\]

All $r$ character coordinates and exactly $h$ of the $d$ selected
coordinates lie in $[1,q]$. Since $x_1>\cdots>x_N$, we have
$x_j>q$ precisely for $1\le j\le d-h$, and all these $x_j$ are selected.
Let $P$ consist of the $x_j-z$ with $x_j$ selected and $x_j\le q$,
and let $K\subseteq P$ consist of the $k$ translated lower endpoints.
Put $Y=\{x_j-z:d-h<j\le d\}$. Then
\[
 \begin{aligned}
 \sum_{j=1}^d(x_j-z)&=\sum_{j=1}^{d-h}(x_j-z)+\sum_{y\in Y}y,\\
 W-dz&=\sum_{j=1}^{d-h}(x_j-z)+\sum_{p\in P}p.
 \end{aligned}
\]
Subtracting gives $D=\sum_{y\in Y}y-\sum_{p\in P}p$.
Since $B_+-kz=\sum_{p\in K}p$ and $q-z=r+h+b\le r+H$,
\[
 \begin{aligned}
 D+2(B_+-kz)
 &=\sum_{y\in Y}y+\sum_{p\in K}p-\sum_{p\in P\setminus K}p\\
 &\le h(r+H)-\binom h2+k(r+H-\delta)-\binom k2
                        -\binom{h-k+1}2 .
 \end{aligned}
\]
Expansion gives \eqref{eq:sp-tail-cost-remove-zero-string}.
For later use, completing the square in $h$ and then setting
$x=H-h$, $y=H-k$ gives
\[
 \begin{aligned}
 f_\delta&\le H^2/4+(3H/2+1-\delta)k-3k^2/4,\\
 f_\delta&=H^2+(1-\delta)H-x^2+xy-y^2+(\delta-1)y .
 \end{aligned}
\]
Since $x,y\ge0$ and $-x^2+xy-y^2+vy\le v^2/3$, integrality gives
\[
 f_0\le H(H+1),\qquad f_5\le H^2-4H+5,\qquad
 f_4+4\le H^2-3H+7.\qedhere
\]
\end{proof}

We next count the missing characters in the central component.
For $m>0$ write $[0,\alpha]$ for the interval adjoined to the set
of exponents and edges as in Lemma~\ref{lem:sp-general-tail-anchor}.
For $m=0$ put $\alpha=0$.
Recall that $K_0$ is the connected component containing $0$ in the
union of the set of exponents, the edges and $[0,\alpha]$.
Put $\beta=\max K_0$.

In the chosen representative of $\mathfrak c$, index by $\nu=1,\ldots,\ell$
the general linear factors of rank at least two with exponent in $K_0$.
Write these factors as $\pi_\nu|{\det}|_\A^{c_\nu}$, where
$\pi_\nu$ is a full-level unitary cuspidal representation of
$\GL_{k_\nu}(\A)$ with trivial central character.
Recall from \S\ref{sec:GL-inputs} that $k_\nu=\#B_\nu$ and
$B_\nu-c_\nu$ is symmetric about zero. Hence
\[
 c_\nu=\frac{\min B_\nu+\max B_\nu}{2}
 \in (0,\beta]\cap\tfrac12\Z .
\]
Distinct twists of the same representation are counted separately.
Then
\[
 \begin{aligned}
 t&=\sum_{\nu=1}^\ell\lfloor k_\nu/2\rfloor,\quad
 o=\#\{\nu:k_\nu\text{ odd}\},\quad e=t-\ell+o,\\
 r&=\#\{\text{positive fine characters in the component}\}+o,\quad
 N=\kappa+2t+z+r .
 \end{aligned}
\]
Let $g$ count the runs of these $\ell$ factors, including singletons,
as in \S\ref{sec:GL-inputs}. For $q=\lfloor\beta\rfloor$
write $q=z+r+h+b$ with $h$ and $b$ as defined before
Lemma~\ref{lem:sp-coordinate-cost}.
Put $\eta=1$ if $\beta$ is an integer which is not a fine character,
and $\eta=0$ otherwise.

\begin{lemma}\label{lem:sp-centre-edge-count}
Suppose $t\ge1$. Set
$L=\#\{j\in\Z_{>0}:j+1/4\le\alpha\}$.
Then
\begin{equation}\label{eq:sp-nontail-edge-count}
 z+h+b+o-\eta\le L+\ell-g.
\end{equation}
If $\eta=1$ and $\beta>\alpha$, then $e\ge2$.
\end{lemma}
\begin{proof}
There are $q-(r-o)=z+h+b+o$ missing fine characters in $[1,q]$.
For each missing $j<\beta$, the point $j+1/4$ lies on no character
edge. Outside $[0,\alpha]$ it lies on an edge
\[
 [j,j+1]\quad\text{or}\quad [j-1/2,j+1/2]
\]
of a positive cuspidal run. Different $j$ require different edges.
There are $\ell-g$ such edges. If $\eta=1$ and $\beta>\alpha$, an
edge ending at $\beta$ joins equal labels with integral centres.
Both ranks are at least three, since elliptic centres are
half-integral. Each contributes at least one to $e$.
\end{proof}

For the central complementary-degree bound $J_0^C$ put $S=J_0^C-2N$.
Throughout, Lemma~\ref{lem:sp-central-block-exterior-slack} gives
the required bound $2n$ as soon as
\begin{equation}\label{eq:sp-central-test}
 S>0\qquad\text{or}\qquad
 S\ge-\delta,\quad |\lambda|\ge 2\delta+2
 \quad(\delta\in\Z_{\ge0}).
\end{equation}

Now let $m=0$. Write $u=r$, $M=2t+u=N$, and
$A_i=x_i$ for $1\le i\le M$. Thus
$\lambda_i=A_i-(M-i+1)$.

\begin{theorem}\label{thm:sp-arbitrary-rank-mixed-core}
If $m=0$, $t\ge2$ and
$\mathcal A_{\mathfrak c}^{K_f}\simeq\mathcal I_P(0)^{K_f}\otimes\D_y$
for the components $K_0,\ldots,K_s$, then
\[
 H^{d_n-j}(\mathfrak g,K_\infty;\mathcal A_{\mathfrak c}^{K_f})=0
 \qquad(0\le j<2n).
\]
\end{theorem}
\begin{proof}
By Lemma~\ref{lem:sp-central-block-exterior-slack} it suffices to prove
$2S+|\lambda|\ge2$. This holds for $S>0$ since $S$ is integral.
From now on we assume $S\le 0$.

Since $m=0$, we have $p_\sigma=q_\sigma=z=0$.
By Proposition~\ref{prop:sp-general-tail-compact} we may take
\begin{equation}\label{eq:sp-general-mixed-R}
 \begin{aligned}
 J_0^C&=A+dv-D-2B_+=2\binom{t+1}{2}+2tu-D-2B_+,\\
 S&=J_0^C-2(2t+u)=t^2-3t+2(t-1)u-D-2B_+ .
 \end{aligned}
\end{equation}
All $u$ character coordinates lie in $[1,q]$, where $q=\lfloor\beta\rfloor$.
Each of the $k$ same-sign pairs has lower endpoint
$0<c_\nu-w_i/2<c_\nu\le\beta$, hence $c_\nu-w_i/2\le q-\eta$
since $\eta=1$ implies $\beta=q$.
These $k$ endpoints are among the $h$ selected coordinates in $[1,q]$.
Thus by Lemma~\ref{lem:sp-centre-edge-count} (and the notations before it) with $L=z=0$,
\[
 k\le h\le h+b\le H:=\ell-o-g+\eta=t-e-g+\eta\le t-1 .
\]
Here $g\ge1$ and $e=\sum_{\nu=1}^\ell(\lceil k_\nu/2\rceil-1)\ge0$.
Since $\beta>\alpha=0$, $\eta=1$ implies $e\ge2$.

\emph{Case 1. $k=0$.}
Then $B_+=0$. By Lemma~\ref{lem:sp-coordinate-cost} and
\eqref{eq:sp-general-mixed-R},
\[
 \begin{aligned}
 D&\le hu+h(H-h)\le(t-1)u+\lfloor(t-1)^2/4\rfloor,\\
 S&\ge t^2-3t+(t-1)u-\lfloor(t-1)^2/4\rfloor .
 \end{aligned}
\]
For $t\ge4$ this gives $4S\ge t(3t-10)-1>0$.
For $t=2,3$ we have $S\ge u-2$ and $S\ge2u-1$, respectively.

The entries of each pair have opposite signs, so $w_i$ is the sum of
two distinct positive integers. Thus $w_i\ge3$ and $W=\sum_{i=1}^t w_i$.
By \eqref{eq:CL}, either all ranks are two and every $w_i\ge11$,
or some $w_i\ge19$. The $u$ character coordinates are distinct
positive integers, so
\[
 W\ge\min\{11t,19+3(t-1)\},\qquad
 |\lambda|=\sum_{i=1}^M A_i-\binom{M+1}2
 \ge W+\binom{u+1}2-\binom{2t+u+1}2 .
\]
For $S\le0$ this gives
\[
 \begin{array}{c|c|c|c}
 t&u&\text{lower bound for }|\lambda|&\text{lower bound for }2S+|\lambda|\\ \hline
 2&0\le u\le2&22+\binom{u+1}2-\binom{u+5}2=12-4u&8-2u\ge4\\
 3&0&25-21=4&2
 \end{array}
\]

\emph{Case 2. $k>0$.}
We choose $\delta\in\{0,1\}$ so that
\[
 H\le t-3+\delta,\qquad
 c_\nu-w_i/2\le q-\delta\quad\text{for every same-sign pair}.
\]

\emph{If $e=0$, take $\delta=1$.}
All $k_\nu=2$ and $\eta=0$. By \eqref{eq:CL},
$c_\nu-w_i/2\le\beta-11/2\le q-1$.
If $g=1$, order the $t$ factors in the unique cuspidal run by
increasing centre. Since $\pi_\nu\simeq\pi_1$ and $c_\nu=c_1+\nu-1$,
the lower entries are consecutive integers
\[
 c_\nu-\tfrac12 w(\pi_\nu)=c_1-\tfrac12 w(\pi_1)+\nu-1
 \qquad(1\le\nu\le t).
\]
None is zero by \eqref{eq:IC}, and at least one is positive since
$k>0$. Hence all are positive, giving $k=t$, contrary to $k\le t-1$.
Thus $g\ge2$ and $H=t-g\le t-2$.

\emph{If $e\ge1$, take $\delta=\eta$.}
If $e+g=2$, then $e=g=1$. All factors in the unique run have the
same rank $k_1$, so $1=e=\ell(\lceil k_1/2\rceil-1)$ forces $\ell=1$.
Then $\eta=0$ and $H=\ell-o-g\le0$, contrary to $k>0$.
Hence $e+g\ge3$ and $H\le t-3+\eta$.

In both cases $k\le h\le H\le H+1-\delta\le t-2$.
By Lemma~\ref{lem:sp-coordinate-cost} and \eqref{eq:sp-general-mixed-R},
\[
 \begin{aligned}
 f_\delta(h,k;H)
 &=H(H+1-\delta)-(H-h)^2-(H-k)(h-k+1-\delta)\\
 &\le H(H+1-\delta)\le(t-2)^2,\\
 D+2B_+&\le(h+k)u+f_\delta(h,k;H)\le2(t-2)u+(t-2)^2,\\
 S&\ge t^2-3t+2(t-1)u-2(t-2)u-(t-2)^2=t-4+2u .
 \end{aligned}
\]
Finally, $A_1\ge10$ by \eqref{eq:CL}. If some $k_\nu\ge3$, then
$19\le w(\pi_\nu)=\max B_\nu-\min B_\nu\le2A_1$.
If all $k_\nu=2$, take a same-sign pair $a>b>0$. Then
$A_1\ge a\ge b+11\ge12$.
Since $M=2t+u$, we obtain
\[
 2S+|\lambda|\ge2S+\lambda_1
 \ge2(t-4+2u)+10-(2t+u)=2+3u\ge2.\qedhere
\]
\end{proof}

\begin{theorem}\label{thm:sp-all-general-linear-supports}
Let $n\ge1$ and let $\mathfrak c$ be a full-level cuspidal support
compatible with $J_0$ and with symplectic factor $\Sp_0$. Then
\begin{equation}\label{eq:sp-all-general-linear-supports}
 H^q(\mathfrak g,K_\infty;\mathcal A_{\mathfrak c}^{K_f})=0
 \qquad(q>n(n-1)).
\end{equation}
\end{theorem}

\begin{proof}
Theorem~\ref{thm:trivial} treats the case $\mathfrak c=\mathrm{triv}$.
Otherwise apply Theorem~\ref{thm:sp-nongeneric-anchored-separation}
to the components defined above for $m=0$.
Recall from the paragraph before Lemma~\ref{lem:sp-centre-edge-count}
that $t=\sum_{\nu=1}^\ell\lfloor k_\nu/2\rfloor$ counts the discrete-series
pairs contributed by the general linear factors in $K_0$.
Suppose $H^q(\mathfrak g,K_\infty;\mathcal A_{\mathfrak c}^{K_f})\ne0$.
Then $q\le\dim\mathfrak p_{G_n}=d_n$.
For $t=0,1$ we apply Lemma~\ref{lem:sp-degree-after-separation}
to a nonzero $E_2$-term of total degree $q$ in \eqref{eq:HS}.
\begin{enumerate}[label=\textup{(\roman*)},leftmargin=2em]
\item $t=0$. Only characters occur in $B_0$. Since the edges in the
central component join consecutive integers,
$\{t_i^0:i\in B_0\}=\{1,\ldots,M\}$.
Thus $\lambda=0$, and for $M\ge1$ we may take $J_0^C=2M$ by
Theorem~\ref{thm:trivial}. For $M=0$ take $J_0^C=0$.
Since $\mathfrak c\ne\mathrm{triv}$, some outer component contains
a cuspidal factor of rank at least two by \S\ref{sec:trivial}.
Hence \eqref{eq:sp-remaining-mixed-implication} and
Lemma~\ref{lem:sp-central-block-exterior-slack} give $d_n-q\ge J_C\ge2n$.
\item $t=1$. Then $\ell=g=1$, $e=o\le1$ and $\beta>\alpha=0$.
By Lemma~\ref{lem:sp-centre-edge-count} with $L=z=0$,
\[
 \eta=0,\qquad 0\le h+b+o\le\ell-g=0.
\]
Thus $k_1=2$ and the character exponents in $K_0$ are $1,\ldots,M-2$.
By the proof of Lemma~\ref{lem:sp-cuspidal-degrees},
$w=w(\pi_1)\ge11$ is odd, so $c_1=s+\tfrac12$ with $s\in\Z_{\ge0}$.
If $s\ge1$, no cuspidal edge meets $c_1$ since $\ell=1$ and $2c_1>1$.
By connectedness of $K_0$, $c_1$ then lies on the character edge
$[s,s+1]$, so $s+1\le M-2$.

Since $h=0$, $|c_1\pm w/2|\ge M-1$. As $c_1<M-1$, we may write
\[
 c_1-\tfrac w2=-(M-1+r),\qquad c_1+\tfrac w2=M+r+2s
 \qquad(r\in\Z_{\ge0}).
\]
Hence $D=B_+=0$ and, as in \S\ref{sec:sp-one-elliptic-factor},
\[
 w=2(M+r+s)-1,\qquad \lambda=(r+2s,r,0^{M-2}).
\]
For $s=0$ and $r\le2$, $M+r\ge6$ gives $M\ge5$ or $(M,r)=(4,2)$.
In the latter case $w=11$, so $\pi_1=\Delta_{11}$ and
$\Lambda(1/2,\pi_1)>0$ by \eqref{eq:sp4-delta-positive-mellin}.
Thus
\[
 J_0^C\ge
 \left\{\begin{array}{lll}
  2M   & s\ge1       & \text{by Theorem~\ref{thm:sp-weighted-higher-shift-endpoint}},\\
  2M-2 & s=0,\ r\ge3 & \text{by Proposition~\ref{prop:sp-general-tail-compact}},\\
  2M+1 & s=0,\ r\le2 & \text{by Theorem~\ref{thm:sp-weighted-halfshift-nextdegree}}.
 \end{array}\right.
\]
Hence $2(J_0^C-2M)+|\lambda|=2(J_0^C-2M)+2(r+s)\ge2$.
By \eqref{eq:sp-remaining-mixed-implication} and
Lemma~\ref{lem:sp-central-block-exterior-slack}, $d_n-q\ge J_C\ge2n$.
\item $t\ge2$. Put $j=d_n-q\ge0$. If $j<2n$, Theorem~\ref{thm:sp-arbitrary-rank-mixed-core}
gives $H^q(\mathfrak g,K_\infty;\mathcal A_{\mathfrak c}^{K_f})=0$,
a contradiction. Thus $d_n-q\ge2n$.
\end{enumerate}
In each case $q\le d_n-2n=n(n-1)$, proving \eqref{eq:sp-all-general-linear-supports}.
\end{proof}

Suppose now that $\mathfrak c$ has a cuspidal factor $\sigma$ on
$\Sp_{2m}(\A)$ with $m>0$. Recall from \eqref{eq:sp-weighted-tail-parameter}
that the Levi subgroup defining $\sigma_\infty$ by cohomological induction is
\[
 L_\sigma=\Sp_{2z}(\R)\times\prod_i\U(p_i,q_i),\qquad
 \kappa=\sum_i(p_i+q_i)=p_\sigma+q_\sigma,\qquad m=z+\kappa.
\]
Put
\[
 a=\lfloor\kappa/2\rfloor,\quad \epsilon=\kappa-2a,\quad
 C_\kappa=\frac{\kappa^2-6\kappa+\epsilon}{4},\quad
 T_\kappa(t)=t^2+(\kappa-3)t+C_\kappa .
\]

For $t\ge1$ take $\alpha=\max\{z+1,(\kappa+1)/2\}$ as in
Lemma~\ref{lem:sp-general-tail-anchor}. Then $L=\max(z,a)$.
By \eqref{eq:sp-nontail-edge-count},
\begin{equation}\label{eq:sp-general-tail-hole}
 h+b\le t-e-g+\eta+\max(0,a-z)\le t-e+\max(0,a-z).
\end{equation}
Among the $t$ pairs
\[
 (b_{\nu,i},b_{\nu,k_\nu+1-i})
 \qquad(1\le\nu\le\ell,\quad 1\le i\le\lfloor k_\nu/2\rfloor),
\]
let $k$ count those with $b_{\nu,i}>0$. Since $b_{\nu,k_\nu+1-i}>c_\nu>0$,
these are precisely the same-sign pairs. Their lower coordinates sum to
$B_+$ and satisfy $0<b_{\nu,i}<c_\nu\le\beta$. Thus they lie in
$[1,q]$, where $q=\lfloor\beta\rfloor$, as do all $r$ character coordinates.
Since
$(p_\sigma-q_\sigma)^2\ge\epsilon$, Proposition~\ref{prop:sp-general-tail-compact}
with $d=\kappa+2t$ gives
\begin{equation}\label{eq:sp-tail-before-cost}
 S\ge T_\kappa(t)+(d-2)(z+r)-D-2B_+ .
\end{equation}
Let $H\ge h+b$ and suppose $B_+\le k(q-\delta)-\binom k2+c$. The proof of
Lemma~\ref{lem:sp-coordinate-cost} then gives
\begin{equation}\label{eq:sp-low-kappa-joint-surplus}
 S\ge T_\kappa(t)-f_\delta(h,k;H)-c
                +(d-2-2k)z+(d-2-h-k)r .
\end{equation}
The following choices satisfy $\rho\le e$, so we may take
$H=t-\rho+\max(0,a-z)$.
\begin{equation}\label{eq:sp-rho-choices}
 \begin{array}{c|ccc}
 &\rho&\delta&c\\ \hline
 e=0\text{ or }e=1\ (\GL_3)&0&5&0\\
 e=1\ (\GL_4)&1&4&4\\
 e\ge2&2&0&0
 \end{array}
\end{equation}
Indeed ranks $2j$ and $2j+1$ contribute $j-1$ and $j$ to $e$.
In the first row every width is at least $11$ by \eqref{eq:CL},
so the lower coordinates are at most $q-5$. In the second row only
the inner pair of the rank-four factor can fail this bound. For
$k\ge1$ its inclusion gives
\[
 B_+\le q+(k-1)(q-5)-\binom{k-1}2
       =k(q-4)-\binom{k}2+4 .
\]
This increases the bound on the sum of the lower coordinates
in Lemma~\ref{lem:sp-coordinate-cost} by at most four for
$\delta=4$. When $k=0$ the sum is zero.

We use the notation of Proposition~\ref{prop:sp-general-tail-compact}
for the central block. Write $(A_1,\ldots,A_m)$ for the dominant
Harish--Chandra parameter of $\sigma_\infty$. By \eqref{eq:sp-real-parameter},
\[
 A_1>\cdots>A_\kappa>z,\qquad A_{\kappa+i}=z+1-i\quad(1\le i\le z).
\]

\begin{lemma}\label{lem:sp-tail-character-Cartan-collapse}
Suppose $t=0$. Let $\tau_0(0)$ be as in the table in
\S\ref{eqn: subsection-separation-constant-term} (row $b=0$, $x^{(0)}=0$).
Assume that the exponents of its $r$ characters $|\cdot|_\A^{t_j^0}$ satisfy
\[
 z<t_j^0<A_\kappa\qquad(j\in B_0).
\]
Put $N=m+r$. Let $V$ be a $\U(N)$-subquotient of
$V_0\otimes\D_{x^{(0)}}$ and let $F=E_\lambda$ be as in
Proposition~\ref{prop:sp-general-tail-compact}. Then
\begin{equation}\label{eq:sp-tail-character-Cartan-collapse}
 \operatorname{Hom}_{\U(N)}
 \bigl(\textstyle\bigwedge^q\mathfrak p_{G_N},V\otimes F\bigr)\ne0
 \quad\Longrightarrow\quad
 \min\{q,N(N+1)-q\}\ge R_\sigma+\kappa r,
\end{equation}
where $R_\sigma=\frac{\kappa(\kappa+1)}2+\kappa z-\sum_i p_iq_i$
by \eqref{eq:sp-weighted-tail-R}.
\end{lemma}

\begin{proof}
Suppose the Hom space in \eqref{eq:sp-tail-character-Cartan-collapse}
is nonzero. As in the proof of Proposition~\ref{prop:sp-general-tail-compact},
$V_0$ and $\bigwedge^q\mathfrak p_{G_N}\otimes F^\vee$ have a common
$\U(N)$-type. With $X$ as in that proof, put $X'=0_{r\times r}\oplus X$.
Since $t_j^0<A_\kappa$ for all $j\in B_0$, we have
\[
 x_i=A_i,\qquad
 \lambda_i=A_i-(N-i+1)=A_i-(m-i+1)-r\qquad(1\le i\le\kappa).
\]
Since $X'$ has exactly $\kappa$ nonzero entries, it follows that
\[
 \max X'(F^\vee)=d\eta_\sigma(X)-r\sum_i|X_i| .
\]
The weights of $\mathfrak p_{G_N}=\operatorname{Sym}^2\C^N\oplus
(\operatorname{Sym}^2\C^N)^*$ are $\beta=\pm(e_i+e_j)$,
$1\le i\le j\le N$, each with multiplicity one.
Choose a weight basis $(v_\beta)_\beta$ and a set $I$ of $q$ weights
such that $\bigwedge_{\beta\in I}v_\beta$ has maximal $X'$-weight.
By Frobenius reciprocity and \cite[Theorem~5.3(c)]{VZ},
\[
 \begin{aligned}
 \sum_{\beta\in I}\beta(X')
 &\ge d\eta_\sigma(X)+2\rho(\mathfrak u\cap\mathfrak p)(X)-\max X'(F^\vee)\\
 &=2\rho(\mathfrak u\cap\mathfrak p)(X)+r\sum_i|X_i|
   =\sum_{\beta(X')>0}\beta(X').
 \end{aligned}
\]
Hence
\[
 0\ge\sum_{\beta(X')>0}\beta(X')-\sum_{\beta\in I}\beta(X')
 =\sum_{\substack{\beta\notin I\\\beta(X')>0}}\beta(X')
  +\sum_{\substack{\beta\in I\\\beta(X')<0}}|\beta(X')|\ge0 .
\]
Both sums on the right vanish, so
\[
 \{\beta:\beta(X')>0\}\subseteq I\subseteq\{\beta:\beta(X')\ge0\}.
\]
By \eqref{eq:sp-weighted-tail-R}, $\mathfrak p_{G_m}$ contributes
$R_\sigma$ weights of each sign. For $1\le j,j'\le r$ and $1\le i\le m$,
$(e_j+e_{r+i})(X')=X_i$ and $(e_j+e_{j'})(X')=0$.
Thus the additional positive weights are $e_j+e_{r+i}$ for $X_i>0$
and $-e_j-e_{r+i}$ for $X_i<0$. By symmetry,
\[
 R_\sigma+r(p_\sigma+q_\sigma)=R_\sigma+\kappa r
 \le q\le N(N+1)-(R_\sigma+\kappa r).\qedhere
\]
\end{proof}

\begin{lemma}\label{lem:sp-ordered-character-tail}
Let $\mathfrak c$ be a $J_0$-compatible cuspidal support of $G_n$ with
full-level cuspidal factor $\sigma$ on $\Sp_{2m}(\A)$.
Let $m=z+\kappa$ as in \eqref{eq:sp-weighted-tail-parameter}.
Let $K_0$ be the connected component containing
$[0,\max\{z+1,(\kappa+1)/2\}]$ in Lemma~\ref{lem:sp-general-tail-anchor}.
Suppose $t=0$, that is, every general linear factor
$\pi_i|{\det}|_\A^{t_i^0}$ with $t_i^0\in K_0$ is a character.
If $\kappa\ge3$, or if $\kappa=2$ and $z\ge1$, then
\[
 H^q(\mathfrak g,K_\infty;\mathcal A_{\mathfrak c}^{K_f})=0
 \qquad(q>n(n-1)).
\]
\end{lemma}
\begin{proof}
In the construction of Lemma~\ref{lem:sp-general-tail-anchor}, adjoin
only $[0,z+1]$. Let $K_0'$ be the connected component of $0$ in
\[
 [0,z+1]\ \cup\ \{t_i^0\}_i\ \cup\
 \bigcup_{\substack{i<j,\ \pi_i\simeq\pi_j\\ t_i^0-t_j^0=1}}
 [t_j^0,t_i^0].
\]
Since $[0,z+1]\subseteq[0,\max\{z+1,(\kappa+1)/2\}]$, this union is
contained in the one defining $K_0$. Hence $K_0'\subseteq K_0$.

We check the hypotheses of Theorem~\ref{thm:sp-nongeneric-anchored-separation}.
For each pair in \eqref{eq:sp-anchor-difference}, the interval
$[t_j^0,t_i^0]$ joins the two exponents in the same component.
For \eqref{eq:sp-anchor-birth} we have $t_i^0=1/2\in[0,z+1]$.
For \eqref{eq:sp-anchor-existing}, Lemma~\ref{lem:sp-general-tail-anchor}
gives $t_i^0\in K_0$. Since $t=0$, $\rho\simeq\pi_i$ is a character.
Thus, by the proof of Lemma~\ref{lem:sp-general-tail-anchor},
\[
 \dim\phi_{\rho_\infty}=1
 \quad\Longrightarrow\quad d=2z+1
 \quad\Longrightarrow\quad t_i^0=(d+1)/2=z+1 .
\]
Thus Theorem~\ref{thm:sp-nongeneric-anchored-separation} applies with
terminal part $\{i:t_i^0\in K_0'\}$.

Since $K_0'\subseteq K_0$ and $t=0$, all general linear factors in
this part are characters. Let $r$ be their number. By \eqref{eq:IC},
none of their exponents lies in $\{1,\ldots,z\}$.
Since the edges in $K_0'$ join consecutive
integers, these exponents are $z+1,\ldots,z+r$, possibly none.
Put $v=z+r$.
Then $A_\kappa>v$ by \eqref{eq:IC}, so
Lemma~\ref{lem:sp-tail-character-Cartan-collapse} gives
\[
 \begin{aligned}
 N&=\kappa+v,\qquad J_0^C=\binom{\kappa+1}2+\kappa v-\sum_i p_iq_i,\\
 S&\ge C_\kappa+(\kappa-2)v
     \qquad\bigl(\textstyle\sum_i p_iq_i\le\lfloor\kappa^2/4\rfloor\bigr).
 \end{aligned}
\]
For $\kappa\ge7$ this is positive. For $\kappa=2$, $z\ge1$,
Lemma~\ref{lem:sp-weighted-tail-small-kappa} gives two singleton
blocks with coordinates $x>y\ge v+1$, $x-y\ge11$. Thus
$S=-1$ and $|\lambda|\ge x-N\ge10$.

Suppose $3\le\kappa\le6$. By Corollary~\ref{cor:sp-small-coordinate-cusp},
$A_1\ge7$.
Suppose there are at least two unitary blocks. Recall that
$d_i=p_i+q_i\ge1$ and $\sum_i d_i=\kappa$.
Put $f(j)=\lfloor j^2/4\rfloor$ for $j\in\Z_{\ge0}$.
For integers $x\ge y\ge1$,
\[
 f(x+1)+f(y-1)-f(x)-f(y)
 =\left\lfloor\frac{x+1}{2}\right\rfloor
  -\left\lfloor\frac y2\right\rfloor\ge0.
\]
While the largest entry $x$ of $(d_i)_i$ is less than $\kappa-1$,
choose another positive entry $y$ and replace $(x,y)$ by $(x+1,y-1)$.
Thus $\sum_i f(d_i)$ does not decrease, and the final entries are
$\kappa-1,1,0,\ldots,0$ up to order.
Since $4p_iq_i\le d_i^2$ and $f(0)=f(1)=0$, we obtain
\[
 \sum_i p_iq_i\le\sum_i f(d_i)\le f(\kappa-1)+f(1)
 =\left\lfloor\frac{(\kappa-1)^2}4\right\rfloor .
\]
Since $S=J_0^C-2N$ and $N=\kappa+v$, we obtain
\[
 S\ge\frac{\kappa(\kappa-3)}2-f(\kappa-1)+(\kappa-2)v
 =\begin{cases}
 v-1  & \kappa=3,\\
 2v   & \kappa=4,\\
 3v+1 & \kappa=5,\\
 4v+3 & \kappa=6.
 \end{cases}
\]
Thus $S\ge\kappa+v-4=N-4$ in each case.
Since $A_1>v$, we have $|\lambda|\ge\lambda_1=A_1-N\ge7-N$.
Hence
\[
 2S+|\lambda|\ge2(N-4)+(7-N)=N-1\ge2.
\]

For one block its coordinates are $b,\ldots,b+\kappa-1$, where
$b\ge8-\kappa$. Hence $|\lambda|=\kappa(b-v-1)$. For $S\le0$
the bounds are
\[
 \begin{array}{c|c|c|c}
 \kappa&v&\text{upper bound for }{-S}&\text{lower bound for }|\lambda|\\ \hline
 3&0,1,2&2-v&3(4-v)\\
 4&0,1&2-2v&4(3-v)\\
 5&0&1&10\\
 6&0&0&6
 \end{array}
\]
Each row gives $2S+|\lambda|\ge6$. Thus \eqref{eq:sp-central-test}
holds in all cases, with $\delta=-S$ when $S\le0$.

If $H^q(\mathfrak g,K_\infty;\mathcal A_{\mathfrak c}^{K_f})\ne0$,
then \eqref{eq:HS} has a nonzero $E_2$-term of total degree $q$.
By \eqref{eq:sp-remaining-mixed-implication} and
Lemma~\ref{lem:sp-central-block-exterior-slack},
\[
 d_n-q\ge J_C\ge2n
 \quad\Longrightarrow\quad q\le d_n-2n=n(n-1).\qedhere
\]
\end{proof}

\begin{theorem}\label{thm:sp-general-tail-uniform-large}
Let $\mathfrak c$ be a full-level cuspidal support compatible with
$J_0$, with symplectic factor $\sigma$. If $\kappa\ge5$, or if
$\kappa\ge2$ and $z\ge1$, then
\[
 H^q(\mathfrak g,K_\infty;\mathcal A_{\mathfrak c}^{K_f})=0
 \qquad(q>n(n-1)).
\]
\end{theorem}
\begin{proof}
For $t=0$ apply Lemma~\ref{lem:sp-ordered-character-tail} to conclude.
Let $t\ge1$. We use the three choices of $\rho$ in \eqref{eq:sp-rho-choices}.

\emph{Case 1. $\kappa\ge5$.}
Recall that $v=z+r$ as defined before Proposition~\ref{prop:sp-general-tail-compact}
and $a=\lfloor\kappa/2\rfloor$ as defined before \eqref{eq:sp-general-tail-hole}.
Since $\rho\le e$ by \eqref{eq:sp-rho-choices} and $z\ge0$,
\eqref{eq:sp-general-tail-hole} gives
\[
 h+b\le t-e+\max(0,a-z)\le t-\rho+\max(0,a-z)\le t+a-\rho.
\]
As in Lemma~\ref{lem:sp-coordinate-cost}, \eqref{eq:sp-low-kappa-joint-surplus}
holds for any integer $H\ge h+b$. Thus we may take $H=t+a-\rho$.
Since $k\le t$ and $h\le H$,
both coefficients of $z,r$ in \eqref{eq:sp-low-kappa-joint-surplus}
are at least $a+\epsilon+\rho-2$. For $x=t-k\ge0$ we have
\[
 \begin{aligned}
 f_\delta(h,k;H)&\le F(k):=H^2/4+(3H/2+1-\delta)k-3k^2/4,\\
 F(t-x)-F(t)&=-\bigl(3(a-\rho)/2+1-\delta\bigr)x-3x^2/4.
 \end{aligned}
\]
The last line is nonpositive except in the first two rows for
$\kappa=5$, where its maximum is $1/3$ and $3/4$, respectively.
Denote these upper bounds by $E$, taking $E=0$ otherwise. Then
\[
 S\ge(\epsilon+2\rho+\delta-4)t+C_\kappa
 -\tfrac14(a-\rho)^2-c-E+(a+\epsilon+\rho-2)v.
\]
Substitute $C_\kappa=a^2+(\epsilon-3)a-\epsilon$ and round up
where needed. For $a\ge4$ each bound is minimized at
$a=4$, $\epsilon=0$. We obtain the following bounds $S(\kappa, \rho)$ for $S$.
\[
 \begin{array}{c|ccc}
 S(\kappa, \rho)&\rho=0&\rho=1&\rho=2\\ \hline
 \kappa=5&2t-2+v&3t-6+2v&t-1+3v\\
 \kappa=6&t-2+v&2t-5+2v&3v\\
 \kappa=7&2t-1/4&3t-3&t+7/4\\
 \kappa\ge8&t&2t-9/4&3
 \end{array}
\]
The last two columns require $t\ge2$. It remains to consider
$S(\kappa,\rho)\le0$, so $\kappa=5$ or $6$.

Suppose $v=0$. Then $z=r=0$, $D=o=0$ and $\ell=t-e$.
By \eqref{eq:sp-tail-before-cost},
\[
 S\ge T_\kappa(t)-2B_+,\qquad T_5(t)=t^2+2t-1,\qquad T_6(t)=t^2+3t.
\]
Only the $\ell-g\le\ell-1$ cuspidal edges can extend $[0,\alpha]$.
Since $\lfloor\alpha\rfloor=3$ and $\rho\le e$, we have
\[
 q=\lfloor\beta\rfloor\le3+\ell-1=t+2-e\le t+2-\rho.
\]
For $\rho=2$, $t=\ell+e\ge3$. We obtain the following bounds.
\[
 \begin{array}{c|c|c|c|c}
 \rho&(\kappa,t)&\text{upper bound for }q&
 \text{upper bound for }2B_+&\text{lower bound for }S\\ \hline
 0&(5,1),(6,1),(6,2)&4&0&2\\
 1&(5,2),(6,2)&3&6&1\\
 2&(6,t),\ t\ge3&t&t(t+1)&2t
 \end{array}
\]
Indeed, for $\rho=0$, $0\le B_+\le k(q-5)-\binom k2\le-k$,
so $k=0$. For $\rho=1$ and $k\ge1$, the estimate following
\eqref{eq:sp-rho-choices} gives $B_+\le k(q-4)-\binom k2+4\le3$.
For $\rho=2$ the lower coordinates are distinct integers in $[1,t]$,
so $2B_+\le2\sum_{i=1}^t i=t(t+1)$. Thus $S>0$.

For $v>0$ only $\kappa=6$, $t=v=1$, $\rho=0$ remains.
One factor and at most one character give $q\le3$, $k=0$.
At most one coordinate is displaced, so $D\le2<T_6(1)$.

\emph{Case 2. $2\le\kappa\le4$, $z\ge2$.}
Take $H=t-\rho$. Then $k\le h\le H\le t$ and
$T_\kappa(t)\ge T_2(t)=t^2-t-2$. Hence
\[
 S\ge t^2+3t-2-(f_\delta+4k)-c .
\]
By the proof of Lemma~\ref{lem:sp-coordinate-cost},
$f_5+4k=f_1\le H^2$ and $f_4+4k=f_0\le H(H+1)$.
Using $k\le H$ and \eqref{eq:sp-rho-choices}, we obtain
\[
 \begin{array}{c|c|c|c}
 \rho&c&\text{upper bound for }f_\delta+4k&\text{lower bound for }S\\ \hline
 0&0&t^2&3t-2\\
 1&4&t(t-1)&4t-6\\
 2&0&(t-2)(t+3)&2t+4
 \end{array}
\]
Thus $S>0$ in all three cases.

\emph{Case 3. $2\le\kappa\le4$, $z=1$.}
For $\kappa=2$ use $H=t-\rho$. We have
\[
 S-(2t-h-k)r\ge t^2+t-2-(f_\delta+2k)-c .
\]
As in the proof of Lemma~\ref{lem:sp-coordinate-cost}, put $x=H-h$ and
$y=H-k$. The inequality $-x^2+xy-y^2+jy\le j^2/3$ for $j=2,1$
and integrality give
\[
 f_5+2k=f_3\le(H-1)^2,\qquad f_4+2k=f_2\le H^2-H.
\]
Using $f_0\le H(H+1)$, $k\le H$ and \eqref{eq:sp-rho-choices}, we obtain
\[
 \begin{array}{c|c|c|c}
 \rho&c&\text{upper bound for }f_\delta+2k&
 \text{lower bound for }S-(2t-h-k)r\\ \hline
 0&0&(t-1)^2&3t-3\\
 1&4&(t-1)(t-2)&4t-8\\
 2&0&(t-2)(t+1)&2t
 \end{array}
\]
Since $k\le h\le H=t-\rho$, we have $2t-h-k\ge2\rho$.
For $\rho=1$, the rank-four factor in \eqref{eq:sp-rho-choices}
gives $t\ge2$. Thus $S\ge(2t-h-k)r\ge0$. The last column gives
\[
 S=0\quad\Longrightarrow\quad
 (\rho,t)\in\{(0,1),(1,2)\},\qquad (2t-h-k)r=0.
\]
Suppose $S=0$. If $r>0$, then $h+k=2t$ forces $h=k=t$ and
$\rho=0$, so $h=k=t=H=1$. With $(\delta,c)=(5,0)$ we obtain
\[
 f_5(1,1;1)=-3,\qquad S\ge-f_5(1,1;1)-2=1,
\]
a contradiction. Hence $r=0$ and $N=\kappa+2t+z+r=3+2t\le7$.
Since $\kappa=2$ and $m=z+\kappa=3$,
Lemma~\ref{lem:sp-weighted-tail-small-kappa} gives
$A_2\ge2$ and $A_1-A_2\ge11$. Thus
\[
 |\lambda|\ge\lambda_1=x_1-N\ge A_1-N\ge13-7=6,
\]
which gives \eqref{eq:sp-central-test} with $\delta=0$.

For $\kappa=3$ the same $H$ works and the lower bound for $S$ in
\eqref{eq:sp-low-kappa-joint-surplus} increases by $t+1+r$.
For $\kappa=4$ take $H=t-\rho+1$.
Then $d-2-h-k\ge1$ and
\[
 S\ge t^2+3t-f_\delta-2k-c
 \ge\begin{cases}
 3t&\rho=0,\quad f_3\le t^2,\\
 4t-4&\rho=1,\quad f_2\le t^2-t,\\
 2t+2&\rho=2,\quad f_0\le t(t-1),\ k\le t-1 .
 \end{cases}
\]
These bounds are positive.

In all three cases $2S+|\lambda|\ge2$. By Lemma~\ref{lem:sp-central-block-exterior-slack}
and \eqref{eq:sp-remaining-mixed-implication}, every nonzero $E_2$-term
in \eqref{eq:HS} has total degree $q$ satisfying $d_n-q\ge J_C\ge2n$.
Since $d_n-2n=n(n-1)$, we conclude that
\[
 H^q(\mathfrak g,K_\infty;\mathcal A_{\mathfrak c}^{K_f})=0
 \qquad(q>n(n-1)).\qedhere
\]
\end{proof}

\begin{theorem}\label{thm:main}\label{thm:sp-all-fine-supports}
Let $n\ge1$.
\begin{enumerate}[label=\textup{(\roman*)},leftmargin=2em]
\item For every full-level cuspidal support
$\mathfrak c$ of $G_n$ compatible with $J_0$, with all finite derivatives,
\[
 H^q(\mathfrak g,K_\infty;\mathcal A_{\mathfrak c}^{K_f})=0
 \qquad(q>n(n-1)).
\]
\item For every integer $0\le i<n$,
\[
 H^{n^2-i}(\Gamma_n;\Q)=0.
\]
\end{enumerate}
\end{theorem}

\begin{proof}
\textup{(i)} If $m=0$, apply Theorem~\ref{thm:sp-all-general-linear-supports} to conclude.
Otherwise $\kappa\ge1$ and $\kappa=1$ implies $z=0$ by
Lemma~\ref{lem:sp-weighted-tail-small-kappa}.
The remaining cases give $d_n-q\ge2n$ as follows.
\[
 \begin{array}{c|c}
 (z\ge1,\ \kappa\ge2)\ \text{or}\ \kappa\ge5
   &\text{Theorem~\ref{thm:sp-general-tail-uniform-large}}\\
 z=0,\ m=\kappa\in\{1,2\}
   &\text{Theorem~\ref{thm:sp-small-one-two-tail-all-supports}}\\
 z=0,\ m=\kappa\in\{3,4\}
   &\text{Theorem~\ref{thm:sp-three-four-active-all-supports}}
 \end{array}
\]
This includes $m=n$. In that case applying the result to the
cuspidal contragredient gives vanishing also for $q<2n$ by
relative duality.

\textup{(ii)} Let $0\le i<n$ and put $q=n^2-i>n(n-1)$.
By Lemma~\ref{lem:sp-final-fine-support-reduction}, every support
$\mathfrak c$ in the sum of Proposition~\ref{prop:conditional} with
$\mathcal A_{\mathfrak c}^{K_f}\ne0$ satisfies the hypotheses of
\textup{(i)}. Thus, by \textup{(i)},
\[
 H^q(\Gamma_n;\Q)\otimes_\Q\C
 \simeq H^q(\Gamma_n;\C)
 \simeq\bigoplus_{\mathfrak c}
 H^q(\mathfrak g,K_\infty;\mathcal A_{\mathfrak c}^{K_f})=0.
\]
Since scalar extension is faithful, $H^{n^2-i}(\Gamma_n;\Q)=0$.
\end{proof}

\section{Exceptional cases}\label{sec:mixed-cohomology}

It remains to treat $z=0$, $m=\kappa\le4$.

\begin{theorem}\label{thm:sp-small-one-two-tail-all-supports}
Let $\mathfrak c$ be a $J_0$-compatible cuspidal support of $G_n$ with
a full-level cuspidal factor $\sigma$ on $\Sp_{2m}(\A)$, where $m=1$ or $2$.
Then
\[
 H^q(\mathfrak g,K_\infty;\mathcal A_{\mathfrak c}^{K_f})=0
 \qquad(q>n(n-1)).
\]
\end{theorem}

\begin{proof}
Lemma~\ref{lem:sp-weighted-tail-small-kappa} gives $z=0$.
By Lemma~\ref{lem:sp-final-fine-support-reduction}\textup{(ii)}, we may
write the dominant Harish--Chandra parameter of $\sigma_\infty$ as
$A=(a)$ with $1\le a\le n$ if $m=1$, and $A=(a,b)$ with
$1\le b<a\le n$ if $m=2$.

Write $\psi_\sigma=\boxplus_j\pi_j[d_j]$ with $\pi_j$ cuspidal on
$\GL_{r_j}(\A)$. Since $z=0$, the unique entry $0$ of the infinitesimal
character of $\operatorname{Std}\circ\psi_{\sigma,\infty}$ comes from
$\eta\boxtimes\nu_1$ in \eqref{eq:sp-weighted-tail-parameter}.
Comparing with the decomposition in the proof of
Lemma~\ref{lem:sp-final-fine-support-reduction}\textup{(ii)}, we find
a unique $j_0$ such that
\[
 \eta\boxtimes\nu_1\subseteq
 L(\pi_{j_0,\infty})\boxtimes\nu_{d_{j_0}}.
\]
Thus $d_{j_0}=1$. Apart from this one copy of $\eta$, all irreducible
summands of the $L(\pi_{j,\infty})$ have dimension two. Hence
$r_{j_0}$ is odd and $r_j$ is even for $j\ne j_0$.
By the proof of Lemma~\ref{lem:sp-weighted-tail-small-kappa},
$r_j=2$ implies that $d_j$ is even.
Since $\sum_j r_jd_j=2m+1\in\{3,5\}$, we obtain the following cases,
where $\rho_k$ and $\pi$ are cuspidal on $\GL_k(\A)$ and $\GL_2(\A)$,
respectively.
\[
 \begin{array}{c|c|l}
 m&\psi_\sigma&\text{restrictions}\\ \hline
 1&\rho_3[1]&2a=w(\rho_3)\ge22\quad\text{by }\eqref{eq:CL}\\
 2&\rho_5[1]&a\ge7\quad\text{by Corollary~\ref{cor:sp-small-coordinate-cusp}}\\
 2&\rho_4[1]\boxplus1[1]&a-b\ge11\\
 2&\pi[2]\boxplus1[1]&a=b+1,\quad 2b+1\ge11,\quad
    \Lambda(1/2,\pi)=0 .
 \end{array}
\]
In the third row, $\rho_4$ is orthogonal with entries $\pm a,\pm b$
at infinity. As in the proof of Lemma~\ref{lem:sp-weighted-tail-small-kappa},
\[
 0<O(2a,2b)=\dim S_{a+b+1}(\SL_2(\Z))\,\dim S_{a-b+1}(\SL_2(\Z))
 \quad\Longrightarrow\quad a-b+1\ge12.
\]
In the last row, \eqref{eq:sp-arthur-restriction} and \eqref{eq:CL} give
\[
 (a,b)=\left(\frac{w(\pi)+1}{2},\frac{w(\pi)-1}{2}\right)
 \quad\Longrightarrow\quad a=b+1,\qquad 2b+1=w(\pi)\ge11.
\]
Thus $\pi$ corresponds to a level-one cuspidal Hecke eigenform of
weight $2b+2$.
If $\Lambda(1/2,\pi)\ne0$, then Proposition~\ref{prop:sp-weighted-SK-residual}
with $m=2$ implies that $\sigma$ is residual, contrary to cuspidality.

In the construction of Lemma~\ref{lem:sp-general-tail-anchor}, adjoin
$[0,\alpha]$ with $\alpha=1$, except that $\alpha=3/2$ in the last
row if $\pi_i\simeq\pi$ and $t_i^0=3/2$ for some $i$.
Indeed, \eqref{eq:sp-anchor-birth} gives $t_i^0=1/2$, while
\eqref{eq:sp-anchor-existing} and the table give
\[
 t_i^0=\frac{d+1}{2}=
 \begin{cases}
  1,&\rho[1]\subset\psi_\sigma,\quad\pi_i\simeq\rho,\\
  3/2,&\pi[2]\subset\psi_\sigma,\quad\pi_i\simeq\pi.
 \end{cases}
\]
Thus each such $t_i^0$ lies in $[0,\alpha]$, so $i\in B_0$.
For each pair $(i,j)$ in \eqref{eq:sp-anchor-difference}, the interval
$[t_j^0,t_i^0]$ joins the two exponents, so $i,j$ lie in the same part.
Hence
Theorem~\ref{thm:sp-nongeneric-anchored-separation} applies.
For $N=m+2t+r$, \eqref{eq:sp-tail-before-cost} gives
\begin{equation}\label{eq:sp-one-two-tail-surplus}
 S+D+2B_+\ge
 \begin{cases}
 t^2-2t-1+(2t-1)r,&m=1,\\
 t^2-t-2+2tr,&m=2 .
 \end{cases}
\end{equation}
For $t\ge1$ the second bound minus the first is $t-1+r\ge0$.

In each of the following four cases we prove $2S+|\lambda|\ge2$,
where $S=J_0^C-2N$. By Lemma~\ref{lem:sp-central-block-exterior-slack}
and \eqref{eq:sp-remaining-mixed-implication}, every nonzero $E_2$-term
in \eqref{eq:HS} then has total degree $q\le d_n-2n=n(n-1)$.

\emph{Case 1. $t\ge2$, $r=0$.}
Then $o=D=0$ and $\beta\le\alpha+\ell-g$.
Recall from the paragraph following \eqref{eq:sp-general-tail-hole}
that $(b_{\nu,i},b_{\nu,k_\nu+1-i})$ is a same-sign pair if and only if
$b_{\nu,i}>0$.
If $e=0$, then $\ell=t$ and $k_\nu=2$ for every $1\le\nu\le\ell$.
By \eqref{eq:CL}, $b_{\nu,2}-b_{\nu,1}=w(\pi_\nu)\ge11$.
Since $\alpha\le3/2$ and $g\ge1$, each same-sign pair satisfies
\[
 0<b_{\nu,1}=c_\nu-\frac{w(\pi_\nu)}2
 \le\beta-\frac{11}2\le\frac32+t-1-\frac{11}2=t-5.
\]
For $e\ge1$ the lower coordinates of same-sign pairs are at most
\[
 \lfloor\alpha-1/2\rfloor+t-e-g\le t-2 ,
\]
since $\alpha=3/2$ requires a rank-two factor and hence $g\ge2$
in this case. Thus, with $x_+=\max(x,0)$,
\[
 2B_+\le
 \begin{cases}
 (t-5)_+((t-5)_++1),&e=0,\\
 (t-2)(t-1),&e\ge1 .
 \end{cases}
\]
For $t\ge3$ this gives $S>0$ except possibly $t=3$, $m=1$,
$e\ge1$. Then $e+g\ge3$ since a rank-four factor with $e=1$
must occur with a rank-two factor. Hence $B_+=0$ and $S\ge2$.

For $t=2$ both pairs have opposite signs. By \eqref{eq:CL}, the sum
of the absolute values of their four entries is at least $\min(22,19+3)=22$.
Hence
\[
 \begin{array}{c|c|c|c}
 m&N&\text{lower bound for }S&\text{lower bound for }|\lambda|\\ \hline
 1&5&-1&11-5=6\\
 2&6&0&22+8-21=9 .
 \end{array}
\]
Here $a+b\ge8$ in rank two. Apply \eqref{eq:sp-central-test}.

\emph{Case 2. $t\ge2$, $r\ge1$.}
If $e\ge1$, we may take $H=t-2$ in
\eqref{eq:sp-tail-cost-remove-zero-string}. Indeed
\[
 h+b_0\le t-e-g+\eta+\mathbf{1}_{\alpha=3/2},
\]
where $b_0$ counts the exterior coordinates in $[1,q]$.
For $\alpha=3/2$ we have $g\ge2$ and $\eta=1$ forces $e\ge2$.
For $\alpha=1$ the only exception to $e+g-\eta\ge2$ would be
$e=g=\eta=1$. Then $\beta=1$ by Lemma~\ref{lem:sp-centre-edge-count}
and the sole factor has rank four, so $r=0$.
Consequently
\[
 D+2B_+\le2(t-2)r+(t-2)(t-1),\qquad
 S\ge t-3+3r>0 .
\]

For $e=0$, $\eta=0$ since $\beta=1$ would require the character
$1$ when $r\ge1$. Use $f_5\le H^2-4H+5$ to obtain
\[
 \begin{array}{c|c|c}
 \alpha&H&\text{lower bound for }S\\ \hline
 1&t-1&4t-11+r\\
 3/2&t&3t-7 .
 \end{array}
\]
Both bounds are positive for $t\ge3$. For $t=2$ substitute
$k\le h\le H$ in $f_5$ to get
\[
 \begin{array}{c|ccc}
 \max_h f_5(h,k;H)&k=0&k=1&k=2\\ \hline
 H=1&0&-3&\text{---}\\
 H=2&1&-1&-4 .
 \end{array}
\]
Thus $S\ge\min(2r-1,r+2)>0$ for $H=1$, and
$S\ge\min(2r-1,r+1,4)>0$ for $H=2$.

\emph{Case 3. $t=1$.}
We have $\ell=1$ and $k_1\in\{2,3\}$, so there is no positive cuspidal edge.
For $k_1=2$ the characters form $1,\ldots,r$.
If $c_1\le\alpha$, then $c_1-w(\pi_1)/2\le3/2-11/2<0$ by \eqref{eq:CL}.
Otherwise $c_1$ lies on a character edge in $[1,r]$, so
$c_1-w(\pi_1)/2<0$ by \eqref{eq:IC}.
For $k_1=3$ the occupied integral centre
cannot meet a character edge. It equals one, so $r=1$ and
$w(\pi_1)\ge22$ by \eqref{eq:CL}. Thus $D=B_+=0$.

In the notation preceding Proposition~\ref{prop:sp-general-tail-compact},
$\lambda_j=x_j-(N-j+1)$, where $x_1>\cdots>x_N>0$ and $N=m+2+r$.
For $m=1$, we have $x_1\ge a\ge11$, so
\[
 |\lambda|\ge\lambda_1=x_1-(3+r)\ge8-r.
\]
For $m=2$, we have $a+b\ge8$. The two entries of the unique pair
have opposite signs, so their absolute values sum to $w(\pi_1)\ge11$
by \eqref{eq:CL}. Together with $a,b$ they give four of the $x_j$.
Hence
\[
 |\lambda|\ge\sum_{j=1}^4\lambda_j
 =\sum_{j=1}^4 x_j-(4r+10)
 \ge a+b+w(\pi_1)-(4r+10)\ge9-4r.
\]
Combining these bounds with \eqref{eq:sp-one-two-tail-surplus} gives
\[
 \begin{array}{c|c|c|c}
 m&\text{lower bound for }S&\text{lower bound for }|\lambda|
  &\text{lower bound for }2S+|\lambda|\\ \hline
 1&r-2&8-r&4+r\\
 2&2r-2&9-4r&5 .
 \end{array}
\]
Thus $2S+|\lambda|\ge2$ in both cases.

\emph{Case 4. $t=0$.}
The character exponents are $1,\ldots,s$, where $s=r$ and $N=m+s$.
By \eqref{eq:IC}, $a>s$ if $m=1$ and $a>b>s$ if $m=2$. Thus
\[
 \lambda+\rho_N=(A,s,\ldots,1),\qquad
 |\lambda|=
 \begin{cases}
 a-s-1,&m=1,\\
 a+b-2s-3,&m=2.
 \end{cases}
\]
Lemma~\ref{lem:sp-tail-character-Cartan-collapse} gives $J_0^C\ge R_\sigma+ms$.
We use this bound for $s=0$ or $\psi_\sigma=\rho_4[1]\boxplus1[1]$.

For the other three parameters and $s>0$, write the exponents as
$j+\delta_j$ for $1\le j\le s$.
For $\psi_\sigma=\rho_3[1]$ or $\rho_5[1]$, there is no summand $1[d]$,
so \eqref{eq:sp-anchor-existing} cannot hold for a character.
For $\psi_\sigma=\pi[2]\boxplus1[1]$, \eqref{eq:sp-nongeneric-character-scalar}
gives
\[
 r(x,\sigma)=\frac{\Lambda(x-1/2,\pi)}{\Lambda(x+3/2,\pi)}
 \frac{\Lambda(x)}{\Lambda(x+1)},\qquad x=1+\delta_1.
\]
At $x=1$ both denominators are nonzero and the zero of $\Lambda(x-1/2,\pi)$
cancels the simple pole of $\Lambda(x)$. The normalized real operator is
holomorphic by Lemma~\ref{lem:sp-nongeneric-character-normalizer}.
Thus we may omit $\delta_1$ in \eqref{eq:sp-nongeneric-internal-regularizer}
without changing $\mathcal A_0$ by Lemma~\ref{lem:sp-coefficient-independence}.

In all three cases the remaining product $\prod_{j=2}^s(\delta_j-\delta_{j-1})$
is independent of the common shift $y=s^{-1}\sum_{j=1}^s\delta_j$.
Let $Q\subset G_N$ be the standard maximal parabolic with Levi
$\GL_s\times\Sp_{2m}$. By Proposition~\ref{prop:sp-common-constant-term},
\eqref{eq:sep-outer-induction} and the proof of
Corollary~\ref{cor:sp-consecutive-character-block},
\[
 \mathcal A_0\simeq
 I_Q\left(\mathcal A_{s,1}^{K_{s,f}}|{\det}|^{(s+1)/2}
       \boxtimes\sigma_\infty\right)\otimes\D_y,
\]
with the action obtained by differentiating $|{\det}|^{(s+1)/2+y}$.
For a nonzero summand in \eqref{eq:HS}, \eqref{eq:sp-levi-matching} and
\eqref{eq:Kostant} give
\[
 v^{-1}(\lambda+\rho_N)=(-1,\ldots,-s;A),\qquad
 V_{\mu_v}^{M_Q}\simeq{\det}^{-N-1}\boxtimes E_{A-\rho_m}.
\]
Only the $ms$ roots $e_i+e_{s+j}$ with $1\le i\le s$, $1\le j\le m$
contribute to \eqref{eq:complementary-roots}, since $A_j-i>0$.
As in the proof of Lemma~\ref{lem:sp-degree-after-separation}, $I_s/s$
acts on $\D_y$ by multiplication by $y$, so the split centre contributes
$1$ by Lemma~\ref{lem:jets}. By Proposition~\ref{prop:sp-typeA-toral-input},
Lemma~\ref{lem:sp-tail-character-Cartan-collapse} with $r=0$ and \eqref{eq:degree},
\[
 J_0^C\ge R_\sigma+(2s-2)+ms+1=R_\sigma+(m+2)s-1.
\]

By \eqref{eq:sp-weighted-tail-parameter} and \eqref{eq:sp-weighted-tail-R},
the singleton blocks in the first three rows give $R_\sigma=m(m+1)/2$.
In the last row $p_1+q_1=2$, so $R_\sigma=3-p_1q_1\ge2$.
Using $2s-1\ge s$ for $s>0$ and $S=J_0^C-2(m+s)$, we obtain for all $s\ge0$
\[
 \begin{array}{c|c|l}
 \psi_\sigma&\text{lower bound for }J_0^C&\text{lower bound for }2S+|\lambda|\\ \hline
 \rho_3[1]&3s&a+s-5\ge6\\
 \rho_5[1]&3+3s&a+b-5\ge3\\
 \rho_4[1]\boxplus1[1]&3+2s&(a-b)+2(b-s)-5\ge8\\
 \pi[2]\boxplus1[1]&2+3s&a+b-7\ge4 .
 \end{array}
\]
Thus $2S+|\lambda|\ge2$ in all cases.
\end{proof}

\begin{theorem}\label{thm:sp-three-four-active-all-supports}
Let $\kappa=3$ or $4$ and $z=0$. Every full-level cuspidal support
$\mathfrak c$ compatible with $J_0$ and having this symplectic factor satisfies
\[
 H^q(\mathfrak g,K_\infty;\mathcal A_{\mathfrak c}^{K_f})=0
 \qquad(q>n(n-1)).
\]
\end{theorem}
\begin{proof}
Use $\alpha=(\kappa+1)/2$. For $t=0$ apply
Lemma~\ref{lem:sp-ordered-character-tail}. For $t\ge1$,
\eqref{eq:sp-tail-before-cost} reads
\[
 S\ge T_\kappa(t)+(\kappa+2t-2)r-D-2B_+,
 \qquad T_3(t)=t^2-2,\quad T_4(t)=t^2+t-2 .
\]

\emph{Case 1. $r=0$.}
Then $D=o=0$ and $\beta\le(\kappa+1)/2+t-e-1$.
Write $x_+=\max(x,0)$. A same-sign pair of width $w$ has lower
coordinate at most $\lfloor\beta-w/2\rfloor$.

For $e=0$ all widths are at least $11$. Thus
\[
 2B_+\le(t-3)_+((t-3)_++1)<t^2-2\qquad(t\ge2).
\]
For $t=1$ the pair has opposite signs. The largest tail coordinate
is at least seven by Corollary~\ref{cor:sp-small-coordinate-cusp}.
With $N=\kappa+2$,
\[
 |\lambda|\ge11+7+\binom{\kappa}2-\binom{N+1}2
 =\begin{cases}6&\kappa=3,\\3&\kappa=4 .\end{cases}
\]
This covers $S\ge-1,0$, respectively.

For $e=1$ one factor has rank four, the others rank two.
All lower coordinates are at most $L'=(t-4)_+$ except possibly that
of the inner rank-four pair, which is at most $t+\kappa-4$. Thus
\[
 S\ge T_\kappa(t)-2(t+\kappa-4)-L'(L'+1)
   \ge t(t-2)-L'(L'+1) .
\]
This is positive for $t\ge3$. For $t=2$ we have $S\ge0$.
The width at least $19$ gives an absolute coordinate at least $10$,
so $|\lambda|\ge10-N\ge2$.

For $e\ge2$ the lower coordinates are at most $t-2,t-1$,
respectively. Distinctness gives
\[
 S\ge\begin{cases}
 t^2-2-(t-2)(t-1)=3t-4,&\kappa=3,\\
 t^2+t-2-(t-1)t=2t-2,&\kappa=4 .
 \end{cases}
\]
Both bounds are positive.

\emph{Case 2. $r\ge1$.}
By \eqref{eq:sp-general-tail-hole},
$h+b\le t-e+\lfloor\kappa/2\rfloor-g+\eta$.
If $\eta=1$ and $\beta=\alpha$, then $\kappa=3$ and
$h+b=2-r\le1$. Otherwise $\eta=1$ requires $e\ge2$ by
Lemma~\ref{lem:sp-centre-edge-count}.

First suppose $e=0$ or $e=1$ with a rank-three factor.
Take $H=t,t+1$ for $\kappa=3,4$ respectively. Since all widths
are at least $11$, \eqref{eq:sp-low-kappa-joint-surplus} gives
\[
 S\ge T_\kappa(t)+(\kappa+2t-2-H-t)r-(H^2-4H+5)
 \ge\begin{cases}
 4t-7+r,&\kappa=3,\\
 3t-4+r,&\kappa=4 .
 \end{cases}
\]
This is positive for $t\ge2$. For $t=1$ use
\[
 \begin{array}{c|cc|c}
 &\max_h f_5(h,0;H)&\max_h f_5(h,1;H)&\text{lower bound for }S\\ \hline
 H=1&0&-3&\min(2r-1,r+2)\\
 H=2&1&-1&\min(2r-1,r+1) .
 \end{array}
\]

Now suppose $e=1$ with a rank-four factor, or $e\ge2$.
Then $H=t-1,t$ respectively for $\kappa=3,4$ suffices. Indeed
$e+g-\eta\ge2$ except possibly when $\beta=\alpha$, $\eta=1$,
where $h+b\le1$ and $t\ge2$. With $f_0\le H(H+1)$ we have
\[
 S\ge T_\kappa(t)+(\kappa+2t-2-2H)r-H(H+1)
 =\begin{cases}t-2+3r,&\kappa=3,\\2r-2,&\kappa=4.\end{cases}
\]
Equality at zero requires $\kappa=4$, $r=1$, $h=k=t$.
For $e\ge2$ this forces $\eta=1$, hence every lower coordinate
is at most $q-1$. Replacing $f_0$ by $f_1=f_0-k$ gives strictness.
For $e=1$ it requires $g=1$, so the sole factor has rank four and
$t=2$. One character and one cuspidal centre give no edges.
Hence $\beta=5/2$, $h+b=2-r=1$, contrary to $h=2$.
This finishes the proof by \eqref{eq:sp-central-test}.
\end{proof}

\bibliographystyle{unsrt}
\bibliography{BibliographySp}

@misc{DengGL,
 author = {Taiwang Deng},
 title = {Vanishing near the virtual cohomological dimension of {$\mathrm{SL}_n(\mathbb Z)$}},
 year = {2026},
 howpublished = {Preprint, {arXiv}:2610.39960 [math.{NT}]},
 url = {https://arxiv.org/abs/2610.39960},
 arXiv = {arXiv:2610.39960}
}

@article{BL,
 author = {Bernstein, Joseph and Lapid, Erez},
 title = {On the meromorphic continuation of {Eisenstein} series},
 fjournal = {Journal of the American Mathematical Society},
 journal = {J. Am. Math. Soc.},
 issn = {0894-0347},
 volume = {37},
 number = {1},
 pages = {187--234},
 year = {2024},
 language = {English},
 doi = {10.1090/jams/1020},
 zbMATH = {7752243},
 Zbl = {1554.11048}
}

@article{BS,
 author = {Borel, Armand and Serre, Jean-Pierre},
 title = {Corners and arithmetic groups ({Appendice}: {Arrondissement} des varietes a coins par {A}. {Douady} et {L}. {Herault})},
 fjournal = {Commentarii Mathematici Helvetici},
 journal = {Comment. Math. Helv.},
 issn = {0010-2571},
 volume = {48},
 pages = {436--491},
 year = {1973},
 language = {English},
 doi = {10.1007/BF02566134},
 url = {https://eudml.org/doc/139559},
 zbMATH = {3430964},
 Zbl = {0274.22011}
}

@book{BW,
 author = {Borel, A. and Wallach, N.},
 title = {Continuous cohomology, discrete subgroups, and representations of reductive groups.},
 edition = {2nd ed.},
 fseries = {Mathematical Surveys and Monographs},
 series = {Math. Surv. Monogr.},
 issn = {0076-5376},
 volume = {67},
 isbn = {0-8218-0851-6},
 year = {2000},
 publisher = {Providence, RI: American Mathematical Society},
 language = {English},
 zbMATH = {1380627},
 Zbl = {0980.22015}
}

@article{BRS,
 author = {Br{\"u}ck, Benjamin and Santos Rego, Yuri and Sroka, Robin J.},
 title = {On the top-dimensional cohomology of arithmetic {Chevalley} groups},
 fjournal = {Proceedings of the American Mathematical Society},
 journal = {Proc. Am. Math. Soc.},
 issn = {0002-9939},
 volume = {152},
 number = {10},
 pages = {4131--4139},
 year = {2024},
 language = {English},
 doi = {10.1090/proc/16948},
 zbMATH = {7910770},
 Zbl = {1566.11054}
}

@misc{BPS,
 author = {Benjamin Br{\"u}ck and Peter Patzt and Robin J. Sroka},
 title = {A presentation of symplectic {Steinberg} modules and cohomology of {$\operatorname{Sp}_{2n}(\mathbb{Z})$}},
 year = {2023},
 howpublished = {Preprint, {arXiv}:2306.03180 [math.{AT}] (2023)},
 url = {https://arxiv.org/abs/2306.03180},
 arXiv = {arXiv:2306.03180}
}

@book{CL,
 author = {Chenevier, Ga{\"e}tan and Lannes, Jean},
 title = {Automorphic forms and even unimodular lattices. {Kneser} neighbors of {Niemeier} lattices. {Translated} by {R}. {Ern{\'e}}},
 fseries = {Ergebnisse der Mathematik und ihrer Grenzgebiete. 3. Folge},
 series = {Ergeb. Math. Grenzgeb., 3. Folge},
 issn = {0071-1136},
 volume = {69},
 isbn = {978-3-319-95890-3; 978-3-319-95891-0},
 year = {2019},
 publisher = {Cham: Springer},
 language = {English},
 doi = {10.1007/978-3-319-95891-0},
 zbMATH = {6999564},
 Zbl = {1430.11001}
}

@book{CR,
 author = {Chenevier, Ga{\"e}tan and Renard, David},
 title = {Level one algebraic cusp forms of classical groups of small rank},
 fseries = {Memoirs of the American Mathematical Society},
 series = {Mem. Am. Math. Soc.},
 issn = {0065-9266},
 volume = {1121},
 isbn = {978-1-4704-1094-0; 978-1-4704-2509-8},
 year = {2015},
 publisher = {Providence, RI: American Mathematical Society (AMS)},
 language = {English},
 doi = {10.1090/memo/1121},
 zbMATH = {6479614},
 Zbl = {1376.11036}
}

@article{Franke,
 author = {Franke, Jens},
 title = {Harmonic analysis in weighted {{\(L_2\)}}-spaces},
 fjournal = {Annales Scientifiques de l'{\'E}cole Normale Sup{\'e}rieure. Quatri{\`e}me S{\'e}rie},
 journal = {Ann. Sci. {\'E}c. Norm. Sup{\'e}r. (4)},
 issn = {0012-9593},
 volume = {31},
 number = {2},
 pages = {181--279},
 year = {1998},
 language = {English},
 doi = {10.1016/S0012-9593(98)80015-3},
 url = {https://eudml.org/doc/82460},
 zbMATH = {1146352},
 Zbl = {0938.11026}
}

@incollection{FrankeModel,
 author = {Franke, Jens},
 title = {A topological model for some summand of the {Eisenstein} cohomology of congruence subgroups},
 booktitle = {Eisenstein series and applications. Collected articles related to the workshop, Palo Alto, CA, USA, August 15--19, 2005},
 isbn = {978-0-8176-4496-3},
 pages = {27--85},
 year = {2008},
 publisher = {Basel: Birkh{\"a}user},
 language = {English},
 doi = {10.1007/978-0-8176-4639-4_2},
 zbMATH = {5286817},
 Zbl = {1243.11066}
}

@article{Hain,
 author = {Hain, Richard},
 title = {The rational cohomology ring of the moduli space of abelian 3-folds.},
 fjournal = {Mathematical Research Letters},
 journal = {Math. Res. Lett.},
 issn = {1073-2780},
 volume = {9},
 number = {4},
 pages = {473--491},
 year = {2002},
 language = {English},
 doi = {10.4310/MRL.2002.v9.n4.a7},
 zbMATH = {1886042},
 Zbl = {1058.14062}
}

@article{HT,
 author = {Hulek, Klaus and Tommasi, Orsola},
 title = {Cohomology of the second {Voronoi} compactification of {{\(\mathcal A_4\)}}},
 fjournal = {Documenta Mathematica},
 journal = {Doc. Math.},
 issn = {1431-0635},
 volume = {17},
 pages = {195--244},
 year = {2012},
 language = {English},
 doi = {10.4171/dm/366},
 zbMATH = {6097004},
 Zbl = {1253.14044}
}

@article{KT,
 author = {Kresch, Andrew and Tamvakis, Harry},
 title = {Quantum cohomology of the {Lagrangian} {Grassmannian}.},
 fjournal = {Journal of Algebraic Geometry},
 journal = {J. Algebr. Geom.},
 issn = {1056-3911},
 volume = {12},
 number = {4},
 pages = {777--810},
 year = {2003},
 language = {English},
 doi = {10.1090/S1056-3911-03-00347-3},
 zbMATH = {2005103},
 Zbl = {1051.53070}
}

@article{MW,
 author = {Moeglin, C. and Waldspurger, J.-L.},
 title = {Le spectre r{\'e}siduel de {GL}(n). ({The} residual spectrum for {GL}(n))},
 fjournal = {Annales Scientifiques de l'{\'E}cole Normale Sup{\'e}rieure. Quatri{\`e}me S{\'e}rie},
 journal = {Ann. Sci. {\'E}c. Norm. Sup{\'e}r. (4)},
 issn = {0012-9593},
 volume = {22},
 number = {4},
 pages = {605--674},
 year = {1989},
 language = {French},
 doi = {10.24033/asens.1595},
 url = {https://eudml.org/doc/82264},
 zbMATH = {4139844},
 Zbl = {0696.10023}
}

@article{Grbac2009,
 author = {Grbac, Neven},
 title = {Residual spectra of split classical groups and their inner forms},
 fjournal = {Canadian Journal of Mathematics},
 journal = {Can. J. Math.},
 issn = {0008-414X},
 volume = {61},
 number = {4},
 pages = {779--806},
 year = {2009},
 language = {English},
 doi = {10.4153/CJM-2009-042-3},
 zbMATH = {5585515},
 Zbl = {1239.11065}
}

@article{Muic2009,
 author = {Mui{\'c}, Goran},
 title = {Intertwining operators and composition series of generalized and degenerate principal series for {{\(\mathrm{Sp}(4,\mathbb R)\)}}},
 fjournal = {Glasnik Matemati{\v{c}}ki. Serija III},
 journal = {Glas. Mat., III. Ser.},
 issn = {0017-095X},
 volume = {44},
 number = {2},
 pages = {349--399},
 year = {2009},
 language = {English},
 doi = {10.3336/gm.44.2.08},
 zbMATH = {5653718},
 Zbl = {1186.22019}
}

@article{VZ,
  title={Unitary representations with non-zero cohomology},
  author={Vogan, David A and Zuckerman, Gregg J},
  journal={Compositio Mathematica},
  volume={53},
  number={1},
  pages={51--90},
  year={1984}
}

@article{Moeglin2008,
 author = {M{\oe}glin, C.},
 title = {Non-cuspidal square integrable automorphic forms.},
 fjournal = {Manuscripta Mathematica},
 journal = {Manuscr. Math.},
 issn = {0025-2611},
 volume = {127},
 number = {4},
 pages = {411--467},
 year = {2008},
 language = {French},
 doi = {10.1007/s00229-008-0205-8},
 zbMATH = {5520091},
 Zbl = {1306.11041}
}

@article{Moeglin2011,
 author = {M{\oe}glin, C.},
 title = {Image of normalized intertwining operators and poles of the {Eisenstein} series},
 fjournal = {Advances in Mathematics},
 journal = {Adv. Math.},
 issn = {0001-8708},
 volume = {228},
 number = {2},
 pages = {1068--1134},
 year = {2011},
 language = {French},
 doi = {10.1016/j.aim.2011.06.003},
 zbMATH = {5949100},
 Zbl = {1225.22016}
}

@article{AMR,
 author = {Arancibia, Nicol{\'a}s and Moeglin, Colette and Renard, David},
 title = {Arthur packets for classical and unitary groups},
 fjournal = {Annales de la Facult{\'e} des Sciences de Toulouse. Math{\'e}matiques. S{\'e}rie VI},
 journal = {Ann. Fac. Sci. Toulouse, Math. (6)},
 issn = {0240-2963},
 volume = {27},
 number = {5},
 pages = {1023--1105},
 year = {2018},
 language = {French},
 doi = {10.5802/afst.1590},
 zbMATH = {7052700},
 Zbl = {1420.22018}
}

@article{FS,
 author = {Franke, Jens and Schwermer, Joachim},
 title = {A decomposition of spaces of automorphic forms, and the {Eisenstein} cohomology of arithmetic groups},
 fjournal = {Mathematische Annalen},
 journal = {Math. Ann.},
 issn = {0025-5831},
 volume = {311},
 number = {4},
 pages = {765--790},
 year = {1998},
 language = {English},
 doi = {10.1007/s002080050208},
 zbMATH = {1221872},
 Zbl = {0924.11042}
}

@article{Grbac2012,
 author = {Grbac, Neven},
 title = {The {Franke} filtration of the spaces of automorphic forms supported in a maximal proper parabolic subgroup},
 fjournal = {Glasnik Matemati{\v{c}}ki. Serija III},
 journal = {Glas. Mat., III. Ser.},
 issn = {0017-095X},
 volume = {47},
 number = {2},
 pages = {351--372},
 year = {2012},
 language = {English},
 doi = {10.3336/gm.47.2.10},
 zbMATH = {6144179},
 Zbl = {1263.22013}
}

@incollection{Arthur,
 author = {Arthur, James},
 title = {The endoscopic classification of representations},
 booktitle = {Automorphic representations and \(L\)-functions. Proceedings of the international colloquium, Mumbai, India, January 3--11, 2012},
 isbn = {978-93-80250-49-6},
 pages = {1--22},
 year = {2013},
 publisher = {New Delhi: Hindustan Book Agency; Mumbai: Tata Institute of Fundamental Research},
 language = {English},
 zbMATH = {6322102},
 Zbl = {1297.22023}
}

@misc{BorelJacquet1979,
 author = {Borel, Armand and Jacquet, H.},
 title = {Automorphic forms and automorphic representations},
 year = {1979},
 language = {English},
 howpublished = {Automorphic forms, representations and {L}-functions, {Proc}. {Symp}. {Pure} {Math}. {Am}. {Math}. {Soc}., {Corvallis}/{Oregon} 1977, {Proc}. {Symp}. {Pure} {Math}. 33, 1, 189-202 (1979).},
 zbMATH = {3643576},
 Zbl = {0414.22020}
}

@incollection{Borel2007,
 author = {Borel, Armand},
 title = {Automorphic forms on reductive groups},
 booktitle = {Automorphic forms and applications. Papers of the IAS/Park City Mathematics Institute, Park City, UT, USA, July 1--20, 2002},
 isbn = {978-0-8218-2873-1},
 pages = {7--39},
 year = {2007},
 publisher = {Providence, RI: American Mathematical Society (AMS)},
 language = {English},
 zbMATH = {5233936},
 Zbl = {1137.11032}
}

@book{Weibel1994,
 author = {Weibel, Charles A.},
 title = {An introduction to homological algebra},
 fseries = {Cambridge Studies in Advanced Mathematics},
 series = {Camb. Stud. Adv. Math.},
 volume = {38},
 isbn = {0-521-43500-5},
 year = {1994},
 publisher = {Cambridge: Cambridge University Press},
 language = {English},
 zbMATH = {595200},
 Zbl = {0797.18001}
}

@book{Humphreys1990,
 author = {Humphreys, James E.},
 title = {Reflection groups and {Coxeter} groups},
 fseries = {Cambridge Studies in Advanced Mathematics},
 series = {Camb. Stud. Adv. Math.},
 volume = {29},
 isbn = {0-521-37510-X},
 year = {1990},
 publisher = {Cambridge etc.: Cambridge University Press},
 language = {English},
 zbMATH = {47598},
 Zbl = {0725.20028}
}

@article{AJ1987,
 author = {Adams, Jeffrey and Johnson, Joseph F.},
 title = {Endoscopic groups and packets of non-tempered representations},
 fjournal = {Compositio Mathematica},
 journal = {Compos. Math.},
 issn = {0010-437X},
 volume = {64},
 pages = {271--309},
 year = {1987},
 language = {English},
 url = {https://eudml.org/doc/89877},
 zbMATH = {4055938},
 Zbl = {0647.22008}
}

@article{MatringeOffen2022,
 author = {Matringe, Nadir and Offen, Omer},
 title = {Intertwining periods and distinction for {{\(p\)}}-adic {Galois} symmetric pairs},
 fjournal = {Proceedings of the London Mathematical Society. Third Series},
 journal = {Proc. Lond. Math. Soc. (3)},
 issn = {0024-6115},
 volume = {125},
 number = {5},
 pages = {1179--1252},
 year = {2022},
 language = {English},
 doi = {10.1112/plms.12481},
 zbMATH = {7740416},
 Zbl = {1530.22014}
}

@article{GanKyoto,
 author = {Gan, Wee Teck and Lomel{\'{\i}}, Luis},
 title = {Globalization of supercuspidal representations over function fields and applications},
 fjournal = {Journal of the European Mathematical Society (JEMS)},
 journal = {J. Eur. Math. Soc. (JEMS)},
 issn = {1435-9855},
 volume = {20},
 number = {11},
 pages = {2813--2858},
 year = {2018},
 language = {English},
 doi = {10.4171/JEMS/825},
 zbMATH = {6965905},
 Zbl = {1454.11099}
}

@article{MillerSchmid2012,
 author = {Miller, Stephen D. and Schmid, Wilfried},
 title = {The archimedean theory of the exterior square {{\(L\)}}-functions over {{\(\mathbb{Q}\)}}},
 fjournal = {Journal of the American Mathematical Society},
 journal = {J. Am. Math. Soc.},
 issn = {0894-0347},
 volume = {25},
 number = {2},
 pages = {465--506},
 year = {2012},
 language = {English},
 doi = {10.1090/S0894-0347-2011-00719-4},
 zbMATH = {6022634},
 Zbl = {1292.11062}
}

@article{MagaardSavin2020,
 author = {Magaard, Kay and Savin, Gordan},
 title = {Computing finite {Galois} groups arising from automorphic forms},
 fjournal = {Journal of Algebra},
 journal = {J. Algebra},
 issn = {0021-8693},
 volume = {561},
 pages = {256--272},
 year = {2020},
 language = {English},
 doi = {10.1016/j.jalgebra.2019.09.031},
 zbMATH = {7239068},
 Zbl = {1471.11180}
}

@misc{Atobe2018,
 author = {Hiraku Atobe},
 title = {Applications of {Arthur}'s multiplicity formula to {Siegel} modular forms},
 year = {2018},
 howpublished = {Preprint, {arXiv}:1810.09089 [math.{NT}] (2018)},
 url = {https://arxiv.org/abs/1810.09089},
 arXiv = {arXiv:1810.09089}
}

@incollection {HTTopology,
    AUTHOR = {Hulek, Klaus and Tommasi, Orsola},
     TITLE = {The topology of {$\mathcal A_g$} and its compactifications},
 BOOKTITLE = {Geometry of moduli},
    SERIES = {Abel Symp.},
    VOLUME = {14},
     PAGES = {135--193},
      NOTE = {With an appendix by Olivier Ta\"ibi},
 PUBLISHER = {Springer, Cham},
      YEAR = {2018},
      ISBN = {978-3-319-94880-5; 978-3-319-94881-2},
   MRCLASS = {14K10 (11F70)},
  MRNUMBER = {3968046},
}

@article{Deligne1974,
 author = {Deligne, Pierre},
 title = {La conjecture de {Weil}. {I}},
 fjournal = {Uspekhi Matematicheskikh Nauk [N. S.]},
 journal = {Usp. Mat. Nauk},
 issn = {0042-1316},
 volume = {30},
 number = {5(185)},
 pages = {159--190},
 year = {1975},
 language = {Russian},
 zbMATH = {3491108},
 Zbl = {0314.14007}
}

@book{MilnorStasheff1974,
 author = {Milnor, John W. and Stasheff, James D.},
 title = {Characteristic classes},
 fseries = {Texts and Readings in Mathematics},
 series = {Texts Read. Math.},
 issn = {2366-8717},
 volume = {32},
 isbn = {81-85931-52-6},
 year = {2005},
 publisher = {New Delhi: Hindustan Book Agency},
 language = {English},
 zbMATH = {2195681},
 Zbl = {1079.57504}
}
\end{document}